\documentclass[11pt,a4paper,reqno]{amsart}
\makeatletter
\def\l@subsection{\@tocline{2}{0pt}{2.5pc}{5pc}{}}
\def\l@subsubsection{\@tocline{3}{0pt}{4.5pc}{7pc}{}}
\makeatother

\usepackage[utf8]{inputenc}
\usepackage[T1]{fontenc}
\usepackage{lmodern}
\usepackage[american]{babel}
\usepackage{microtype}
\AtBeginDocument{\sbox0{$\left(\frac{1}{2}\right)$}}

\usepackage{amsmath, amsfonts, amssymb, amsthm, mathtools}
\usepackage{etoolbox}
\usepackage[shortlabels]{enumitem}

\usepackage{geometry}
\usepackage{fancyhdr, lastpage}
\headwidth=\textwidth
\usepackage{graphicx}
\usepackage[svgnames]{xcolor}
\usepackage{tikz-cd}
\usepackage[colorlinks=true, urlcolor=blue, linkcolor=DarkBlue, citecolor=DarkGreen]{hyperref}

\theoremstyle{plain}
\newtheorem{theorem}{Theorem}[section]
\newtheorem{proposition}[theorem]{Proposition}
\newtheorem{corollary}[theorem]{Corollary}
\newtheorem{lemma}[theorem]{Lemma}

\newtheorem{maintheorem}{Theorem}

\theoremstyle{definition}
\newtheorem{definition}[theorem]{Definition}

\theoremstyle{remark}
\newtheorem{remark}{Remark}[section]
\AtBeginEnvironment{remark}{%
	\pushQED{\qed}%
}
\AtEndEnvironment{remark}{\popQED}

\newtheorem{example}{Example}[section]
\AtBeginEnvironment{example}{%
	\pushQED{\qed}%
}
\AtEndEnvironment{example}{\popQED}

\newcommand{\inv}[1]{{#1}^{-1}}

\providecommand{\ZZ}{\mathbb{Z}}
\providecommand{\QQ}{\mathbb{Q}}
\providecommand{\RR}{\mathbb{R}}
\providecommand{\CC}{\mathbb{C}}
\providecommand{\C}{\mathbb{C}}
\providecommand{\HH}{\mathbb{H}}
\providecommand{\PP}{\mathbb{P}}
\providecommand{\RP}{\mathbb{RP}}

\newcommand{\ee}[1]{\mathrm{e}^{#1}}
\newcommand{\abs}[1]{\left\vert #1 \right\vert}
\newcommand{\norm}[1]{\left\lVert#1\right\rVert}
\newcommand{\set}[2]{\left\{#1 \,\middle|\, #2\right\}}
\newcommand{\quer}[1]{\overline{#1}}
\newcommand{\id}{\textup{id}}
\newcommand{\del}{\partial}
\newcommand{\dif}{\mathrm{d}}
\newcommand{\eps}{\varepsilon}

\newcommand{\g}{\mathfrak{g}}
\newcommand{\h}{\mathfrak{h}}
\newcommand{\kk}{\mathfrak{k}}
\newcommand{\m}{\mathfrak{m}}
\newcommand{\n}{\mathfrak{n}}
\newcommand{\bb}{\mathfrak{b}}
\newcommand{\ttt}{\mathfrak{t}}
\newcommand{\gl}[1]{\mathfrak{gl}(#1,\CC)}
\newcommand{\glk}{\gl{k}}
\newcommand{\sll}[1]{\mathfrak{sl}(#1,\CC)}
\newcommand{\slk}{\sll{k}}

\DeclareMathOperator{\Gl}{GL}

\newcommand{\SL}[1]{\mathrm{SL}(#1,\CC)}
\newcommand{\SLk}{\SL{k}}
\newcommand{\PSL}[1]{\mathrm{PSL}(#1,\CC)}
\newcommand{\PSLk}{\PSL{k}}
\newcommand{\SU}[1]{\mathrm{SU}(#1)}
\newcommand{\SUk}{\SU{k}}
\newcommand{\PSUk}{\mathrm{PSU}(k)}

\newcommand{\nil}{\mathcal{N}}

\newcommand{\nild}{\widetilde{\nil}}
\newcommand{\orb}[1]{\mathcal{O}_{#1}}
\newcommand{\Torb}[1]{\widetilde{\mathcal{O}}_{#1}}
\newcommand{\Oreg}{\mathcal{O}_{\mathrm{reg}}}
\newcommand{\TOreg}{\widetilde{\mathcal{O}}_{\mathrm{reg}}}
\newcommand{\Osubreg}{\mathcal{O}_{\mathrm{subreg}}}
\newcommand{\TOsubreg}{\widetilde{\mathcal{O}}_{\mathrm{subreg}}}
\newcommand{\Bor}{\mathcal{B}}
\newcommand{\IC}{\mathrm{IC}}

\DeclareMathOperator{\Ad}{Ad}
\DeclareMathOperator{\ad}{ad}
\DeclareMathOperator{\tr}{tr}
\DeclareMathOperator{\Hom}{Hom}
\DeclareMathOperator{\lie}{Lie}
\DeclareMathOperator{\rk}{rk}
\DeclareMathOperator{\codim}{codim}
\DeclareMathOperator{\IH}{IH}

\title[]{One-Parameter Subgroup Weight Filters and Extension Criteria for Differential Forms on the Nilpotent Cone}

\author{Greg L. A. Weiler}
\thanks{\textit{Acknowledgement.} While working on this manuscript, the author was supported as a member and associate member by the DFG RTG 2491 ``Fourier Analysis and Spectral Theory''.}
\address{Mathematisches Institut, Georg-August-Universit\"at G\"ottingen, Bunsenstra\ss e 3--5, 37073 G\"ottingen, Germany}
\email{greg.weiler@mathematik.uni-goettingen.de}

\date{\today}
\begin{document}

\begin{abstract}
	For the nilpotent cone $\mathcal{N} \subset \mathfrak{sl}(k, \mathbb{C})$ ($k \ge 3$) of $G = \mathrm{SL}(k, \mathbb{C})$ with maximal compact subgroup $K = \mathrm{SU}(k)$, maximal torus $T$, regular orbit $\mathcal{O}_{\mathrm{reg}}$, and Springer resolution $\widetilde{\mathcal{N}} \cong \mathrm{T}^\vee(G/B) \to \mathcal{N}$, pulling back positive-degree closed left-$K$-invariant forms from $K/T$ along the Springer--Iwasawa map $f_K = \psi \circ f \colon \mathcal{O}_{\mathrm{reg}} \to K/T$ renders them exact on $\mathcal{O}_{\mathrm{reg}}$, yet no interior primitive of a non-trivial class extends smoothly across $\partial\mathcal{O}_{\mathrm{reg}}$ downstairs or across $\partial\widetilde{\mathcal{O}}_{\mathrm{reg}}$ on $\widetilde{\mathcal{N}}$ upstairs. Simultaneously, the vanishing $\mathrm{IH}^{>0}(\mathcal{N}, \mathbb{Q}) = 0$ forces local $L^2$-acyclicity $\mathrm{H}_{(2)}^{>0}(U \cap \mathcal{O}_{\mathrm{reg}}) = 0$, obstructing square-integrability of all closed representatives of non-trivial odd classes in $\mathrm{H}^*(\mathcal{O}_{\mathrm{reg}}; \mathbb{C}) \cong \mathrm{H}^*(K; \mathbb{C})$. The objective of this paper is to capture, measure, and classify these smooth and $L^2$ boundary obstructions algebraically at the level of explicit differential forms.
	
	Localizing along the open dense subregular stratum $\mathcal{O}_{\mathrm{subreg}}$ via a Slodowy slice $S_x$ reduces the analysis to the punctured Kleinian surface $X_0^\circ = S_x \cap \mathcal{O}_{\mathrm{reg}} \cong (\mathbb{C}^2 \setminus \{0\})/\mu_k$ equipped with Slodowy's contracting $\mathbb{C}^\times$-action $\rho(t) = t^2\mathrm{Ad}(\lambda(t^{-1}))$ of weights $(2, k, k)$ and the conical quotient metric $g_{\mathrm{orb}}$. Using the equivariance relation $f(\rho(t)s) = \lambda(t^{-1}) \cdot f(s)$, we obtain raywise bihomogeneous Laurent expansions for flag pullbacks, and establish a sharp radial $\rho$-weight filter for uniformly radially expandable $p$-forms with minimal weight $W_0$: pointwise $g_{\mathrm{orb}}$-boundedness near $x$ holds if and only if $W_0 \ge p$ (with $W_0 \ge 2p$ necessary for smooth extension on $S_x$), while local $L^2$-integrability holds if and only if $W_0 > p - 2$. In degrees $p \ge 2$, every closed $L^2$-integrable $\rho(t)$-finite form is forced into weights $W \ge 1$ and explicitly cobounded in $L^2$ by the radial Euler homotopy $h_{(W)} = \frac{1}{W}\iota_{\mathcal{E}_\rho^{\mathrm{rad}}}$, realizing local $L^2$-acyclicity at the cochain level. 
	
	We evaluate the filter explicitly for $\mathfrak{sl}(3, \mathbb{C})$ across degrees $p = 2, 3, 4$, and show that $\Omega_{\mathrm{can}}$ has universal weight $\kappa = 2$ on the subregular slice of every simple complex Lie algebra, extending the weight filter and $L^2$-threshold to all Dynkin types. 
\end{abstract}

\maketitle

\tableofcontents

\section{Introduction and Main Results}

\subsection{The Boundary Extension Problem on the Nilpotent Cone}
For the complex special linear group $G = \SLk$ ($k \ge 3$) with Lie algebra $\g = \slk$, maximal compact subgroup $K = \SUk$, Borel subgroup $B$, and maximal compact torus $T = K \cap B$, the nilpotent cone $\nil \subset \g$ is a singular, normal, irreducible affine cone variety stratified into finitely many adjoint $G$-orbits \cite{Jantzen2004, chrissginz}. Its unique open dense stratum is the regular nilpotent orbit $\Oreg$, whose complement $\del\Oreg = \nil \setminus \Oreg$ is the closure of the codimension-$2$ subregular orbit $\Osubreg$ \cite{Slodowy1980}. Resolving the singularities of $\nil$ via the Springer resolution $p_2 \colon \nild \cong \mathrm{T}^\vee(G/B) \to \nil$ and applying the Iwasawa diffeomorphism $\psi \colon G/B \xrightarrow{\sim} K/T$ links the singular cone $\nil$, its smooth regular locus $\Oreg$, and the compact flag manifold $K/T$ through the Springer--Iwasawa diagram~\eqref{pbdiag}.

The three spaces in this diagram exhibit contrasting cohomological behavior:
\begin{enumerate}[(1)]
	\item Upstairs on the resolution $\nild \simeq G/B \cong K/T$, the complex cohomology ring is isomorphic to the coinvariant algebra $\mathrm{H}^*(\nild; \CC) \cong \mathrm{H}^*(K/T; \CC) \cong S(\h^\vee)/I_W$, which is concentrated in even degrees and generated multiplicatively in degree $2$ by the weight curvature forms $\omega_\lambda = \lambda(F_{\ttt})$ (see our companion paper~\cite{Weiler2026a}).
	\item On the smooth open stratum $\Oreg \simeq \PSUk$, the de Rham cohomology 
	\[\mathrm{H}^*(\Oreg; \CC) \cong \mathrm{H}^*(\SUk; \CC)\]
is a free exterior algebra generated entirely in odd degrees $3, 5, \dots, 2k-1$; in particular, $\mathrm{H}^2(\Oreg; \CC) = 0$.
	\item Across the singular cone $\nil$, Borho and MacPherson's application of the Beilinson--Bernstein--Deligne--Gabber decomposition theorem \cite{borho_macpherson_1981, borho1983partial} establishes that $\nil$ is a rational homology manifold whose middle intersection cohomology vanishes in all positive degrees, $\IH^{>0}(\nil, \QQ) = 0$. By the Cheeger--Goresky--MacPherson theorem \cite{cheeger1982}, this topological acyclicity translates analytically into local $L^2$-acyclicity, $\mathrm{H}_{(2)}^{>0}(U \cap \Oreg) = 0$, on conical neighborhoods $U \subset \nil$ of singular points.
\end{enumerate}

In \cite{Weiler2026a}, we constructed explicit left-$K$-invariant differential forms realizing Borel's presentation directly on $K/T$ and $K$: horizontal relative transgression primitives $\alpha_j \in (\Lambda^{2j-1}\m_\CC^\vee)^T$ satisfying $\dif_\m \alpha_j = -p_j(F_{\ttt})$ on $K/T$, non-Weyl-invariant curvature $2$-forms $\omega_\lambda = \lambda(F_{\ttt})$ generating $\mathrm{H}^2(K/T; \CC)$, and bi-invariant odd cocycles $\eta_j = \frac{j}{2j-1}\tr(\theta_{\mathrm{MC}}^{2j-1})$ generating $\mathrm{H}^*(K; \CC)$. In the present paper, we transport these explicit differential forms onto $\Oreg$ along the Springer--Iwasawa map $f_K = \psi \circ f \colon \Oreg \to K/T$ (where $f = p_1 \circ \inv{\tilde{p}_2}$ assigns to each regular nilpotent matrix its unique stabilizing flag) and study their boundary behavior as one approaches the singular locus $\del\Oreg$.

Because $\mathrm{H}^*(K/T; \CC)$ is generated in degree $2$ while $\mathrm{H}^2(\Oreg; \CC) = 0$, pulling back along $f_K$ annihilates all positive-degree cohomology: every closed left-$K$-invariant form $\omega_K$ of degree $2d \ge 2$ on $K/T$ becomes exact on $\Oreg$, admitting an interior primitive $\beta \in \Omega^{2d-1}(\Oreg; \CC)$ with $\dif\beta = f_K^*\omega_K$. Whenever $[\omega_K] \neq 0 \in \mathrm{H}^{2d}(K/T; \CC)$, however, the lifted form $\widetilde{\omega}_K := p_1^*\psi^*\omega_K \in \Omega^{2d}_{\mathrm{cl}}(\nild; \CC)$ (which agrees with $\tilde{p}_2^*(f_K^*\omega_K)$ on $\TOreg$) remains cohomologically non-trivial on the full resolution $\nild$; consequently, no interior primitive $\beta$ on $\Oreg$ can extend smoothly across $\del\Oreg$ downstairs or lift to a smooth form across $\del\TOreg$ on $\nild$ upstairs. Simultaneously, the local $L^2$-acyclicity $\mathrm{H}_{(2)}^{>0}(U \cap \Oreg) = 0$ forbids any closed representative of a non-trivial odd cohomology class $[\eta_j^{\mathrm{reg}}]$ on $\Oreg$ from being square-integrable near the singular boundary. The central objective of this paper is to capture, measure, and classify these smooth and $L^2$ boundary obstructions algebraically at the level of explicit differential forms. 

A naive radial analysis at the cone vertex $0 \in \nil$ cannot detect these obstructions: because $f_K$ is invariant under scalar homotheties $\xi \mapsto c\,\xi$ ($c \in \CC^\times$) and the full cone has complex dimension $k(k-1)$, scale-invariant forms of degree $i < k(k-1)$ converge radially at the apex. Instead, the singular behavior is governed transversely by the open dense subregular boundary stratum $\Osubreg \subset \del\Oreg$. Under the Springer resolution, pulling back halves complex codimensions, so $\TOsubreg$ is a divisor in $\nild$ whereas the deeper strata $\widetilde{\Sigma}$ have complex codimension at least $2$ (and are automatically bridged by Hartogs' extension theorem for holomorphic forms). Passing to a Slodowy slice $S_x = x + \mathfrak{z}_\g(y)$ at $x \in \Osubreg$ \cite{Slodowy1980} factors out the smooth contractible tangential directions along $\Osubreg$ via a local product decomposition \cite{chrissginz}, compressing the entire high-dimensional boundary analysis onto the two-dimensional punctured Kleinian surface
\begin{align*}
	X_0^\circ \;:=\; (S_x \cap \nil) \setminus \{x\} \;=\; S_x \cap \Oreg \;&\cong\; \set{(u, v, w) \in \CC^3 \setminus \{(0,0,0)\}}{u^k + vw = 0}\\
\;&\cong\; (\CC^2 \setminus \{0\})/\mu_k,
\end{align*}
whose minimal resolution $\widetilde{X}_0 = p_2^{-1}(X_0)$ replaces the isolated $A_{k-1}$ rational double point $x$ by the subregular Dynkin curve $\Bor_x = \bigcup_{i=1}^{k-1} C_i$ (with $C_i \cong \PP^1$).

The decisive algebraic tool on $X_0^\circ$ is Slodowy's contracting $\CC^\times$-action $\rho(t) = t^2\Ad(\lambda(\inv{t}))$, built from the Jacobson--Morozov one-parameter subgroup $\lambda \colon \CC^\times \to G$, which acts with weights $(2, k, k)$ on $(u, v, w)$ and scales the flat conical quotient metric $g_{\mathrm{orb}} = \dif r \otimes \dif r + r^2 g_{S^3/\mu_k}$ by $\rho(r_0)^*g_{\mathrm{orb}} = r_0^2 g_{\mathrm{orb}}$ ($r_0 \in \RR_{>0}$). Crucially, the restricted flag map intertwines $\rho(t)$ with left translation on $G/B$:
\[
f\big(\rho(t)s\big) \;=\; \lambda(\inv{t}) \cdot f(s) \qquad (s \in X_0^\circ, \; t \in \CC^\times).
\]
This equivariance turns the analytic behavior of flag pullbacks near $\Osubreg$ into an algebraic weight problem governed by the $\lambda$-fixed points in the subregular Springer fiber $\Bor_x$. Decomposing differential forms on $X_0^\circ$ by radial $\rho$-weight yields a differential-form analogue of the Hilbert--Mumford criterion: pointwise $g_{\mathrm{orb}}$-boundedness, ambient smooth extension, and local $L^2$-integrability are governed by linear weight inequalities ($W_0 \ge p$, $W_0 \ge 2p$, and $W_0 > p - 2$), while in degrees $p \ge 2$ the radial Euler vector field $\mathcal{E}_\rho^{\mathrm{rad}}$ provides an explicit algebraic contracting homotopy $h_{(W)} = \frac{1}{W}\iota_{\mathcal{E}_\rho^{\mathrm{rad}}}$ that cobounds every closed $L^2$-admissible algebraic form directly in $L^2$.

\subsection{Statement of Principal Results}
The primary contributions of this paper establish the boundary obstructions on $\Oreg$, construct the algebraic one-parameter subgroup weight filter and $L^2$-threshold on the subregular slice, realize the filter explicitly on $\mathfrak{sl}_3(\CC)$, and extend it uniformly across all simple complex Lie algebras across five main results. Throughout, we fix $G = \SLk$ ($k \ge 3$) with Lie algebra $\g = \slk$, Borel subgroup $B$, maximal compact subgroup $K = \SUk$, maximal torus $T = K \cap B$, Springer resolution $p_2 \colon \nild \cong \mathrm{T}^\vee(G/B) \to \nil$, flag map $f = p_1 \circ \inv{\tilde{p}_2} \colon \Oreg \to G/B$, and Iwasawa diffeomorphism $\psi \colon G/B \xrightarrow{\sim} K/T$, setting $f_K := \psi \circ f \colon \Oreg \to K/T$.

\paragraph{\textit{1. Exactness of Flag-Manifold Pullbacks and Boundary Obstructions.}}
Because $\mathrm{H}^*(K/T; \CC)$ is generated multiplicatively in degree $2$ (\cite[Theorem~2.5]{Weiler2026a}) while \[\mathrm{H}^*(\Oreg; \CC) \cong \mathrm{H}^*(\SUk; \CC)\]
is an exterior algebra generated in odd degrees (Theorem~\ref{oregsuk}), pulling back along $f_K$ forces every positive-degree closed left-$K$-invariant form on $K/T$ to become exact on $\Oreg$. Combining this degree mismatch with the intersection-cohomological acyclicity $\IH^{>0}(\nil, \QQ) = 0$ (Propositions~\ref{prop:ih_nil_vanishing} and~\ref{prop:borho_rhm}) yields smooth and $L^2$ boundary obstructions localized to a subregular Slodowy slice $X_0 = S_x \cap \nil$ for $x \in \Osubreg$, $X_0^\circ = X_0 \setminus \{x\} = S_x \cap \Oreg$ (proven in Theorem~\ref{excri}, Corollary~\ref{cor:topological_obstruction}, Proposition~\ref{prop:upstairs_downstairs_bridge}, and Example~\ref{ex:weight_curvature_slodowy}):	
\begin{maintheorem}[Exactness and Boundary Obstructions on $\Oreg$]\label{thm:intro_exactness_obstruction}
	Let $\omega_K \in \prescript{K}{}{\Omega}^{2d}_{\mathrm{cl}}(K/T; \CC)$ ($d \ge 1$) be a positive-degree closed left-$K$-invariant differential form on $K/T$, with lift $\widetilde{\omega}_K := p_1^*\psi^*\omega_K \in \Omega^{2d}_{\mathrm{cl}}(\nild; \CC)$:
	\begin{enumerate}[(i)]
		\item The pullback $\omega_{\mathrm{reg}} := f_K^*\omega_K$ is exact on $\Oreg$: there exists an interior primitive $\beta \in \Omega^{2d-1}(\Oreg; \CC)$ such that $\dif\beta = f_K^*\omega_K$.
		\item If $[\omega_K] \neq 0 \in \mathrm{H}^{2d}(K/T; \CC)$, then no interior primitive $\beta$ extends smoothly across $\del\Oreg$ downstairs on $\nil$, nor does its lift $\tilde{p}_2^*\beta$ extend smoothly across $\del\TOreg$ to the resolution $\nild$ upstairs.
		\item For $d = 1$ and $x \in \Osubreg$ with subregular Springer fiber $\Bor_x = \bigcup_{i=1}^{k-1} C_i$ ($C_i \cong \PP^1$), if $[\widetilde{\omega}_K|_{\Bor_x}] \neq 0 \in \mathrm{H}^2(\Bor_x; \CC)$ (which holds for every non-zero weight curvature $2$-form $\omega_\lambda = \lambda(F_{\ttt})$, $\lambda \in \h^\vee \setminus \{0\}$, with periods $\int_{C_i} \widetilde{\omega}_\lambda = 2\pi \mathrm{i}\,\langle \lambda, \alpha_i^\vee \rangle$), then $(f_K^*\omega_K)\vert{}_{X_0^\circ}$ does not extend smoothly across $\{x\} \subset X_0$ downstairs, and no transverse primitive extends smoothly across $\{x\} \subset X_0$ downstairs or across $\Bor_x \subset \widetilde{X}_0$ upstairs.
		\item Every closed representative of a non-trivial class in $\mathrm{H}^{2j-1}(\Oreg; \CC)$ ($2 \le j \le k$) fails square-integrability on any bounded conical neighborhood $B_R(0) \cap \Oreg$ of $0$, and on any conical product neighborhood $U \cap \Oreg$ of $x \in \Osubreg$ every closed representative of a non-trivial local class in $\mathrm{H}^p_{\mathrm{dR}}(U \cap \Oreg; \CC)$ ($p \ge 1$) fails square-integrability, with respect to a conical metric $g$.
	\end{enumerate}
\end{maintheorem}

\paragraph{\textit{2. The Algebraic One-Parameter Subgroup Weight Filter.}}
Localizing along the open dense subregular stratum $\Osubreg \subset \del\Oreg$ via a Slodowy slice $S_x = x + \mathfrak{z}_\g(y)$ compresses the transverse boundary geometry to the punctured Kleinian surface $X_0^\circ = S_x \cap \Oreg \cong \{u^k + vw = 0\} \setminus \{0\} \cong (\CC^2 \setminus \{0\})/\mu_k$, carrying Slodowy's contracting $\CC^\times$-action $\rho(t) = t^2\Ad(\lambda(\inv{t}))$ of weights $(2, k, k)$ and the conical quotient metric $g_{\mathrm{orb}} = \dif r \otimes \dif r + r^2 g_{S^3/\mu_k}$ (with $\rho(r_0)^*g_{\mathrm{orb}} = r_0^2 g_{\mathrm{orb}}$ and $\dif\mathrm{vol}_{g_{\mathrm{orb}}} = \frac{1}{4k^2}\Omega_{\mathrm{can}} \wedge \quer{\Omega}_{\mathrm{can}} = r^3\,\dif r \wedge \dif\mathrm{vol}_{S^3/\mu_k}$). Decomposing differential forms on $X_0^\circ$ by their radial $\rho(r_0)$-weights converts analytic boundary behavior into linear weight inequalities (proven in Lemmas~\ref{lem:springer_slodowy_intertwining}, \ref{lem:poincare_residue_quotient_metric}, and~\ref{lem:raywise_expansion_existence}, Theorem~\ref{thm:algebraic_extension_criterion}, and Corollaries~\ref{cor:holomorphic_antiholomorphic_filter} and~\ref{cor:smooth_forms_iwasawa_filter}):

\begin{maintheorem}[Algebraic 1PS Extension Criterion and Raywise Filter]\label{thm:intro_weight_filter}
	Let $x \in \Osubreg \subset \slk$ ($k \ge 3$) with punctured Kleinian slice $X_0^\circ \cong (0, \infty) \times (S^3/\mu_k)$ and contracting action $\rho(t) = t^2\Ad(\lambda(\inv{t}))$:
	\begin{enumerate}[(i)]
		\item The restricted flag map satisfies the $\CC^\times$-equivariance identity $f(\rho(t)s) = \lambda(\inv{t}) \cdot f(s)$ for all $s \in X_0^\circ$ and $t \in \CC^\times$. For every real-analytic $p$-form $\omega_K \in \Omega^p(K/T; \CC)$ ($p \ge 1$), the pullback $\varphi := (f_K^*\omega_K)|_{X_0^\circ}$ admits an absolutely convergent raywise bihomogeneous Laurent expansion $(\rho(t)^*\varphi)_s = \sum_{w_+, w_- \ge M} t^{w_+}\quer{t}^{w_-}\sigma_{(w_+, w_-)}(s)$ at every $s \in X_0^\circ$; whenever $\omega_K$ is left-$K$-invariant, $S^1$-invariance forces $w_+ = w_-$ and strictly even radial weights $W = 2w_+ \in 2\ZZ$.
		\item For any $p$-form $\varphi = \sum_{W \ge W_0} \varphi_{(W)}$ ($p \ge 1$) with minimal non-zero radial weight $W_0 \in \ZZ$, its pointwise metric norm scales as \[\abs{\varphi}_{g_{\mathrm{orb}}}(\rho(r_0)s) = r_0^{W_0 - p}(\abs{\varphi_{(W_0)}}_{g_{\mathrm{orb}}}(s) + O(r_0))\quad\text{as}\quad r_0 \to 0^+.\] 
		In particular, when the leading asymptotic holds uniformly on $S^3/\mu_k$ (as is automatic for $\varphi \in \Omega^p_{\mathrm{alg}}(X_0^\circ)$), $\varphi$ is pointwise $g_{\mathrm{orb}}$-bounded on $B_\eps(x) \cap X_0^\circ$ if and only if $W_0 \ge p$ (blowing up at rate $r^{-(p - W_0)}$ when $W_0 < p$); smooth extension of $\pi_{\mu_k}^*\varphi$ across $0 \in \CC^2$ requires $W_0 \ge p$, while smooth extension from the ambient slice $S_x$ (equivalently, from the reduced $3$-dimensional slice $M \cong \CC^3 \subset S_x$) requires $W_0 \ge 2p$. The same necessary bounds and blow-up rates apply raywise via $W_0(s)$; moreover, every holomorphic $(p,0)$-form $\varphi$ on $X_0^\circ$ automatically satisfies $W_0 \ge p$ and its pullback $\pi_{\mu_k}^*\varphi$ extends holomorphically across $0 \in \CC^2$.
	\end{enumerate}
\end{maintheorem}

\paragraph{\textit{3. Critical $L^2$-Threshold and Algebraic Euler Contracting Homotopy.}}
Integrating the pointwise scaling law of Theorem~\ref{thm:intro_weight_filter} against the radial volume element $r^3\,\dif r \wedge \dif\mathrm{vol}_{S^3/\mu_k}$ of weight $4$ determines a sharp $L^2$-integrability threshold and pairs it with an explicit algebraic homotopy on $\rho(t)$-finite forms $\Omega^\bullet_{\mathrm{alg}}(X_0^\circ)$ (proven in Corollaries~\ref{cor:closed_exact_euler_homotopy} and~\ref{cor:l2_cohomology_weight_filter}):

\begin{maintheorem}[$L^2$-Weight Filter and Explicit $L^2$-Exactness]\label{thm:intro_l2_filter}
	Let $\mathcal{E}_\rho^{\mathrm{rad}} := r\frac{\del}{\del r} = \mathcal{E}_\rho + \quer{\mathcal{E}}_\rho$ be the real radial Euler vector field generating $r_0 \mapsto \rho(r_0)$ on $X_0^\circ$, where $\mathcal{E}_\rho = (2u\frac{\del}{\del u} + kv\frac{\del}{\del v} + kw\frac{\del}{\del w})|_{X_0^\circ}$:
	\begin{enumerate}[(i)]
		\item A $p$-form $\varphi = \sum_{W \ge W_0} \varphi_{(W)}$ ($p \ge 0$, $\varphi_{(W_0)} \neq 0$) whose leading asymptotic holds uniformly on $S^3/\mu_k$ (in particular, any non-zero $\varphi \in \Omega^p_{\mathrm{alg}}(X_0^\circ)$) lies in $L^2\Omega^p(B_\eps(x) \cap X_0^\circ, g_{\mathrm{orb}})$ if and only if
		\[
		W_0 \;>\; W_{\mathrm{crit}}(p) \;:=\; p - 2.
		\]
		\item In all degrees $p \ge 2$, every radially expandable form (as in~(i)) with $W_0 \le 0$ and every smooth closed representative of a non-trivial class in $\mathrm{H}^p_{\mathrm{dR}}(X_0^\circ; \CC)$ ($p \ge 1$, concentrated in degree $p = 3$ and weight $W = 0$) violates $W > p - 2$ and fails to lie in $L^2\Omega^p(B_\eps(x) \cap X_0^\circ, g_{\mathrm{orb}})$.
		\item For every non-zero weight $W \in \ZZ \setminus \{0\}$, the algebraic contraction $h_{(W)} := \frac{1}{W}\iota_{\mathcal{E}_\rho^{\mathrm{rad}}}$ satisfies $\dif \circ h_{(W)} + h_{(W)} \circ \dif = \id$. Consequently, in all degrees $p \ge 2$, every non-zero closed $L^2$-integrable form $\varphi = \sum_{W \ge W_0} \varphi_{(W)} \in \Omega^p_{\mathrm{alg}}(X_0^\circ) \cap L^2\Omega^p(B_\eps(x) \cap X_0^\circ, g_{\mathrm{orb}})$ has strictly positive radial weights ($W \ge W_0 \ge 1$) and is explicitly $L^2$-exact on $B_\eps(x) \cap X_0^\circ$:
		\[
		\varphi \;=\; \dif\vartheta, \qquad \vartheta \;:=\; \sum_{W \ge W_0} \frac{1}{W}\iota_{\mathcal{E}_\rho^{\mathrm{rad}}}\varphi_{(W)} \;\in\; \Omega^{p-1}_{\mathrm{alg}}(X_0^\circ) \cap \operatorname{dom}\dif_{p-1}\big(B_\eps(x) \cap X_0^\circ\big),
		\]
		realizing the local $L^2$-acyclicity $\mathrm{H}_{(2)}^p(B_\eps(x) \cap X_0^\circ) = 0$ at the cochain level.
	\end{enumerate}
\end{maintheorem}

\paragraph{\textit{4. Explicit Realization on the $A_2$ Subregular Slice.}}
Specializing to the benchmark case $k = 3$ ($\g = \mathfrak{sl}_3(\CC)$), where $X_0 = \{u^3 + vw = 0\} \cong \CC^2/\mu_3$ and the components of $\Bor_x = C_1 \cup C_2$ meet at the attracting fixed point $p_{12} = C_1 \cap C_2$, we evaluate the filter explicitly on the characteristic and transgression forms constructed in \cite{Weiler2026a} across all non-trivial degrees $p \in \{2, 3, 4\}$ (proven in Subsection~\ref{sec:k3_filter_example}; collected in Proposition~\ref{prop:a2_weight_realization}):

\begin{maintheorem}[Explicit $A_2$ Weight Realization]\label{thm:intro_a2_realization}
	For $\g = \mathfrak{sl}_3(\CC)$ and the punctured subregular Kleinian slice $X_0^\circ \cong (\CC^2 \setminus \{0\})/\mu_3$ equipped with $g_{\mathrm{orb}}$:
	\begin{enumerate}[(i)]
		\item \emph{Degree $p = 2$:} Every non-zero weight curvature $2$-form $\omega_\lambda$ ($\lambda = c_1\varpi_1 + c_2\varpi_2 \neq 0$) has minimal radial weight $W_0(s) = +2$ along generic rays ($\zeta_1\zeta_2 \neq 0$, limit $p_{12} = C_1 \cap C_2$), but drops to $W_0(s) = -2 \le W_{\mathrm{crit}}(2) = 0$ along non-generic rays converging to repelling fixed points $p_2 \in C_2 \setminus C_1$ (when $c_1 \neq 0$) or $p_1 \in C_1 \setminus C_2$ (when $c_2 \neq 0$). Consequently, $(f_K^*\omega_\lambda)\vert{}_{X_0^\circ}$ blows up at rate $r_0^{-4}$ along those rays, obstructing smooth extension across $\{x\} \subset X_0$ and $0 \in \CC^2$ as well as pointwise $g$-boundedness near $\Osubreg$.
		\item \emph{Degree $p = 3$:} The scale-invariant link volume form $\Theta_0 = \pi_2^*\dif\mathrm{vol}_{S^3/\mu_3}$ generating $\mathrm{H}^3_{\mathrm{dR}}(X_0^\circ; \CC) \cong \CC$ violates $W > W_{\mathrm{crit}}(3) = 1$ and diverges in $L^2$, whereas every closed $L^2$-integrable algebraic $3$-form has weights $W \ge 2$ and is explicitly $L^2$-exact via $h_{(W)}$. By contrast, the pulled-back relative transgression $3$-form $(f_K^*\alpha_2)\vert{}_{X_0^\circ}$ (\cite[Corollary~4.5 and Section~5.3]{Weiler2026a}) has radial weight $W_0(s) = +4 > 1$ on an open dense subset of generic rays (decaying at least as $O(r_0^4)$ along every generic ray), vanishes pointwise on non-generic rays, and extends smoothly to $(p_1^*\psi^*\alpha_2)|_{\widetilde{X}_0}$ on the minimal resolution $\widetilde{X}_0$.
		\item \emph{Degree $p = 4$:} Both $\dif\mathrm{vol}_{g_{\mathrm{orb}}}$ (with explicit $L^2$-primitive $\frac{1}{4}r^4\Theta_0$) and $(f_K^*p_2(F_{\ttt}))\vert{}_{X_0^\circ}$ (generic weight $+4 > W_{\mathrm{crit}}(4) = 2$, vanishing pointwise on non-generic rays, with smooth primitive $-(f_K^*\alpha_2)\vert{}_{X_0^\circ}$ extending smoothly across $\Bor_x$ on $\widetilde{X}_0$) are pointwise $g_{\mathrm{orb}}$-bounded and $L^2$-integrable on $B_\eps(x) \cap X_0^\circ$.
	\end{enumerate}
\end{maintheorem}

\paragraph{\textit{5. Universal Extension to General Simple Lie Algebras.}}
Finally, computing the $\rho(t)$-weight of the canonical holomorphic $2$-form $\Omega_{\mathrm{can}}$ from Slodowy's weight table across all irreducible Dynkin diagrams extends the subregular weight filter uniformly beyond type $A$ (see Proposition~\ref{prop:universal_simple_lie_filter}):

\begin{maintheorem}[Universal Subregular Filter Across Simple Lie Algebras]\label{thm:intro_universal_simple}
	Let $\g$ be any simple complex Lie algebra of rank $r$ with subregular Slodowy slice $X_0 = S_x \cap \nil(\g) = \{P(z_r, z_{r+1}, z_{r+2}) = 0\} \cong \CC^2/\Gamma$ ($\Gamma \subset \mathrm{SL}_2(\CC)$ conjugate into $\mathrm{SU}(2)$). Across every irreducible Dynkin type ($A_r$ for $r \ge 1$, $B_r$ for $r \ge 2$, $C_r$ for $r \ge 3$, $D_r$ for $r \ge 4$, $E_6, E_7, E_8, F_4, G_2$), the canonical nowhere-vanishing holomorphic $2$-form $\Omega_{\mathrm{can}}$ on $X_0^\circ$ carries the universal $\rho(t)$-weight
	\[
	\kappa \;:=\; \operatorname{wt}_\rho(\Omega_{\mathrm{can}}) \;=\; (w_r + w_{r+1} + w_{r+2}) - d_r \;=\; 2.
	\]
	Consequently, the Euclidean metric on $\CC^2$ descends to a conical quotient metric $g_{\mathrm{orb}} = \dif r \otimes \dif r + r^2 g_{S^3/\Gamma}$ of radial volume weight $4$, and the extension criteria, algebraic Euler homotopy $h_{(W)}$, and critical $L^2$-threshold $W > W_{\mathrm{crit}}(p) = p - 2$ of Theorem~\ref{thm:intro_weight_filter}(ii) and Theorem~\ref{thm:intro_l2_filter} hold verbatim for every simple complex Lie algebra $\g$ (with the ambient $\CC^3$-bound $2p$ replaced by $w_r p$).
\end{maintheorem}

\subsection{Organization of the Paper}

The paper is organized as follows: 

In Section~\textbf{\ref{nilcone}}, we recall the necessary theory and assemble the algebraic, geometric, and topological reductions on the nilpotent cone $\nil \subset \slk$. In Subsections~\textbf{\ref{sec:foundation}--\ref{topreg}}, we review the orbit stratification, irreducibility, and normality of $\nil$ (Propositions~\ref{nilirr} and~\ref{nilnormal}), the Springer resolution $p_2 \colon \nild \cong \mathrm{T}^\vee(G/B) \to \nil$ and flag map $f \colon \Oreg \to G/B$ (Proposition~\ref{cotb} and Definition~\ref{def:flagmap}), the Iwasawa compact reduction $\psi \colon G/B \xrightarrow{\sim} K/T$ (Definition~\ref{def:iwasawa_psi} and Proposition~\ref{Q2b}), and the cohomology isomorphism $\mathrm{H}^*(\Oreg; \CC) \cong \mathrm{H}^*(\SUk; \CC)$ (Theorem~\ref{oregsuk}) summarized in the commutative Springer--Iwasawa diagram~\eqref{pbdiag}.

The second half of Section~\textbf{\ref{nilcone}} localizes the boundary geometry and intersection topology of $\nil$. Beginning in Subsection~\textbf{\ref{extprob}}, we isolate the open dense subregular orbit $\Osubreg \subset \del\Oreg$ via codimension counts and Hartogs' extension theorem for holomorphic forms (Theorem~\ref{hartogs} and Corollary~\ref{cor:hartogs_subreg_reduction}), construct the globally transverse Slodowy slice $S_x = x + \mathfrak{z}_\g(y)$ at $x \in \Osubreg$ (Definition~\ref{def:slodowy_slice} and Theorem~\ref{thm:global_transversality}), and in Subsection~\textbf{\ref{1ps}} analyze Slodowy's contracting $\CC^\times$-action $\rho(t) = t^2\Ad(\lambda(\inv{t}))$ to identify the transverse nilpotent slice $X_0 = S_x \cap \nil \cong \{u^k + vw = 0\} \cong \CC^2/\mu_k$ as a type $A_{k-1}$ rational double point (Propositions~\ref{prop:subreg_slice_weights} and~\ref{prop:subreg_ak_singularity}) admitting a local product decomposition along $\Osubreg$ (Remark~\ref{rem:transverse_reduction}). We then recall the Whitney stratification of $\nil$, deduce the intersection-cohomological acyclicity $\IH^{>0}(\nil, \QQ) = 0$ and rational smoothness of $\nil$ from the Borho--MacPherson decomposition theorem and Springer correspondence (Propositions~\ref{prop:bmp_decomp}, \ref{prop:ih_nil_vanishing}, and~\ref{prop:borho_rhm}), and translate this vanishing in Subsection~\textbf{\ref{sec:l2_cohomology_final_ext}} via Cheeger--Goresky--MacPherson $L^2$-cohomology into local $L^2$-acyclicity $\mathrm{H}_{(2)}^{>0}(U \cap \Oreg) = 0$ (equation~\eqref{eq:l2_vanishing_oreg} and Remark~\ref{rem:formtypes}).

In Section~\textbf{\ref{algex}}, we construct and apply the algebraic one-parameter subgroup weight filter. In Subsections~\textbf{\ref{sec:exactness_pullbacks}--\ref{sec:slice_localization}}, we prove that every positive-degree closed left-$K$-invariant form on $K/T$ becomes exact when pulled back along $f_K = \psi \circ f$ to $\Oreg$ (Theorem~\ref{excri}), establish the topological obstruction preventing interior primitives of non-trivial classes from extending smoothly across $\del\Oreg$ (Corollary~\ref{cor:topological_obstruction}), localize both smooth and $L^2$ obstructions to $X_0^\circ$ (Proposition~\ref{prop:upstairs_downstairs_bridge}), and explicitly evaluate the periods of the weight curvature $2$-forms $\omega_\lambda$ on the subregular Dynkin curve $\Bor_x$ (Example~\ref{ex:weight_curvature_slodowy}).

In Subsection~\textbf{\ref{sec:transverse_1ps_filter}}, we develop the weight filter itself. We establish the $\CC^\times$-equivariance of $f|_{X_0^\circ}$ under $\rho(t)$ (Lemma~\ref{lem:springer_slodowy_intertwining}), construct the canonical holomorphic $2$-form $\Omega_{\mathrm{can}}$ and conical quotient metric $g_{\mathrm{orb}}$ on $X_0^\circ$ (Lemma~\ref{lem:poincare_residue_quotient_metric}), and prove the master algebraic extension criterion (Theorem~\ref{thm:algebraic_extension_criterion}). We then specialize the filter in four corollaries to holomorphic and antiholomorphic forms (Corollary~\ref{cor:holomorphic_antiholomorphic_filter}), smooth forms and flag-manifold pullbacks via raywise bihomogeneous Laurent expansions (Lemma~\ref{lem:raywise_expansion_existence} and Corollary~\ref{cor:smooth_forms_iwasawa_filter}), closed and exact forms via the algebraic Euler contracting homotopy $h_{(W)}$ (Corollary~\ref{cor:closed_exact_euler_homotopy}), and $L^2$-integrable forms governed by the critical threshold $W > p - 2$ (Corollary~\ref{cor:l2_cohomology_weight_filter} and Remark~\ref{rem:pole_order_regimes}).

Finally, in Subsection~\textbf{\ref{sec:k3_filter_example}}, we realize the weight filter explicitly for the benchmark case $k = 3$ ($\mathfrak{sl}_3(\CC)$, type $A_2$) across degrees $p = 2, 3, 4$, contrasting the repelling blow-up of $f_K^*\omega_\lambda$ ($W_0 = -2$) and the $L^2$-divergence of the weight-$0$ generator of $\mathrm{H}_{\mathrm{dR}}^3(X_0^\circ; \CC)$ with the unobstructed generic weight $+4$ of $f_K^*\alpha_2$ and $L^2$-boundedness of $f_K^*p_2(F_{\ttt})$ (Proposition~\ref{prop:a2_weight_realization}). In Subsection~\textbf{\ref{sec:filter_applications}}, we prove that $\Omega_{\mathrm{can}}$ carries the universal weight $\kappa = 2$ across all Dynkin types to extend the subregular filter verbatim to every simple complex Lie algebra (Proposition~\ref{prop:universal_simple_lie_filter}), concluding with the differential-form analogy to the Hilbert--Mumford criterion (Remark~\ref{rem:hilbert_mumford_and_generalizations}).

\section{The Geometry and Topology of the Nilpotent Cone}\label{nilcone}

The nilpotent cone $\nil$ of a semisimple complex Lie algebra is an object rich in structure that has been examined using various methods and serves as the springboard towards many generalizations. In this section we describe a sequence of reductions that greatly simplify its exploration.
Throughout the topological and sheaf-theoretic arguments of this section (in particular, when invoking Hopf's theorem in Subsection~\ref{topreg} and the Borho--MacPherson decomposition and Springer correspondence in Subsections~\ref{sec:ih_ic}--\ref{sec:nil_acyclicity}), we follow the standard literature in working over $\QQ$, passing to complex coefficients via extension of scalars whenever we compare with complex de Rham cohomology, $L^2$-cohomology, and the complexified flag-manifold forms of~\cite{Weiler2026a}.

\subsection{Algebraic and Lie-Theoretic Foundations}\label{sec:foundation}
In setting up the objects of interest we closely follow chapter 6 of \cite{Jantzen2004}.
Let $V$ be a $k$-dimensional complex vector space and let $G\subset\Gl(V)$ be a connected reductive algebraic group over $\CC$. Let $\g:=\lie(G).$

\begin{definition}
		The nilpotent cone of $\g$ is the following subset of $\g$:
		\begin{equation}\label{nildef}
			\nil:=\nil(\g):=\set{\xi\in\g}{\xi\text{ nilpotent}}=\set{\xi\in\g}{\xi^k=0}=\g\cap\nil(\mathfrak{gl}(V)).
		\end{equation}
		Here, following the introduction of \cite{Jantzen2004}, an element $\xi\in\g=\lie(G)$ is called \emph{nilpotent} if, under the derived representation, it acts nilpotently on every finite-dimensional $G$-module; for $G\subset\Gl(V)$ as above, this holds if and only if $\xi$ acts nilpotently on $V$ (and in particular implies that $\xi$ is \emph{$\ad$-nilpotent}, i.e., that $\ad(\xi)\in\mathrm{End}(\g)$ is nilpotent).
\end{definition}
Let $\xi\in\mathfrak{gl}(V)$. Since the matrix entries of $\xi^k$ are polynomials in the entries of $\xi$ and since $\xi\in\mathfrak{gl}(V)$ is nilpotent if and only if $\xi^k=0$, the set of nilpotent matrices in  $\mathfrak{gl}(V)$, namely $\nil(\mathfrak{gl}(V))$, is Zariski closed in $\mathfrak{gl}(V)$. By the final equality in (\ref{nildef}), our nilpotent cone $\nil$ is therefore closed in $\g$.
\begin{remark}\label{contr}
	Since the nilpotent cone is the vanishing locus of a set of homogeneous polynomials (in the entries of the nilpotent matrices), it is  a cone variety with a cone vertex at $0$. In particular it is contractible. At first glance, its topology is therefore that of a point, paradoxically making our quest seem pointless. However decomposing (or, more precisely, stratifying) the nilpotent cone into adjoint orbits will reveal a wealth of topological information.
\end{remark}
Note that $\xi\in\g$ is nilpotent if and only if its characteristic polynomial has the form 
\begin{equation}\label{charpo}
	\chi_\xi(t):=\det(t1-\xi)=\prod_{j=1}^k(t-\lambda_j)=t^k+\sum_{j=1}^k(-1)^js_j(\xi)t^{k-j}=t^k,    
\end{equation}
where $\lambda_j$ are the eigenvalues of $\xi$ and $s_j(\xi)$ is a homogeneous polynomial of degree $j$ in the entries of $\xi$. More precisely, $s_j(\xi)=e_j(\lambda_1,\dots,\lambda_k)$, where $e_j$ is the $j$-th elementary symmetric polynomial. We can therefore write
\begin{equation}\label{hompo}
	\nil=\set{\xi\in\g}{\forall1\leq j\leq k: s_j(\xi)=0}.
\end{equation}
Since the characteristic polynomial of $\xi\in\g$ is invariant under the adjoint action of $G$, $s_j|_\g$ can be considered as a polynomial map in the symmetric power $\prescript{G}{}{}(S^j(\g^\vee))$ (where we used a prescript because the adjoint action is a left action).
Writing $S^+(\g^\vee):=\bigoplus_{j>0}S^j(\g^\vee)$ we get:
\begin{equation}\label{nilpviainvpolys}
	\nil=\set{\xi\in\g}{\forall f\in \prescript{G}{}{}(S^+(\g^\vee)): f(\xi)=0}.
\end{equation}
Indeed, $f(0)=0$ and  $0 \in \overline{\orb{\xi}}$ for all $\xi\in\nil$,  and  furthermore $f$ is constant on the adjoint orbits $\orb{\xi}$ and their closures. This shows the inclusion `$\subset$'. The other inclusion is easy to see.

Now consider a Borel subgroup $B<G$, a maximal torus $T_\CC\subset B$ and the unipotent radical $U\subset B$. This means that $B$ is a maximal (w.r.t. inclusion) Zariski closed connected solvable algebraic subgroup, $T_\CC$ is maximal among algebraic subgroups that can be written as finite products of $\CC^\times$, and $U$ is the subset of unipotent elements in $R(B)$, the radical of $B$ defined as the maximal normal solvable subgroup of $B$.
The unipotent radical $U$ is a maximal connected unipotent normal subgroup of $B$. We introduce the following notation:
\begin{equation*}
	\mathfrak{b}:=\mathrm{Lie}(B),\quad
	\mathfrak{h}:=\mathrm{Lie}(T_\CC),\quad
	\mathfrak{n}:=\mathrm{Lie}(U).
\end{equation*}
\begin{remark}\label{surjn}
	The Lie algebra $\mathfrak{n}$ is the set of nilpotent elements of $\mathfrak{b}$, or in other words, of strictly upper-triangular matrices in a suitable basis.
	Furthermore, by 14.26 in  \cite{borel2012linear}, $\nil=\Ad_{G}(\mathfrak{n})$.
\end{remark}

\begin{proposition}\label{nilirr}
	The nilpotent cone is an irreducible variety.
\end{proposition}

\begin{proof}
	By the above, $\nil$ is the image of the surjective morphism of varieties given by 
	\begin{equation}\label{coneirrmap}
		G\times\mathfrak{n}\longrightarrow\nil,\quad (g,\xi)\mapsto\Ad_{g}(\xi).
	\end{equation}
	Next note that $G$ and $\n$ are irreducible varieties. Since $G$ is a smooth variety, it is in particular normal, so its (assumed) connectedness is equivalent to its irreducibility. The Lie algebra $\n$ is a vector space, so in particular it is isomorphic to an affine space. Affine spaces are irreducible over $\CC$. 
	The irreducibility of $G$ and $\n$ 
	then implies that of $\nil$.
\end{proof}
From now on we specialize to $G = \SLk$ and $\g = \slk$ (with $V = \CC^k$).
To each nilpotent matrix in $\g$, one can attribute its Jordan normal form, a block diagonal matrix with Jordan cells on its diagonal that is conjugate to the original matrix. In particular, all the matrices in a given nilpotent orbit share the same Jordan normal form. Ordering the Jordan cells along the diagonal according to their size, one sees that the nilpotent $k\times k$ Jordan normal forms are in one to one correspondence with the partitions (or Young diagrams) of $k$, of which there are $p(k)$, $p$ being the partition function. We can therefore write the nilpotent cone as a finite union of nilpotent orbits:

\[\nil=\bigcup_{i=1}^{p(k)}\orb{\nu_i},\]

where the $\nu_i$ are the nilpotent Jordan normal forms. Since $\nil$ is closed, we can replace $\orb{\nu_i}$ by $\overline{\orb{\nu_i}}$. Since $\nil$ is irreducible, we have $\nil=\overline{\orb{\nu_i}}$ for some $i$, i.e., $\nil$ has a dense orbit which we shall call its regular nilpotent orbit.

\begin{proposition}
	Let $e$ be the $k\times k$ Jordan cell. Then $\orb{e}$ is the regular nilpotent orbit of $\nil$.
\end{proposition}
\begin{proof}
	Since $\nil$ is an irreducible and therefore connected variety (in the Zariski sense), it is sufficient to show that $\orb{e}\subset\nil$ is a non-empty open subset. 
	Non-emptiness is clear. For the openness, note that elements $\xi\in\orb{e}\subset\nil=\set{\xi}{\xi^k=0}$ are defined by the open condition $\xi^{k-1}\neq0$. 
\end{proof}

\begin{remark}[Direct Argument for Regularity of $\orb{e}$]\label{regarg}
	Alternatively, one can show this using the following dimension argument. An orbit $\orb{\nu}$ is regular nilpotent if and only if its dimension is maximal among the nilpotent orbits, if and only if the dimension of the corresponding stabilizer $G_\nu$ is minimal. In other words, $\orb{\nu}$ is regular if $\dim \g_\nu$ is minimal. Fittingly, an element whose centralizer has minimal dimension is called \textit{regular}. It is a standard fact of Lie theory that the minimal centralizer dimension is attained on regular semisimple elements, whose centralizers are Cartan subalgebras; thus an element is regular if and only if its centralizer has dimension $\rk(\g)$. The rank is the dimension of any Cartan subalgebra, for instance the subalgebra of traceless diagonal matrices, which is of dimension $k-1$. To see that this is equal to $\dim\g_e$, we explicitly compute the centralizer $\g_e$ of $e$ in $\slk$ as the intersection of its centralizer in $\glk$ with $\slk$. In $\glk$, a matrix commutes with $e$ if and only if it is a polynomial in $e$, so the centralizer is given by $\CC[e]=\mathrm{span}(\{\mathrm{Id},e,e^2,\dots,e^{k-1}\})$. These are precisely the upper triangular Toeplitz matrices:
	\[\C[e] = \set{
		\begin{pmatrix}
			a_0 & a_1 & \dots & \dots & a_{k-2} & a_{k-1}\\
			0 & a_0 & a_1    &  \dots & \dots & a_{k-2}\\
			\vdots & 0 & a_0 & a_1 & \dots & \vdots \\
			\vdots & \vdots & 0 &  \ddots & \dots & \vdots \\
			\vdots & \vdots & \vdots & \ddots & a_0 & a_1 \\
			0 & \dots & \dots & \dots & 0 & a_0 
		\end{pmatrix}
	}{a_i \in \C} .\]
	The intersection with $\slk$ is obtained by considering only traceless matrices, i.e., forcing $a_0=0$. The dimension of $\g_e\subset\slk$ is therefore indeed equal to $k-1=\rk\slk$. Together with the orbit stabilizer theorem, this implies in particular that
	\[\dim \nil = \dim \orb{e} = \dim \g - \dim \g_e = (k^2 - 1) - (k - 1) = k^2 - k=k(k-1).\]
	We also observe that as a codimension $k-1$ subvariety of $\g$ defined by the vanishing of the $k-1$ algebraically independent (see Proposition 7.9 in \cite{Jantzen2004}) polynomials $f_2,\dots,f_k$ (where $f_j(\xi) := \tr(\xi^j)$ ), the nilpotent cone $\nil$ is a complete intersection variety. Note that these polynomials span the same ideal as the elementary symmetric polynomials above via Newton's identities.
\end{remark}
\begin{remark}[Generalized Argument]
	More generally, the formula 
	\begin{equation}\label{dimcent}
		\dim(\glk_\nu)=k+2\sum_{j=1}^r(j-1)d_j,
	\end{equation}
	where $[d_1\geq d_2\geq\dots\geq d_r]$ is a partition of $k$, shows that the trivial partition $[k]$ minimizes the dimension. This partition corresponds to the Jordan normal form $e$. A proof of (\ref{dimcent}) can be found in \cite{Jantzen2004} 3.1 (4).    
\end{remark}

\begin{proposition}[Normality of the Nilpotent Cone]\label{nilnormal}
	The nilpotent cone $\nil \subset \g$ is normal as an affine variety.
\end{proposition}
\begin{proof}
	To establish that $\nil$ is normal, we apply Serre's criterion for normality $(R_1 + S_2)$:
	\begin{itemize}
		\item[$(S_2)$] We observed in Remark \ref{regarg} that $\nil$ is a (global) complete intersection, which by Lemma 10.135.3 of \cite[\href{https://stacks.math.columbia.edu/tag/00S8}{Tag 00S8}]{stacks-project} implies it is Cohen--Macaulay and in particular satisfies Serre's condition $(S_2)$.
		\item[$(R_1)$] The smooth regular orbit $\Oreg \subset \nil$ is open dense and the singular locus lives in its complement. By Proposition 0.5 in \cite{kostant1963lie}, all the adjoint orbits have even dimension. The singular locus must therefore have codimension at least $2$, so $\nil$ is regular in codimension $1$. This is precisely Serre's Condition $(R_1)$.
	\end{itemize}
	By Serre's criterion, $\nil$ is normal.
\end{proof}
\begin{remark}
	Proposition \ref{nilnormal} is equivalent to the statement that the coordinate ring $\CC[\nil] = S(\g^\vee)/\langle f_2, \dots, f_k \rangle$ is an integrally closed domain in its field of fractions. 
\end{remark}

\begin{remark}\label{grpstab}
	In Remark \ref{regarg}, we computed the Lie algebra centralizer $\g_e$ and found it to consist of strictly upper triangular Toeplitz matrices. Integrating this yields a $(k-1)$-dimensional unipotent Lie subgroup $U_e<\SLk$. This is the identity component of the Lie group centralizer $G_e$, in particular it is a closed subgroup. The full centralizer is obtained by multiplying $U_e$ with the center of $\SLk$, namely the discrete group $\mu_k$ of $k$-th roots of unity. Indeed, any $g \in \SLk$ commuting with $e$ lies in $\CC[e]$ (Remark~\ref{regarg}), so $g = a_0 I + \sum_{m=1}^{k-1} a_m e^m$ with $\det(g) = a_0^k = 1$; thus $a_0 \in \mu_k$ and $g = (a_0 I)(I + \sum_{m=1}^{k-1} (a_m/a_0) e^m)$ uniquely decomposes $G_e = \mu_k \times U_e$, where the `$\times$' represents the inner direct product of commuting normal subgroups with trivial intersection.
	As a consequence, we can rewrite the regular orbit $\Oreg$ as follows:
	\[\Oreg\cong G/G_e\cong \SLk/(\mu_k\times U_e).\]
\end{remark}

\subsection{The Springer Resolution}\label{springer}

A crucial notion in the exploration of the nilpotent cone is the so-called Springer resolution. We will restate the most central results here, again basing ourselves on chapter 6 of \cite{Jantzen2004}.
We also use \cite{borho1983partial} as a guide. We omit some proofs in favor of references.

The quotient $G/B$ is the variety $\mathbb{F}$ of full flags in $\CC^k$. Varieties of incomplete flags are obtained by picking a parabolic subgroup $P<G$ and considering $G/P$. 
\begin{remark}\label{uniflag}
	To each nilpotent matrix one can attribute two flags, namely one given by the images of its powers and one given by their kernels. Consider for example the Jordan normal form corresponding to the partition $k=5=(3+2)$. Then the flag of kernels is
	\[0\subset \langle e_3,e_5\rangle\subset\langle e_2,e_3,e_4,e_5\rangle\subset\CC^5,\]
	and the flag of images is
	\[\CC^5\supset \langle e_1,e_2,e_4\rangle\supset\langle e_1\rangle\supset 0.\]
	For a regular nilpotent element both the flag of images and that of kernels agree, indeed for $e$ one obtains the full flag
	\[0\subset\langle e_1\rangle\subset\langle e_1,e_2\rangle\subset\langle e_1,e_2,e_3\rangle\subset\langle e_1,e_2,e_3,e_4\rangle\subset \CC^5.\]
	This further illustrates Example \ref{expsf}: each regular nilpotent element is associated to a unique full flag in $G/B$, which is associated to the Borel subalgebra of matrices fixing that flag (see Lie's theorem), resulting in a Springer fiber consisting of a single point.
\end{remark}
We consider the set $\mathcal{B}:=\set{\mathfrak{b'}\subset\g}{\mathfrak{b}'\text{ is a Borel subalgebra}}$ as a variety via the bijection 
\[G/B\longrightarrow\mathcal{B},\quad gB\mapsto\Ad{g}(\mathfrak{b}).\]
\begin{definition}
	We define the incidence variety
	\[\nild:=\set{(\mathfrak{b}',\xi)\in\mathcal{B}\times\nil}{\xi\in\mathfrak{b}'}.\]
	We call the projections onto the first and second components $p_1$, respectively $p_2$. 
\end{definition}
Another way to formulate this definition is to set $\tilde{\g}:=\set{(\bb',\xi)\in\mathcal{B}\times\g}{\xi\in\bb'}$ (with the product order reversed relative to \cite{chrissginz}) and consider the following diagram:
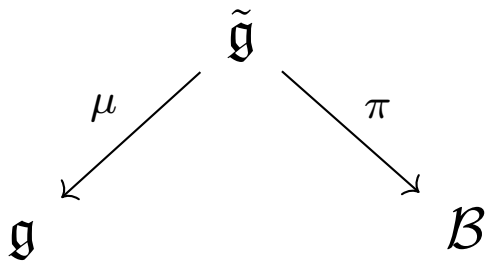
\begin{equation}\label{cgdiag}
	\begin{tikzcd}
		& \tilde{\g} \arrow[dl, "\mu"'] \arrow[dr, "\pi"] & \\
		\g & & \mathcal{B}
	\end{tikzcd}
\end{equation}
This is part of Definition 3.1.32 in \cite{chrissginz}. The maps $\mu$ and $\pi$ are just the projections on the respective components, and their restrictions to $\nild$ correspond to $p_2$, respectively $p_1$. The fiber $\inv{\pi}(\bb)$ is the set of all elements of $\bb$, therefore $\pi:\tilde{\g}\to\mathcal{B}$ is a vector bundle whose fibers are the Borel subalgebras of $\g$. More precisely,  $\pi:\tilde{\g}\to\mathcal{B}$ is also a $G$-equivariant vector bundle over $\mathcal{B}=G/B$ with fiber $\bb$.\\
Fix a Borel subgroup $B<G$, write $\bb:=\mathrm{Lie}(B)$ and consider the free action of $b\in B$ on $G\times\bb$ given by $(g,\xi)\mapsto(g\cdot \inv{b},b\cdot \xi\cdot\inv{b})$. Denote the orbit space by $G\times_B\bb$. Projecting to $G/B$ makes this a $G$-equivariant vector bundle with fiber $\bb$:
\begin{align*}
	G\times_B\bb&\longrightarrow G/B\\
	[g,\xi]&\mapsto(g\cdot B).
\end{align*}
The following assignment is a $G$-equivariant isomorphism between these vector bundles:
\begin{align*}
	G\times_B\bb&\longrightarrow\tilde{\g}\\
	[g,\xi]&\mapsto(g\cdot B,g\cdot\xi\cdot\inv{g}).
\end{align*}

We can combine these data in Grothendieck's simultaneous resolutions diagram (which commutes):
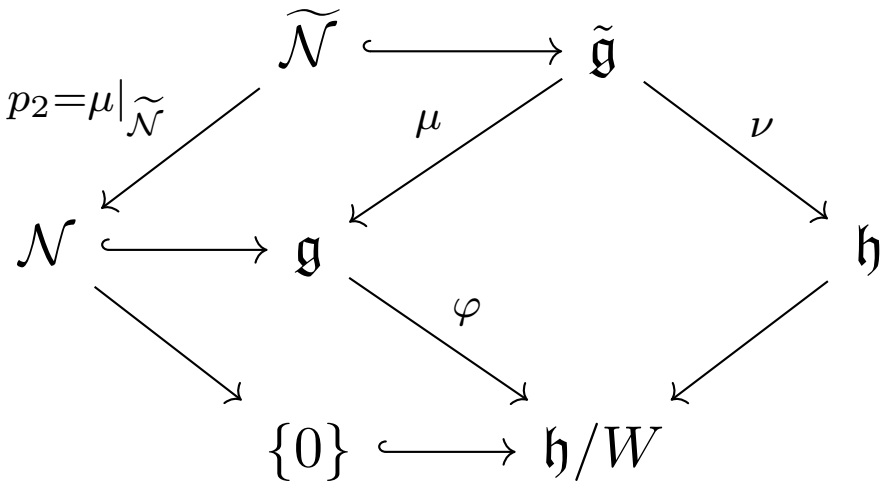
\begin{equation}\label{groth}
	\begin{tikzcd}
		& \nild \arrow[dl, "p_2=\mu|_{\nild}"'] \arrow[hook, r] & \tilde{\g} \arrow[dl, "\mu"'] \arrow[dr, "\nu"] & \\
		\nil \arrow[hook, r] \arrow[dr] & \g \arrow[dr, "\varphi"] & & \h \arrow[dl, ""] \\
		& \{0\} \arrow[hook, r] & \h/W & 
	\end{tikzcd}
\end{equation}
This is diagram (3.2.6) in \cite{chrissginz}, except that we are satisfied with the standard Cartan subalgebra $\h$ and Weyl group $W$ here, whereas Chriss and Ginzburg generalize this to an abstract Weyl group. 
Using the aforementioned identification between $\mathcal{B}$ and $G/B$, we can consider elements $F_\bullet\in\mathcal{B}$ as full flags in $\CC^k$, i.e., $F_\bullet=(F_0\subset\dots\subset F_k)$. In our case, namely $\g=\slk$, we can write 
\[\tilde{\g}=\set{(F_\bullet,\xi)\in\mathcal{B}\times\slk}{\forall 1\leq i \leq k:\xi(F_i)\subset F_i}.\]
The map $\nu$ assigns to a pair $(F_\bullet,\xi)\in\tilde{\g}$ the ordered $k$-tuple of the eigenvalues of $\xi$. Denote by $x_i$ the eigenvalue of the map induced by $\xi$ on the $1$-dimensional vector space $F_i/F_{i-1}$ and define $\nu(F_\bullet,\xi):=(x_1,\dots,x_k)\in\CC^k$. We think of $\h\cong\CC^{k-1}$ as the hyperplane $\{\sum x_i = 0\} \subset \CC^k$ (containing the $A_{k-1}$ coroot lattice). Note that the image of $\nu$ lives in this hyperplane since $\tr\xi=0$.
The Weyl group in our case is given by $W=S_k$, and the map $\varphi:\slk\to\CC^{k-1}/S_k$
maps a matrix $\xi\in\slk$ to the unordered set of its eigenvalues $\{x_1,\dots,x_k\}$. Since $\tr\xi=0$ and the hyperplane is stable under reordering of the eigenvalues, the image really lies in $\CC^{k-1}/S_k$.
We recall the following properties of the total space $\nild$.

\begin{proposition}\label{cotb}
	The variety $\nild$ is smooth and irreducible and has dimension $2\dim(\n)$. The projection $p_1:\nild\to G/B$ is a vector bundle isomorphic to $\mathrm{T}^\vee(G/B)$ via a $G$-equivariant isomorphism:
	\[\nild=\inv{\mu}(\nil)\cong\mathrm{T}^\vee(G/B).\]
\end{proposition}

\begin{proof}
	For the irreducibility and dimension see the proposition in Section~6.5 of \cite{Jantzen2004}.
	On the level of sets, the map between $\nild$ and $\mathrm{T}^\vee(G/B)$ can be seen as follows: Consider the base point $1B\in G/B$. Then $\mathrm{T}_{1B}(G/B)=\g/\bb$. Dualizing this yields
	\[\mathrm{T}_{1B}^\vee(G/B)=(\g/\bb)^\vee=\bb^\perp\subset\g^\vee,\]
	where $\bb^\perp$ is the annihilator of $\bb$ in $\g^\vee$. Consequently, we have $\mathrm{T}_{gB}^\vee(G/B)=g\bb^\perp\inv{g}$ and so $\mathrm{T}^\vee(G/B)=G\times_B\bb^\perp$ as sets. To get the map on manifolds, one considers the map $G/B\times\g\to\mathrm{T}(G/B)$ induced by the infinitesimal action of $\g$ on $G/B$:
	\begin{align}\label{infac}
		G/B \times \g &\longrightarrow \mathrm{T}(G/B)\\
		(x, \xi) &\longmapsto \left. \frac{\dif}{\dif t} \right|_{t=0} \left( \exp(t\xi) \cdot x \right).\nonumber
	\end{align}
	The kernel of this map is given by $G\times_B\bb\cong\tilde{\g}$. Indeed, the stabilizer of a point $x=gB$ is given by $G_x = gBg^{-1}$, and $\bb_x:=\mathrm{Lie}(G_x)=\mathrm{Ad}_g(\mathfrak{b})$ (this is called the isotropy Lie algebra). 
	Dualizing the resulting isomorphism $\mathrm{T}(G/B)\cong G\times_B(\g/\bb)$ yields the $G$-equivariant isomorphism between the vector bundles (see Lemma 1.4.9 in \cite{chrissginz} for more details). Using the Killing form to identify $\g\cong\g^\vee$, the annihilator $\bb^\perp \subset\g^\vee$ is identified with the orthogonal complement of $\bb$ in $\g$, which is the nilradical $\n:=[\bb,\bb]$ of $\bb$. We deduce that $\mathrm{T}^\vee(G/B)=G\times_B\n$ (see also  Lemma 3.2.2 of \cite{chrissginz}).\\
	Now it remains to see that $\nild=G\times_B\n$. Consider the projection $p_1:\nild\to\mathcal{B}=G/B$ onto the first component. Fix a Borel subalgebra $\bb\in\mathcal{B}$. Clearly, the fiber $\inv{p_1}(\{\bb\})$ consists of all the nilpotent elements of $\bb=\h\oplus\n$, where $\h$ is a Cartan subalgebra. In order to be nilpotent, an element $\xi\in\bb$ can have no $\h$-component (pick an ordered basis where $\h$ corresponds to diagonal entries and the remainder of the root-space decomposition summands yield entries strictly above the diagonal). Thus $p_1:\nild\to G/B$ is a vector bundle with fiber $\n$. Since any nilpotent element of $\g$ is $G$-conjugate to an element in $\n$ (i.e., $\nil = \Ad_G(\n)$ by~\eqref{coneirrmap}), we again get a $G$-equivariant vector bundle isomorphism 
	\begin{equation}\label{nildiso}
		\nild=\inv{\mu}(\nil)\cong G\times_B\n.
	\end{equation}
	More details are to be found in Section~3.2 in \cite{chrissginz}.
\end{proof}
In summary, we have the following commutative diagram:
\begin{center}
	\begin{tikzcd}[row sep=large, column sep=large]
		G \times_B \mathfrak{n} \arrow[r, "\sim"] \arrow[d, hook] & \widetilde{\nil} = \{(\mathfrak{b}', \xi) \in \mathcal{B} \times \nil \mid \xi \in \mathfrak{b}'\} \arrow[d, hook] \\
		G \times_B \mathfrak{b} \arrow[r, "\sim"] & \widetilde{\g} = \{(\mathfrak{b}', \xi) \in \mathcal{B} \times \g \mid \xi \in \mathfrak{b}'\},
	\end{tikzcd}
\end{center}
where the bottom isomorphism is given by mapping $[g,\xi]$ to $(\Ad_g(\bb),\Ad_g(\xi))$ under the identification $G/B\cong \mathcal{B}$ which we defined via $gB\mapsto \Ad_g(\bb)$. We also keep in mind the decomposition $\bb=\h\oplus\n$. 
\begin{proposition}[Kernel of $\nu$]
	The kernel of the map $\nu$ from (\ref{groth}) is the total space of the Springer fibration:
	\[\ker\nu=\nild.\]
\end{proposition}
\begin{proof}
	Given the definition of $\nu$, the set theoretical equality is an immediate consequence of the fact that a matrix is nilpotent if and only if all its eigenvalues are zero. More precisely, an element $(\mathfrak{b}', \xi) \in \tilde{\g}$ lies in $\ker \nu$ if and only if the ordered tuple of eigenvalues of $\xi$ is zero and by definition, $\nild$ is the subspace of pairs in $\tilde{\g}$ where $\xi$ is nilpotent.
	
	However, we can also see the equality on the level of vector bundles. Recall the standard decomposition $\bb=\h\oplus\n$ where $\n=[\bb,\bb]$ as well as the $G$-equivariant vector bundle isomorphisms established above:
	\[\tilde{\g}\cong G\times_B\bb;\quad \nild\cong G\times_B\n.\]
	As discussed briefly under (\ref{cgdiag}), the fibers of the vector bundle $\pi: \tilde{\g} \to \mathcal{B}$ are given by $\{\bb'\}\times\bb'\cong\bb'$. The equivalence between vanishing eigenvalues and nilpotency implies that on each fiber, the map $\nu$ corresponds to the projection 
	\[\bb'\longrightarrow\bb'/[\bb',\bb']\cong\h.\]
	The kernel is evidently given by $[\bb',\bb']=\n'$, which corresponds to the nilpotent elements of $\bb'$. Taking this kernel fiberwise and exploiting the isomorphisms above, we see that $\nu$ restricts $\tilde{\g}\cong G\times_B\bb$ to $\nild\cong G\times_B\n$ with kernel $\ker\nu=G\times_B\n\cong\nild$.
\end{proof}

\begin{remark}[Principal Bundle Viewpoint]\label{Q2}
	Note that the vector bundles discussed here, namely $\tilde{\g}\cong G\times_B\bb$ and $\nild\cong G\times_B\n$, are both associated to the same $B$-principal bundle $G\to G/B$. This bundle is another `main player' besides the Weyl group, and we shall reencounter it several more times, usually in a compactified form we shall introduce in Proposition \ref{Q2b}.
\end{remark}

We call $\nild\xrightarrow{p_2}\nil$ the \textit{Springer resolution} of $\nil$. The fibers $\inv{p_2}(\{\xi\})$ can be identified with \[\mathcal{B}_\xi:=p_1(\inv{p_2}(\{\xi\}))=\set{\mathfrak{b}'\in\mathcal{B}}{\xi\in\mathfrak{b}'}.\] We call $\mathcal{B}_\xi$ the \textit{Springer fiber} over $\xi$.
\begin{remark}\label{isofib}
	Note that for all $g\in G: \mathcal{B}_{\Ad_{g}(\xi)}=L_{g}(\mathcal{B}_\xi)$ because
	\[\begin{aligned} 
		hB \in \mathcal{B}_\xi  &\iff \xi \in \operatorname{Ad}_h(\mathfrak{b}) \\ &\iff \operatorname{Ad}_g(\xi) \in \operatorname{Ad}_g\big(\operatorname{Ad}_h(\mathfrak{b})\big) = \operatorname{Ad}_{gh}(\mathfrak{b}) \\ &\iff ghB \in \mathcal{B}_{\operatorname{Ad}_g(\xi)} \\ &\iff L_g(hB) \in \mathcal{B}_{\operatorname{Ad}_g(\xi)}. 
	\end{aligned}\]
	
	It follows that the Springer fibers of two elements in the same orbit are isomorphic as varieties. 
\end{remark}
Proposition 3.2.14 and its consequence in \cite{chrissginz} lead to the following conclusion.
\begin{proposition}
	The Springer resolution is indeed a  resolution of singularities. In particular it resolves the singularity of $\nil$ at $0$.
\end{proposition}

\begin{example}\label{expsf}
	The Springer fibers over the minimal and maximal orbits look as follows.
	\begin{enumerate}[(1)]
		\item The Springer fiber over $0$ is simply $\mathcal{B}$, since $\forall\mathfrak{b'}\in\mathcal{B}:0\in\mathfrak{b'}$. 
		\item The Springer fiber over an element $\xi\in\orb{e}$ consists of a single point, i.e., there is a unique Borel subalgebra containing $\xi$. \\
		Indeed, consider the standard basis $(e_1,\dots,e_k)$ of $\CC^k$. Pick the Borel subgroup $B$ of all upper triangular matrices with respect to this basis. Writing $V_i:=\langle e_1,\dots,e_i\rangle$ for $0\leq i\leq k$, we can write $B=\set{g\in G}{L_g(V_i)=V_i}$. By Lie's theorem, the corresponding Borel subalgebra is of the form $\mathfrak{b}:=\set{\xi\in\g}{\xi(V_i)\subset V_i}$ and the nilpotent elements in $\mathfrak{b}$ are $\n=\set{\xi\in\mathfrak{b}}{\xi(V_i)\subset V_{i-1}}$. Then by definition of $\mathcal{B}$, for any $\xi\in\nil$, we can identify $\mathcal{B}_\xi$ as follows: 
		\begin{align*}
			\mathcal{B}_\xi&\cong
			\set{gB\in G/B}{\xi\in\Ad{g}(\mathfrak{b})}\\
			&=\set{gB\in G/B}{\forall 1\leq i\leq k: \Ad{\inv{g}}(\xi)(V_i)\subset V_{i-1}}\\
			&=\set{gB\in G/B}{\forall 1\leq i\leq k: \xi(gV_i)\subset gV_{i-1}}.
		\end{align*}
		For $\xi=e,$ we have $V_i=\ker(\xi^i)$ and $\xi(V_i)\subset V_{i-1}$. We claim that in this case, $\mathcal{B}_\xi\cong\{1B\}$. Indeed, if $\forall 1\leq i\leq k: \xi(gV_i)\subset gV_{i-1}$, then for all $j\leq i: \xi^j(gV_i)\subset gV_{i-j}$ and in particular $\xi^i(gV_i)=0$. Therefore $gV_i\subset\ker(\xi^i)=V_i$, so since the dimensions agree, $gV_i=V_i$ for all $i$. This is exactly the condition for $g\in B$.

		\item Over the subregular orbit $\Osubreg$ (corresponding to the partition $(k-1, 1)$), the Springer fiber $\mathcal{B}_{x_{\mathrm{subreg}}}$ is a connected complex projective curve of pure dimension $1$. \\
		Indeed, for $\g = \slk$, our Lie algebra of type $A_{k-1}$ and rank $r = k-1$, an element $x \in \g$ is defined to be subregular if its centralizer achieves the sub-minimal dimension $\dim Z_G(x) = r + 2 = k + 1$ (see \cite[Section~5.4, p.~67]{Slodowy1980}). Similarly, an element is regular if and only if the dimension of its centralizer is equal to the rank.
		The nilpotent cone has dimension $\dim \nil = 2\dim\mathcal{B} = 2\dim\mathfrak{n}$ (\cite[Corollary~3.2.8]{chrissginz}).
		Furthermore, by writing the orbits as homogeneous spaces using the centralizer of one of their elements, we get:
		\[\dim\nil=\dim\Oreg=\dim\g-\dim Z_G(x_\mathrm{reg})=\dim\g-r.\]
		Combining, we get the following expression for the dimension of the subregular orbit:
		\[ \dim \Osubreg = \dim \g - \dim Z_G(x_{\mathrm{subreg}}) = \dim \nil - 2 = 2(\dim\mathcal{B} - 1).\]
		By Corollary~3.3.24 in \cite{chrissginz}, all irreducible components of a Springer fiber $\mathcal{B}_x$ have the same dimension and satisfy the following equation: 
		\begin{equation}\label{cgdim}
			\frac{1}{2}\dim \orb{x} + \dim \mathcal{B}_x = \dim \mathcal{B}=\dim G/B,
		\end{equation}
		where we again identified $\mathcal{B} = G/B$. Substituting $\dim \Osubreg = 2(\dim\mathcal{B} - 1)$ immediately yields
		\[ \dim \mathcal{B}_{x_{\mathrm{subreg}}} = \dim \mathcal{B} - (\dim\mathcal{B} - 1) = 1. \]
		Furthermore, by Chriss--Ginzburg \cite[Remark~3.3.26]{chrissginz}, Zariski's Main Theorem applied to the Springer resolution over the normal variety $\nil$ implies that $\mathcal{B}_{x_{\mathrm{subreg}}}$ is connected.
		
		The explicit geometric configuration of this curve within the flag variety is established in \cite[Section~6.3, Theorem, p.~87]{Slodowy1980}: the fiber $\mathcal{B}_{x_{\mathrm{subreg}}}$ over a subregular element is a \emph{Dynkin curve} in $\mathcal{B} \cong G/B$. In particular, for $\mathrm{SL}_k(\mathbb{C})$, i.e., type $A_{k-1}$, the fiber consists of exactly $r = k-1$ one-parameter families of complete flags stabilized by $x_{\mathrm{subreg}}$, each isomorphic to the projective line (\cite[Section~6.3, Example, pp.~87--88]{Slodowy1980}):
		\[ \mathcal{B}_{x_{\mathrm{subreg}}} = \bigcup_{i=1}^{k-1} C_i, \qquad C_i \cong \mathbb{P}^1. \]
		Two distinct irreducible components $C_i$ and $C_j$ intersect at a single point if $|i - j| = 1$ and are disjoint otherwise, so that the dual intersection diagram of the curve reproduces the linear Dynkin diagram of type $A_{k-1}$.
		
		\item Over a general intermediate nilpotent orbit $\orb{\xi} \subset \nil$, the dimension and component structure of the Springer fibers are analogously governed by equation~(3.3.25) of \cite{chrissginz}, which, using $\dim \nil = 2\dim\mathcal{B}$ can be reformulated in terms of the codimension of the orbit in the nilpotent cone:
		\[ \dim \mathcal{B}_\xi = \dim \mathcal{B} - \frac{1}{2}\dim \orb{\xi} = \frac{1}{2}\big(\dim\nil - \dim\orb{\xi}\big) = \frac{1}{2}\codim_\nil(\orb{\xi}). \]
		Again, Zariski's Main Theorem ensures that every Springer fiber $\mathcal{B}_\xi$ is Zariski-connected.

		Moreover, the dimension identity $2\dim\mathcal{B}_\xi + \dim\orb{\xi} = \dim\nil$ holding across all orbits means that the Springer resolution $p_2 \colon \nild \to \nil$ (identified with $\mu \colon \mathrm{T}^\vee(G/B) \to \nil$) is a \emph{semi-small morphism} in the sense of Goresky--MacPherson with respect to the stratification of $\nil$ by its adjoint orbits (see \cite[Definition 8.9.2]{chrissginz}). 
	\end{enumerate}
\end{example}

\begin{remark}[Equivalence of Group and Lie Algebra Models]\label{rmk:unip_nilp_equiv}
	Many of the results in \cite{Slodowy1980} are formulated on the level of Lie groups and unipotent varieties. These abstractly carry over to the Lie algebra level in characteristic $0$
	via several equivariant isomorphisms (see Section~4.7 in \cite{Slodowy1980}), and more explicitly in our concrete case, namely $G=\SLk$. Indeed, as used in the proof of Theorem~\ref{oregsuk} below, the matrix exponential on the nilpotent cone is a polynomial map which can be inverted using the logarithm. All relevant topological and stratification properties are preserved.
\end{remark}

The following rather technical proposition will be useful in Remark~\ref{rem:slice_minimal_resolution} and Lemma~\ref{lem:raywise_expansion_existence} below.

\begin{proposition}[Morphism Properties of the Springer Resolution]\label{prop:springer_proj_birat}
	The Springer resolution $p_2: \nild \to \nil$ is a projective, birational morphism between Noetherian integral schemes.
\end{proposition}

\begin{proof}
	We first examine the total and target spaces of $p_2$.
	Under the standard equivalence between algebraic varieties and schemes (see \cite{hartsh77}, Chapter II, Proposition 4.10), any algebraic variety over $\CC$ is an integral separated scheme of finite type over $\CC$, and being of finite type over a field (which is in particular a Noetherian ring) implies that it is Noetherian. The only thing to check is irreducibility, which Hartshorne assumes by definition. But we already know this:
	By Proposition~\ref{nilirr}, the nilpotent cone $\nil = \mathrm{Spec}(\CC[\nil])$ is an irreducible affine variety; and
	by Proposition \ref{cotb}, the resolution space $\nild \cong \mathrm{T}^\vee(G/B)$ is smooth and irreducible.
	
	Next, we verify the projectivity. By definition (Hartshorne \cite{hartsh77}, Chapter II, Section~4), a morphism of schemes $f: X \to Y$ is projective if it factors as a closed immersion into a projective space $X \hookrightarrow \mathbb{P}^M \times Y$ followed by the canonical projection $\mathbb{P}^M \times Y \to Y$.
	
	The full flag variety $G/B$ is a smooth projective variety (see Jantzen \cite{Jantzen2004}, §6.10), which yields a closed immersion $G/B \hookrightarrow \mathbb{P}^M$ and consequently $G/B \times \nil \hookrightarrow \mathbb{P}^M \times \nil$. In Section~6.4 of \cite{Jantzen2004}, $\nild$ is shown to be a Zariski-closed subvariety of $G/B \times \nil$. The composite inclusion:
	\[ \nild \hookrightarrow G/B \times \nil \hookrightarrow \mathbb{P}^M \times \nil \]
	is therefore a closed immersion into $\mathbb{P}^M \times \nil$. Thus, the projection $p_2: \nild \to \nil$ is a projective morphism (and in particular proper, cf. Lemma 1 in Section~6.10 of \cite{Jantzen2004}).
	
	Finally, we come to birationality. The regular nilpotent orbit $\Oreg \subset \nil$ is a non-empty, Zariski-open, and dense subvariety. By continuity of $p_2$ and irreducibility of $\nild$ (Proposition \ref{cotb}), the preimage $\TOreg = p_2^{-1}(\Oreg)$ is a non-empty dense Zariski-open subvariety of $\nild$. By Lemma 2 in Section~6.10 of \cite{Jantzen2004} (as well as Example \ref{expsf} and Remark \ref{pullback}), the restricted morphism:
	\[\tilde{p}_2:= p_2|_{\TOreg}: \TOreg \xrightarrow{\;\sim\;} \Oreg \]
	is an isomorphism of algebraic varieties. An isomorphism between non-empty dense Zariski-open subvarieties of integral schemes induces an isomorphism of function fields $\CC(\nild) \cong \CC(\nil)$, proving that $p_2$ is birational (see also Remark 1 in Section~6.10 of \cite{Jantzen2004}).
\end{proof}

The Springer projection $p_2$ is an isomorphism over the regular orbit $\Oreg$ (see Lemma 2 under 6.10 in \cite{Jantzen2004}). 

We may therefore formulate the following definition:
\begin{definition}\label{def:flagmap}
	We call the map
	\[ f := p_1 \circ \tilde{p}_2^{-1} \colon \Oreg \longrightarrow G/B\]
	the \textit{flag map.} Since $p_1$ is a morphism and $\tilde{p}_2$ is an isomorphism of algebraic varieties, it is a morphism of algebraic varieties (and, in particular, holomorphic).
\end{definition}

\begin{remark}[From the Regular Orbit to the Flag Variety]\label{pullback}
	By definition, for any $x \in \Oreg$, the singleton preimage $\tilde{p}_2^{-1}(x) \in \widetilde{\mathcal{O}}_{\mathrm{reg}}$ projects under $p_1$ to the Springer fiber $\mathcal{B}_x \subset G/B$, so that $\mathcal{B}_x = \{ f(x) \}$.
	
	Now write a generic element of the regular orbit as $x = \operatorname{Ad}_g(e)$ for some $g \in G$. By Example~\ref{expsf}, the Springer fiber over the standard basepoint is the singleton $\mathcal{B}_e = \{ 1B \}$. Applying Remark~\ref{isofib}, left translation by $g$ yields:
	\[ \{ f(\operatorname{Ad}_g(e)) \} = \mathcal{B}_{\operatorname{Ad}_g(e)} = L_g(\mathcal{B}_e) = L_g(\{ 1B \}) = \{ gB \} . \]
	Consequently, the map $f$ evaluates explicitly as:
	\[ f(\operatorname{Ad}_g(e)) = gB . \]
	
	Summarizing the two projections from Springer theory in a single diagram yields:
	\begin{center}
		\begin{tikzcd}[column sep=large, row sep=large]
			\mathrm{T}^\vee(G/B) \arrow[r, equal] \arrow[d, "p_1"'] & \nild \arrow[d, "p_2"] & \TOreg \arrow[l, hook'] \\
			G/B & \nil & \Oreg \arrow[l, hook'] \arrow[u, "(\tilde{p}_2)^{-1}"']
		\end{tikzcd}
	\end{center}
\end{remark}

\begin{remark}[The Flag Variety inside $\nild$]\label{Q1}
	We have observed in Example \ref{expsf} that the flag variety $G/B$ sits inside $\nild$ as the fiber over $0$: 
	\[G/B=\inv{p_2}(\{0\}) = \{(\mathfrak{b}', 0) \mid \mathfrak{b}' \in \mathcal{B}\}\subset\nild= \{(\mathfrak{b}', \xi) \in \mathcal{B} \times \nil \mid \xi \in \mathfrak{b}'\}.\]
	Let us examine this more closely in view of the vector bundle isomorphism \[\nild\cong\mathrm{T}^\vee(G/B)=G\times_B\n\]
	from Proposition \ref{cotb}. 
	
	Consider the zero section $s_0:G/B\to \mathrm{T}^\vee(G/B)$ assigning to each flag $gB$ the zero vector in $\mathrm{T}^\vee_{gB}(G/B)$, i.e., $s_0(gB)=[g,0]\in G\times_B\n$ by the description of the isomorphism between $\mathrm{T}^\vee(G/B)$ and $G\times_B\n$ coming from (\ref{infac}). 
	Applying the $G$-equivariant isomorphism between $G\times_B\n$ and $\nild$ to $s_0(gB)$ leads to:
	\[[g, 0] \mapsto (\Ad_g(\mathfrak{b}), \Ad_g(0)) = (\mathfrak{b}', 0).\]
	We conclude that $G/B=\inv{p_2}(\{0\})=s_0(G/B)$ as expected.
	Similarly, it is easy to see that $\inv{p_1}(\bb)=\n$ if we keep in mind the decomposition $\bb=\h\oplus\n$. Indeed, $\inv{p_1}(\bb)$ is by definition the set of nilpotent elements of $\bb$, which is $\n$ by the proof of Proposition \ref{cotb}.
\end{remark}

\subsection{The Compact Reduction}\label{compred}

A significant simplification can be achieved by use of the Iwasawa decomposition of our semisimple Lie group $G$. Let $K<G$ be a maximal compact subgroup, $B<G$ a Borel subgroup and $T = K \cap B < K$ be a maximal compact torus.

Indeed, recall that any semisimple complex Lie group $G$ can be decomposed as $G=KAN$ for some compact subgroup $K$, abelian subgroup $A$ and unipotent subgroup $N$. This decomposition can be seen as integrating the corresponding Iwasawa decomposition $\g=\mathfrak{k}\oplus\mathfrak{a}\oplus\mathfrak{n}$ of $\g=\mathrm{Lie}(G)$ on the Lie algebra level, where the Lie subalgebras integrate to the obvious Lie subgroups above. More precisely, $ \mathfrak{n} = \bigoplus_{\alpha \in \Phi^+} \g_\alpha $ (denoted $\m^+$ in~\cite[Section~6.6]{Weiler2026a}, where $\kk = \ttt \oplus \m$ is the reductive splitting of~\cite[Section~2.1]{Weiler2026a}, so that $\m_\CC = \n \oplus \m^-$), $\mathfrak{h}$ is a Cartan subalgebra and given a Cartan decomposition $\g=\mathfrak{k}\oplus\mathfrak{p}$, the Lie algebra $\mathfrak{a}$ is a maximal abelian subspace of $\mathfrak{p}$. Considering the subalgebra $\h\subset\g$ through the Cartan decomposition, one obtains $\h=\ttt\oplus\mathfrak{a}$, where $\ttt$ and $\mathfrak{a}$ are maximal abelian subspaces in $\kk$ and $\mathfrak{p}$, respectively. Now the standard Borel subalgebra for this setup is given by $\mathfrak{b}=\mathfrak{h}\oplus\mathfrak{n}=\ttt\oplus\mathfrak{a}\oplus\n$.

Thus equipped with intuition from the Lie algebra level, let us pass back to the Lie group setting. Given $G=KAN$ and a decomposition $B=TAN$ of the Borel subgroup, or, more simply, using the inclusions $A\subset B$ and $N\subset B$, we can see that the maximal compact subgroup $K$ acts transitively on the quotient $G/B$: any $gB\in G/B$ can be written as \[gB=k_ga_gn_gB=k_gB.\]
Clearly, $k\in\mathrm{Stab}_{1B}(K)\iff k\in K\cap B=T$, so writing $G/B$ as a transitive orbit yields the desired map $ K/T\cong G/B$, which as a continuous bijection from a compact to a Hausdorff space is a homeomorphism.

In our specific case of $G=\SLk$, we may use the standard Borel subgroup $B$ of upper triangular matrices, the subgroup $A$ of diagonal matrices with strictly positive real entries, $K=\SUk$, and $T=K\cap B= \mathrm{S}(\mathrm{U}(1)^k)$. To see this, take $g\in\SLk$ arbitrary and apply the Gram--Schmidt orthonormalization process in order to rewrite it as a product $g=QR$ for a unitary matrix $Q\in\mathrm{U}(k)$ and an upper triangular matrix $R$. Writing the diagonal entries of $R$ as $0\neq r_{ii} = \ee{\mathrm{i}\theta_i} |r_{ii}|$ and setting $D := \mathrm{diag}(\ee{\mathrm{i}\theta_1}, \dots, \ee{\mathrm{i}\theta_k})$, we arrive at $g=(QD)(D^{-1}R)$. Write $k:=QD$ and $b:=D^{-1}R$. From the fact that $1=\det g=\det k\det b$ and since the diagonal of $b$ is strictly positive real, it follows that $\det b$ and therefore also $\det k$ are positive real. Since $k$ is unitary, this implies that they both have determinant $1$, in particular $k\in K$. Finally, let $a:= \mathrm{diag}(b_{11},\dots,b_{kk})$ and $n:=\inv{a}b$. The latter is an upper triangular matrix with only $1$'s on the diagonal, so $n\in N$, and clearly $a\in A$. Our desired decomposition is $g=kan$.

\begin{definition}[Iwasawa Compact Reduction]\label{def:iwasawa_psi}
	Let $K/T \xrightarrow{\sim} G/B$, $kT \longmapsto kB$, be the homeomorphism induced by the inclusion $K \hookrightarrow G$ and the Iwasawa decomposition $G = KAN$ (with $K \cap B = T$). Its inverse, called the \emph{Iwasawa compact reduction}, is the map
	\[
	\psi \colon G/B \xrightarrow{\;\sim\;} K/T, \qquad gB = k_g B \longmapsto k_g T,
	\]
	where $g = k_g a_g n_g$ with $k_g \in K$, $a_g \in A$, and $n_g \in N$.
\end{definition}
Note that $\psi$ is well-defined because $gB = k_g B = k'_g B$ (where $k_g, k'_g \in K$) implies $\inv{k_g} k'_g \in K \cap B = T$, and hence $k_g T = k'_g T$. Moreover, $\psi$ is \emph{left-$K$-equivariant}: for any $k \in K$ and $gB = k_g a_g n_g B = k_g B \in G/B$, we have $kg = (k k_g) a_g n_g$ with $k k_g \in K$, and therefore
\[
\psi\big(L_k(gB)\big) \;=\; \psi(kgB) \;=\; \psi\big((k k_g)B\big) \;=\; (k k_g)T \;=\; L_k(k_g T) \;=\; L_k\big(\psi(gB)\big).
\]

As an immediate consequence of the existence of the homeomorphism we have established, we obtain an isomorphism between the cohomologies of $G/B$ and $K/T$.

Hence our chain of reductions reads:
\begin{equation}\label{reds}
	\mathrm{H}^*(\nild)\cong \mathrm{H}^*(\mathrm{T}^\vee (G/B)) \cong \mathrm{H}^*(G/B) \cong \mathrm{H}^*(K/T). 
\end{equation}

On top of our compact reduction for the flag manifold, we also get a reduction of principal bundles. We employ standard notions from the theory of principal bundles as explained in Section~2.5 of \cite{baum2014eichfeldtheorie}.

\begin{proposition}\label{Q2b}
	The $T$-principal bundle $K\to K/T$ is a reduction of the $B$-principal bundle $G\to G/B$ via the inclusion $T\hookrightarrow B$.
\end{proposition}

\begin{proof}
	This is an application of several basic theorems appearing in \cite{baum2014eichfeldtheorie}. We saw previously that $K<G$ is a maximal compact subgroup (the existence of which is guaranteed by Theorem 2.16) and conclude the same for $T=K\cap B<B$. Theorem 2.17 then guarantees the existence of a reduction of $G\to G/B$ to a $T$-principal bundle. We examine this explicitly.
	
	By Theorem 2.19, the bundle $K\to G/B$ is a reduction of the bundle $K\times_T B\to G/B$. The latter is naturally isomorphic to the bundle $G\to G/B$ via the following map: 
	\begin{align*}
		F: K \times_T B &\longrightarrow G \\
		[k, b] &\longmapsto kb.
	\end{align*}
	The map is surjective due to the Iwasawa decomposition $G=KB$. To see that it is injective, let $k_1 b_1 = k_2 b_2$ and thus $k_2^{-1} k_1 = b_2 b_1^{-1}$. Since $K\cap B=T$, we have $t:=k_2^{-1} k_1 = b_2 b_1^{-1}\in T$. As such, $k_1=k_2t$ and $b_1=\inv{t}b_2$. Therefore
	\[[k_1, b_1] = [k_2 t, t^{-1} b_2]=[k_2,b_2]\]
	by definition of $ K \times_T B$.
	To see that $F$ is $B$-equivariant, note that for $b,b'\in B$:
	\[F([k, b] \cdot b') = F([k, bb']) = k(bb') = (kb)b' = F([k,b])b'.\]
	The reduction itself is given by the map 
	\begin{align*}
		\iota_{\mathrm{red}}:K&\longrightarrow K\times_T B\\
		k&\longmapsto[k,1_B].
	\end{align*}
	There remains the apparent issue of the differing base spaces: We have reduced the $B$-bundle $\pi:G\to G/B$ to the $T$-bundle $K\to G/B$. We claim that this bundle can be identified with $K\to K/T$. Indeed, by the Iwasawa decomposition, the restriction $\pi|_K: K \to G/B$ is surjective. Two points $k_1,k_2\in K$ are in the same fiber if and only if $\inv{k_1}k_2\in B$. But being elements of $K$, this is equivalent to $\inv{k_1}k_2\in K\cap B=T$. As such, the base space, being the orbit space of these fibers, is in fact $K/T$. This concludes the proof.
\end{proof}
An application of Theorem 2.18 yields a nice corollary.
\begin{corollary}
	The bundles $\nild\cong G\times_B \n$ (the Springer fibration) and $\tilde{\g}\cong G\times_B \bb$ can be studied entirely through the use of the reduced bundle $K\to K/T$. More precisely, we have the following isomorphisms:
	\[K\times_T\n\cong\nild\cong G\times_B \n,\quad K\times_T\bb\cong\tilde{\g}\cong G\times_B \bb\]
	where we map $[k, v] \in K \times_T \n$ to $[k, v] \in G \times_B \n$ (via $F \circ \iota_{\mathrm{red}} \colon K \hookrightarrow G$), for $k \in K$ and an element $v$ of the fiber $\n$, respectively $\bb$.
\end{corollary}

\subsection{Topology of the Regular Orbit}\label{topreg}

Let us investigate the cohomology of the regular orbit more closely. This will involve some arguments similar to the reductions above.	
\begin{theorem}\label{oregsuk}
	The complex de Rham cohomology of the regular nilpotent orbit is isomorphic as a graded $\CC$-algebra to the de Rham cohomology of the maximal compact subgroup $\SUk$:
	\[ \mathrm{H}^*(\Oreg; \CC) \cong \mathrm{H}^*(\SUk; \CC) . \]
	In particular, $\mathrm{H}^*(\Oreg; \CC)$ is a free exterior algebra generated by $k-1$ odd-degree classes.
\end{theorem}

\begin{proof}
	As per Remark~\ref{grpstab}, we can write the regular nilpotent orbit as the homogeneous space:
	\[ \Oreg \cong \frac{\SLk}{U_e \times \mu_k} = \frac{\PSLk}{U_e}, \]
	where $\mu_k \cong \ZZ/k\ZZ$ is the center of $\SLk$ and $U_e = \exp(\g_e)$ is the unipotent subgroup consisting of strictly upper-triangular Toeplitz matrices.
	The canonical projection to the quotient defines the smooth principal $U_e$-bundle $\PSLk \to \PSLk/U_e \cong \Oreg$.  
	Because every matrix $X \in \g_e$ is nilpotent, the matrix exponential $\exp(X) = \sum_{m=0}^{k-1} \frac{X^m}{m!}$ and the matrix logarithm $\log(g) = \sum_{m=1}^{k-1} \frac{(-1)^{m-1}}{m} (g-I)^m$ are finite polynomial maps. By the formal identities $\log(\exp(X)) = X$ and $\exp(\log(g)) = g$ on nilpotent matrices, $\exp$ and $\log$ are global mutual inverses in this setting. Thus, $\exp \colon \g_e \xrightarrow{\sim} U_e$ is a global diffeomorphism, identifying the fiber $U_e \cong \g_e \cong \CC^{k-1}$ as a contractible space.
	The contractibility of the fiber implies that $\pi_n(U_e) = 0$ for all $n \ge 0$. In the long exact sequence of homotopy groups for the fibration $U_e \hookrightarrow \PSLk \xrightarrow{p} \Oreg$, this produces isomorphisms on all homotopy groups:
	\[ p_* \colon \pi_n(\PSLk) \xrightarrow{\;\sim\;} \pi_n(\Oreg) \quad \text{for all } n \ge 0 . \]
	Because smooth manifolds have the homotopy type of CW-complexes, Whitehead's theorem (e.g. Theorem 4.5 in \cite{hatcher_2001}) implies that the bundle projection $p$ is a global homotopy equivalence, $\Oreg \simeq \PSLk,$ and thus:
	\[ \mathrm{H}^*(\Oreg; \QQ) \cong \mathrm{H}^*(\PSLk; \QQ).\]
	
	Recall the Iwasawa decomposition for complex semisimple Lie groups from Subsection~\ref{compred}: we have the global diffeomorphism $\SLk = K \cdot A \cdot N$, where $K = \SUk$, $A \cong (\RR_{>0})^{k-1}$, and $N \cong \CC^{k(k-1)/2} \cong \RR^{k(k-1)}$. The Euclidean factor $A \cdot N \cong \RR^{k^2-1}$ admits a canonical deformation retraction to the identity matrix along straight lines, yielding $\SUk$ as a strong deformation retract of $\SLk$.
	
	Because the central subgroup $\mu_k = Z(\SLk)$ is contained within the maximal compact subgroup $K = \SUk$, factoring out $\mu_k$ commutes with the retraction. Thus, the projective unitary group $\PSUk := \SUk / \mu_k$ is a strong deformation retract of $\PSLk$.
	
	Summarizing, we have the following chain of homotopy equivalences:
	\[ \Oreg \simeq \PSLk \simeq \mathrm{PSU}(k) = \SUk / \mu_k . \]
	
	The quotient map $q \colon \SUk \to \mathrm{PSU}(k)$ is a regular covering space with finite deck transformation group $\mu_k \cong \ZZ/k\ZZ$. By Proposition 3G.1 in \cite{hatcher_2001}, it therefore induces an isomorphism $\mathrm{H}^n(\PSUk;\CC)\cong \mathrm{H}^n(\SUk;\CC)^{\mu_k}$ for each $n\ge0$. Combined with the homotopy equivalence above, this implies:
	\begin{equation}\label{inviso}
		\mathrm{H}^*(\Oreg; \CC) \cong \mathrm{H}^*(\SUk; \CC)^{\mu_k}. 
	\end{equation}	
	Next, we evaluate the action of $\mu_k$ on the cohomology of $\SUk$. Because $\SUk$ is a path-connected topological group, translation by any central element $g \in \mu_k$ is connected to the identity map via a continuous path. This provides a homotopy between the translation action and the identity map. More precisely, for $g\in\mu_k$ as above, pick a path $\gamma_g:[0,1]\to\SUk$ with $\gamma_g(0)=g$ and $\gamma_g(1)=1$. The mapping 
	\[ H_g \colon \SUk\times[0,1]\longrightarrow\SUk,\quad (x,t)\longmapsto \gamma_g(t)\cdot x \]
	is a homotopy between $\phi_g$ and  $\id_{\SUk}$ (denoting left translation by $g$ by $\phi_g$). 
	Since homotopic maps induce the identical homomorphism on cohomology rings, we get $\phi_g^*=\id_{\mathrm{H}^*(\SUk;\CC)}$, and so the action of $\mu_k$ on $\mathrm{H}^*(\SUk; \CC)$ is trivial. 
	
	As a result, every cohomology class is invariant, meaning
	\[\mathrm{H}^*(\SUk; \CC)^{\mu_k} = \mathrm{H}^*(\SUk; \CC).\]
	Combining this with equation~\eqref{inviso} yields the isomorphism of graded algebras:
	\[ \mathrm{H}^*(\Oreg; \CC) \cong \mathrm{H}^*(\SUk; \CC). \]
	Notice that under the inclusion of the compact core $j_0 \colon \PSUk \hookrightarrow \Oreg$, $k\mu_k \mapsto \Ad_k(e)$, the composite map $j_0 \circ q \colon K \to \Oreg$ is precisely the orbit map $\iota_e(k) = \Ad_k(e)$ from diagram~\eqref{pbdiag}. By functoriality of pullbacks, this isomorphism is therefore directly realized by $\iota_e^* \colon \mathrm{H}^*(\Oreg; \CC) \xrightarrow{\sim} \mathrm{H}^*(K; \CC)$.
	
	Finally, by Hopf's Theorem (e.g. \cite[Theorem 1.34]{felix}), the rational cohomology ring of a compact, connected Lie group $K$ is generated purely in odd degrees: there exist elements $x_{2p_i+1}\in \mathrm{H}^{2p_i+1}(K;\QQ)$ such that, as an algebra:
	\[\mathrm{H}^*(K;\QQ)\cong\bigwedge(x_{2p_1+1},\dots,x_{2p_r+1}),\]
	where $r=\rk(K)$. In our case, $K=\SUk$ and $r=k-1$. 
	Extending scalars from $\QQ$ to $\CC$ yields:
	\[\mathrm{H}^*(K;\CC)\cong\bigwedge\nolimits_\CC(x_{2p_1+1},\dots,x_{2p_r+1}).\]
	This concludes the proof.
\end{proof}

\begin{remark}
	The homotopy between $\Oreg$ and $\PSLk$ also follows from Theorem 3.2 of \cite{biswas2022} by picking $X=e, \mathbf{d}=[k^1]$.
\end{remark}
We can now further refine the diagram from Remark \ref{pullback}:
\begin{center}
	\begin{equation}\label{pbdiag}
		\begin{tikzcd}[column sep=large, row sep=large]
			\mathrm{T}^\vee(G/B) \arrow[d, "p_1"'] & \widetilde{\mathcal{O}}_{\mathrm{reg}} \arrow[l, hook'] \arrow[d, "\tilde{p}_2"] \\
			G/B \arrow[d, "\psi"']     & \Oreg \arrow[l, "f"'] \\
			K/T                        & K \arrow[l, "\pi"] \arrow[u, "\iota_e"']
		\end{tikzcd}
	\end{equation}
\end{center}
where $\psi$ denotes the compact reduction and $\iota_e(k) := \Ad_k(e)$ for $k\in K$.  
The diagram commutes: The upper square does so by definition of $f$. For the lower square, let $k\in K$ and observe:
\[\psi\circ f\circ \iota_e(k)=\psi\circ f(\Ad_k(e))=\psi(kB)=kT=\pi(k).\]

\subsection{Transverse Geometry}
To analyze boundary singularities of differential forms on $\Oreg$, we first isolate the codimension-$1$ subregular divisor $\TOsubreg \subset \nild$ via Hartogs' extension theorem (Subsection~\ref{extprob}), and then localize transversely onto a two-dimensional Slodowy slice equipped with a contracting $\CC^\times$-action (Subsections~\ref{sec:slodowy_slices}--\ref{1ps}).
	
\subsubsection{The Extension Problem and the Boundary Stratum}\label{extprob}

Let us expand the observations of Example~\ref{expsf} in order to gain a better understanding of the stratification of the nilpotent cone into adjoint orbits. We already know that the regular orbit $\Oreg$ is dense inside $\nil$. We note further that the subregular orbit $\Osubreg$ is dense inside the boundary $\partial\Oreg$ of the regular orbit (see \cite[Section~5.4, Theorem, p.~68]{Slodowy1980}):
$\partial \Oreg = \overline{\Osubreg}.$ As we showed in Example~\ref{expsf}(3), the subregular orbit has codimension $2$ inside $\nil$. 
Using the same arguments, one can deduce the following formula:
\[\dim\orb{x} =\dim\nil + r - \dim Z_G(x).\]
In other words, $\codim_\nil(\orb{x})=\dim Z_G(x)-r$. For $x\notin\Oreg\cup\Osubreg$, the dimension of its centralizer $Z_G(x)$ is strictly greater than $r+2$. Consequently, all orbits other than the regular and subregular have codimension greater than $2$. Knowing that all orbits have even dimension in characteristic $0$ (again \cite[Section~5.4, p.~67]{Slodowy1980}), their codimension is actually greater or equal to $4$.

From Proposition~\ref{nilnormal}, we know that the nilpotent cone $\nil$ is a normal subvariety of $\g$.

In Proposition~\ref{cotb}, we observed that $\nild\cong\mathrm{T}^\vee(G/B)$. It follows in particular that $\nild$ is a smooth complex manifold of dimension $2\dim(G/B)=k(k-1)$. We are therefore interested in \textit{holomorphic} forms on $\TOreg$. 

Our goal remains to study the topology of the nilpotent cone and of its strata. We shall therefore consider differential forms on the smooth regular stratum and try to extend them to the boundary, and thereby to the entire cone. Before attempting to do this, certain dimension considerations will clarify our task.

Let $\orb{x}\subset\nil$ be an adjoint orbit and let $\Torb{x}:=\inv{p_2}(\orb{x})$. The proof of Corollary 3.3.20 in \cite{chrissginz} provides the following dimension formula:
\[\dim\Torb{x}=\dim(G/B)+\frac{1}{2}\dim\orb{x}.\]
Together with equation~\eqref{cgdim}, we obtain:
\begin{equation}\label{dimlift}
	\dim\Torb{x}=\dim\orb{x}+\dim\mathcal{B}_x=\frac{1}{2}\left(\dim\nil+\dim\orb{x}\right),
\end{equation}
where we again used $\dim \nil = 2\dim\mathcal{B}$ for the second equality.

Alternatively, one can arrive at this expression for the dimension of the lift of a stratum by using the associated bundle description $\Torb{x}=G\times_{Z_G(x)}\mathcal{B}_x$, where $Z_G(x)$ is the stabilizer of $x$. The projection to the first component gives rise to a fiber bundle over $G/Z_G(x)=\orb{x}$ with fiber $\mathcal{B}_x$. By Corollary 3.3.24 in \cite{chrissginz}, each irreducible component of the fiber has pure dimension $\dim\mathcal{B}_x$, so that the total space $\Torb{x}$ has dimension $\dim\orb{x}+\dim\mathcal{B}_x$. 

The stratification looks as follows:
\[\nil = \Oreg \sqcup \Osubreg \sqcup \Sigma, \qquad \text{where } \Sigma := \bigcup_{\substack{\orb{\lambda} \subset \nil \\ \lambda \notin \{(k), \, (k-1,1)\}}} \orb{\lambda}.\]
Pulling back via $p_2$, this yields:
\[\TOreg=\nild\setminus\left(\TOsubreg\sqcup\widetilde{\Sigma}\right), \qquad \text{where } \widetilde{\Sigma} := \bigcup_{\substack{\Torb{\lambda} \subset \nild \\ \lambda \notin \{(k), \, (k-1,1)\}}} \Torb{\lambda}.\]
Because the restriction $\tilde{p}_2 := p_2|_{\TOreg} \colon \TOreg \xrightarrow{\sim} \Oreg$ of the Springer resolution is a biholomorphism of complex manifolds, pulling back a holomorphic differential form $\omega \in \Omega^{p,0}(\Oreg)$ yields a holomorphic $p$-form $\tilde{p}_2^*\omega \in \Omega^{p,0}(\TOreg)$.

The extension problem consists in determining whether a given differential form $\omega \in \Omega^\bullet(\Oreg)$ extends across the singular boundary $\partial\Oreg = \nil \setminus \Oreg$. Via the Springer resolution, this is linked to the question of whether the pulled-back forms $\tilde{p}_2^*\omega$ extend to the boundary $\TOsubreg\sqcup\widetilde{\Sigma}$. We shall focus on the particular role played by the subregular component $\TOsubreg$.

Indeed, consider the codimensions: We have seen that $\codim_\nil(\Osubreg)=2$ and that for all $\lambda \notin \{(k), (k-1,1)\}$, $\codim_\nil(\orb{\lambda})\ge4.$ Using equation~\eqref{dimlift}, we find that pulling back along $p_2$ halves the codimension for any orbit:
\begin{align*}
	\codim_{\nild} {(\Torb{x})}&=\dim\nild-\dim\Torb{x}\\
	&=\dim\nil-\frac{1}{2}\left(\dim\nil+\dim\orb{x}\right)\\
	&=\frac{1}{2}\left(\dim\nil-\dim\orb{x}\right)\\
	&=\frac{1}{2}\codim_\nil(\orb{x}).
\end{align*}
In particular, the pullback $\TOsubreg$ of the subregular orbit is a divisor (codimension $1$), and the pullbacks of all smaller orbits have codimension greater or equal to $2$ in $\nild$. Together with a version of the Hartogs Extension Theorem, this allows us to reduce the holomorphic extension problem to $\TOsubreg$.

\begin{theorem}[Hartogs Extension for Differential Forms]\label{hartogs}
	Let $M$ be a complex manifold and let $V \subset M$ be a closed complex-analytic subset with $\codim_M(V) \ge 2$. Then every \mbox{(anti-)holomorphic}  differential $p$-form on $M \setminus V$ (i.e., an element of $\Omega^{p,0}(M \setminus V)$, respectively $\Omega^{0,p}(M \setminus V)$) admits a unique \mbox{(anti-)holomorphic} extension to $M$, that is, the restriction map
	\[ \Omega^{p,0}(M) \longrightarrow \Omega^{p,0}(M \setminus V) \]
	is an isomorphism for every $p \ge 0$.
\end{theorem}

\begin{proof}
	By the formulation of the Hartogs extension in \cite[Theorem~5B, p.~50]{whitney1965}, any holomorphic function defined on an open set $H \subset \mathbb{C}^n$ outside an analytic subset of codimension at least $2$ admits a unique holomorphic extension through all of $H$. 
	
	Let $\omega \in \Omega^{p,0}(M \setminus V)$ and let $\{U_\alpha\}_{\alpha \in A}$ be an open cover of $M$ by holomorphic coordinate charts biholomorphic to open polydisks  in $\mathbb{C}^n$. On each chart $U_\alpha$, the intersection $V_\alpha := V \cap U_\alpha$ is a closed complex-analytic subset of codimension $\ge 2$ in $U_\alpha$. In local complex coordinates $(z_1, \dots, z_n)$ on $U_\alpha$, the form restricts on the punctured chart $U_\alpha \setminus V_\alpha$ to
	\[ \omega|_{U_\alpha \setminus V_\alpha} = \sum_{1 \le i_1 < \dots < i_p \le n} f_{i_1 \dots i_p}(z) \, \dif z_{i_1} \wedge \dots \wedge \dif z_{i_p}, \]
	where each coefficient function $f_{i_1 \dots i_p} \colon U_\alpha \setminus V_\alpha \to \mathbb{C}$ is holomorphic. 
	
	Since the coordinate differentials $\dif z_{i_1} \wedge \dots \wedge \dif z_{i_p}$ are smooth and holomorphic on the entire chart $U_\alpha$, any obstruction to extending $\omega$ lies entirely in the scalar coefficients. By \cite[Theorem~5B]{whitney1965}, each coefficient $f_{i_1 \dots i_p}$ extends uniquely to a holomorphic function $\widehat{f}_{i_1 \dots i_p} \colon U_\alpha \to \mathbb{C}$. Setting
	\[ \widehat{\omega}_\alpha := \sum_{1 \le i_1 < \dots < i_p \le n} \widehat{f}_{i_1 \dots i_p}(z) \, \dif z_{i_1} \wedge \dots \wedge \dif z_{i_p} \in \Omega^{p,0}(U_\alpha) \]
	yields the unique holomorphic $p$-form on $U_\alpha$ extending $\omega|_{U_\alpha \setminus V_\alpha}$. 
	
	On any non-empty intersection $U_\alpha \cap U_\beta$, the difference $\widehat{\omega}_\alpha - \widehat{\omega}_\beta$ vanishes  on the open subset $(U_\alpha \cap U_\beta) \setminus V$  (which is dense in $U_\alpha \cap U_\beta$ because the closed complex-analytic subset $V$ of complex codimension $\ge 2$ has empty interior). By the uniqueness assertion of Theorem~5B, $\widehat{\omega}_\alpha = \widehat{\omega}_\beta$ on all of $U_\alpha \cap U_\beta$. The local forms $\{\widehat{\omega}_\alpha\}$ therefore glue to a global holomorphic form $\widehat{\omega} \in \Omega^{p,0}(M)$, uniquely extending $\omega$. 
	The antiholomorphic case follows by complex conjugation. This concludes the proof.
\end{proof}

\begin{corollary}[Reduction to the Subregular Divisor]\label{cor:hartogs_subreg_reduction}
	For every $p \ge 0$, the restriction map on the Springer resolution
	\[
	\Omega^{p,0}(\nild) \longrightarrow \Omega^{p,0}(\nild \setminus \widetilde{\Sigma}) = \Omega^{p,0}(\TOreg \sqcup \TOsubreg)
	\]
	is an isomorphism. Consequently, a holomorphic $p$-form $\omega \in \Omega^{p,0}(\Oreg)$ on the regular orbit lifts to a holomorphic form $\tilde{p}_2^*\omega$ extending to the entire resolution $\nild$ if and only if $\tilde{p}_2^*\omega$ extends holomorphically from $\TOreg$ across the subregular divisor $\TOsubreg$.
\end{corollary}

\begin{proof}
	By Proposition~\ref{cotb}, $M := \nild \cong \mathrm{T}^\vee(G/B)$ is a smooth complex manifold. The complement of $\TOreg \sqcup \TOsubreg$ in $\nild$ is the closed complex-analytic subset $V := \widetilde{\Sigma} = p_2^{-1}(\Sigma)$, which satisfies $\codim_{\nild}(\widetilde{\Sigma}) = \frac{1}{2}\codim_\nil(\Sigma) \ge 2$. Applying Theorem~\ref{hartogs} to $M = \nild$ and $V = \widetilde{\Sigma}$ yields the isomorphism $\Omega^{p,0}(\nild) \xrightarrow{\sim} \Omega^{p,0}(\TOreg \sqcup \TOsubreg)$.
\end{proof}

\subsubsection{Slodowy Slices}\label{sec:slodowy_slices}
Recall the following classical result from \cite[Sections 7.1 and 7.2]{Slodowy1980}:
\begin{theorem}[Jacobson--Morozov Theorem]\label{thm:jacobson_morozov}
	Let $\g = \slk$ and denote the standard basis of $\sll{2}$ by $(X,H,Y)$. For every non-zero nilpotent element $x \in \g$, there exist elements $h, y \in \g$ spanning an $\sll{2}$-subalgebra containing $x$; that is, $(x, h, y)$ forms a standard $\sll{2}$-triple satisfying the commutation relations
	\begin{equation}\label{eq:sl2_comm_relations}
		[h, x] = 2x, \qquad [h, y] = -2y, \qquad [x, y] = h.
	\end{equation}
	Moreover, the associated Lie algebra homomorphism $\phi \colon \sll{2} \to \g$ defined by 
	\[
	\phi(X) = x, \qquad \phi(H) = h, \qquad \phi(Y) = y
	\]
	equips $\g$ with the structure of a completely reducible $\sll{2}$-module under the adjoint action $\ad \circ \, \phi \colon \sll{2} \to \mathfrak{gl}(\g)$.
\end{theorem}

Now let $x \in \nil \subset \g$ be a non-zero nilpotent element, and let $(x, h, y)$ be an associated Jacobson--Morozov $\sll{2}$-triple in $\g = \slk$ as above. The next lemma describes the tangent space to $\orb{x}$ at $x$:

\begin{lemma}[Tangent Space to the Adjoint Orbit]\label{lem:orbit_tangent_space}
	Let $\orb{x} = \Ad(G) \cdot x \subset \g$ be the adjoint orbit through $x$. The tangent space to $\orb{x}$ at $x$ is the linear subspace
	\begin{equation}\label{eq:orbit_tangent_space}
		\mathrm{T}_x \orb{x} = [x, \g] = \ad(x)(\g) \subset \g.
	\end{equation}
\end{lemma}

\begin{proof}
	Consider the orbit map $\operatorname{orb}_x \colon G \to \g$ defined by $g \mapsto \Ad(g)x$. Differentiating at the identity $1 \in G$, the differential $\dif_1(\operatorname{orb}_x) \colon \g \to \mathrm{T}_x \orb{x}$ acts on $\xi \in \g$ by
	\[
	\dif_1(\operatorname{orb}_x)(\xi) = \left. \frac{\dif}{\dif t} \right|_{t=0} \Ad(\exp(t\xi))x = [\xi, x] = -\ad(x)(\xi).
	\]
	Since $\operatorname{orb}_x$ has constant rank and surjects onto $\orb{x}$, the tangent space is simply the image of this differential, yielding $\mathrm{T}_x \orb{x} = \ad(x)(\g) = [x, \g]$ (see also \cite[Section~7.4, p.~109]{Slodowy1980}). 
\end{proof}

By Theorem~\ref{thm:jacobson_morozov}, the adjoint action equips $\g$ with the structure of a finite-dimensional $\sll{2}$-module via $\ad \circ \, \phi \colon \sll{2} \to \mathfrak{gl}(\g)$.
By Weyl's theorem on complete reducibility, $\g$ decomposes into a direct sum of irreducible $\sll{2}$-submodules:
\begin{equation}\label{eq:sl2_decomp_g}
	\g = \bigoplus_{j=1}^m E_j,
\end{equation}
where each $E_j$ is an irreducible $\sll{2}$-representation of dimension $\dim E_j = n_j + 1$ with highest weight $n_j \in {\ZZ_{\ge0}}$ with respect to $\ad(h)$. The following proposition summarizes more results from \cite[Sections~7.2, 7.3 and 7.4]{Slodowy1980}.

\begin{proposition}[$\sll{2}$-Weight Decomposition and Transverse Complement]\label{prop:sl2_complement} 
	Under the $\sll{2}$-module decomposition (\ref{eq:sl2_decomp_g}):
	\begin{enumerate}[(i)]
		\item Each irreducible submodule $E_j$ decomposes under $\ad(h)$ into one-dimensional weight spaces
		\[
		E_j = \bigoplus_{r \in \{-n_j, -n_j+2, \dots, n_j-2, n_j\}} E_j(r),
		\]
		where $E_j(r) = \{v \in E_j \mid [h, v] = rv\}$.
		\item The operator $\ad(x) \colon E_j(r) \to E_j(r+2)$ is an isomorphism for all $r < n_j$ and $\ad(x)(E_j(n_j)) = 0$. In particular, 
		\begin{equation}\label{eq:image_ad_x}
			\ad(x)(E_j) = \bigoplus_{l=1}^{n_j} E_j(-n_j + 2l).
		\end{equation}
		\item The lowest-weight space $E_j(-n_j) = \ker(\ad(y)) \cap E_j$ is a one-dimensional vector space complement to $\ad(x)(E_j)$ in $E_j$:
		\begin{equation}\label{eq:local_summand_complement}
			E_j = \ad(x)(E_j) \oplus E_j(-n_j).
		\end{equation}
		\item Summing over all irreducible components $j = 1, \dots, m$ yields the direct sum decomposition of vector spaces
		\begin{equation}\label{eq:global_transverse_decomposition}
			\g = [x, \g] \oplus \mathfrak{z}_\g(y),
		\end{equation}
		where $\mathfrak{z}_\g(y) = \ker(\ad(y)) = \bigoplus_{j=1}^m E_j(-n_j)$ is the centralizer of $y$ in $\g$.
	\end{enumerate}
\end{proposition}

\begin{proof}
	Assertions (i) and (ii) are standard properties of finite-dimensional irreducible $\sll{2}$-modules (\cite[Section~7.1, pp.~104--105]{Slodowy1980}). For each $r \ge -n_j + 2$, the one-dimensional subspace $E_j(r)$ lies in the image of $\ad(x)$, since $E_j(r) = \ad(x)(E_j(r-2))$ (\cite[Section~7.4, p.~109]{Slodowy1980}). Summing over all weights $r \ge -n_j + 2$ yields (\ref{eq:image_ad_x}).
	
	Comparing weights, the lowest-weight space $E_j(-n_j)$ has weight $-n_j$, which cannot appear in $\ad(x)(E_j)$ because every weight in $\ad(x)(E_j)$ is strictly bounded below by $-n_j + 2$. Since $\dim E_j = n_j + 1$ and $\dim(\ad(x)(E_j)) = n_j$, dimension counting proves that $E_j(-n_j)$ is a direct sum complement to $\ad(x)(E_j)$ in $E_j$, establishing (\ref{eq:local_summand_complement}) (\cite[Section~7.4, p.~109]{Slodowy1980}).
	
	Because $\ad(y)$ lowers weights by $2$ and acts injectively on $E_j(r)$ for all $r > -n_j$, the kernel of $\ad(y)$ restricted to $E_j$ consists precisely of the lowest-weight line: $\ker(\ad(y)) \cap E_j = E_j(-n_j)$ (\cite[Section~7.1, p.~105]{Slodowy1980}). Summing across all $j = 1, \dots, m$:
	\[
	\mathfrak{z}_\g(y) = \ker(\ad(y)) = \bigoplus_{j=1}^m \Big(\ker(\ad(y)) \cap E_j\Big) = \bigoplus_{j=1}^m E_j(-n_j) .
	\]
	Applying (\ref{eq:local_summand_complement}) to each summand of $\g = \bigoplus_{j=1}^m E_j$ yields
	\[
	\g = \bigoplus_{j=1}^m \Big( \ad(x)(E_j) \oplus E_j(-n_j) \Big) = \ad(x)\left(\bigoplus_{j=1}^m E_j\right) \oplus \bigoplus_{j=1}^m E_j(-n_j) = [x, \g] \oplus \mathfrak{z}_\g(y),
	\]
	which establishes (\ref{eq:global_transverse_decomposition}) (see, again, \cite[Section~7.4, p.~109]{Slodowy1980}).
\end{proof}

\begin{remark}[Dimension of the Complementary Centralizer]\label{rem:dim_centralizer}
	In any finite-dimensional irreducible $\sll{2}$-module $E_j$ of dimension $n_j+1$, the raising operator $\ad(x)$ shifts weights by $+2$ and acts injectively on all weight spaces $E_j(r)$ with $r < n_j$. Hence, the kernel $\ker(\ad(x)) \cap E_j$ consists of the one-dimensional highest-weight space $E_j(n_j)$.
	
	Since the decomposition $\g = \bigoplus_{j=1}^m E_j$ is a direct sum of $\sll{2}$-submodules, the Lie algebra centralizer $\mathfrak{z}_\g(x) = \ker(\ad(x))$ splits across the direct summands:
	\[
	\mathfrak{z}_\g(x) = \bigoplus_{j=1}^m \Big(\ker(\ad(x)) \cap E_j\Big) = \bigoplus_{j=1}^m E_j(n_j).
	\]
	Because each highest-weight line $E_j(n_j)$ and each lowest-weight line $E_j(-n_j)$ have dimension $1$, counting dimensions yields
	\[
	\dim \mathfrak{z}_\g(y) = \sum_{j=1}^m \dim E_j(-n_j) = m = \sum_{j=1}^m \dim E_j(n_j) = \dim \mathfrak{z}_\g(x)=\dim Z_G(x) .
	\]
	In particular, when $x \in \Osubreg \subset \slk$ is subregular, by \cite[Section~7.3, Lemma~2, p.~108]{Slodowy1980} we have $\dim Z_G(x) = \rk(\g) + 2 = (k-1) + 2 = k+1$, so the transverse complement $\mathfrak{z}_\g(y)$ has complex dimension $\dim \mathfrak{z}_\g(y) = k+1$.
\end{remark}

With the direct sum decomposition $\g = [x, \g] \oplus \mathfrak{z}_\g(y)$ established in Proposition~\ref{prop:sl2_complement}, we now construct the transverse slice to the adjoint orbit $\orb{x}$ at $x$.

\begin{definition}[Slodowy Slice]\label{def:slodowy_slice}
	Let $x \in \nil$ be a non-zero nilpotent element, and let $(x, h, y)$ be an associated $\sll{2}$-triple in $\g = \slk$. The affine linear subspace
	\begin{equation}\label{eq:slodowy_slice_def}
		S_x := x + \mathfrak{z}_\g(y) \subset \g
	\end{equation}
	is called the \emph{Slodowy slice} to the adjoint orbit $\orb{x}$ at the basepoint $x$.
\end{definition}

\begin{proposition}[Linear Transversality and Dimension]\label{prop:slice_transversality}
	Let $x \in \nil$, and let $S_x = x + \mathfrak{z}_\g(y)$ be the associated Slodowy slice.
	\begin{enumerate}[(i)]
		\item The tangent space to $S_x$ at any point $s \in S_x$ is canonically identified with the underlying vector space:
		\[
		\mathrm{T}_s S_x = \mathfrak{z}_\g(y).
		\]
		In particular, at the basepoint $s = x$, the slice is linearly transverse to the adjoint orbit $\orb{x}$ in $\g$:
		\begin{equation}\label{eq:linear_transversality}
			\mathrm{T}_x \g = \mathrm{T}_x\orb{x} \oplus \mathrm{T}_xS_x = [x, \g] \oplus \mathfrak{z}_\g(y).
		\end{equation}
		\item The dimension of $S_x$ is independent of the choice of $\sll{2}$-triple and satisfies
		\begin{equation}\label{eq:dim_slodowy_slice}
			\dim S_x = \dim \mathfrak{z}_\g(y) = \dim \mathfrak{z}_\g(x) = \dim Z_G(x).
		\end{equation}
		For a subregular nilpotent element $x \in \Osubreg \subset \slk$, the dimension of the slice is
		\begin{equation}\label{eq:dim_subreg_slice}
			\dim S_x = \rk(\g) + 2 = (k - 1) + 2 = k + 1.
		\end{equation}
	\end{enumerate}
\end{proposition}

\begin{proof}
	Because $S_x$ is an affine linear subspace modeled on the vector subspace $\mathfrak{z}_\g(y)$, its tangent space at every point $s \in S_x$ is identical to $\mathfrak{z}_\g(y)$. Setting $s = x$ and substituting $\mathrm{T}_x\orb{x} = [x, \g]$ from Lemma~\ref{lem:orbit_tangent_space}, equation (\ref{eq:linear_transversality}) is precisely the decomposition established in (\ref{eq:global_transverse_decomposition}).
	
	Assertion (ii) follows from Remark~\ref{rem:dim_centralizer}, which established $\dim \mathfrak{z}_\g(y) = \dim \mathfrak{z}_\g(x) = m = \dim Z_G(x)$. When $x \in \Osubreg$, we have $\dim Z_G(x) = \rk(\g) + 2 = k+1$, which yields (\ref{eq:dim_subreg_slice}) (recall Example~\ref{expsf}(3)).
\end{proof}

\subsubsection{One-Parameter Subgroups}\label{1ps}

\begin{definition}[Adapted One-Parameter Subgroup and Contracting Slice Action {\cite[Section~7.3, p.~106, and Section~7.4, pp.~110--111]{Slodowy1980}}]\label{def:contracting_1ps_action}
	Let $x \in \nil \setminus \{0\}$ with associated Jacobson--Morozov $\sll{2}$-triple $(x, h, y)$ in $\g = \slk$ (Theorem~\ref{thm:jacobson_morozov}), and let $\g = \bigoplus_{j=1}^m E_j$ be the decomposition into irreducible $\sll{2}$-submodules of highest weights $n_j \in {\ZZ_{\ge0}}$ from Proposition~\ref{prop:sl2_complement}, so that $\g = \bigoplus_{r \in \ZZ} \g(r)$ decomposes under $\ad(h)$ into integer weight spaces $\g(r) := \{v \in \g \mid [h, v] = rv\}$.
	\begin{enumerate}[(i)]
		\item \emph{Adapted One-Parameter Subgroup:} Under the $\sll{2}$-subalgebra spanned by $(x, h, y)$, the defining representation $\CC^k$ is a finite-dimensional $\sll{2}$-module, so $h \in \slk$ acts diagonally on $\CC^k$ with integer eigenvalues $m_1, \dots, m_k \in \ZZ$ satisfying $\sum_{j=1}^k m_j = \tr(h) = 0$ (cf.\ Proposition~\ref{prop:sl2_complement}(i)). In an eigenbasis of $h$, the matrix exponential $\exp(\tau h) = \operatorname{diag}(\ee{\tau m_1}, \dots, \ee{\tau m_k})$ depends only on $t = \ee{\tau} \in \CC^\times$ because $m_j \in \ZZ$, and therefore factors through an algebraic one-parameter subgroup
			\begin{equation}\label{eq:adapted_1ps_lambda}
				\lambda \colon \CC^\times \longrightarrow G = \SLk, \qquad \lambda(t) = \operatorname{diag}(t^{m_1}, \dots, t^{m_k}), \qquad \dif_1\lambda(1) = h,
			\end{equation}
			uniquely characterized under the adjoint representation by
			\begin{equation}\label{eq:lambda_weight_action}
				\Ad\big(\lambda(t)\big)v \;=\; t^r v \qquad \forall v \in \g(r), \;\; t \in \CC^\times.
			\end{equation}
			Here, $\lambda$ is a morphism of algebraic groups because every matrix entry lies in the coordinate ring $\CC[t, t^{-1}]$ of $\CC^\times$ and $\det\lambda(t) = t^{\tr(h)} = 1$.
		\item \emph{Contracting $\CC^\times$-Action on $S_x$:} Combining $\Ad(\lambda(t^{-1}))$ with the quadratic scalar homothety $v \mapsto t^2 v$ on $\g$, we define the linear $\CC^\times$-action $\rho \colon \CC^\times \to \Gl(\g)$ by
		\begin{equation}\label{eq:contracting_rho_def}
			\rho(t)v \;:=\; t^2 \Ad\big(\lambda(t^{-1})\big)v \qquad (t \in \CC^\times, \; v \in \g).
		\end{equation}
		Since $[h, x] = 2x$ ($x \in \g(2)$), we have $\rho(t)x = t^2(t^{-2}x) = x$, so $\rho(t)$ fixes the basepoint $x$. Moreover, choosing a basis $e_1, \dots, e_m$ of $\mathfrak{z}_\g(y) = \ker(\ad(y)) = \bigoplus_{j=1}^m E_j(-n_j)$ with $e_j \in E_j(-n_j) \subset \g(-n_j)$, each basis vector transforms under~\eqref{eq:lambda_weight_action}--\eqref{eq:contracting_rho_def} as
		\[
		\rho(t)e_j \;=\; t^2 \Ad\big(\lambda(t^{-1})\big)e_j \;=\; t^2\big((t^{-1})^{-n_j} e_j\big) \;=\; t^{n_j + 2} e_j.
		\]
		Consequently, $\rho(t)$ preserves $\mathfrak{z}_\g(y)$ and restricts to an affine algebraic $\CC^\times$-action on the Slodowy slice $S_x = x + \mathfrak{z}_\g(y)$, called the \emph{contracting action}. In terms of the affine coordinates $(z_1, \dots, z_m)$ on $S_x$ defined by $s = x + \sum_{j=1}^m z_j(s) e_j$, $\rho(t)$ acts on points and pulls back coordinate functions via
		\begin{equation}\label{eq:rho_coordinate_scaling}
			\rho(t)\!\left(x + \sum_{j=1}^m z_j e_j\right) \;=\; x + \sum_{j=1}^m t^{w_j} z_j e_j, \qquad \big(\rho(t)^*z_j\big)(s) \;=\; z_j\big(\rho(t)s\big) \;=\; t^{w_j} z_j(s),
		\end{equation}
		with strictly positive integer \emph{$\rho(t)$-weights} $w_j := n_j + 2 \ge 2$ ($j = 1, \dots, m$). In particular, $\lim_{t \to 0} \rho(t)s = x$ for every $s \in S_x$.
	\end{enumerate}
\end{definition}

\begin{theorem}[Global Transversality]\label{thm:global_transversality}
	Let $x \in \nil$, and let $S_x = x + \mathfrak{z}_\g(y)$ be the corresponding Slodowy slice. Consider the adjoint action morphism
	\begin{equation}\label{eq:action_morphism}
		\mu \colon G \times S_x \longrightarrow \g, \qquad (g, s) \longmapsto \Ad(g)s.
	\end{equation}
	Then $S_x$ is a globally transverse slice to the $G$-action on $\g$ in the sense of algebraic geometry (cf.\ \cite[Definition, Section~5.1, p.~60]{Slodowy1980}), i.e.:
	\begin{enumerate}[(i)]
		\item The action morphism $\mu$ is smooth at all points of $G \times S_x$,
		\item the dimension of $S_x$ is minimal among all subvarieties satisfying the smoothness of $\mu$, that is, $\dim S_x = \codim_\g(\orb{x})$ (see also \cite[Remark~2), Section~5.1]{Slodowy1980}).
	\end{enumerate}
\end{theorem}

\begin{proof}
	\begin{enumerate}[(i)]
		\item This is shown in \cite[Section~7.4, Corollary~1, p.~111]{Slodowy1980}. At the point $(1, x) \in G \times S_x$, the differential of $\mu$ is given by the product rule as
		\[
		\dif_{(1, x)}\mu \colon \g \oplus \mathrm{T}_x S_x \longrightarrow \g, \qquad (\xi, v) \longmapsto [\xi, x] + v,
		\]
		whose image $[x, \g] + \mathfrak{z}_\g(y)$ is direct and spans $\g$ by Proposition~\ref{prop:slice_transversality}(i). Since $G \times S_x$ and $\g$ are smooth varieties over $\CC$, surjectivity of $\dif_{(1, x)}\mu$ guarantees that $\mu$ is smooth at $(1, x)$ (\cite[Section~III.10, Definition, and Proposition~III.10.4]{hartsh77}). Because maximal rank of the differential is an open condition characterized by the non-vanishing of minors and $\mu$ is equivariant under left translation by $G$ on the first factor, the locus of smooth points of $\mu$ is a $G$-invariant Zariski-open subset containing an open neighborhood of $G \times \{x\}$.
		
		Now let $\CC^\times$ act on $\g$ by $t \cdot v := t^2 v$ and on $G \times S_x$ by $t \cdot (g, s) := (g\lambda(t), \, \rho(t)s)$, where $\lambda(t)$ and $\rho(t)$ are as in Definition~\ref{def:contracting_1ps_action}. The morphism $\mu$ is $\CC^\times$-equivariant with respect to these actions:
		\[
		\mu\big(t \cdot (g, s)\big) \;=\; \Ad\big(g\lambda(t)\big)\big(\rho(t)s\big) \;=\; t^2\Ad(g)s \;=\; t \cdot \mu(g, s).
		\]
		Consequently, the smooth locus of $\mu$ is $\CC^\times$-invariant. Since $\lim_{t \to 0} \rho(t)s = x$ for every $s \in S_x$ by Definition~\ref{def:contracting_1ps_action}(ii), the curve $t \cdot (g, s) = (g\lambda(t), \rho(t)s)$ enters the smooth neighborhood of $G \times \{x\}$ for sufficiently small $t \in \CC^\times$. By $\CC^\times$-invariance, $(g, s)$ is itself a smooth point, so $\mu$ is smooth on all of $G \times S_x$.
		\item Because $\g = [x, \g] \oplus \mathfrak{z}_\g(y)$ by Proposition~\ref{prop:slice_transversality}(i), we have
		\[
		\dim S_x \;=\; \dim \mathfrak{z}_\g(y) \;=\; \dim \g - \dim [x, \g] \;=\; \codim_\g(\orb{x}),
		\]
		attaining the minimal dimension required for the surjectivity of $\dif_{(1,x)}\mu$. \qedhere
	\end{enumerate}
\end{proof}

We now systematically develop the one-parameter subgroup action introduced in Definition~\ref{def:contracting_1ps_action} and determine the explicit weight structure of the Slodowy slice $S_x = x + \mathfrak{z}_\g(y)$ for a subregular nilpotent element $x \in \Osubreg \subset \slk$.

Recall from Remark~\ref{regarg} in Subsection~\ref{sec:foundation} that the nilpotent cone $\nil \subset \g$ is the common zero locus of the $r = k-1$ algebraically independent homogeneous trace invariants $f_2, \dots, f_k \in \prescript{G}{}{}(S(\g^\vee))$, where $f_j(\xi) = \tr(\xi^j)$ has polynomial degree $\deg(f_j) = j$.
Together, these invariants define the adjoint quotient morphism (corresponding to the map $\g \to \h/W$ in diagram~\eqref{groth} of Section~\ref{springer}):
\[
\varphi := (f_2, \dots, f_k) \colon \g \longrightarrow \h/W \;\cong\; \CC^{k-1},
\]
which cuts out the nilpotent cone as the zero fiber $\nil = \varphi^{-1}(0)$ (\cite[Section~3.6, p.~35]{Slodowy1980}). Setting $m := \dim S_x = \dim \mathfrak{z}_\g(y)$, we choose a basis of lowest-weight vectors $e_1, \dots, e_m \in \mathfrak{z}_\g(y)$ with $e_j \in E_j(-n_j)$ as in Proposition~\ref{prop:sl2_complement}, and let $(z_1, \dots, z_m)$ denote the corresponding affine coordinates on $S_x$ defined by $s = x + \sum_{j=1}^m z_j e_j$.

We recall the following definition.
\begin{definition}[Quasihomogeneous Morphisms and Polynomials {\cite[Section~7.4, Definition, p.~110]{Slodowy1980}}]\label{def:quasihomogeneous}
	A polynomial morphism $\Phi = (\Phi_1, \dots, \Phi_r) \colon \CC^m \to \CC^r$ between affine spaces equipped with linear $\CC^\times$-actions of integer weights $(w_1, \dots, w_m)$ on $\CC^m$ and $(d_1, \dots, d_r)$ on $\CC^r$ is called \emph{quasihomogeneous of type $(d_1, \dots, d_r; \, w_1, \dots, w_m)$} if $\Phi$ is $\CC^\times$-equivariant in the sense that each component polynomial $\Phi_i \in \CC[z_1, \dots, z_m]$ satisfies 
	\[
	\Phi_i\big(t^{w_1}z_1, \dots, t^{w_m}z_m\big) = t^{d_i}\Phi_i(z_1, \dots, z_m) \qquad \forall t \in \CC^\times.
	\]
\end{definition}

{
	\begin{proposition}[Quasihomogeneity and Subregular $\rho(t)$-Weights {\cite[Section~7.4, Propositions~1 and~2, pp.~110--112]{Slodowy1980}}]\label{prop:subreg_slice_weights}
		Let $x \in \nil$ with associated $\sll{2}$-triple $(x, h, y)$, and let $\rho(t) = t^2\Ad(\lambda(t^{-1}))$ be the contracting $\CC^\times$-action on $S_x = x + \mathfrak{z}_\g(y)$ from Definition~\ref{def:contracting_1ps_action}.
		\begin{enumerate}[(i)]
			\item Under $\rho(t)s = x + \sum_{j=1}^m t^{w_j} z_j e_j$ with $w_j = n_j + 2 \ge 2$, each restricted invariant $\varphi_j := f_j|_{S_x} \in \CC[S_x]$ ($j = 2, \dots, k$) is weighted homogeneous of degree
			\begin{equation}\label{eq:slodowy_doubled_degrees}
				\deg_\rho(\varphi_j) = 2\deg(f_j) = 2j.
			\end{equation}
			Equivalently, the restricted adjoint quotient $\varphi|_{S_x} = (\varphi_2, \dots, \varphi_k) \colon S_x \to \h/W \cong \CC^{k-1}$ is $\CC^\times$-equivariant (quasihomogeneous) of type $(4, 6, \dots, 2k; \, w_1, \dots, w_m)$.
			\item When $x \in \Osubreg \subset \slk$ ($k \ge 3$) is subregular, the slice has dimension $m = k + 1$ and the $\rho(t)$-weights $w_j = n_j + 2$ on the coordinates $(z_1, \dots, z_{k+1})$ of $S_x$ are given explicitly by
			\begin{equation}\label{eq:subreg_weight_spectrum}
				(w_1, \dots, w_{k+1}) = (4, 6, \dots, 2k-2, \, 2, \, k, \, k).
			\end{equation}
		\end{enumerate}
	\end{proposition}
	
	\begin{proof}
		\begin{enumerate}[(i)]
			\item Because each fundamental invariant $f_j \in \prescript{G}{}{}(S^j(\g^\vee))$ is $\Ad(G)$-invariant and homogeneous of polynomial degree $j$, evaluating $\varphi_j = f_j|_{S_x}$ on $\rho(t)s = t^2\Ad(\lambda(t^{-1}))s$ for any $s \in S_x$ and $t \in \CC^\times$ yields
			\[
			\varphi_j\big(\rho(t)s\big) = f_j\Big(t^2\Ad\big(\lambda(t^{-1})\big)s\Big) = (t^2)^j f_j(s) = t^{2j}\varphi_j(s),
			\]
			establishing \eqref{eq:slodowy_doubled_degrees} (\cite[Section~7.4, Proposition~1, p.~110]{Slodowy1980}).
			
			\item A subregular nilpotent element $x \in \Osubreg \subset \slk$ has Jordan normal form with partition $(k-1, 1)$. Under the $\sll{2}$-subalgebra spanned by $(x, h, y)$, the standard representation $\CC^k$ splits as $\CC^k = V_{k-1} \oplus V_1$, where $V_{k-1} \cong \CC^{k-1}$ is the irreducible $(k-1)$-dimensional $\sll{2}$-module (highest weight $k-2$) and $V_1 \cong \CC$ is the $1$-dimensional trivial $\sll{2}$-module (highest weight $0$). Writing matrices in $\g = \mathfrak{sl}(V_{k-1} \oplus V_1)$ in $(k-1) \times 1$ block form yields:
			\begin{align*}
				\begin{pmatrix} A & u \\ v^T & -\tr(A) \end{pmatrix} &= \underbrace{\begin{pmatrix} A - \frac{\tr(A)}{k-1}I_{k-1} & 0 \\ 0 & 0 \end{pmatrix}}_{\in \mathfrak{sl}(V_{k-1}) \cong \mathfrak{sl}_{k-1}(\CC)} + \underbrace{\frac{\tr(A)}{k-1}\begin{pmatrix} I_{k-1} & 0 \\ 0 & -(k-1) \end{pmatrix}}_{\in \CC H_0}\\
				&+ \underbrace{\begin{pmatrix} 0 & u \\ 0 & 0 \end{pmatrix}}_{\in \operatorname{Hom}(V_1, V_{k-1})} + \underbrace{\begin{pmatrix} 0 & 0 \\ v^T & 0 \end{pmatrix}}_{\in \operatorname{Hom}(V_{k-1}, V_1)}.
			\end{align*}
			
			This corresponds to the following $\sll{2}$-module decomposition:
			\begin{equation}\label{eq:slk_subreg_sl2_splitting}
				\slk \;\cong\; \mathfrak{sl}(V_{k-1}) \;\oplus\; \CC H_0 \;\oplus\; \operatorname{Hom}(V_1, V_{k-1}) \;\oplus\; \operatorname{Hom}(V_{k-1}, V_1),
			\end{equation}
			where:
			\begin{itemize}
				\item $H_0 := \operatorname{diag}(I_{k-1}, -(k-1))$ acts as a scalar on $V_{k-1}$ and $V_1$, hence commutes with $x, h, y \in \mathfrak{sl}(V_{k-1})$ and spans a $1$-dimensional trivial $\sll{2}$-module of highest weight $n_{k-1} = 0$ and $\rho$-weight $w_{k-1} = 0 + 2 = 2$;
				\item the off-diagonal blocks $\operatorname{Hom}(V_1, V_{k-1}) \cong V_{k-1}$ and $\operatorname{Hom}(V_{k-1}, V_1) \cong V_{k-1}^\vee$ are irreducible $\sll{2}$-modules of dimension $k-1$, hence have highest weights $n_k = n_{k+1} = k-2$ and $\rho$-weights $w_k = w_{k+1} = (k-2) + 2 = k$;
				\item since $x|_{V_{k-1}}$ is regular nilpotent in $\mathfrak{sl}(V_{k-1}) \cong \mathfrak{sl}_{k-1}(\CC)$, the summand $\mathfrak{sl}(V_{k-1})$ decomposes into $k-2$ irreducible $\sll{2}$-submodules of highest weights $n_i = 2i$ ($i = 1, \dots, k-2$), yielding $\rho$-weights $w_i = 2i + 2 \in \{4, 6, \dots, 2k-2\}$ (\cite[Section~7.4, Proposition~2, pp.~111--112]{Slodowy1980}).
			\end{itemize}
			Collecting the weights across all $k+1$ summands gives \eqref{eq:subreg_weight_spectrum}.
		\end{enumerate}
	\end{proof}
	
	\begin{remark}[Degree Doubling]\label{rem:degree_doubling}
		Under the Chern--Weil homomorphism $cw_K^\CC : S(\h^\vee) \to \mathrm{H}^*_{\mathrm{dR}}(K/T; \CC)$ and the Chevalley restriction $\mathrm{res} \colon S(\g^\vee)^G \xrightarrow{\sim} S(\h^\vee)^W$ (see \cite[Theorem~2.5 and Section~3.1]{Weiler2026a}), the linear coordinate functionals $L_i \in \h^\vee$ carry both $\rho(t)$-weight $2$ on $\h$ and de Rham degree $2$ via $c_1(\mathbb{L}_{L_i}) = -\frac{1}{2\pi \mathrm{i}}[L_i(F_{\ttt})]$, so that each restricted invariant $p_j = f_j|_\h$ carries both $\rho(t)$-weight $2j$ on $\h/W$ and de Rham degree $2j$ on $G/B$.
	\end{remark}
	
	In addition to the contracting action $\rho(t)$, the Slodowy slice $S_x$ carries a commuting group of symmetries arising from the centralizer of the $\sll{2}$-triple $(x, h, y)$.
	
	\begin{definition}[Reductive Centralizer {\cite[Section~7.5, Lemma~2 and Remark, p.~115]{Slodowy1980}}]\label{def:reductive_centralizer}
		Let $x \in \nil$ with associated $\sll{2}$-triple $(x, h, y)$ in $\g$. The \emph{reductive centralizer} of $x$ is the algebraic subgroup
		\begin{equation}\label{eq:reductive_centralizer_def}
			C(x) := Z_G(x) \cap Z_G(h) = Z_G(x) \cap Z_G(h) \cap Z_G(y) = Z_G(\sll{2}) \subset G
		\end{equation}
		consisting of all elements of $G$ whose adjoint action centralizes the entire $\sll{2}$-subalgebra spanned by $(x, h, y)$. Here, the equality $Z_G(x) \cap Z_G(h) = Z_G(\sll{2})$ follows from $[x, \Ad(g)y] = h = [x, y]$ and the injectivity of $\ad(x) \colon \g(-2) \to \g(0)$ (\cite[Section~7.5, Lemma~2, p.~115]{Slodowy1980}).
	\end{definition}
	
	\begin{proposition}[Commuting Torus Symmetry on the Subregular Slice {\cite[Section~7.5, Lemmas~2 and~4, pp.~115--116]{Slodowy1980}}]\label{prop:reductive_centralizer_action}
		Let $x \in \nil$ with $\sll{2}$-triple $(x, h, y)$ and Slodowy slice $S_x = x + \mathfrak{z}_\g(y)$.
		\begin{enumerate}[(i)]
			\item The reductive centralizer $C(x)$ stabilizes $S_x$, commutes with $\rho(t)$, and preserves all fibers of $\varphi|_{S_x} \colon S_x \to \h/W$ (in particular, $X_0 := S_x \cap \nil = (\varphi|_{S_x})^{-1}(0)$).
			\item For subregular $x \in \Osubreg \subset \slk$ ($k \ge 3$), the reductive centralizer $C(x) \cong \CC^\times$ is a $1$-dimensional algebraic torus. Under its induced adjoint action on $S_x$ (which factors through $C(x)/\mu_k \cong \CC^\times$), the first $k-1$ coordinates of $\rho$-weights $(4, 6, \dots, 2k-2, \, 2)$ have weight $0$, while the two coordinates of $\rho$-weight $k$ have opposite weights $+1$ and $-1$. 
		\end{enumerate}
	\end{proposition}
	
	\begin{proof}
		\begin{enumerate}[(i)]
			\item Every $g \in C(x)$ fixes $x$, $h$, and $y$. Thus $\Ad(g)$ preserves $\mathfrak{z}_\g(y) = \ker(\ad(y))$ and stabilizes $S_x = x + \mathfrak{z}_\g(y)$. Since $g \in Z_G(h)$, $g$ commutes with $\lambda(t)$ and hence with $\rho(t) = t^2\Ad(\lambda(t^{-1}))$. The $\Ad(G)$-invariance of $\varphi$ implies $\varphi(\Ad(g)s) = \varphi(s)$, so $C(x)$ preserves the fibers of $\varphi|_{S_x}$ (\cite[Section~7.5, p.~115]{Slodowy1980}).
			
			\item Since $\Ad(g)\xi = g\xi g^{-1}$, an element $g \in \SLk$ centralizes $\sll{2}$ if and only if $g\xi = \xi g$ for all $\xi \in \sll{2}$, that is, $g$ defines an $\sll{2}$-module automorphism of $\CC^k = V_{k-1} \oplus V_1$ with $\det(g) = 1$.
			Since $k \ge 3$, $V_{k-1}$ and $V_1$ are non-isomorphic irreducible $\sll{2}$-modules, so Schur's lemma implies $\operatorname{Hom}_{\sll{2}}(V_{k-1}, V_1) = 0$, $\operatorname{End}_{\sll{2}}(V_{k-1}) = \CC I_{k-1}$, and $\operatorname{End}_{\sll{2}}(V_1) = \CC I_1$. Together with $\det(g) = 1$, this forces
			\[
			C(x) = \big\{\operatorname{diag}(c I_{k-1}, \, c^{-(k-1)}) \;\big|\; c \in \CC^\times\big\} \;\cong\; \CC^\times.
			\]
			In the block decomposition \eqref{eq:slk_subreg_sl2_splitting}, conjugation by \[g(c) = \operatorname{diag}(c I_{k-1}, c^{-(k-1)})\] acts trivially on $\mathfrak{sl}(V_{k-1}) \oplus \CC H_0$ (containing the $k-1$ coordinates of $\rho$-weights $4, 6, \dots, 2k-2$ and $2$) and scales the off-diagonal blocks $\operatorname{Hom}(V_1, V_{k-1})$ and $\operatorname{Hom}(V_{k-1}, V_1)$ (containing the two coordinates of $\rho$-weight $k$) by $c^k$ and $c^{-k}$, respectively, yielding weights $+1$ and $-1$ under $t_c := c^k \in C(x)/\mu_k \cong \CC^\times$ (see also {\cite[Section~7.5, Lemma~2, Remark, and Lemma~4, pp.~115--116; Section~7.6, p.~120; Section~8.4, p.~128]{Slodowy1980}}).
		\end{enumerate}
	\end{proof}
}

We now combine the $\rho(t)$-weight grading of Proposition~\ref{prop:subreg_slice_weights} with the commuting $C(x)$-torus symmetry of Proposition~\ref{prop:reductive_centralizer_action} to determine the explicit geometry of the nilpotent slice $X_0 := S_x \cap \nil = (\varphi|_{S_x})^{-1}(0)$ for a subregular element $x \in \Osubreg \subset \slk$.

We begin by recalling some technical notions from the theory of singularities, as found in \cite[Section~6.1, pp.~70--73]{Slodowy1980}: 

Let $(X, x)$ be a two-dimensional normal complex surface singularity, and let $\pi \colon \widetilde{X} \to X$ be a resolution of singularities with reduced exceptional divisor $E = \pi^{-1}(x)_{\mathrm{red}} = \bigcup_{i=1}^{k-1} C_i$. 
\begin{itemize}
	\item The singularity $(X, x)$ is called \emph{rational} if the higher direct images of the structure sheaf vanish, $R^q\pi_*\mathcal{O}_{\widetilde{X}} = 0$ for all $q \ge 1$ (a condition independent of the choice of resolution $\pi$; \cite[Section~6.1, p.~70]{Slodowy1980}). 
	\item The resolution $\pi \colon \widetilde{X} \to X$ is said to have an \emph{exceptional configuration of type $A_{k-1}$} if the irreducible components $C_1, \dots, C_{k-1}$ of $E$ are smooth rational curves ($C_i \cong \mathbb{P}^1$) whose intersection pairing on $\widetilde{X}$ reproduces the negative Cartan matrix of type $A_{k-1}$, that is, $(C_i \cdot C_j) = -A_{ij}$ with $C_i^2 = -2$, $(C_i \cdot C_j) = 1$ for $|i - j| = 1$, and $(C_i \cdot C_j) = 0$ otherwise (\cite[Section~6.1, Definition, pp.~70--71, and Section~6.4, p.~89]{Slodowy1980}; cf.\ Example~\ref{expsf}(3)). 
\end{itemize}

\begin{theorem}[Characterizations of Rational Double Points {\cite[Section~6.1, Theorem, pp.~71--72]{Slodowy1980}}]\label{thm:rdp_characterizations}
	For a two-dimensional normal surface singularity $(X, x)$, the following four properties are equivalent: 
	\begin{enumerate}[(i)]
		\item $(X, x)$ is rational of embedding dimension $3$ at $x$. 
		\item $(X, x)$ is rational of multiplicity $2$ at $x$. 
		\item $(X, x)$ is of multiplicity $2$ at $x$ and can be resolved by successive blowing up of points. 
		\item The minimal resolution of $(X, x)$ has the exceptional configuration of a simply-laced Dynkin diagram (of type $A$, $D$, or $E$). 
	\end{enumerate}
\end{theorem}

\begin{definition}[Rational Double Point of Type $A_{k-1}$ {\cite[Section~6.1, Definition, p.~72]{Slodowy1980}}]\label{def:rdp}
	A surface singularity $(X, x)$ satisfying the equivalent conditions of Theorem~\ref{thm:rdp_characterizations} is called a \emph{rational double point}. It is said to be of \emph{type $A_{k-1}$} if its minimal resolution has an exceptional configuration of type $A_{k-1}$.
\end{definition}

\begin{theorem}[Normal Form and Kleinian Quotient of Type $A_{k-1}$ {\cite[Section~6.1, Theorems, pp.~72--73, and Section~8.2, p.~124]{Slodowy1980}}]\label{thm:rdp_normal_forms}
	Over $\CC$, a rational double point $(X, x)$ of type $A_{k-1}$ is uniquely determined up to isomorphism and is represented by the hypersurface at $0 \in \CC^3$ defined by the \emph{normal form} equation 
	\begin{equation}\label{eq:ak_normal_form_def}
		u^k + vw = 0 \;\subset\; \CC^3.
	\end{equation}
	Moreover, \eqref{eq:ak_normal_form_def} is the unique polynomial relation between the fundamental generators $u = -\zeta_1\zeta_2$, $v = \zeta_1^k$, $w = -(-\zeta_2)^k$ of the invariant algebra $\CC[\zeta_1, \zeta_2]^{\mu_k}$ under the action of the cyclic group $\mu_k \subset \mathrm{SL}_2(\CC)$ via $\operatorname{diag}(\xi, \xi^{-1})$ ($\xi \in \mu_k$), realizing $(X, x) \cong \CC^2/\mu_k$ as a \emph{Kleinian quotient singularity} with quotient map $\pi_{\mu_k}(\zeta_1, \zeta_2) = (-\zeta_1\zeta_2, \, \zeta_1^k, \, -(-\zeta_2)^k)$. Since $\mu_k < \mathrm{SU}(2)$ acts freely by unitary transformations on $\CC^2 \setminus \{0\}$, it preserves the unit $3$-sphere $S^3 \subset \CC^2$, identifying the link of $(X, x)$ as $S^3/\mu_k$ and the punctured surface as $X \setminus \{x\} \cong (\CC^2 \setminus \{0\})/\mu_k \cong (0, \infty) \times (S^3/\mu_k)$.  
\end{theorem}

\begin{proposition}[The Subregular Transverse Surface of Type $A_{k-1}$ {\cite[Section~7.4, Corollary~1, p.~111; Section~8.2, pp.~123--124; Section~8.3, Propositions~1 and~2, pp.~126--127]{Slodowy1980}}]\label{prop:subreg_ak_singularity}
	Let $x \in \Osubreg \subset \slk$ ($k \ge 3$), and let $X_0 := S_x \cap \nil = (\varphi|_{S_x})^{-1}(0)$ be the transverse nilpotent slice centered at $x$.
	\begin{enumerate}[(i)]
		\item The affine surface $X_0$ has a unique singular point at the basepoint $x$, and its smooth locus is the punctured surface
		\begin{equation}\label{eq:punctured_slice_smooth}
			X_0^\circ := X_0 \setminus \{x\} = S_x \cap \Oreg.
		\end{equation}
		\item 
		The restricted mapping $\varphi|_{S_x} = (\varphi_2, \dots, \varphi_k) \colon S_x \to \h/W \cong \CC^{k-1}$ has differential of rank $k - 2$ at $x$. Specifically, the equations $\varphi_2 = \dots = \varphi_{k-1} = 0$ express the first $k - 2$ coordinates $(z_1, \dots, z_{k-2})$ of $\rho$-weights $(4, 6, \dots, 2k-2)$ uniquely as $\rho(t)$-quasihomogeneous, $C(x)$-invariant polynomials in the remaining three coordinates $(u, v, w) := (z_{k-1}, z_k, z_{k+1})$ of $\rho(t)$-weights $(2, k, k)$ and $C(x)/\mu_k$-weights $(0, +1, -1)$. After a $\CC^\times$-equivariant rescaling of $(u, v, w)$, the final invariant equation $\varphi_k = 0$ cuts out $X_0$ as the hypersurface
		\begin{equation}\label{eq:ak_hypersurface}
			X_0 \;\cong\; \big\{(u, v, w) \in \CC^3 \;\big|\; u^k + vw = 0\big\} \;\cong\; \CC^2 / \mu_k,
		\end{equation}
		identifying $(X_0, x)$ as a rational double point of type $A_{k-1}$.
	\end{enumerate}
\end{proposition}

\begin{proof}
	\begin{enumerate}[(i)]
		\item By Theorem~\ref{thm:global_transversality}(i), the action morphism $\mu \colon G \times S_x \to \g$ is smooth at all points. Restricting to the $G$-invariant subvariety $\nil \subset \g$ shows that the restricted action morphism $G \times X_0 \to \nil$ is smooth, which implies that $s \in X_0$ is a smooth point of $X_0$ if and only if $s$ is a smooth point of $\nil$, i.e., $s \in \Oreg$ (\cite[Section~5.2, Lemma~(ii), p.~64]{Slodowy1980}). Moreover, surjectivity of $\dif_{(1,s)}\mu(\xi, v) = [\xi, s] + v$ for all $s \in S_x$ implies $\dim \orb{s} = \dim [s, \g] \ge \dim \g - \dim S_x = \dim \Osubreg$, so $X_0 \subset \Osubreg \sqcup \Oreg$. Since $S_x$ is linearly transverse to $\Osubreg$ at $x$, $x$ is an isolated point of $S_x \cap \Osubreg$; because $\rho(\CC^\times)$ preserves $S_x \cap \Osubreg$ and contracts $S_x$ to $x$ as $t \to 0$, we have $S_x \cap \Osubreg = \{x\}$ (\cite[Section~7.4, Corollary~1, p.~111]{Slodowy1980}). Thus $X_0 \setminus \{x\} = S_x \cap \Oreg$ is smooth, and $x$ is the unique singular point of $X_0$.

		\item By Proposition~\ref{prop:subreg_slice_weights}, the coordinates $(z_1, \dots, z_{k+1})$ on $S_x$ have $\rho(t)$-weights 
		\[(4, 6, \dots, 2k-2, \, 2, \, k, \, k),\]
		whereas the component polynomials $(\varphi_2, \dots, \varphi_{k-1}, \varphi_k)$ of $\varphi|_{S_x}$ have $\rho(t)$-degrees $2j \in (4, 6, \dots, 2k-2, \, 2k)$ (equivalently, $\rho(t)$-weights on the target $\h/W \cong \CC^{k-1}$; \cite[Section~7.4, Proposition~1, p.~110]{Slodowy1980}). Because every coordinate weight on $S_x$ is strictly smaller than $2k$, the polynomial $\varphi_k$ of weighted degree $2k$ cannot contain any linear term at $x$, so $\dif_x \varphi_k = 0$ and $\operatorname{rank}(\dif_x(\varphi|_{S_x})) \le k - 2$ (\cite[Section~8.3, Lemma~1, p.~125]{Slodowy1980}). Using the isolatedness of the singularity of $X_0$ at $x$ from (i), Slodowy shows in \cite[Section~8.3, Proposition~1, p.~126]{Slodowy1980} that $\dif_x(\varphi|_{S_x})$ attains the maximal possible rank $k - 2$.
		
		We may therefore apply Slodowy's equivariant splitting lemma (\cite[Section~8.1, Lemma~2, p.~122, and Section~8.2, pp.~123--124]{Slodowy1980}): the slice $S_x$ and target $\h/W$ decompose into $C(x) \times \CC^\times$-invariant direct summands
		\begin{equation}\label{slice_decomp}
			S_x = M \oplus B \qquad \text{and} \qquad \h/W = E \oplus B,
		\end{equation}
		where $B \cong \CC^{k-2}$ carries the matching $\rho(t)$-weights $(4, 6, \dots, 2k-2)$ (and $C(x)$-weight $0$), $M \cong \CC^3$ carries coordinates $(u, v, w)$ of $\rho(t)$-weights $(2, k, k)$ and $C(x)/\mu_k$-weights $(0, +1, -1)$, and $E \cong \CC$ carries $\rho(t)$-weight $2k$. Moreover, after a $C(x) \times \CC^\times$-equivariant polynomial automorphism of $S_x$, the restricted quotient $\varphi|_{S_x} \colon M \oplus B \to E \oplus B$ takes the form (\cite[Section~8.2, p.~123, and Section~8.4, p.~130]{Slodowy1980}):
		\[
		\varphi|_{S_x}(m, b) = \big(\varphi_E(m, b), \, b\big), \qquad m = (u, v, w) \in M, \; b \in B.
		\]
		Consequently, the zero fiber $X_0 = (\varphi|_{S_x})^{-1}(0, 0)$ lies entirely in the $3$-dimensional subspace $\{b = 0\} = M \cong \CC^3$, where it is cut out by the single restricted polynomial
		\[
		P(u, v, w) := \varphi_E\big((u, v, w), \, 0\big) = 0,
		\]
		which is $C(x)$-invariant and $\rho(t)$-quasihomogeneous of type $(2k; \, 2, k, k)$ (\cite[Section~8.4, p.~130]{Slodowy1980}).
		
		Any monomial $u^a v^b w^c$ appearing in $P(u, v, w)$ has $C(x)/\mu_k$-weight $b - c$, so $C(x)$-invariance forces $b = c$. Its $\rho(t)$-degree $2k$ then requires
		\[
		2a + kb + kc = 2a + 2kb = 2k \implies a + kb = k.
		\]
		Since $k \ge 3$, the only non-negative integer solutions for $(a, b, c)$ are $(k, 0, 0)$ and $(0, 1, 1)$, corresponding to the monomials $u^k$ and $vw$. Thus $P(u, v, w) = c_1 u^k + c_2 vw = 0$, where $c_1, c_2 \in \CC^\times$ because $x = (0,0,0)$ is an isolated singularity (\cite[Section~8.3, Proposition~2, p.~127]{Slodowy1980}). Rescaling $(u, v, w)$ yields the normal form $u^k + vw = 0$, and Theorem~\ref{thm:rdp_normal_forms} gives the Kleinian quotient isomorphism $X_0 \cong \CC^2/\mu_k$ (\cite[Section~6.1, Theorem, pp.~72--73]{Slodowy1980}). 
	\end{enumerate}
\end{proof}

\begin{remark}[Minimal Resolution of the Subregular Slice]\label{rem:slice_minimal_resolution}
	In general, restricting a resolution of singularities to a subvariety need not yield a resolution of that subvariety, as the preimage may fail to be smooth or birational. For the Slodowy slice $X_0 = S_x \cap \nil$, however, the smoothness of the action morphism $\mu \colon G \times S_x \to \g$ (Theorem~\ref{thm:global_transversality}) guarantees that the Springer resolution $p_2 \colon \nild \to \nil$ restricts to a true resolution of singularities
	\[
	p_{2,x} := p_2|_{\widetilde{X}_0} \colon \widetilde{X}_0 := p_2^{-1}(X_0) \longrightarrow X_0
	\]
	(\cite[Section~5.1, Lemma~2, p.~62, and Section~5.3, Corollary and Remark, pp.~65--66]{Slodowy1980}). Specifically, applying \cite[Section~5.1, Lemma~2, p.~62]{Slodowy1980} to the $G$-equivariant morphism $p_2 \colon \nild \to \nil$ and the transverse slice $X_0 \subset \nil$ yields the cartesian square
	\[
	\begin{tikzcd}[column sep=large, row sep=large]
		G \times \widetilde{X}_0 \arrow[r, "\widetilde{\mu}"] \arrow[d, "\mathrm{id}_G \times p_{2,x}"'] & \nild \arrow[d, "p_2"] \\
		G \times X_0 \arrow[r, "\mu|_{G \times X_0}"] & \nil
	\end{tikzcd}
	\]
	where $\mu|_{G \times X_0}(g, s) = \Ad(g)s$ and $\widetilde{\mu}(g, \tilde{s}) = g \cdot \tilde{s}$ are smooth by base change (\cite[Section~5.2, Lemma, p.~64, and Section~5.3, pp.~65--66]{Slodowy1980}). From this diagram, the defining properties of a resolution follow directly (\cite[Section~5.3, p.~66]{Slodowy1980}):
	\begin{enumerate}[(i)]
		\item \emph{Properness:} Since $p_2$ is proper (Proposition~\ref{prop:springer_proj_birat}), its base change $p_{2,x} \colon \widetilde{X}_0 \to X_0$ is proper.
		\item \emph{Smoothness of $\widetilde{X}_0$:} Because $\widetilde{\mu} \colon G \times \widetilde{X}_0 \to \nild$ is smooth and $\nild$ is smooth (Proposition~\ref{cotb}), the product $G \times \widetilde{X}_0$, and hence $\widetilde{X}_0$ itself, are smooth.
		\item \emph{Birationality:} Because $\mu|_{G \times X_0}$ is smooth, it preserves regular points, identifying the smooth locus of $G \times X_0$ as $(G \times X_0) \cap \mu^{-1}(\Oreg) = G \times X_0^\circ$. Since $p_2$ is an isomorphism over $\Oreg$, the map $p_{2,x}$ restricts to an isomorphism $\widetilde{X}_0 \setminus \mathcal{B}_x = p_{2,x}^{-1}(X_0^\circ) \xrightarrow{\sim} X_0^\circ$ over the dense smooth locus $X_0^\circ \subset X_0$.
	\end{enumerate}
	Furthermore, for subregular $x \in \Osubreg \subset \slk$, the exceptional divisor $p_{2,x}^{-1}(x) = \mathcal{B}_x = \bigcup_{i=1}^{k-1} C_i$ ($C_i \cong \mathbb{P}^1$) is the subregular Dynkin curve from Example~\ref{expsf}(3) (\cite[Section~6.3, Theorem, p.~87]{Slodowy1980}). Its components satisfy $C_i^2 = -2$ and $(C_i \cdot C_j) = -A_{ij}$ (\cite[Section~6.4, Lemma and Theorem, pp.~89--90]{Slodowy1980}). In particular, $p_{2,x}$ is the \emph{minimal} resolution of the rational double point $(X_0, x)$ of type $A_{k-1}$ (\cite[Section~6.1, Theorem, pp.~71--72]{Slodowy1980}).
\end{remark}

\begin{remark}[Local Product Decomposition and Transverse Reduction on $\nild$]\label{rem:transverse_reduction}
	By Proposition~\ref{prop:slice_transversality}, the Slodowy slice $S_x$ is linearly transverse to $\Osubreg$ in the ambient Lie algebra: $\mathrm{T}_x\g = \mathrm{T}_x\Osubreg \oplus \mathrm{T}_x S_x$. By \cite[Lemma~3.2.20, p.~152]{chrissginz}, this linear transversality implies that for a sufficiently small open neighborhood $U \subset \nil$ of $x$, the nilpotent slice $X_0 = S_x \cap \nil$ is a transverse slice to $\Osubreg$ in $\nil$ in the sense of \cite[Definition~3.2.19, p.~151]{chrissginz}. That is, there is a complex-analytic isomorphism
	\begin{equation}\label{eq:local_analytic_product}
		(\Osubreg \cap U) \times (X_0 \cap U) \xrightarrow{\;\sim\;} U \subset \nil
	\end{equation}
	that preserves the orbit stratification of $\nil$.
	
	Because the Springer resolution $p_2 \colon \nild \to \nil$ is $G$-equivariant, equation \eqref{eq:local_analytic_product} lifts to a product decomposition of the preimage $\widetilde{U} := p_2^{-1}(U) \subset \nild$ by \cite[Corollary~3.2.21, p.~153]{chrissginz}:
	\begin{equation}\label{eq:lifted_analytic_product}
		\widetilde{U} \;\cong\; (\Osubreg \cap U) \times p_{2,x}^{-1}(X_0 \cap U),
	\end{equation}
	under which the subregular divisor $\TOsubreg = p_2^{-1}(\Osubreg)$ and the regular stratum $\TOreg = p_2^{-1}(\Oreg)$ factor locally as
	\begin{equation}\label{eq:strata_analytic_product}
		\TOsubreg \cap \widetilde{U} \;\cong\; (\Osubreg \cap U) \times \mathcal{B}_x, \qquad \TOreg \cap \widetilde{U} \;\cong\; (\Osubreg \cap U) \times (X_0^\circ \cap U).
	\end{equation}
	Because the tangential (in the sense of the splitting \eqref{eq:linear_transversality}) factor $\Osubreg \cap U$ is a smooth complex manifold, shrinking $U$ if necessary ensures that $\Osubreg \cap U \cong \mathbb{D}^m$ ($m = \dim_{\CC}\Osubreg = k(k-1)-2$) is a contractible open polydisk. By the Poincaré Lemma, $\Osubreg \cap U$ is acyclic in all positive degrees, and its tangential coordinate differentials remain smooth and non-degenerate across the boundary divisor $(\Osubreg \cap U) \times \mathcal{B}_x$ since the first factors of both neighborhoods are identical. The Künneth splitting of $\Omega^\bullet(\TOreg \cap \widetilde{U})$ thus factors out the directions along $\Osubreg$. Consequently, the extension problem for holomorphic forms from $\TOreg$ across $\TOsubreg$ formulated in Section~\ref{extprob} (as well as the necessary codimension-$1$ boundary test for smooth and $L^2$-integrable forms) reduces in the transverse direction to analyzing differential forms on the punctured Kleinian surface $X_0^\circ = X_0 \setminus \{x\} \cong \widetilde{X}_0 \setminus \mathcal{B}_x$ near the isolated singularity $x$ (or across the exceptional Dynkin curve $\mathcal{B}_x \subset \widetilde{X}_0$ after lifting).
\end{remark}

So far, the results of this section reduce the global boundary extension problem on $\nil$ to a concrete, low-dimensional algebraic problem. Starting from the stratification $\nil = \Oreg \sqcup \Osubreg \sqcup \Sigma$ and its lift to the smooth Springer resolution $\nild = \TOreg \sqcup \TOsubreg \sqcup \widetilde{\Sigma}$, we first separated the boundary of the regular locus into the open dense subregular stratum and the deeper singular strata $\Sigma$ of complex codimension at least $4$ in $\nil$ (complex codimension at least $2$ in $\nild$). For purely holomorphic differential forms on $\TOreg$, Hartogs' Extension Theorem (Theorem~\ref{hartogs}) automatically bridges $\widetilde{\Sigma}$, isolating the codimension-$1$ divisor $\TOsubreg$ as the sole obstruction to global holomorphic extension on $\nild$. 

For general smooth forms and transgression forms pulled back via the Iwasawa retraction $\psi \colon G/B \to K/T$ in diagram~\eqref{pbdiag} (which involves Gram--Schmidt orthonormalization and hence depends on both holomorphic and anti-holomorphic coordinates), Hartogs' theorem does not apply directly across $\widetilde{\Sigma}$. Nevertheless, because $\Osubreg$ is open and dense in $\partial\Oreg$, regularity (or local $L^2$-integrability) across the codimension-$1$ boundary divisor $\TOsubreg$ remains a necessary condition for global extension, making the subregular slice $X_0^\circ$ the primary local testing ground for boundary singularities (see Remark~\ref{rem:formtypes} for the full synthesis).

Finally, by passing to the Slodowy slice $S_x$ at $x \in \Osubreg$ and factoring out the smooth tangential directions along $\Osubreg$ via equation~\eqref{eq:strata_analytic_product}, the high-dimensional boundary analysis along $\TOsubreg \subset \nild$ is compressed entirely into the two-dimensional punctured Kleinian surface $X_0^\circ = S_x \cap \Oreg \cong \{u^k + vw = 0\} \setminus \{0\} \subset \CC^3$ (or its minimal resolution $\widetilde{X}_0 \setminus \mathcal{B}_x$). Crucially, Propositions~\ref{prop:subreg_slice_weights}--\ref{prop:subreg_ak_singularity} equip this transverse surface with a contracting $\CC^\times$-action $\rho(t)$ of weights $(2, k, k)$ and a commuting $C(x)$-torus action of weights $(0, +1, -1)$.

We summarize these observations in the following diagram:
\begin{figure}[htbp]
	\centering
	\resizebox{\textwidth}{!}{%
		\begin{tikzcd}[ampersand replacement=\&, column sep=1.5em, row sep=3.2em]
			K/T 
			\& G/B \arrow[l, "\psi"', "\sim"] 
			\& \TOreg \arrow[l, "{p_1|_{\TOreg}}"'] \arrow[r, hook] \arrow[d, "\tilde{p}_2"', "\sim" sloped] 
			\& \nild \setminus \widetilde{\Sigma} = \TOreg \sqcup \TOsubreg \arrow[r, hook, 
			] \arrow[d, "p_2"] 
			\& \nild \arrow[d, "p_2"'] 
			\& \widetilde{U} \cong (\Osubreg \cap U) \times p_{2,x}^{-1}(X_0 \cap U) \arrow[l, hook'] \arrow[r, "\mathrm{pr}_2"] \arrow[d, "{\mathrm{id} \times p_{2,x}}"'] 
			\& \widetilde{X}_0 = (\widetilde{X}_0 \setminus \mathcal{B}_x) \sqcup \mathcal{B}_x \arrow[d, "{p_{2,x}}", "{\text{min.\ res.}}"'] 
			\& \mathcal{B}_x = \bigcup_{i=1}^{k-1} C_i \arrow[l, hook'] \arrow[d, "{p_{2,x}|_{\mathcal{B}_x}}"] 
			\\
			\& 
			\& \Oreg \arrow[ul, "f", bend left=15] \arrow[r, hook] 
			\& \nil \setminus \Sigma = \Oreg \sqcup \Osubreg \arrow[r, hook, 
			] 
			\& \nil 
			\& U \cong (\Osubreg \cap U) \times (X_0 \cap U) \arrow[l, hook'] \arrow[r, "\mathrm{pr}_2"'] 
			\& X_0 = X_0^\circ \sqcup \{x\} \cong \CC^2/\mu_k 
			\& \{x\} \arrow[l, hook']
		\end{tikzcd}%
	}
	\caption{Summary of the geometric reductions seen so far: global stratification of the nilpotent cone $\nil$ (bottom left) and its Springer resolution $\nild$ (top left), local analytic product decomposition around $x \in \Osubreg$ (middle), and projection to the two-dimensional subregular Kleinian slice $X_0 = S_x \cap \nil \cong \{u^k + vw = 0\} \subset \CC^3$ and its minimal resolution $\widetilde{X}_0 = p_2^{-1}(X_0)$ with exceptional Dynkin curve $\mathcal{B}_x$ (right).}
	\label{fig:extension_reduction_summary}
\end{figure}

\subsection{Intersection Topology of Singular Spaces}

As we observed in Remark~\ref{contr}, the nilpotent cone $\nil$ appears a priori topologically uninteresting. However, there is a way to incorporate the rich structure provided by the presence of the adjoint orbits into our topological considerations. 

\subsubsection{Stratified Spaces}

The nilpotent cone is an irreducible subvariety of the ambient Lie algebra $\g$. We have seen previously that it is `stratified' into adjoint orbits. More precisely:
\begin{definition}[Topological Stratification, {\cite[Section~1.1.1, p.~15]{pflaum2001}}]\label{def:top_stratification}
	Let $X$ be a paracompact Hausdorff space with countable topology (for instance, a subset $X \subset M$ of a smooth manifold $M$ equipped with the subspace topology). A \emph{topological stratification} (or \emph{decomposition}) of $X$ is a partition $X = \bigsqcup_{i \in I} X_i$ into non-empty locally closed subsets $X_i \subset X$, called the \emph{strata} of $X$, each endowed with the structure of a smooth manifold compatible with the subspace topology (in particular, locally closed smooth submanifolds $X_i \subset M$ when $X \subset M$), satisfying the following two conditions:
	\begin{enumerate}[(i)]
		\item \emph{Local finiteness:} Every point $x \in X$ admits an open neighborhood $U \subset X$ that intersects only finitely many strata $X_i$.
		\item \emph{Frontier property:} If $X_i, X_j$ are strata such that $X_i \cap \quer{X_j} \neq \emptyset$, then $X_i \subset \quer{X_j}$ (where the closure is taken in $X$). In this case, we write $X_i \le X_j$; when $X_i \neq X_j$, one has $\dim X_i < \dim X_j$ and $X_i$ is said to lie in the \emph{frontier} $\quer{X_j} \setminus X_j$ of $X_j$.
	\end{enumerate}
\end{definition}

A classic result of Whitney (see \cite{whitney1965}) states that every complex variety admits what is now called a \textit{Whitney stratification}. These are stratifications satisfying certain conditions on the limit behavior of the tangent spaces for sequences in different strata converging to the same point.
Explicitly, the conditions are:

\begin{definition}[Whitney Conditions, {\cite[Sections~1.4.3--1.4.5, pp.~36--38]{pflaum2001}}]\label{def:whitney_conditions}
	Let $M$ be a smooth manifold and let $R, S \subset M$ be smooth submanifolds.
	\begin{enumerate}[(A)]
		\item The pair $(R, S)$ is said to fulfill the \emph{Whitney condition~(A)} at $x \in R$, or to be \emph{(A)-regular} at $x$, if for every sequence $(y_j)_{j \in {\ZZ_{\ge0}}}$ of points $y_j \in S$ converging to $x$ such that the sequence of tangent spaces $\mathrm{T}_{y_j} S$ converges in the Grassmannian of $(\dim S)$-dimensional subspaces of $\mathrm{T}M$ to a subspace $\tau \subset \mathrm{T}_x M$, one has
		\[
		\mathrm{T}_x R \subset \tau.
		\]
		\item Given a smooth chart $\mathbf{x} \colon U \to \RR^n$ of $M$ around $x \in R$, the pair $(R, S)$ is said to satisfy the \emph{Whitney condition~(B)} at $x$ \emph{with respect to the chart} $\mathbf{x}$ if for every pair of sequences $(x_j)_{j \in {\ZZ_{\ge0}}}$ in $R \cap U$ and $(y_j)_{j \in {\ZZ_{\ge0}}}$ in $S \cap U$ satisfying:
		\begin{enumerate}[(B1)]
			\item $x_j \neq y_j$ and $\lim_{j \to \infty} x_j = \lim_{j \to \infty} y_j = x$,
			\item the sequence of connecting lines $\overline{\mathbf{x}(x_j)\mathbf{x}(y_j)} \subset \RR^n$ converges in projective space $\RP^{n-1}$ to a line $\ell$, and
			\item the sequence of tangent spaces $\mathrm{T}_{y_j} S$ converges in the Grassmannian to a subspace $\tau \subset \mathrm{T}_x M$,
		\end{enumerate}
		one has
		\[
		(\mathrm{T}_x \mathbf{x})^{-1}(\ell) \subset \tau.
		\]
	\end{enumerate}
	By \cite[Lemma~1.4.4, p.~37]{pflaum2001}, the validity of the Whitney condition~(B) at $x \in R$ is independent of the chosen chart $\mathbf{x}$, so one simply says that $(R, S)$ satisfies the \emph{Whitney condition~(B)} at $x$, or is \emph{(B)-regular} at $x$; moreover, if $(R, S)$ is (B)-regular at $x \in R$, then it satisfies Whitney's condition~(A) at $x$ (\cite[Lemma~1.4.5, pp.~37--38]{pflaum2001}).
	
	If Condition~(A) (resp.~(B)) is satisfied at every point $x \in R$, one says that the pair $(R, S)$ \emph{satisfies the Whitney condition~(A)} (resp.~\emph{(B)}), or that $S$ is \emph{(A)-regular} (resp.~\emph{(B)-regular}) \emph{over} $R$. A topological stratification $X = \bigsqcup_{i \in I} X_i$ of a subset $X \subset M$ is called a \emph{Whitney stratification} (and $X$ a \emph{Whitney stratified space} or \emph{(B)-stratified space}) if every pair of strata $(X_i, X_j)$ satisfies Whitney's condition~(B).
\end{definition}

\begin{remark}
	Note that at any point $x \in X_i$, Conditions~(A) and~(B) hold vacuously if $x \notin \quer{X_j}$ (since no sequence in $X_j$ converges to $x$) and hold trivially if $X_i = X_j$; by the frontier property (Definition~\ref{def:top_stratification}(ii)), verifying a Whitney stratification therefore reduces to checking pairs of strata $(X_i, X_j)$ with $X_i \subset \quer{X_j} \setminus X_j$. In our setting, the ambient manifold is the Lie algebra $M = \g$ viewed as a vector space with the global identity chart $\mathbf{x} = \id_{\g}$, and $X = \nil \subset \g$ is the nilpotent cone partitioned into its nilpotent adjoint orbits $\mathbb{O} \subset \nil$ (with $\Oreg$ as the open dense top stratum). Since $\mathrm{T}_x \mathbf{x} = \id_{\g}$, the tangent spaces $\mathrm{T}_{y_j}\mathbb{O}$ are linear subspaces of $\g$ and the connecting line $\overline{x_j y_j}$ is simply the secant line spanned by $y_j - x_j$ in $\g$.
\end{remark}

From \cite[Definition~3.2.19, p.~151]{chrissginz}:
\begin{definition}[Transverse Slice]\label{def:cgslice}
	Let $X$ be an algebraic variety embedded into a smooth algebraic variety $V$, and let $Y \subset X$ be a smooth locally closed algebraic subvariety. Let $y \in Y$.
	A complex-analytic subset $S \subset X$ that is locally closed in the ordinary Hausdorff topology and contains $y$ is called a \emph{transverse slice} to $Y$ at $y$ if there exist an open neighborhood $U \subset X$ of $y$ and a complex-analytic isomorphism
	\begin{equation}\label{stratmap}
		f \colon (Y \cap U) \times S \xrightarrow{\;\sim\;} U
	\end{equation} 
	which restricts to the tautological inclusions on the factors, i.e.,
	\begin{equation*}
		f \colon \{y\} \times S \longrightarrow S, \qquad (Y \cap U) \times \{y\} \longrightarrow Y \cap U. 
	\end{equation*}
\end{definition}

\begin{example}\label{ex:cg_slice}
	Consider an algebraic group $G$, a smooth algebraic $G$-variety $V$, and a $G$-stable algebraic subvariety $X \subset V$. Let $\mathbb{O} \subset X$ be a $G$-orbit containing $y$. By \cite[Lemma~3.2.20, p.~152]{chrissginz}, if $S_V \subset V$ is a locally closed complex-analytic submanifold that is linearly transverse to $\mathbb{O}$ at $y$ in the sense that $\mathrm{T}_y V = \mathrm{T}_y \mathbb{O} \oplus \mathrm{T}_y S_V$, then for a sufficiently small open neighborhood $U_S \subset S_V$ of $y$, the intersection $U_S \cap X$ is a transverse slice to $\mathbb{O}$ in $X$. In our setting $X = \nil \subset \g = V$, taking $S_V$ to be the Slodowy slice $S_y = y + \mathfrak{z}_{\g}(y_-)$ (for an $\sll{2}$-triple $(y, h, y_-)$) of Definition~\ref{def:slodowy_slice} (which satisfies $\mathrm{T}_y \g = \mathrm{T}_y \mathbb{O} \oplus \mathrm{T}_y S_y$ by Proposition~\ref{prop:slice_transversality}(i)) yields the transverse nilpotent slice $S_y \cap \nil$ at $y$; for $y = x \in \Osubreg$, this is precisely the Kleinian surface slice $X_0 = S_x \cap \nil$ of Section~\ref{1ps} and Remark~\ref{rem:transverse_reduction}.
\end{example}

\begin{definition}[Stratified Slice]
	Given a finite partition $X = \bigsqcup_{i \in I} X_i$ of the algebraic variety $X$ into smooth locally closed pieces and a point $y \in X_j$ for some $j \in I$, a transverse slice $S$ to $X_j$ at $y$ is said to be a \emph{stratified slice} if the isomorphism~\eqref{stratmap} carries the product partition $(X_j \cap U) \times S = \bigsqcup_{i \in I} \big((X_j \cap U) \times (S \cap X_i)\big)$ onto the induced partition $U = \bigsqcup_{i \in I} (X_i \cap U)$ (\cite[Section~3.2.18, p.~153]{chrissginz}).
\end{definition}

From \cite[Definition~3.2.23, p.~153]{chrissginz}:
\begin{definition}[Algebraic Stratification]\label{def:alg_stratification}
	A finite partition $X = \bigsqcup_{i \in I} X_i$ is called an \emph{algebraic stratification} of $X$ if the following conditions are satisfied:
	\begin{enumerate}[(i)]
		\item Each $X_i$ is a smooth locally closed subvariety of $X$;
		\item For any $j \in I$, the closure $\overline{X_j}$ is a union of strata $X_i$;
		\item For any $j \in I$ and $y \in X_j$, there exists a stratified slice to $X_j$ at $y$.
	\end{enumerate}
\end{definition}

Finally, from \cite[Proposition~3.2.24 and Corollary~3.2.25, p.~153]{chrissginz}:
\begin{proposition}[Stratification of $\nil$]
	The partition $\nil=\bigsqcup\mathbb{O}$ of the nilpotent cone in $\g$ into $G$-conjugacy classes is an algebraic stratification of $\nil$.
\end{proposition}

In our case, this algebraic stratification is also a Whitney stratification, as the following proposition shows.

\begin{proposition}
	The partition of the nilpotent cone $\nil \subset \g$ by its adjoint $G$-orbits forms a Whitney stratification.
\end{proposition}

\begin{proof}
	It follows from our previous considerations that the orbit partition is locally finite and satisfies the frontier property, thereby constituting a valid topological stratification.
	
	To prove that it is a Whitney stratification, we must verify that the Whitney Conditions hold for any pair of adjacent strata. Let $\orb{1}, \orb{2} \subset \nil$ be two nilpotent orbits such that $\orb{1} \subset \overline{\orb{2}}$, which implies $\dim \orb{1} < \dim \orb{2}$. Because nilpotent orbits are smooth homogeneous spaces, every point is simple, meaning $\orb{1} = {(\orb{1})}_{\mathrm{sp}}$ (where the subscript identifies the locus of simple points of $\orb{1}$ in~\cite{whitney1965}).
	
	By Lemma 19.3 of \cite{whitney1965}, there exists a subvariety $B \subset \orb{1}$ of strictly lower dimension ($\dim B < \dim \orb{1}$) such that $\orb{2}$ is regular (i.e., satisfies the Whitney conditions) over the complement $\orb{1} \setminus B$. Thus, the `bad set' $B$ where the Whitney conditions fail is a proper subvariety of the orbit $\orb{1}$.
	
	The group $G$ acts on the ambient vector space $\g$ via linear automorphisms and therefore diffeomorphisms of $\g$, and this action preserves the individual orbits $\orb{1}$ and $\orb{2}$. Because the Whitney conditions evaluate the limits of secant lines and tangent spaces within this flat ambient space, they are strictly preserved under global linear automorphisms. Consequently, if the limit conditions fail at a point $x \in \orb{1}$, they must also fail at the transformed point $g \cdot x$ for all $g \in G$. Thus the bad set $B$ is $G$-invariant.
	
	However, $\orb{1}$ is a single $G$-orbit, so the group $G$ acts transitively on it. A space with a transitive group action admits no proper, non-empty invariant subsets. Since $B$ is a proper subset of $\orb{1}$ (as $\dim B < \dim \orb{1}$), it must be the empty set ($B = \emptyset$).
	
	Therefore, the Whitney conditions hold at every point of $\orb{1}$. Because this holds for all pairs of orbits in $\nil$, the orbit stratification satisfies the Whitney conditions.
\end{proof}

In the terminology of \cite{goresky1980}, where  Goresky and MacPherson developed \textit{intersection homology} and \textit{intersection cohomology} and also pioneered the study of perverse sheaves, the nilpotent cone is a \textit{pseudomanifold} with a \textit{stratification}, or \textit{stratified pseudomanifold}. Their foundational paper also shows that intersection homology generalizes the ordinary homology of compact oriented manifolds and satisfies Poincar\'e duality. 

\begin{definition}[Pseudomanifold]
	A \textit{pseudomanifold of dimension $n$} is a locally compact (or compact) piecewise linear space $X$ admitting a closed subspace $\Sigma\subset X$ such that $X\setminus\Sigma$ is an $n$-dimensional oriented manifold which is dense in $X$. 
\end{definition}
As an example, \cite{goresky1980} cites that every complex irreducible algebraic variety has a p.l. structure which makes it into a pseudomanifold, a fact shown in \cite{goresky78}.
\begin{definition}[Stratification of a Pseudomanifold]
	A \textit{stratification} of a pseudomanifold $X^n$ is a filtration of closed subspaces 
	\[X=X_n\supset X_{n-1}=X_{n-2}=\Sigma\supset X_{n-3}\supset\dots\supset X_1\supset X_0,\]
	such that for each $p\in X_i\setminus X_{i-1}$ there exists a filtered space 
	\[V=V_n\supset V_{n-1}\supset\dots\supset V_i=\{\text{pt}\},\]
	as well as a mapping $V\times B^i\to X$, where $B^i$ is the p.l. $i$-ball, taking for each $j$ the product $V_j\times B^i$ p.l.-homeomorphically to a neighborhood of $p$ in $X_j$.
\end{definition}
Every pseudomanifold admits a stratification. Many notions from the differential geometry of manifolds can be adapted to the stratified setting (in the presence of a smooth structure), for example tangent and cotangent bundles, vector fields, differential forms, and even the de Rham complex. A detailed reference is \cite{pflaum2001}.  The links between the resulting de Rham theory and the notions of intersection (co-)homology discussed below are given a useful exposition in \cite{brasselet1996}.

\subsubsection{Intersection Homology and Cohomology}\label{sec:ih_ic}

Intersection homology is defined by considering a subcomplex of \emph{allowable chains} of a given perversity within the Borel--Moore chain complex $C_*(X)$ of locally finite geometric piecewise linear (p.l.) chains on a paracompact p.l.\ space $X$ (see \cite[Chapter~II, \S 1]{borel1984} and \cite[\S 2.1]{goresky1983}). A concise summary of this setup can be found in \cite{rietsch2003}, which reiterates that of \cite{goresky1980}; for a historical overview of the development of intersection homology, see also \cite{kleiman2008}. Since we are interested only in the middle perversity (which is canonically well-defined in the complex setting because all strata have even real dimension and hence even real codimension), we briefly recall the notation and conventions in that special case.

Following \cite[\S 2.1, pp.~309--310]{cheeger1982} (cf. also \cite[Chapter~I, \S\S 3.1--3.2, pp.~8--10]{borel1984}), let $X$ be an $n$-dimensional complex analytic variety equipped with an analytic Whitney stratification by closed analytic subvarieties $X_0 \subset X_1 \subset \dots \subset X_n = X$ ($\dim_\CC X_l = l$, so $X_l$ has even real codimension $c = 2(n-l)$ and middle perversity $m(c) = (c-2)/2 = n - l - 1$). The subcomplex $IC_*(X) \subset C_*(X)$ of \emph{allowable chains} consists of $i$-chains $\xi \in C_i(X)$ satisfying, for all $l < n$,
\[
\dim\big(\abs{\xi} \cap X_l\big) \;\le\; i - n + l - 1 \qquad \text{and} \qquad \dim\big(\abs{\del\xi} \cap X_l\big) \;\le\; i - n + l - 2,
\]
and its homology $\IH_i(X) := \mathrm{H}_i(IC_*(X))$ is the $i^{\text{th}}$ \emph{(middle) intersection homology group} (where \cite[\S 2.1, p.~310]{cheeger1982} uses compactly supported chains, while locally finite Borel--Moore chains define closed-support intersection homology; cf.\ \cite[Chapter~I, \S\S 2.2, 3.2, pp.~6, 11]{borel1984}). As shown in \cite{cheeger1982}, intersection homology recovers many properties of usual homology on singular spaces; in particular, it satisfies Poincar\'e duality.

In the sheaf-theoretic formulation (\cite[Chapter~V, \S\S 2.1--2.2 and 2.6, pp.~60--62]{borel1984}; \cite[Sections~1.3--1.4, pp.~32--34]{borho1983partial}), let $X$ be a complex algebraic variety of complex dimension $n$ with open dense smooth stratum $U_2 = X \setminus \Sigma$. Given a local system $L_\phi$ of $\QQ$-vector spaces on $U_2$ (whose monodromy representation has character $\phi$, cf.\ \cite[p.~707]{borho_macpherson_1981}), \emph{Deligne's sheaf} $\underline{\IC}^\bullet(L_\phi) := \mathcal{P}_m^\bullet(L_\phi)$ is the bounded constructible complex of sheaves on $X$ obtained from $L_\phi$ by iterated derived pushforward and middle-perversity truncation along the stratification (normalized so that $\underline{\mathrm{H}}^0(\underline{\IC}^\bullet(L_\phi))|_{U_2} = L_\phi$, written $\underline{\IC}^\bullet(\underline{\QQ})$ when $L_\phi = \underline{\QQ}$ is the constant sheaf). Writing $\underline{\mathrm{H}}^i(\mathcal{S}^\bullet)$ for the $i^{\text{th}}$ cohomology sheaf of a complex $\mathcal{S}^\bullet$ and $(\dots)_u$ for the stalk at $u \in X$, the global and local middle intersection cohomology groups are defined by
\begin{align*}
	\IH^i(X, L_\phi) \;&:=\; \HH^i\big(X; \underline{\IC}^\bullet(L_\phi)\big),\quad \text{and}\\
	\IH_u^i(X, L_\phi) \;&:=\; \underline{\mathrm{H}}^i\big(\underline{\IC}^\bullet(L_\phi)\big)_u \;\cong\; \varinjlim_{u \in U} \IH^i(U, L_\phi)
\end{align*}
(and analogously $\IH^i(X, \QQ)$ and $\IH_u^i(X, \QQ)$ for $L_\phi = \underline{\QQ}$), where the direct system is constant over distinguished neighborhoods $U$ of $u$ (\cite[Chapter~V, Proposition~3.10(b), p.~77, and Lemma~3.15, pp.~83--84]{borel1984}).

Intersection cohomology is closely related to intersection homology: on an oriented $2n$-dimensional stratified pseudomanifold $X$, Deligne's intersection cohomology complex is canonically quasi-isomorphic (up to degree shift) to the sheafified complex of allowable chains, so that intersection homology and cohomology agree in complementary degrees, $\IH_i(X, \QQ) \cong \IH^{2n-i}(X, \QQ)$ (\cite[\S 2.3, p.~98, and \S 3.6, Corollary, p.~105]{goresky1983}; \cite[Chapter~V, Proposition~2.9]{borel1984}). Moreover, the intersection (co)homology groups are topological invariants of $X$ and do not depend on the choice of p.l.\ structure or stratification (\cite[\S 4.1, Corollary~1, p.~107]{goresky1983}; \cite[Chapter~V, Corollaries~4.18--4.19]{borel1984}).

\subsubsection{Acyclicity of the Nilpotent Cone}\label{sec:nil_acyclicity}

We now explicitly compute the intersection cohomology of the nilpotent cone. For this purpose we consider a special case of the celebrated decomposition theorem by Beilinson, Bernstein, Deligne and Gabber from the theory of derived categories, see \cite{beilinson1982}.

In \cite[Sections~1--3, Theorems~1 and~2, pp.~707--708]{borho_macpherson_1981}, Borho and MacPherson apply the BBDG decomposition theorem to the Springer resolution $p_2 \colon \nild \to \nil$ (denoted $\pi$ in \cite{borho_macpherson_1981}) of a connected semisimple complex algebraic group $G$ by decomposing the derived direct image $A^\bullet := R(p_2)_*\underline{\QQ}_{\nild} \in D^b(\nil)$ into simple perverse sheaves supported on the nilpotent orbit closures $\quer{\orb{x}} \subset \nil$. 

Because the Weyl group $W$ acts on $A^\bullet$ via Lusztig's construction on the Grothendieck simultaneous resolution (\cite[Section~4, p.~708]{borho_macpherson_1981}), this direct sum is an isomorphism in the category of perverse sheaves carrying a $W$-action. Passing to stalk cohomology at a point $z \in \nil$, where $(\underline{\mathrm{H}}^i A^\bullet)_z \cong \mathrm{H}^i(\Bor_z, \QQ)$, yields a canonical decomposition of $\mathrm{H}^i(\Bor_z, \QQ)$ as a $W$-module into its \emph{$W$-isotypic components} (\cite[Section~6, Corollary~1, p.~709]{borho_macpherson_1981}):
\begin{equation}\label{eq:bmp_isotypic_general}
	\mathrm{H}^i(\Bor_z, \QQ) \;\cong\; \bigoplus_{(x, \phi)} \IH_z^{i - 2d_x}\big(\quer{\orb{x}}, L_\phi\big) \otimes V_{(x, \phi)},
\end{equation}
where $W$ acts trivially on the local intersection cohomology stalks $\IH_z^{i - 2d_x}(\quer{\orb{x}}, L_\phi)$ and via the irreducible representation $\rho_{(x, \phi)}$ on the multiplicity spaces $V_{(x, \phi)}$ (\cite[Section~5, Theorem~3(b), p.~708]{borho_macpherson_1981}). In particular, the local intersection cohomology space $\IH_z^{i - 2d_x}(\quer{\orb{x}}, L_\phi)$ is precisely the multiplicity space of the irreducible $W$-module $\rho_{(x, \phi)}$ occurring in $\mathrm{H}^i(\Bor_z, \QQ)$ (\cite[formula~(***), p.~709]{borho_macpherson_1981}) in the following sense:
\[
\operatorname{mtp}\big(\rho_{(x, \phi)}, \mathrm{H}^i(\Bor_z, \QQ)\big) \;=\; \dim_\QQ \IH_z^{i - 2d_x}\big(\quer{\orb{x}}, L_\phi\big).
\]
In the special case $z = 0$, where $\Bor_0 = G/B$, this decomposition refines the classical $W$-isotypic decomposition of the cohomology $\mathrm{H}^*(G/B, \QQ)$ (studied via the coinvariant algebra and the Chevalley--Eilenberg complex in \cite[Sections~2 and~6]{Weiler2026a}) by identifying the degree-by-degree occurrences of each irreducible representation $\rho_{(x, \phi)}$ with the intersection cohomology groups $\IH^{* - 2d_x}(\quer{\orb{x}}, L_\phi)$ of the nilpotent varieties.

In \cite[Section~7, pp.~709--710]{borho_macpherson_1981}, this setup is generalized to a parabolic subgroup $P \subset G$: denoting by $\mathcal{P} \simeq G/P$ the variety of conjugates of $P$ and by $\nild_P := \{(x, P') \mid P' \in \mathcal{P},\, x \in (\lie P')^\perp\} \simeq \mathrm{T}^*\mathcal{P}$, the projection $(p_2)_P \colon \nild_P \to \nil$ (denoted $\pi_P$ in \cite{borho_macpherson_1981}) forgetting $P'$ has image a nilpotent orbit closure $\nil_P = \quer{\orb{y}} \subset \nil$, and when $G_y \subset P$, $(p_2)_P$ is a resolution of singularities of $\quer{\orb{y}}$ with fibers $\mathcal{P}_x = \{P' \in \mathcal{P} \mid x \in (\lie P')^\perp\}$ of complex dimension $d_x - d_y = \frac{1}{2}\operatorname{codim}_{\quer{\orb{y}}} \quer{\orb{x}}$. Specializing to $G = \SLk$—where all monodromy characters $\phi$ of $\pi_1(\orb{x})$ are trivial ($\phi = 1$, so that $\phi$ and $L_\phi$ are omitted from the notation) and every nilpotent variety admits such a resolution—Corollary~5 of \cite[p.~710]{borho_macpherson_1981} gives the following decomposition, which we then reduce to the classical Springer resolution ($P = B$, $\mathcal{P} = \Bor$, and $\quer{\orb{y}} = \quer{\orb{e}} = \nil$ with $d_e = 0$):

\begin{proposition}[Decomposition into $W$-Isotypic Components, {\cite[Corollaries~1 and~5, pp.~709--710]{borho_macpherson_1981}}]\label{prop:bmp_decomp}
	For each of the finitely many nilpotent orbits stratifying $\nil \subset \slk$, pick a basepoint $x$, let $\orb{x}$ be its adjoint orbit, and let $d_x = \dim_\CC \Bor_x$ denote the complex dimension of the Springer fiber $\Bor_x$ over $x$. Then for a parabolic resolution $(p_2)_P \colon \nild_P \to \quer{\orb{y}}$ as above and every $z \in \quer{\orb{y}}$, one has an isomorphism
	\begin{equation}\label{decomp}
		\mathrm{H}^i(\mathcal{P}_z, \QQ) \;\cong\; \bigoplus_{x \in \quer{\orb{y}}} \IH_z^{i - 2(d_x - d_y)}\big(\quer{\orb{x}}, \QQ\big) \otimes \mathrm{H}^{2(d_x - d_y)}(\mathcal{P}_x, \QQ),
	\end{equation}
	where $x$ runs over the chosen basepoints of the orbits contained in $\quer{\orb{y}}$ (with non-zero contributions only when $z \in \quer{\orb{x}}$). In particular, for a Borel subgroup $P = B$ (so that $\mathcal{P}_z = \Bor_z$, $y = e \in \Oreg$ with $\quer{\orb{e}} = \nil$, and $d_e = 0$), this provides the decomposition of the Springer fiber cohomology into $W$-isotypic components for every $z \in \nil$:
	\begin{equation}\label{decomp_borel}
		\mathrm{H}^i(\Bor_z, \QQ) \;\cong\; \bigoplus_{x \in \nil} \IH_z^{i - 2d_x}\big(\quer{\orb{x}}, \QQ\big) \otimes \mathrm{H}^{2d_x}(\Bor_x, \QQ),
	\end{equation}
	where each top-degree cohomology space $\mathrm{H}^{2d_x}(\Bor_x, \QQ) \cong \rho_{(x, 1)}$ is an irreducible representation of $W$, and $\IH_z^{i - 2d_x}(\quer{\orb{x}}, \QQ)$ is its multiplicity space.
\end{proposition}

As remarked below Corollary~2 of \cite[p.~709]{borho_macpherson_1981}, the fact that $\nil$ (and each orbit closure $\quer{\orb{x}} \subset \nil$) is a cone with summit $0$ allows us to identify the local stalk at $0$ with the global intersection cohomology:
\[
\IH_0^{i - 2d_x}\big(\quer{\orb{x}}, \QQ\big) \;\cong\; \IH^{i - 2d_x}\big(\quer{\orb{x}}, \QQ\big).
\]
Keeping this in mind along with the shapes of the Springer fibers over the regular and zero orbits from Example~\ref{expsf} ($\Bor_0 \cong G/B$ and $\Bor_e = \{\mathrm{pt}\}$), we substitute $z = 0$ into \eqref{decomp_borel} (corresponding to $z = 0$ and $y = e$ in \eqref{decomp}, where $\quer{\orb{e}} = \nil$ and $d_e = 0$) to obtain:
\begin{equation}\label{decomp2}
	\mathrm{H}^i(G/B, \QQ) \;\cong\; \bigoplus_{x \in \nil} \IH^{i - 2d_x}\big(\quer{\orb{x}}, \QQ\big) \otimes \mathrm{H}^{2d_x}(\Bor_x, \QQ)
\end{equation}
(where, as in~\eqref{decomp_borel}, $x$ runs over the chosen basepoints of the finitely many nilpotent orbits in $\nil$). Note that the summand for the regular orbit $x = e \in \Oreg$ (where $\quer{\orb{e}} = \nil$ and $d_e = 0$) on the right-hand side is given by
\begin{equation}\label{esummand}
	\IH^i(\nil, \QQ) \otimes \mathrm{H}^0(\Bor_e, \QQ) \;\cong\; \IH^i(\nil, \QQ) \otimes \QQ,
\end{equation}
where we again used the fact that the Springer fibers over the regular orbit are single points (Example~\ref{expsf}).

At this point, we again use the fundamental object pulling the strings in this Section and the next: the Weyl group $W$ and its representation theory. A hidden detail in the decomposition formulas~\eqref{decomp} and~\eqref{decomp_borel} for $G = \SLk$ is that for a general connected semisimple (or reductive) complex algebraic group $G$, the decomposition of $A^\bullet = R(p_2)_*\underline{\QQ}_{\nild}$ into isotypic simple perverse sheaves (equation~$(**)$ in \cite[Theorem~2(c), p.~708]{borho_macpherson_1981} and \cite[Section~1.7, p.~38]{borho1983partial}),
\begin{equation}\label{eq:bmp_sheaf_decomp}
	A^\bullet \;\simeq\; \bigoplus_{(x, \phi)} R j_*^x \underline{\IC}^\bullet(L_\phi)[-2d_x] \otimes V_{(x, \phi)},
\end{equation}
and the resulting $W$-isotypic stalk decomposition \[\mathrm{H}^i(\Bor_z, \QQ) \simeq \bigoplus_{(x, \phi)} \IH_z^{i - 2d_x}(\quer{\orb{x}}, L_\phi) \otimes V_{(x, \phi)}\] (\cite[Corollary~1, p.~709]{borho_macpherson_1981}; equation~$(*)$ in \cite[Section~1.5, p.~36]{borho1983partial}), are indexed by pairs $(x, \phi)$ \emph{relevant} for $p_2$ (\cite[Sections~1.1--1.2, pp.~30--32, and Section~2.1, pp.~46--47]{borho1983partial}): here $x$ again runs over the chosen basepoints of the nilpotent orbits $\orb{x} \subset \nil$ (with $j^x \colon \quer{\orb{x}} \hookrightarrow \nil$ the inclusion), $\phi \colon \pi_1(\orb{x}) \to \Gl(V_\phi)$ runs over the irreducible rational representations occurring with positive multiplicity $m_{(x, \phi)} = \dim_\QQ V_{(x, \phi)}$ in the monodromy representation $\mu_x$ of $\pi_1(\orb{x})$ on the top-degree fiber cohomology $V_x = \mathrm{H}^{2d_x}(\Bor_x, \QQ)$ (corresponding to the local system $(R^{2d_x}(p_2)_*\underline{\QQ}_{\nild})|_{\orb{x}}$), $L_\phi$ is the local system on $\orb{x}$ with monodromy representation $\phi$, and
\[
V_{(x, \phi)} \;=\; \Hom_{\pi_1(\orb{x})}\big(V_\phi, \mathrm{H}^{2d_x}(\Bor_x, \QQ)\big)
\]
is the corresponding multiplicity space (\cite[Section~1.2, equation~(1), p.~31]{borho1983partial}). By the \emph{Springer correspondence}, these spaces $V_{(x, \phi)}$ realize the irreducible representations of $W$:

\begin{theorem}[Springer Correspondence, {\cite[Section~5, Theorem~3, p.~708]{borho_macpherson_1981}; \cite[Section~2.2, Theorem, pp.~47--48]{borho1983partial}}]\label{thm:springer_correspondence}
	\leavevmode
	\begin{enumerate}[(a)]
		\item Lusztig's action of $W$ on $A^\bullet = R(p_2)_*\underline{\QQ}_{\nild}$ induces an algebra isomorphism 
		\[\alpha \colon \QQ[W] \xrightarrow{\sim} \mathrm{End} A^\bullet.\]
		\item In the decomposition~\eqref{eq:bmp_sheaf_decomp} of $A^\bullet$, the Weyl group $W$ acts on $A^\bullet$ via linear representations $\rho_{(x, \phi)}$ on the $\QQ$-vector spaces $V_{(x, \phi)}$.
		\item The representations $\rho_{(x, \phi)}$ are absolutely irreducible, and the assignment $(x, \phi) \mapsto \rho_{(x, \phi)}$ defines a bijection between the pairs $(x, \phi)$ relevant for $p_2$ and the isomorphism classes of irreducible representations of $W$.
	\end{enumerate}
\end{theorem}

In the special case $G = \SLk$, all characters $\phi$ equal $1$ (\cite[Section~7, p.~710]{borho_macpherson_1981}), so $L_1 = \underline{\QQ}_{\orb{x}}$ and $V_{(x, 1)} = \mathrm{H}^{2d_x}(\Bor_x, \QQ)^{\pi_1(\orb{x})} = \mathrm{H}^{2d_x}(\Bor_x, \QQ)$ (\cite[Section~1.2, Lemma, p.~32]{borho1983partial}), which is why our decomposition formulas~\eqref{decomp}--\eqref{decomp2} only involve a sum over the orbit basepoints $x \in \nil$. In the case of the regular nilpotent orbit $x = e \in \Oreg$ (the dense stratum of $\nil$, with $\quer{\orb{e}} = \nil$ and $d_e = 0$), the corresponding irreducible representation is the trivial representation of $W$: $\rho_{(e, 1)} = 1_W$ (\cite[Section~2.3, p.~49]{borho1983partial}).

The action of $W$ on the left-hand side of \eqref{decomp2}—identifying $\Bor_0$ with the flag variety $\Bor = G/B$—is the usual action on $\mathrm{H}^*(G/B, \QQ)$, which is the \emph{regular representation} $\QQ[W]$, see part~(a) of the Proposition in \cite[p.~709]{borho_macpherson_1981}. Specifically, as we previously discussed in detail in \cite[Theorem~2.5]{Weiler2026a}, Borel's theorem identifies $\mathrm{H}^*(G/B, \QQ)$ $W$-equivariantly with the coinvariant algebra of $W$, which by Chevalley's theorem is isomorphic to the regular representation $\QQ[W]$.

By standard representation theory of finite groups, 
every irreducible representation $V$ of $W$ occurs in the regular representation $\QQ[W]$ with multiplicity equal to $\dim V$. In particular, the one-dimensional trivial representation $1_W$ appears in $\mathrm{H}^*(G/B, \QQ)$ with total multiplicity $1$. By the connectedness of the flag manifold $G/B$, this single copy occurs in degree $i = 0$: indeed, $\mathrm{H}^0(G/B, \QQ) \cong \QQ = 1_W$ carries the trivial representation, so $1_W$ does not appear in $\mathrm{H}^i(G/B, \QQ)$ for any $i > 0$.


\begin{proposition}[Intersection Cohomology of the Nilpotent Cone]\label{prop:ih_nil_vanishing}
	For $G = \SLk$, the middle intersection cohomology of the nilpotent cone $\nil$ is given by
	\[
	\IH^i(\nil, \QQ) \;\cong\; \begin{cases} \QQ & \text{for } i = 0, \\ 0 & \text{for } i > 0. \end{cases}
	\]
\end{proposition}

\begin{proof}
	For the right-hand side of \eqref{decomp2}, Theorem~3(b) of \cite[p.~708]{borho_macpherson_1981}, Section~2.2 of \cite[p.~48]{borho1983partial}, and Theorem~4.9 of \cite{springer1982} affirm that the $W$-action is given by $\id \otimes \rho_{(x, \phi)}$ in the general formula, and therefore by $\id \otimes 1_W$ on the summand involving the regular orbit $x = e \in \Oreg$, which by \eqref{esummand} is $\IH^i(\nil, \QQ) \otimes 1_W$.
	
	By Corollary~1 of \cite[p.~709]{borho_macpherson_1981}, the decomposition~\eqref{decomp2} is an isomorphism of $W$-modules, where the irreducible representations $\rho_{(x, 1)} = \mathrm{H}^{2d_x}(\Bor_x, \QQ)$ are pairwise non-isomorphic by Theorem~\ref{thm:springer_correspondence}. Comparing degrees on both sides of \eqref{decomp2} and enforcing the equality of the multiplicities of the irreducible $W$-representations (see \cite[Corollaries~2 and~3, p.~709]{borho_macpherson_1981} and \cite[Sections~2.2--2.3, pp.~48--49]{borho1983partial}) isolates the regular-orbit summand as the $W$-invariant subspace:
	\[
	\IH^i(\nil, \QQ) \;\cong\; \Hom_W\big(1_W, \mathrm{H}^i(G/B, \QQ)\big) \;=\; \mathrm{H}^i(G/B, \QQ)^W.
	\]
	As shown above, $1_W$ appears in $\mathrm{H}^*(G/B, \QQ) \cong \QQ[W]$ with multiplicity $1$ in degree $i = 0$ and multiplicity $0$ for all $i > 0$. We thus conclude that $\IH^0(\nil, \QQ) \cong \QQ$ and $\IH^i(\nil, \QQ) = 0$ for all $i > 0$.
\end{proof}

\begin{remark}\label{rem:nil_rhm}
	This behavior arises not only over the $0$ stalk, but over all other stalks $u \in \nil$ as well: in the terminology of Sections~1.4 and~2.3 of \cite[pp.~33, 49]{borho1983partial}, the nilpotent cone $\nil$ is a \emph{rational homology manifold} (or \emph{rationally smooth}, meaning that $\mathrm{H}_i(\nil, \nil \setminus \{u\}; \QQ) = \QQ$ for $i = 2\dim_\CC \nil$ and $0$ otherwise). In \cite[Section~2.3, Theorem and Lemma, p.~49]{borho1983partial}, this is shown by taking $W$-invariants in the local stalk decomposition~\eqref{decomp_borel} at an arbitrary point $u \in \nil$ to obtain $\IH_u^i(\nil, \QQ) = \mathrm{H}^i(\Bor_u, \QQ)^W$, and invoking a lemma of Lusztig (proven in \cite[Section~2.9, p.~54]{borho1983partial}) which states that the trivial representation $1_W$ occurs in the Springer representation $\mathrm{H}^i(\Bor_u, \QQ)$ with multiplicity $1$ if $i = 0$ and $0$ if $i > 0$.
\end{remark}

With the sheaf and stalk notations introduced in Subsection~\ref{sec:ih_ic}, the proposition in Section~1.4 of \cite[p.~34]{borho1983partial} further confirms:

\begin{proposition}[{\cite[Section~1.4, Proposition, p.~34]{borho1983partial}}]\label{prop:borho_rhm}
	Let $X$ be a complex algebraic variety. The following are equivalent:
	\begin{enumerate}[(i)]
		\item $X$ is a rational homology manifold;
		\item For all $u \in X$,
		\[
		\IH_u^i(X, \QQ) \;=\; \begin{cases} 
			\QQ & \text{for } i = 0, \\
			0 & \text{for } i \neq 0; 
		\end{cases}
		\]
		\item 
		\[
		\underline{\mathrm{H}}^i\big(\underline{\IC}^\bullet(\underline{\QQ})\big) \;=\; \begin{cases} 
			\underline{\QQ}(X) & \text{for } i = 0, \\ 
			0 & \text{for } i \neq 0,
		\end{cases}
		\]
	\end{enumerate}
	where $\underline{\QQ}(X)$ denotes the constant sheaf with stalk $\QQ$ on $X$.
\end{proposition}

The interplay between the representation theory of the Weyl group and intersection cohomology is also explored in Chapter~4 of \cite{springer1982}.

\subsubsection{\texorpdfstring{$L^2$}{L2}-Cohomology and Formulation of the Extension Problem}\label{sec:l2_cohomology_final_ext}

To translate the topological vanishing of intersection cohomology established in Propositions~\ref{prop:ih_nil_vanishing} and~\ref{prop:borho_rhm} into an analytic condition on differential forms on the smooth regular orbit $\Oreg = \nil \setminus \del\Oreg$, we use the framework of \emph{$L^2$-cohomology} on singular varieties developed by Cheeger, Goresky, and MacPherson in \cite{cheeger1982} (see also \cite[\S 3.5, pp.~104--105]{goresky1983}).

Following \cite[\S 1.6, p.~306, and \S 3.1, p.~315]{cheeger1982}, let $Y$ be an (in general incomplete) smooth oriented Riemannian manifold without boundary equipped with a Riemannian metric $g$; in our setting, $Y = X \setminus \Sigma$ is the smooth locus of a singular variety $X$ with singular set $\Sigma$, equipped with the incomplete Riemannian metric $g$ induced by a smooth ambient metric. Denote by $\Omega^i(Y)$ the space of smooth complex-valued $i$-forms on $Y$ and by $L^2\Omega^i(Y, g)$ the Hilbert space of square-integrable $i$-forms with respect to the $L^2$-norm
\begin{equation}\label{eq:l2_norm_def}
	\norm{\alpha}_{L^2(Y, g)}^2 \;:=\; \int_{Y} \alpha \wedge *\quer{\alpha},
\end{equation}
where $*$ is the Hodge star operator associated to $g$ (cf.~\cite[\S 3.5, Example, p.~105]{goresky1983}). 

\begin{definition}[$L^2$-Cohomology, {\cite[\S 3.1, equations~(3.1)--(3.4), p.~315, and \S\S 3.4--3.5, pp.~321--322]{cheeger1982}}]\label{def:l2_cohomology}
	Let $(Y, g)$ be as above, and let $\dif_i \colon \Omega^i(Y) \to \Omega^{i+1}(Y)$ denote exterior differentiation, viewed as an unbounded operator on $L^2$ with domain
	\begin{equation}\label{eq:l2_domain_conditions}
		\operatorname{dom} \dif_i \;:=\; \set{\alpha \in \Omega^i(Y) \cap L^2\Omega^i(Y, g)}{\dif\alpha \in \Omega^{i+1}(Y) \cap L^2\Omega^{i+1}(Y, g)}.
	\end{equation}
	Setting
	\begin{align*}
		\ker \dif_i \;&:=\; \set{\alpha \in \operatorname{dom} \dif_i}{\dif\alpha = 0} \quad \text{and} \\
		\operatorname{range} \dif_{i-1} \;&:=\; \set{\eta \in \Omega^i(Y)}{\eta = \dif_{i-1}\alpha \text{ for some } \alpha \in \operatorname{dom} \dif_{i-1}},
	\end{align*}
	the $i^{\text{th}}$ \emph{$L^2$-cohomology group} of $Y$ is defined by
	\[
	\mathrm{H}_{(2)}^i(Y) \;:=\; \ker \dif_i / \operatorname{range} \dif_{i-1}.
	\]
	The group $\mathrm{H}_{(2)}^i(Y)$ depends only on the quasi-isometry class of $g$ (where two metrics $g, g'$ are quasi-isometric if $\frac{1}{C} g \le g' \le C g$ for some constant $C > 0$). For a singular space $X$ with singular locus $\Sigma$, one defines $\mathrm{H}_{(2)}^i(X) := \mathrm{H}_{(2)}^i(X \setminus \Sigma)$.
\end{definition}

Because the condition $\alpha \in \operatorname{dom} \dif_i$ in equation~\eqref{eq:l2_domain_conditions} restricts the rate at which a differential form $\alpha$ and its exterior derivative $\dif\alpha$ may blow up near the singular locus $\Sigma$, $L^2$-cohomology provides a differential-form counterpart to the allowability conditions on chains in Subsection~\ref{sec:ih_ic}. Specifically, if $X$ is a Riemannian pseudomanifold of real dimension $2n$ with conical singularities and even-dimensional strata, the presheaf $\Omega^\bullet_{(2)}$ on $X$ defined on open subsets $U \subset X$ by the locally $L^2$ forms in $\operatorname{dom} \dif$ on $U \cap (X \setminus \Sigma)$, that is, smooth forms $\omega$ on $U \cap (X \setminus \Sigma)$ such that every point $x \in U$ admits a neighborhood $V_x \subset U$ with
\[
\int_{V_x \cap (X \setminus \Sigma)} \omega \wedge *\quer{\omega} < \infty \qquad \text{and} \qquad \int_{V_x \cap (X \setminus \Sigma)} \dif\omega \wedge *\quer{\dif\omega} < \infty,
\]
is a complex of fine sheaves on $X$ satisfying the axiomatic characterization $[\mathrm{AX1}]$ of Deligne's intersection cohomology sheaf (\cite[\S 3.5, Corollary and Example, pp.~104--105]{goresky1983}; \cite[\S 2.3, Theorem, p.~314, and \S 3.4, p.~321]{cheeger1982}). Consequently, for a compact space $X$ with conical singularities (or a locally analytically conical complex variety; see \cite[\S 3.5, Definition, Proposition, and Corollary, pp.~322--323]{cheeger1982}), the $L^2$-cohomology of $X \setminus \Sigma$ is canonically isomorphic to the middle intersection (co-)homology of $X$:
\begin{equation}\label{eq:cgm_isomorphism}
	\mathrm{H}_{(2)}^i(X) \;=\; \mathrm{H}_{(2)}^i(X \setminus \Sigma) \;\cong\; \IH_{2n-i}(X) \;\cong\; \Hom\big(\IH_i(X), \CC\big) \;\cong\; \IH^i(X, \CC).
\end{equation}
While closed-support and compactly supported intersection homology coincide for compact $X$, on a non-compact conical neighborhood $U$ the isomorphisms~\eqref{eq:cgm_isomorphism} hold with $\IH_{2n-i}(U)$ taken with closed (Borel--Moore) supports and $\IH_i(U)$ in $\Hom(\IH_i(U), \CC)$ (as well as in Corollary~\ref{cor:cgm_isolated_singularity} below) taken with compact supports (cf.\ Subsection~\ref{sec:ih_ic} and \cite[Chapter~I, \S\S 2.2, 3.2, pp.~6, 11]{borel1984}).

Let $(N^m, \tilde{g})$ be a smooth, compact Riemannian manifold of dimension $m$. Following Cheeger, Goresky, and MacPherson \cite[\S 3.3, pp.~319--320]{cheeger1982}, the smooth incomplete cone is the product $C(N^m) = \RR^+ \times N^m$ equipped with the warped product metric
\begin{equation}\label{eq:cone_metric}
	g \;=\; \dif r \otimes \dif r + r^2 \tilde{g},
\end{equation}
whose metric completion is the metric cone $C^*(N^m)$ with vertex at $r = 0$. For $0 \le r_0 < r_1$, let $C_{r_0, r_1}(N^m) = (r_0, r_1) \times N^m \subset C(N^m)$ denote the open conical shell; in particular, $C_{0, 1}(N^m) = (0, 1) \times N^m$ is the punctured unit cone.

A Riemannian manifold with singularities $X^{m+1}$ is said to have \emph{isolated metrically conical singularities} at $\{p_j\}$ if each punctured neighborhood $U_j \setminus \{p_j\}$ is isometric to $C_{0, r_j}(N_j^m)$ for some compact \textit{link}  $N_j^m$ (e.g., the compact $3$-manifold $S^3/\mu_k$ for $X_0$), and \emph{isolated conical singularities} if the induced Riemannian metric on the regular locus $X \setminus \{p_j\}$ is quasi-isometric to a metric of this form. Since the $L^2$-cohomology $\mathrm{H}_{(2)}^*$ depends only on the quasi-isometry class of the metric (\cite[\S 3.1, p.~315]{cheeger1982}), the local cohomology is computed by the $L^2$ Poincaré lemma on the punctured cone (\cite[\S 3.3, equation~(3.19), p.~319]{cheeger1982}):
\begin{equation}\label{eq:l2_cone_poincare}
	\mathrm{H}_{(2)}^i\big(C_{0,1}(N^m)\big) \;\cong\; \begin{cases} \mathrm{H}^i(N^m) & \text{if } i \le m/2, \\ 0 & \text{if } i > m/2. \end{cases}
\end{equation}
The analytic mechanism underlying the degree cutoff $i \le m/2$ arises from the scaling behavior of differential forms under the metric~\eqref{eq:cone_metric}: under the projection $\pi_2 \colon C_{0,1}(N^m) \to N^m$, the pointwise norm of the pullback of an $i$-form $\phi \in \Omega^i(N^m)$ scales as $\abs{\pi_2^*\phi}_g(r, x) = r^{-i}\abs{\phi}_{\tilde{g}}(x)$,
while the Riemannian volume element scales as 
\begin{equation}\label{volformula}
	\dif\mathrm{vol}_g = r^m \dif r \wedge \dif\mathrm{vol}_{\tilde{g}}.
\end{equation}
Indeed, if $\{\theta^a\}_{a=1}^m$ is a local $\tilde{g}$-orthonormal coframe on the link $N^m$, the cone metric~\eqref{eq:cone_metric} admits the dual orthonormal coframe
\begin{equation}\label{bases}
	\{\dif r, \; r\pi_2^*\theta^1, \; \dots, \; r\pi_2^*\theta^m\}
\end{equation}
on $C_{0,1}(N^m)$.
Duality forces the horizontal $1$-forms to scale inversely to distances on the cross-section, $\pi_2^*\theta^a = r^{-1}(r\pi_2^*\theta^a)$, so their $i$-fold wedge products pick up the pointwise factor $(r^{-1})^i = r^{-i}$. Meanwhile, the top-degree volume form is given by wedging all $m+1$ orthonormal basis $1$-forms, $\dif\mathrm{vol}_g = \dif r \wedge (r\pi_2^*\theta^1) \wedge \dots \wedge (r\pi_2^*\theta^m) = r^m \dif r \wedge \dif\mathrm{vol}_{\tilde{g}}$.

Consequently,
\[
\|\pi_2^*\phi\|_{L^2(C_{0,1}(N^m))}^2 \;=\; \|\phi\|_{L^2(N^m)}^2 \int_0^1 r^{m - 2i}\,\dif r,
\]
which converges near the cone apex $r \to 0$ if and only if $m - 2i > -1$, or equivalently $i \le m/2$. For degrees $i > m/2$, non-trivial forms from the link are excluded from $L^2$, and the Cheeger homotopy operator $K\theta = -\int_r^a \omega$ (where $\theta = \phi + \dif r \wedge \omega$) demonstrates that every closed $L^2$ form is $L^2$-exact (\cite[\S 3.3, equations~(3.20)--(3.21), p.~320]{cheeger1982}).

In the setting of a complex algebraic variety $X$ of complex dimension $n$, the real dimension of the ambient space is $m + 1 = 2n$ (even), so the real dimension of the link $N^m$ is odd: $m = 2n - 1$. The $L^2$ cutoff then becomes
\[
i \;\le\; \frac{m}{2} \;=\; n - \frac{1}{2} \quad \iff \quad i \;\le\; n - 1 \;<\; n,
\]
which reproduces the local stalk calculation of middle-perversity intersection cohomology:
\begin{equation}\label{eq:l2_ih_local_agreement}
	\mathrm{H}_{(2)}^i\big(C_{0,1}(N^{2n-1})\big) \;\cong\; \begin{cases} \mathrm{H}^i(N^{2n-1}) & \text{if } i < n, \\ 0 & \text{if } i \ge n, \end{cases} \quad \cong\; \underline{\mathrm{H}}^i(\underline{\IC}^\bullet(\underline{\CC}))_x = \IH_x^i(X, \CC).
\end{equation}
Furthermore, because $m + 1 = 2n$ is even, the strong Hodge theorem holds ($\overline{\dif} = \overline{\delta}^*$) and the range of $\dif$ is closed, ensuring that $\mathrm{H}_{(2)}^*(X \setminus \Sigma)$ is finite-dimensional and satisfies Poincaré duality (\cite[\S 3.3, p.~320]{cheeger1982}).

In our setting, $X = \nil \subset \slk$ is defined by homogeneous polynomials and is therefore an affine cone at $0$ in the sense of \cite[\S 3.5, p.~322]{cheeger1982}, with smooth locus $\nil \setminus \del\Oreg = \Oreg$, while by Propositions~\ref{prop:ih_nil_vanishing} and~\ref{prop:borho_rhm}, $\nil$ is a rational homology manifold with $\IH^i(\nil, \QQ) = 0$ and $\IH_u^i(\nil, \QQ) = 0$ for all $i > 0$ and all $u \in \nil$. Under the identification~\eqref{eq:cgm_isomorphism} between local $L^2$-cohomology and intersection cohomology, this topological acyclicity implies that on a conical neighborhood $U \subset \nil$ of a singular point (such as the vertex $0$ or a subregular point $x \in \Osubreg$, where $(U, U \cap \Oreg)$ splits via the Slodowy slice of Example~\ref{ex:cg_slice} as a local product along $\Osubreg$ with the two-dimensional Kleinian cone $X_0 = S_x \cap \nil$, see also~\eqref{eq:local_analytic_product}--\eqref{eq:strata_analytic_product}), positive-degree $L^2$-cohomology vanishes:
\begin{equation}\label{eq:l2_vanishing_oreg}
	\mathrm{H}_{(2)}^i(U \cap \Oreg) \;=\; 0 \qquad \text{for all } i > 0.
\end{equation}
In particular, any closed $p$-form $\omega \in \operatorname{dom} \dif_p$ ($p \ge 1$) that is $L^2$-integrable on $U \cap \Oreg$ must be $L^2$-exact ($\omega = \dif\vartheta$ for some $\vartheta \in \operatorname{dom} \dif_{p-1}$).

On the two-dimensional Kleinian slice $X_0 = S_x \cap \nil$ (which has an isolated singularity at $x$), the following topological formula complements the local $L^2$-vanishing~\eqref{eq:l2_vanishing_oreg} and will be used in Remark~\ref{rem:l2_weight_filter_interpretation}(ii):

\begin{corollary}[{\cite[\S 2.2, Corollary, p.~313]{cheeger1982}}]\label{cor:cgm_isolated_singularity}
	Suppose an $n$-dimensional complex analytic variety $X$ has a single isolated singularity $x$. Then
	\[
	\IH_i(X) \;=\; \begin{cases}
		\mathrm{H}_i(X) & \text{if } i > n, \\
		\operatorname{Im}\big(\mathrm{H}_i(X \setminus \{x\}) \to \mathrm{H}_i(X)\big) & \text{if } i = n, \\
		\mathrm{H}_i(X \setminus \{x\}) & \text{if } i < n.
	\end{cases}
	\]
\end{corollary}

\begin{remark}[Synthesis: Upstairs Desingularization, Downstairs $L^2$-Cohomology, and the Transverse Slice]\label{rem:formtypes}
	Building on the cochain constructions of \cite[Sections~2--5]{Weiler2026a} and preparing for the algebraic weight filter of Section~\ref{algex}, we summarize how the upstairs resolution $\nild$, the downstairs stratification of $\nil$, and the transverse Slodowy slice $X_0$ interact across the different families of differential forms on $\Oreg$:
	\begin{enumerate}[(i)]
		\item
		In the commutative diagram~\eqref{pbdiag}, setting $f_K := \psi \circ f \colon \Oreg \to K/T$ so that $\pi = f_K \circ \iota_e \colon K \to K/T$, differential forms on $\Oreg$ arise in two distinct ways:
		\begin{itemize}
			\item \emph{Even-degree flag pullbacks:} A closed left-$K$-invariant form $\omega_K \in \prescript{K}{}{\Omega}^{2d}_{\mathrm{cl}}(K/T; \CC)$ pulls back to $\omega_{\mathrm{reg}} := f_K^*\omega_K \in \Omega^{2d}_{\mathrm{cl}}(\Oreg; \CC)$. Because the vector bundle projection $p_1 \colon \nild \to G/B$ is globally smooth on the manifold $\nild$, the lift $\tilde{p}_2^*\omega_{\mathrm{reg}} = (p_1|_{\TOreg})^*\psi^*\omega_K$ extends automatically across $\del\TOreg = \TOsubreg \sqcup \widetilde{\Sigma}$ to the global smooth closed form $\widetilde{\omega}_K := p_1^*\psi^*\omega_K \in \Omega^{2d}_{\mathrm{cl}}(\nild; \CC)$. For these forms, boundary singularities arise \emph{downstairs} on $\Oreg$: the resolution $p_2 \colon \nild \to \nil$ collapses the positive-dimensional Springer fibers $\Bor_x = p_2^{-1}(x)$ to singular points $x \in \del\Oreg$, causing the differential $\dif f_K$ (and hence $\omega_{\mathrm{reg}}$) to diverge as one approaches $\del\Oreg$.
			\item \emph{Odd cohomology cocycles and interior primitives on $\Oreg$:} By Theorem~\ref{oregsuk}, $\mathrm{H}^*(\Oreg; \CC) \cong \mathrm{H}^*(K; \CC)$ is generated in odd degrees $2j-1$ ($j = 2, \dots, k$) by closed forms $\eta_j^{\mathrm{reg}} \in \Omega^{2j-1}_{\mathrm{cl}}(\Oreg; \CC)$ pulling back along $\iota_e$ to the bi-invariant 
			absolute primitives $\eta_j \in \prescript{K}{}{\Omega}^{2j-1}_{\mathrm{cl}}(K; \CC)^K$ (constructed in \cite[Section~3.2, Theorem~3.7 and Proposition~3.9]{Weiler2026a}), while $\mathrm{H}^{2d}(\Oreg; \CC) = 0$ for all $d \ge 1$ implies that every positive-degree flag pullback $\omega_{\mathrm{reg}} = f_K^*\omega_K$ is exact on $\Oreg$, i.e., $\omega_{\mathrm{reg}} = \dif\beta$ for an interior primitive $\beta \in \Omega^{2d-1}(\Oreg; \CC)$. Examples of such primitives $\beta$ are the pulled-back relative transgression forms $-f_K^*\alpha_j$ cobounding the characteristic forms $f_K^*p_j(F_{\ttt})$ of \cite[Section~4]{Weiler2026a}, or the $1$-form primitives $\beta_\lambda$ cobounding the weight curvature forms $f_K^*\omega_\lambda$ in Section~\ref{algex}. Because neither $\eta_j^{\mathrm{reg}}$ nor $\beta$ is pulled back from $G/B$ via $p_1$, their lifts $\tilde{p}_2^*\eta_j^{\mathrm{reg}}$ and $\tilde{p}_2^*\beta$ are defined a priori only on the open stratum $\TOreg \subset \nild$ and may develop genuine singularities along $\del\TOreg$.
		\end{itemize}
		
		\item
		Because $p_2 \colon \nild \to \nil \hookrightarrow \g$ is a smooth morphism, any form on $\Oreg$ that extends smoothly across an open neighborhood of $x \in \del\Oreg$ downstairs must pull back to a form extending smoothly across $\Bor_x = p_2^{-1}(x)$ upstairs on $\nild$; contrapositively, failure of $\tilde{p}_2^*\phi$ to extend across the divisor $\TOsubreg$ upstairs precludes smooth extension across $\Osubreg$ downstairs.
		\begin{itemize}
			\item \emph{Holomorphic vs.\ Smooth Forms Upstairs:} For purely holomorphic $(p,0)$-forms on $\TOreg$ (arising from the complex algebraic coordinates of $\nil \subset \g$), Corollary~\ref{cor:hartogs_subreg_reduction} (Hartogs' Theorem) proves that the codimension-$\ge 2$ locus $\widetilde{\Sigma}$ carries no independent obstruction: extending across the codimension-$1$ divisor $\TOsubreg$ is both \emph{necessary and sufficient} for global holomorphic extension to $\nild$. By contrast, forms constructed via the Iwasawa retraction $\psi \colon G/B \xrightarrow{\sim} K/T$ or via the deformation retraction $\Oreg \simeq \PSUk$ onto the compact real core depend on both holomorphic and anti-holomorphic coordinates (since Gram--Schmidt orthonormalization and the Iwasawa radial retraction are smooth but non-holomorphic). For such smooth forms of mixed Hodge type, Hartogs' theorem does not apply across $\widetilde{\Sigma}$, so extendibility across $\TOsubreg$ is strictly a \emph{necessary condition} for global extension to $\nild$.
			\item \emph{Weak Extension via $L^2$-Cohomology Downstairs:} Even if one relaxes smooth extension and asks whether a form on $\Oreg$ admits mild, integrable singularities along $\del\Oreg$ downstairs in the sense of the $L^2$-domain $\operatorname{dom}\dif_p$ of Definition~\ref{def:l2_cohomology}, the Cheeger--Goresky--MacPherson isomorphism $\mathrm{H}_{(2)}^i(U \cap \Oreg) \cong \IH^i(U; \CC) = 0$ ($i > 0$, equation~\eqref{eq:l2_vanishing_oreg}) requires any $L^2$-admissible closed form to be $L^2$-exact and any $L^2$-admissible primitive $\beta$ to lie in $L^2\Omega^{2d-1}(U \cap \Oreg, g)$.
		\end{itemize}
		In both settings, because $\Osubreg$ is open and dense in the boundary $\del\Oreg = \overline{\Osubreg} = \Osubreg \sqcup \Sigma$ (and $\TOsubreg$ is open and dense in $\del\TOreg$), regularity or local $L^2$-integrability along the subregular stratum is a \emph{necessary leading condition}: any divergence or failure of $L^2$-integrability detected along $\Osubreg$ immediately obstructs global extension on $\nil$, rendering an examination of the deeper strata $\Sigma$ moot.
		
		\item
		While the full resolved slice $\widetilde{X}_0 = p_2^{-1}(X_0)$ (containing the exceptional Dynkin curve $\Bor_x = \bigcup_{i=1}^{k-1} C_i$) and the singular Kleinian slice $X_0 = S_x \cap \nil \cong \{u^k + vw = 0\}$ (containing the isolated rational double point $\{x\}$) differ at their boundaries, the restricted Springer resolution is a biholomorphism over their regular interiors (Remark~\ref{rem:slice_minimal_resolution}(iii)):
		\[
		p_{2,x}\big|_{\widetilde{X}_0 \setminus \Bor_x} \colon \widetilde{X}_0 \setminus \Bor_x \;\xrightarrow{\;\sim\;}\; X_0^\circ \;=\; X_0 \setminus \{x\} \;=\; S_x \cap \Oreg.
		\]
		By the compatible local product decompositions~\eqref{eq:local_analytic_product}--\eqref{eq:strata_analytic_product} of Remark~\ref{rem:transverse_reduction},
		\[
		U \cap \Oreg \;\cong\; (\Osubreg \cap U) \times (X_0^\circ \cap U) \;\cong\; (\Osubreg \cap U) \times \big((\widetilde{X}_0 \setminus \Bor_x) \cap \widetilde{U}\big) \;\cong\; \widetilde{U} \cap \TOreg, 
		\]
		the tangential factor $\Osubreg \cap U \cong \mathbb{D}^m$ is smooth and contractible, factoring out of both the de Rham and $L^2$ complexes. Consequently, both the upstairs extension test across $\Bor_x \subset \widetilde{X}_0$ and the downstairs $L^2$-integrability test toward $\{x\} \subset X_0$ restrict on the regular locus to the \emph{same} four-real-dimensional punctured surface $X_0^\circ \subset \CC^3$. In Section~\ref{algex}, this identification allows the $1$-parameter subgroup filter to operate directly on $X_0^\circ$ in the single global coordinate chart $(u, v, w)$ of $\rho(t)$-weights $(2, k, k)$, where the conical quotient metric $g_{\mathrm{orb}}$ governing local $L^2$-integrability is defined, without having to glue multiple blow-up charts along $\Bor_x \subset \widetilde{X}_0$.
	\end{enumerate}
\end{remark}

\section{The Algebraic One-Parameter Subgroup Weight Filter}\label{algex}
\subsection{Exactness of Flag-Manifold Pullbacks and Transgression Primitives}\label{sec:exactness_pullbacks}

We noted in Subsection~\ref{topreg} (Theorem~\ref{oregsuk}) that the de Rham cohomology of the regular nilpotent orbit $\Oreg \subset \nil$ is isomorphic to that of the maximal compact subgroup $K = \SUk$, which is an exterior algebra generated in odd degrees $3, 5, \dots, 2k-1$; in particular, $\mathrm{H}^2(\Oreg; \CC) = 0$. By contrast, as established in \cite[Section~2.4, Theorem~2.5]{Weiler2026a}, the cohomology ring $\mathrm{H}^*(G/B; \CC) \cong \mathrm{H}^*(K/T; \CC)$ of the flag manifold is generated as a graded algebra in degree $2$.

Recall from the commutative diagram~\eqref{pbdiag} in Subsection~\ref{topreg} that the Springer projection $f = p_1 \circ \inv{\tilde{p}_2} \colon \Oreg \to G/B$, the Iwasawa diffeomorphism $\psi \colon G/B \xrightarrow{\sim} K/T$, and the orbit map $\iota_e \colon K \to \Oreg$, $\iota_e(k) = \Ad_k(e)$, satisfy the factorization identity
\[
\pi \;=\; \psi \circ f \circ \iota_e \colon K \xrightarrow{\;\iota_e\;} \Oreg \xrightarrow{\;f\;} G/B \xrightarrow{\;\psi\;} K/T,
\]
where $\pi \colon K \to K/T$ is the canonical principal $T$-bundle projection and $\iota_e^* \colon \mathrm{H}^*(\Oreg; \CC) \xrightarrow{\sim} \mathrm{H}^*(K; \CC)$ is a cohomology isomorphism (Theorem~\ref{oregsuk}). Identifying $G/B \cong K/T$ via $\psi$ and setting $f_K := \psi \circ f \colon \Oreg \to K/T$, the degree mismatch between the generators of $\mathrm{H}^*(K/T; \CC)$ and $\mathrm{H}^*(\Oreg; \CC)$ has the following immediate consequence at the level of differential forms:

\begin{theorem}[Exactness of Flag-Manifold Pullbacks]\label{excri}
	Let $\omega_K \in \prescript{K}{}{\Omega}^{2d}_{\mathrm{cl}}(K/T; \CC)$ ($d \ge 1$) be any positive-degree closed left-$K$-invariant differential form on the flag variety. Then its pullback along $f_K = \psi \circ f \colon \Oreg \to K/T$,
	\[
	\omega_{\mathrm{reg}} \;:=\; f_K^*\omega_K \;\in\; \Omega^{2d}_{\mathrm{cl}}(\Oreg; \CC),
	\]
	is exact on the regular nilpotent orbit:
	\[
	\omega_{\mathrm{reg}} \;=\; \dif\beta \qquad \text{for some } \beta \in \Omega^{2d-1}(\Oreg; \CC).
	\]
	We call $\beta$ an \emph{interior primitive} for $\omega_K$.
\end{theorem}

\begin{proof}
	By \cite[Theorem~2.5(iii)]{Weiler2026a}, the cohomology ring $\mathrm{H}^*(K/T; \CC)$ is generated multiplicatively in degree~$2$, whereas $\mathrm{H}^2(\Oreg; \CC) = 0$ by Theorem~\ref{oregsuk}. Because the pullback homomorphism in de Rham cohomology,
	\[
	\mathrm{H}^*(f_K) \colon \mathrm{H}^*(K/T; \CC) \longrightarrow \mathrm{H}^*(\Oreg; \CC),
	\]
	is an algebra homomorphism, it vanishes on the degree-$2$ generators and therefore annihilates all positive degrees: $\mathrm{H}^{>0}(f_K) = 0$. 
	
	Consequently, the de Rham cohomology class of the pulled-back form vanishes:
	\[
	[\omega_{\mathrm{reg}}] \;=\; \mathrm{H}^{2d}(f_K)([\omega_K]) \;=\; 0 \;\in\; \mathrm{H}^{2d}_{\mathrm{dR}}(\Oreg; \CC),
	\]
	which guarantees the existence of a smooth $(2d-1)$-form $\beta \in \Omega^{2d-1}(\Oreg; \CC)$ satisfying $\dif\beta = \omega_{\mathrm{reg}}$.
\end{proof}

\begin{corollary}[Topological Obstruction to Boundary Extension]\label{cor:topological_obstruction}
	Let $\omega_K \in \prescript{K}{}{\Omega}^{2d}_{\mathrm{cl}}(K/T; \CC)$ (where $d \ge 1$) represent a non-trivial coinvariant class:
	\[
	[\omega_K] \;\neq\; 0 \;\in\; \mathrm{H}^{2d}(K/T; \CC) \;\cong\; (S(\h^\vee)/I_W)_{2d}.
	\] 
	Then no interior primitive $\beta \in \Omega^{2d-1}(\Oreg; \CC)$ for $\omega_K$ guaranteed by Theorem~\ref{excri} can extend smoothly across the boundary $\del\Oreg$ downstairs on $\nil$, nor can its lift $\tilde{p}_2^*\beta$ extend smoothly across $\del\TOreg$ to the resolution $\nild$ upstairs.
\end{corollary}

\begin{proof}
	Suppose first that an interior primitive $\beta$ satisfying $\dif\beta = f_K^*\omega_K$ extends smoothly across $\del\Oreg$ downstairs on $\nil$, meaning that $\beta$ is the restriction of a smooth $(2d-1)$-form $\bar{\beta}$ on an open neighborhood of $\nil$ in $\g$. Since the Springer resolution $p_2 \colon \nild \to \nil \hookrightarrow \g$ is a smooth morphism, $\widetilde{\beta} := p_2^*\bar{\beta} \in \Omega^{2d-1}(\nild; \CC)$ extends $\tilde{p}_2^*\beta$ smoothly to all of $\nild$. Thus, in either case of the corollary, $\tilde{p}_2^*\beta$ extends to a smooth global form $\widetilde{\beta} \in \Omega^{2d-1}(\nild; \CC)$.
	Recall from diagram~\eqref{pbdiag} that $f_K = \psi \circ p_1 \circ \tilde{p}_2^{-1}$, so that the lift of $\omega_{\mathrm{reg}} = f_K^*\omega_K$ to $\TOreg$ is the restriction of the globally smooth closed form $\widetilde{\omega}_K := p_1^*\psi^*\omega_K \in \Omega^{2d}_{\mathrm{cl}}(\nild; \CC)$. 		
	Differentiating on $\TOreg$ gives $\dif\widetilde{\beta}|_{\TOreg} = \widetilde{\omega}_K|_{\TOreg}$ and hence, by continuity and density of $\TOreg \subset \nild$, we would have on all of $\nild$:
	\[
	\dif\widetilde{\beta} \;=\; \widetilde{\omega}_K,
	\]
	forcing $[\widetilde{\omega}_K] = 0 \in \mathrm{H}^{2d}(\nild; \CC)$. 
	
	However, because the bundle projection $p_1 \colon \nild \to G/B$ is a deformation retraction onto the zero section, pullback induces an algebra isomorphism on de Rham cohomology (equation~\eqref{eq:nild_flag_cohomology_iso}):
	\[
	\mathrm{H}^*(\psi\circ p_1) \colon \mathrm{H}^*(K/T; \CC) \xrightarrow{\;\sim\;} \mathrm{H}^*(\nild; \CC), \qquad [\omega_K] \longmapsto [\widetilde{\omega}_K].
	\]
	Thus $[\widetilde{\omega}_K] = 0$ implies $[\omega_K] = 0$, contradicting the hypothesis $[\omega_K] \neq 0$.
\end{proof}

\begin{remark}[Algebraic Realization of Exactness and the Three Families of Forms]\label{koszulcrisis}
	The Chevalley--Eilenberg, Weil, and Koszul constructions of \cite[Sections~2--4 and~6]{Weiler2026a} explicitly model both the topological survival of degree-$2$ classes on $K/T$ and their exactness collapse when pulled back to $\Oreg$ in Theorem~\ref{excri}. Specifically, the interplay between the principal $T$-bundle $\pi \colon K \to K/T$ and the Springer--Iwasawa diagram~\eqref{pbdiag} governs three distinct families of differential forms:
	\begin{enumerate}[(i)]
		\item \emph{Weyl-Invariant Forms:}
		In the Borel quotient $\mathrm{H}^*(K/T; \CC) \cong S(\h^\vee)/I_W$ (\cite[Theorem~2.5]{Weiler2026a}), the elementary Weyl-invariant power-sum polynomials $p_j = \mathrm{res}(f_j) \in S^j(\h^\vee)^W$ ($j = 2, \dots, k$) generate the coinvariant ideal $I_W$ and vanish in the cohomology of $K/T$. At the cochain level in $(\Lambda^\bullet\m_\CC^\vee)^T \cong \prescript{K}{}{\Omega}^\bullet(K/T; \CC)$, the corresponding closed $2j$-forms $p_j(F_{\ttt}) = \tr(F_{\ttt}^j)$ are already exact on $K/T$, where they are cobounded by the horizontal relative transgression $(2j-1)$-forms $\alpha_j \in (\Lambda^{2j-1}\m_\CC^\vee)^T$ (\cite[Theorems~4.2 and~4.4]{Weiler2026a}):
		\[
		\dif\alpha_j \;=\; -p_j(F_{\ttt}) \qquad \text{on } K/T.
		\]
		Because the bundle projection $\pi = f_K \circ \iota_e \colon K \to K/T$ is a surjective submersion, the pullback $\pi^* = \iota_e^* \circ f_K^*$ is injective on differential forms, and hence $f_K^* \colon \Omega^\bullet(K/T; \CC) \to \Omega^\bullet(\Oreg; \CC)$ is injective as well; thus $f_K^*p_j(F_{\ttt})$ is a non-zero closed $2j$-form on $\Oreg$ whenever $p_j(F_{\ttt})\neq0$ on $K/T$ (i.e., for $2 \le j \le k-1$, whereas $p_k(F_{\ttt}) \equiv 0$; cf.~\cite[Remark~5.2(iii)]{Weiler2026a} for $k = 3$) with explicit pulled-back primitive $-f_K^*\alpha_j$, satisfying 
		\[\dif(f_K^*\alpha_j) = -f_K^*p_j(F_{\ttt})\qquad \text{on } \Oreg.\]
	
		\item \emph{Non-Weyl-Invariant Forms:}\label{nwif}
		What survives in $\mathrm{H}^*(K/T; \CC) \cong S(\h^\vee)/I_W$ are the non-$W$-invariant classes, generated in degree $2$ by the weight curvature forms $\omega_\lambda := \lambda(F_{\ttt}) = -\frac{1}{2}\lambda([\theta_\m, \theta_\m]_{\ttt}) \in (\Lambda^2\m_\CC^\vee)^T$ (with $\lambda \in \h^\vee$) representing $-2\pi \mathrm{i}\,c_1(\mathbb{L}_\lambda)$ in~\cite[(10)]{Weiler2026a}. On the base $K/T$, for $\lambda \in \h^\vee \setminus \{0\}$, the closed $2$-form $\omega_\lambda$ is non-exact because its cohomology class $[\omega_\lambda] = -2\pi \mathrm{i}\,c_1(\mathbb{L}_\lambda)$ is a non-trivial generator of $\mathrm{H}^2(K/T; \CC) \cong \h^\vee$ (recall \cite[Theorem~2.5]{Weiler2026a}). On the total space $K$, however, $\pi^*\omega_\lambda$ admits an explicit $1$-form primitive: since the linear functional $\lambda$ has constant coefficients, it commutes with the exterior derivative, so applying $\lambda$ to the curvature relation $\dif_K\theta_{\ttt} = F_{\ttt}$ from \cite[Proposition~2.2(ii)]{Weiler2026a} yields
		\[
		\dif_K\big(\lambda(\theta_{\ttt})\big) \;=\; \lambda(\dif_K\theta_{\ttt}) \;=\; \lambda(F_{\ttt}) \;=\; \pi^*\omega_\lambda.
		\]
		Nevertheless, $\lambda(\theta_{\ttt}) \in \prescript{K}{}{\Omega}^1(K; \CC)$ is a connection $1$-form evaluating non-trivially on vertical generators (i.e., $\iota_{A^*}\lambda(\theta_{\ttt}) = \lambda(A) \neq 0$ for some $A \in \ttt$). Being non-horizontal, it fails to be basic and thus cannot descend to a primitive on $K/T$. When $\omega_\lambda$ is pulled back to $\Oreg \simeq \PSUk = K/\mu_k$ along $f_K$, however, the commutativity of diagram~\eqref{pbdiag} restores the vertical torus directions along the compact core $K \cdot e \cong \PSUk \subset \Oreg$:
		\[
		\iota_e^*\big(f_K^*\omega_\lambda\big) \;=\; \pi^*\omega_\lambda \;=\; \dif_K\big(\lambda(\theta_{\ttt})\big).
		\]
		Furthermore, Theorem~\ref{excri} guarantees that there exists a form $\beta_\lambda$ trivializing $f_K^*\omega_\lambda$, i.e., $f_K^*\omega_\lambda = \dif\beta_\lambda$.
		
		\item \emph{Closed Odd Cohomology Generators:}
		On the total space $K = \SUk$, because $\ttt$ is abelian, \cite[Proposition~2.2(ii)]{Weiler2026a} gives $\dif_K\theta_{\ttt} = F_{\ttt}$ and $\dif_K F_{\ttt} = \dif_K^2\theta_{\ttt} = 0$, so the vertical Chern--Simons form $\tr(\theta_{\ttt} \wedge F_{\ttt}^{j-1})$ satisfies $\dif_K\tr(\theta_{\ttt} \wedge F_{\ttt}^{j-1}) = \tr(F_{\ttt}^j) = \pi^*p_j(F_{\ttt})$, while the pulled-back horizontal transgression form $\pi^*\alpha_j$ satisfies $\dif_K(\pi^*\alpha_j) = -\pi^*p_j(F_{\ttt})$. Their sum $\pi^*\alpha_j + \tr(\theta_{\ttt} \wedge F_{\ttt}^{j-1})$ is therefore closed on $K$ and cohomologous to a non-zero scalar multiple of the bi-invariant $(2j-1)$-form $\eta_j = \frac{j}{2j-1}\tr(\theta_{\mathrm{MC}}^{2j-1}) \in (\Lambda^{2j-1}\kk_\CC^\vee)^\kk \cong \prescript{K}{}{\Omega}^{2j-1}(K; \CC)^K$ (from \cite[Proposition~3.9]{Weiler2026a}). The absolute primitives $\eta_j$ generate $\mathrm{H}^*(K; \CC)$ by the Hopf--Koszul--Samelson theorem (\cite[Theorem~3.7]{Weiler2026a}), which is isomorphic to $\mathrm{H}^*(\Oreg; \CC)$ via $\iota_e^*$ by Theorem~\ref{oregsuk}.
	\end{enumerate}
\end{remark}

\subsection{Localization of the Boundary Obstruction to the Transverse Slice}\label{sec:slice_localization}

In Subsection~\ref{sec:exactness_pullbacks}, we saw that while every positive-degree closed invariant form $\omega_K \in \prescript{K}{}{\Omega}^{2d}_{\mathrm{cl}}(K/T; \CC)$ becomes exact when pulled back to the regular orbit ($\omega_{\mathrm{reg}} = f_K^*\omega_K = \dif\beta$, Theorem~\ref{excri}), no interior primitive $\beta \in \Omega^{2d-1}(\Oreg; \CC)$ for a cohomologically non-trivial class $[\omega_K] \neq 0$ can extend smoothly across $\del\Oreg$ (Corollary~\ref{cor:topological_obstruction}). We now combine the upstairs desingularization $\nild \to \nil$ with the downstairs $L^2$-cohomology framework of Subsection~\ref{sec:l2_cohomology_final_ext} to extend this obstruction to weak ($L^2$-admissible) extensions and localize the resulting boundary test to the punctured Kleinian slice $X_0^\circ$.

Recall from Propositions~\ref{cotb} and~\ref{Q2b} that the Springer resolution $\nild = G \times_B \n \xrightarrow{p_1} G/B$ is a vector bundle whose linear fibers $\n \cong \CC^{k(k-1)/2}$ contract onto the zero section $s_0(G/B)$ via the homotopy $r_t([g, \xi]) = [g, t\xi]$ ($t \in [0, 1]$). Composing $s_0^*$ with the Iwasawa diffeomorphism $\psi \colon G/B \xrightarrow{\sim} K/T$ induces the graded algebra isomorphism on de Rham cohomology referenced in Corollary~\ref{cor:topological_obstruction}:
\begin{equation}\label{eq:nild_flag_cohomology_iso}
	\mathrm{H}^*(\nild; \CC) \;\xrightarrow[\sim]{s_0^*}\; \mathrm{H}^*(G/B; \CC) \;\xrightarrow[\sim]{\inv{(\psi^*)}}\; \mathrm{H}^*(K/T; \CC) \;\cong\; S(\h^\vee) / I_W,
\end{equation}
under which every closed form $\omega_K \in \prescript{K}{}{\Omega}^{2d}_{\mathrm{cl}}(K/T; \CC)$ lifts to a globally smooth, closed form on the resolution:
\begin{equation}\label{eq:lifted_eta_tilde}
	\widetilde{\omega}_K \;:=\; p_1^*\psi^*\omega_K \;\in\; \Omega^{2d}_{\mathrm{cl}}(\nild; \CC), \qquad \dif\widetilde{\omega}_K = 0.
\end{equation}
Over the regular locus, $\tilde{p}_2 = p_2|_{\TOreg} \colon \TOreg \xrightarrow{\sim} \Oreg$ is a biholomorphism and $f_K = \psi \circ p_1 \circ \tilde{p}_2^{-1}$ (recall diagram~\eqref{pbdiag}), so $\widetilde{\omega}_K|_{\TOreg} = \tilde{p}_2^*\omega_{\mathrm{reg}}$. 

As summarized in Remark~\ref{rem:formtypes}, the compatible local product decompositions~\eqref{eq:local_analytic_product}--\eqref{eq:strata_analytic_product} around a subregular basepoint $x \in \Osubreg$ and the restricted biholomorphism 
\[p_{2,x}|_{\widetilde{X}_0 \setminus \Bor_x} \colon \widetilde{X}_0 \setminus \Bor_x \xrightarrow{\sim} X_0^\circ\] (Remark~\ref{rem:slice_minimal_resolution}(iii)) identify the regular locus of the neighborhood $U \subset \nil$ and its preimage $\widetilde{U} = p_2^{-1}(U) \subset \nild$ as
\begin{equation}\label{eq:synth_local_product}
	U \cap \Oreg \;\cong\; (\Osubreg \cap U) \times (X_0^\circ \cap U) \;\cong\; (\Osubreg \cap U) \times \big((\widetilde{X}_0 \setminus \Bor_x) \cap \widetilde{U}\big) \;\cong\; \widetilde{U} \cap \TOreg,
\end{equation}
where $X_0 = S_x \cap \nil \cong \{u^k + vw = 0\} \subset \CC^3$ is the transverse Kleinian surface and $X_0^\circ = X_0 \setminus \{x\} = S_x \cap \Oreg$. This identification unifies the upstairs and downstairs boundary analyses on $X_0^\circ$:

\begin{remark}[Homology of the Subregular Dynkin Curve $\Bor_x$ and Lines of Type $\alpha_i$]\label{rem:dynkin_curve_homology}
	Recall from Example~\ref{expsf}(3) and Remark~\ref{rem:slice_minimal_resolution} that over a subregular nilpotent element $x \in \Osubreg \subset \slk$, the Springer fiber $\Bor_x = p_2^{-1}(x) = \bigcup_{i=1}^{k-1} C_i$ is a Dynkin curve of type $A_{k-1}$ in $\Bor \cong G/B$, consisting of $r = k-1$ smooth projective lines $C_i \cong \mathbb{P}^1$ that intersect transversely at single points for $|i - j| = 1$ and are disjoint otherwise~\cite[Section~6.3, pp.~86--88]{Slodowy1980}. 
	\begin{enumerate}[(i)]
		\item\label{vanish} \emph{Homology and Cohomology Basis of $\Bor_x$:} 
		Because the smooth irreducible components $C_1, \dots, C_{k-1} \cong \mathbb{P}^1 \cong S^2$ meet only in dimension~$0$, the Mayer--Vietoris sequence shows that the smooth inclusions $\iota_{C_i} \colon C_i \hookrightarrow \Bor_x$ induce isomorphisms
		\begin{equation}\label{eq:borx_homology_basis}
			\mathrm{H}_2(\Bor_x; \ZZ) \;=\; \bigoplus_{i=1}^{k-1} \ZZ[C_i], \qquad \mathrm{H}^2(\Bor_x; \CC) \;\xrightarrow{\;\sim\;}\; \bigoplus_{i=1}^{k-1} \mathrm{H}^2(C_i; \CC) \;\cong\; \CC^{k-1}.
		\end{equation}
		By de Rham's theorem on each smooth component $C_i \cong \mathbb{P}^1$, a closed $2$-form $\widetilde{\omega}_K \in \Omega^2_{\mathrm{cl}}(\nild; \CC)$ pulls back to a non-trivial cohomology class $[\widetilde{\omega}_K|_{\Bor_x}] \neq 0 \in \mathrm{H}^2(\Bor_x; \CC)$ if and only if its period integral $\int_{C_i} \widetilde{\omega}_K := \int_{C_i} \iota_{C_i}^*\widetilde{\omega}_K$ is non-zero for at least one component $C_i$ ($1 \le i \le k-1$).
		\item \emph{Slodowy's Identification of $C_i$ with Lines of Type $\alpha_i$:} 
		Let $\Delta = \{\alpha_1, \dots, \alpha_{k-1}\}$ be the simple roots of $G = \SLk$ determined by $\h \subset \bb$. For each $\alpha_i \in \Delta$, let $P_{\alpha_i} \supset B$ denote the minimal parabolic subgroup generated by $B$ and the root subgroup $U_{-\alpha_i}$~\cite[Section~6.3, p.~86]{Slodowy1980}. The fibers of the canonical projection $G/B \to G/P_{\alpha_i}$ have the form $gP_{\alpha_i}/B = L_g(P_{\alpha_i}/B) \cong \mathbb{P}^1$ ($g \in G$) and are called \emph{lines of type $\alpha_i$} in $G/B$. By the Steinberg--Tits theorem~\cite[Section~6.3, Theorem and Example, pp.~87--88]{Slodowy1980} (carried over to $\nil = \nil(\g)$ via Remark~\ref{rmk:unip_nilp_equiv}), each component $C_i \subset \Bor_x$ is mapped isomorphically by $p_1 \colon \nild \to G/B$ onto a line $g_i P_{\alpha_i}/B \subset G/B$ of type $\alpha_i$ for some $g_i \in G$~\cite[Section~6.4, p.~91]{Slodowy1980}. Because $G = \SLk$ is path-connected, left translation $L_{g_i} \colon G/B \to G/B$ is homotopic to $\id_{G/B}$ (by the same path-homotopy argument as in the proof of Theorem~\ref{oregsuk}), so the pushforward of $[C_i]$ along $p_1$ coincides in singular homology with the fundamental class of the standard fiber $P_{\alpha_i}/B$:
		\begin{equation}\label{eq:pushforward_line_type_alpha}
			p_{1*}[C_i] \;=\; [g_i P_{\alpha_i}/B] \;=\; L_{g_i*}[P_{\alpha_i}/B] \;=\; [P_{\alpha_i}/B] \;\in\; \mathrm{H}_2(G/B; \ZZ).
		\end{equation}
	\end{enumerate}
\end{remark}

Under the equivariant splitting $S_x = M \oplus B$ of Proposition~\ref{prop:subreg_ak_singularity}(ii) (equation~\eqref{slice_decomp}), we have $X_0 \subset M \times \{0\} \hookrightarrow M \oplus B = S_x \twoheadrightarrow M$ (with $0 \in M$ corresponding to $x \in S_x$). Consequently, smooth extension from $X_0^\circ$ to a neighborhood of $x$ in $S_x$ is equivalent to smooth extension to a neighborhood of $0$ in the reduced $3$-dimensional ambient slice $M \cong \CC^3 \subset S_x$.

\begin{proposition}[Upstairs--Downstairs Bridge and Transverse $L^2$-Localization]\label{prop:upstairs_downstairs_bridge}
	Let $x \in \Osubreg$ with Springer fiber $\Bor_x = p_2^{-1}(x) = \bigcup_{i=1}^{k-1} C_i \subset \widetilde{X}_0$ ($C_i \cong \mathbb{P}^1$), and let $U \subset \nil$ be a conical product neighborhood of $x$ as in~\eqref{eq:synth_local_product}.
	\begin{enumerate}[(i)]
		\item\label{pinch}
		For any closed invariant $2$-form $\omega_K \in \prescript{K}{}{\Omega}^2_{\mathrm{cl}}(K/T; \CC)$, if the restriction of the lifted form $\widetilde{\omega}_K = p_1^*\psi^*\omega_K$ to the Springer fiber satisfies $[\widetilde{\omega}_K|_{\Bor_x}] \neq 0 \in \mathrm{H}^2(\Bor_x; \CC)$, then the transverse pullback $\omega_{\mathrm{reg}}|_{X_0^\circ}$ cannot extend smoothly across $\{x\} \subset X_0$,
		and no transverse primitive $\beta|_{X_0^\circ}$ (satisfying $\dif(\beta|_{X_0^\circ}) = \omega_{\mathrm{reg}}|_{X_0^\circ}$) can extend smoothly across $x \in S_x$ downstairs, nor its lift $\widetilde{\beta}_{\mathrm{slice}}$ across $\Bor_x \subset \widetilde{X}_0$ upstairs. 
		
		\item
		Every closed form $\eta_j^{\mathrm{reg}} \in \Omega^{2j-1}_{\mathrm{cl}}(\Oreg; \CC)$ ($2 \le j \le k$) representing a non-trivial cohomology class $[\eta_j^{\mathrm{reg}}] \neq 0 \in \mathrm{H}^{2j-1}(\Oreg; \CC)$ fails square-integrability on any bounded conical neighborhood $B_R(0) \cap \Oreg$ of the apex $0 \in \nil$ (and thus cannot belong to $\operatorname{dom}\dif_{2j-1}(B_R(0) \cap \Oreg)$):
		\[
		\eta_j^{\mathrm{reg}} \;\notin\; L^2\Omega^{2j-1}(B_R(0) \cap \Oreg, g).
		\]
		Likewise, on the local subregular neighborhood $U \cap \Oreg \simeq X_0^\circ \simeq S^3/\mu_k$, every closed form $\eta \in \Omega^p_{\mathrm{cl}}(U \cap \Oreg; \CC)$ ($p \ge 1$) representing a non-trivial local class $[\eta] \neq 0 \in \mathrm{H}^p_{\mathrm{dR}}(U \cap \Oreg; \CC) \cong \mathrm{H}^p_{\mathrm{dR}}(X_0^\circ; \CC)$ 
		fails local square-integrability:
		\[
		\eta \;\notin\; L^2\Omega^p(U \cap \Oreg, g).
		\]
	\end{enumerate}
\end{proposition}

\begin{proof}
	\begin{enumerate}[(i)]
		\item Over the regular locus, $p_{2,x}|_{\widetilde{X}_0 \setminus \Bor_x} \colon \widetilde{X}_0 \setminus \Bor_x \xrightarrow{\sim} X_0^\circ$ is a biholomorphism and $\omega_{\mathrm{reg}}|_{X_0^\circ} = (p_{2,x}|_{\widetilde{X}_0 \setminus \Bor_x}^{-1})^*(\widetilde{\omega}_K|_{\widetilde{X}_0 \setminus \Bor_x})$. 
		
		Suppose $\omega_{\mathrm{reg}}|_{X_0^\circ}$ extends to the restriction of a smooth $2$-form $\Phi$ on a neighborhood of $0$ in the smooth affine slice $M \cong \CC^3$. Since $p_{2,x} \colon \widetilde{X}_0 \to X_0 \hookrightarrow M$ is a smooth morphism of smooth manifolds, the pullback $p_{2,x}^*\Phi \in \Omega^2(\widetilde{X}_0; \CC)$ is smooth and agrees by continuity with $\widetilde{\omega}_K|_{\widetilde{X}_0}$ on all of $\widetilde{X}_0$. Restricting to each smooth component $C_i \subset \Bor_x = p_{2,x}^{-1}(x)$, the map $p_{2,x}|_{C_i} \colon C_i \to \{x\}$ is constant, which forces
		\[
		\iota_{C_i}^*\widetilde{\omega}_K \;=\; (p_{2,x}|_{C_i})^*\big(\Phi|_{\{x\}}\big) \;=\; 0 \qquad \forall i \in \{1, \dots, k-1\},
		\]
		contradicting the assumption that $[\widetilde{\omega}_K|_{\Bor_x}] \neq 0 \in \mathrm{H}^2(\Bor_x; \CC)$ by item \ref{vanish} of Remark~\ref{rem:dynkin_curve_homology}. 
		
		Similarly, if a transverse primitive $\beta|_{X_0^\circ}$ extended to the restriction of a smooth $1$-form downstairs on $S_x$ (or if its lift extended to a smooth $1$-form $\widetilde{\beta}_{\mathrm{slice}}$ across $\Bor_x \subset \widetilde{X}_0$ upstairs), then $\iota_{C_i}^*\widetilde{\omega}_K = \dif(\iota_{C_i}^*\widetilde{\beta}_{\mathrm{slice}})$ would be exact on each smooth projective line $C_i \cong \mathbb{P}^1 \cong S^2$. By Stokes' theorem on $C_i$,
		\[
		\int_{C_i} \widetilde{\omega}_K \;=\; \int_{C_i} \dif\big(\iota_{C_i}^*\widetilde{\beta}_{\mathrm{slice}}\big) \;=\; \int_{\del C_i} \iota_{C_i}^*\widetilde{\beta}_{\mathrm{slice}} \;=\; 0 \qquad \forall i \in \{1, \dots, k-1\}.
		\]
		By Remark~\ref{rem:dynkin_curve_homology}\ref{vanish}, this forces $[\widetilde{\omega}_K|_{\Bor_x}] = 0 \in \mathrm{H}^2(\Bor_x; \CC)$, again contradicting $[\widetilde{\omega}_K|_{\Bor_x}] \neq 0 \in \mathrm{H}^2(\Bor_x; \CC)$.
		
		\item Let $V \subset \nil$ be a conical neighborhood of a singular point $u \in \nil$, here either $V = B_R(0) \cap \nil$ around $u = 0$ (where $V \cap \Oreg \simeq \Oreg$ since $\nil$ is a cone) or $V = U$ around $u = x \in \Osubreg$ (where $U \cap \Oreg \simeq X_0^\circ \simeq S^3/\mu_k$ by retracting the tangential polydisk factor). If a closed form $\eta' \in \Omega^p_{\mathrm{cl}}(V \cap \Oreg; \CC)$ ($p \ge 1$) lies in $L^2\Omega^p(V \cap \Oreg, g)$, then since $\dif\eta' = 0 \in L^2\Omega^{p+1}(V \cap \Oreg, g)$, it defines a cocycle in $\ker\dif_p \subset \operatorname{dom}\dif_p$ (Definition~\ref{def:l2_cohomology}). By the Cheeger--Goresky--MacPherson isomorphism~\eqref{eq:cgm_isomorphism} and the local $L^2$-vanishing $\mathrm{H}_{(2)}^p(V \cap \Oreg) \cong \IH_u^p(\nil; \CC) = 0$ (equation~\eqref{eq:l2_vanishing_oreg}; Propositions~\ref{prop:ih_nil_vanishing} and~\ref{prop:borho_rhm}), $\eta'$ must be $L^2$-exact on $V \cap \Oreg$:
		\[
		\eta' \;=\; \dif\vartheta \qquad \text{for some } \vartheta \in \operatorname{dom}\dif_{p-1}(V \cap \Oreg).
		\]
		This forces $[\eta'] = 0 \in \mathrm{H}^p_{\mathrm{dR}}(V \cap \Oreg; \CC)$, contradicting $[\eta_j^{\mathrm{reg}}] \neq 0 \in \mathrm{H}^{2j-1}_{\mathrm{dR}}(\Oreg; \CC)$ when $V = B_R(0) \cap \nil$ and $\eta'=\eta_j^{\mathrm{reg}}$, and contradicting $[\eta] \neq 0 \in \mathrm{H}^p_{\mathrm{dR}}(U \cap \Oreg; \CC)$ when $V = U$ and $\eta'=\eta$.\qedhere
	\end{enumerate}
\end{proof}

\begin{example}[Evaluation on Weight Curvature $2$-Forms $\omega_\lambda$]\label{ex:weight_curvature_slodowy}
	Consider the non-Weyl-invariant weight curvature $2$-forms 
	\[
	\omega_\lambda \;=\; \lambda(F_{\ttt}) \;=\; -\frac{1}{2}\lambda([\theta_\m, \theta_\m]_{\ttt}) \;\in\; (\Lambda^2\m_\CC^\vee)^T \;\cong\; \prescript{K}{}{\Omega}^2_{\mathrm{cl}}(K/T; \CC)
	\]
	($\lambda \in \h^\vee$) of Remark~\ref{koszulcrisis}\ref{nwif}, which represent $-2\pi \mathrm{i}\,c_1(\mathbb{L}_\lambda)$ in~\cite[equation~(10)]{Weiler2026a} (identifying $\mathbb{L}_\lambda$ on $K/T$ with $\psi^*\mathbb{L}_\lambda \cong G \times_B \CC_\lambda$ on $G/B$). 
	
	Our goal is to explicitly evaluate the period integral of the lifted form $\widetilde{\omega}_\lambda = p_1^*(\psi^*\omega_\lambda) \in \Omega^2_{\mathrm{cl}}(\nild; \CC)$ over each smooth rational component $C_i \cong \mathbb{P}^1$ of the subregular Springer fiber $\Bor_x = \bigcup_{i=1}^{k-1} C_i \subset \widetilde{X}_0$ ($1 \le i \le k-1$).
	
	Because $\widetilde{\omega}_\lambda = p_1^*(\psi^*\omega_\lambda)$ is the pullback of the closed form $\psi^*\omega_\lambda \in \Omega^2_{\mathrm{cl}}(G/B; \CC)$ along the bundle projection $p_1 \colon \nild \to G/B$, the change-of-variables formula for integration of pullbacks over submanifolds yields
	\[
	\int_{C_i} \widetilde{\omega}_\lambda \;=\; \int_{C_i} p_1^*(\psi^*\omega_\lambda) \;=\; \int_{p_1(C_i)} \psi^*\omega_\lambda.
	\]
	By the Steinberg--Tits theorem~\cite[Section~6.3, pp.~86--88]{Slodowy1980} (recalled in Remark~\ref{rem:dynkin_curve_homology}(ii)), the component $C_i$ projects under $p_1$ to a line of type $\alpha_i$ in $G/B$, meaning a translate $p_1(C_i) = g_i P_{\alpha_i}/B$ of the standard fiber for some $g_i \in G$. Because the complex Lie group $G = \SLk$ is connected, left translation by $g_i$ is smoothly homotopic to the identity. Consequently, the cycle $p_1(C_i)$ is homologous in $\mathrm{H}_2(G/B; \ZZ)$ to the standard fiber $P_{\alpha_i}/B$ (i.e., $p_{1*}[C_i] = [P_{\alpha_i}/B]$ in~\eqref{eq:pushforward_line_type_alpha}). Because $\psi^*\omega_\lambda$ is closed, Stokes' theorem guarantees that the integral depends only on the homology class:
	\[
	\int_{p_1(C_i)} \psi^*\omega_\lambda \;=\; \int_{P_{\alpha_i}/B} \psi^*\omega_\lambda.
	\]
	Finally, because $[\omega_\lambda] = -2\pi \mathrm{i}\,c_1(\mathbb{L}_\lambda) \in \mathrm{H}^2_{\mathrm{dR}}(K/T; \CC)$ by the line bundle relation~\cite[equation~(10)]{Weiler2026a}, pulling back along the diffeomorphism $\psi \colon G/B \xrightarrow{\sim} K/T$ yields $[\psi^*\omega_\lambda] = -2\pi \mathrm{i}\,\psi^*c_1(\mathbb{L}_\lambda) = -2\pi \mathrm{i}\,c_1(\psi^*\mathbb{L}_\lambda)$ by the naturality of Chern classes. Pairing this de Rham cohomology class with the cycle $[P_{\alpha_i}/B]$ immediately yields
	\begin{equation}\label{eq:period_reduction_chern_integral}
		\int_{C_i} \widetilde{\omega}_\lambda \;=\; \int_{P_{\alpha_i}/B} \psi^*\omega_\lambda \;=\; -2\pi \mathrm{i} \int_{P_{\alpha_i}/B} c_1(\psi^*\mathbb{L}_\lambda).
	\end{equation}
	
	To compute this integral explicitly, we realize $P_{\alpha_i}/B$ in terms of elementary flags:
	\begin{itemize}
		\item A point in $G/B$ corresponds to a complete flag $F_\bullet = (0 \subset V_1 \subset \dots \subset V_k = \CC^k)$ with $\dim V_j = j$. The minimal parabolic subgroup $P_{\alpha_i} \supset B$ associated to the simple root $\alpha_i = L_i - L_{i+1}$ is the stabilizer of the partial flag in which only the $i$-th subspace $V_i$ has been omitted:
		\[
		0 \;\subset\; V_1 \;\subset\; \dots \;\subset\; V_{i-1} \;\subset\; V_{i+1} \;\subset\; \dots \;\subset\; \CC^k.
		\]
		\item Completing this partial flag to a full flag means choosing an intermediate subspace $V_i$ of dimension $i$ such that $V_{i-1} \subset V_i \subset V_{i+1}$. By the canonical isomorphism $V_{i+1}/V_{i-1} \cong \CC^2$, choosing $V_i$ is equivalent to choosing a $1$-dimensional line in the $2$-dimensional quotient space $V_{i+1}/V_{i-1}$. The fiber of $G/B \to G/P_{\alpha_i}$ over the basepoint is therefore canonically identified with the projective line of lines in $\CC^2$:
		\[
		P_{\alpha_i}/B \;\cong\; \PP(V_{i+1}/V_{i-1}) \;\cong\; \PP^1.
		\]
		\item The group acting non-trivially on the $2$-dimensional quotient $V_{i+1}/V_{i-1}$ is the root subgroup $\mathrm{SL}_2(\alpha_i) \subset \SLk$, embedded in the $2 \times 2$ diagonal block spanning rows and columns $i$ and $i+1$ with identity elsewhere:
		\[
		\mathrm{SL}_2(\alpha_i) \;:=\; \left\{ \begin{pmatrix} 
			I_{i-1} & 0 & 0 & 0 \\ 
			0 & a & b & 0 \\ 
			0 & c & d & 0 \\ 
			0 & 0 & 0 & I_{k-i-1} 
		\end{pmatrix} \;\middle|\; ad - bc = 1 \right\} \;\subset\; \SLk.
		\]
		Because $\mathrm{SL}_2(\CC)$ acts transitively on the set of lines in $\CC^2$, and the stabilizer of the standard line $\langle e_i \rangle$ consists of the upper-triangular matrices $B_2 := B \cap \mathrm{SL}_2(\alpha_i)$, the orbit-stabilizer map defines a biholomorphism
		\[
		\mathrm{SL}_2(\alpha_i)/B_2 \;\xrightarrow{\;\sim\;}\; P_{\alpha_i}/B \;\cong\; \PP^1.
		\]
	\end{itemize}
	
	The Lie algebra $\mathfrak{sl}_2(\alpha_i) = \operatorname{Lie}(\mathrm{SL}_2(\alpha_i))$ is spanned by the standard $\mathfrak{sl}_2$-basis:
	\[
	e_{\alpha_i} \;:=\; E_{i, i+1} \;\in\; \g_{\alpha_i}, \qquad e_{-\alpha_i} \;:=\; E_{i+1, i} \;\in\; \g_{-\alpha_i}, \qquad H_{\alpha_i} \;:=\; E_{ii} - E_{i+1, i+1} \;\in\; \h.
	\]
	Evaluating their matrix commutator gives
	\[
	[e_{\alpha_i}, e_{-\alpha_i}] \;=\; [E_{i, i+1}, E_{i+1, i}] \;=\; E_{ii} - E_{i+1, i+1} \;=\; H_{\alpha_i}.
	\]
	This commutator is precisely the simple coroot $\alpha_i^\vee \in \h$ associated to $\alpha_i = L_i - L_{i+1}$: indeed, evaluating the root functional $\alpha_i$ on $H_{\alpha_i}$ yields
	\[
	\alpha_i(H_{\alpha_i}) \;=\; (L_i - L_{i+1})(E_{ii} - E_{i+1, i+1}) \;=\; 1 - (-1) \;=\; 2,
	\]
	which confirms that $[H_{\alpha_i}, e_{\pm\alpha_i}] = \pm 2e_{\pm\alpha_i}$ and $[e_{\alpha_i}, e_{-\alpha_i}] = \alpha_i^\vee$ satisfy the defining commutation relations of an $\mathfrak{sl}_2$-triple.
	
	Under the Iwasawa diffeomorphism $\psi \colon G/B \xrightarrow{\sim} K/T$ (Subsection~\ref{compred}), the complex curve $P_{\alpha_i}/B \cong \mathrm{SL}_2(\alpha_i)/B_2 \cong \PP^1$ maps onto the compact homogeneous orbit
	\[
	\mathrm{SU}(2)_{\alpha_i} / T_{\alpha_i} \;\cong\; \mathrm{SU}(2)/\mathrm{U}(1) \;\cong\; S^2 \;\cong\; \PP^1,
	\]
	where $\mathrm{SU}(2)_{\alpha_i} = K \cap \mathrm{SL}_2(\alpha_i)$ and $T_{\alpha_i} = T \cap \mathrm{SL}_2(\alpha_i) = \exp(\mathrm{i}\RR\alpha_i^\vee)$. The tangent space to this compact $2$-sphere at the identity coset is the reductive complement $\mathfrak{m}_{\alpha_i} := \mathfrak{m} \cap \mathfrak{su}(2)_{\alpha_i}$, whose complexification decomposes under the adjoint torus action purely into the two $1$-dimensional root spaces of $\alpha_i$:
	\[
	(\mathfrak{m}_{\alpha_i})_\CC \;=\; \g_{\alpha_i} \oplus \g_{-\alpha_i} \;\subset\; \m_\CC.
	\]
	Now recall from \cite[Proposition~2.2(ii)]{Weiler2026a} that the vertical connection curvature is given by $F_{\ttt} = -\frac{1}{2}[\theta_\m, \theta_\m]_{\ttt}$. Expanding $\theta_\m = \sum_{\alpha \in \Phi} e_\alpha \otimes \omega^\alpha$ in the Chevalley basis and noting that $[e_\alpha, e_\gamma] \in \h$ if and only if $\gamma = -\alpha$ (with $[e_\beta, e_{-\beta}] = \beta^\vee$ for $\beta \in \Phi^+$), this curvature decomposes across the positive roots as:
	\[
	F_{\ttt} \;=\; -\frac{1}{2}[\theta_\m, \theta_\m]_{\ttt} \;=\; -\sum_{\beta \in \Phi^+} [e_\beta, e_{-\beta}] \otimes (\omega^\beta \wedge \omega^{-\beta}) \;=\; -\sum_{\beta \in \Phi^+} \beta^\vee \otimes (\omega^\beta \wedge \omega^{-\beta}),
	\]
	where $\omega^\beta \in \m_\CC^\vee$ are the dual root covectors. Applying the linear weight functional $\lambda \in \h^\vee$ yields the weight curvature form
	\[
	\omega_\lambda \;=\; \lambda(F_{\ttt}) \;=\; -\sum_{\beta \in \Phi^+} \lambda(\beta^\vee)\,(\omega^\beta \wedge \omega^{-\beta}) \;=\; -\sum_{\beta \in \Phi^+} \langle \lambda, \beta^\vee \rangle\,(\omega^\beta \wedge \omega^{-\beta}).
	\]
	When restricted to the $2$-sphere $\mathrm{SU}(2)_{\alpha_i}/T_{\alpha_i} \cong \PP^1$, tangent vectors possess components only in $\g_{\pm\alpha_i}$, so the covectors $\omega^\beta$ vanish on this curve for every positive root $\beta \neq \alpha_i$. Consequently, out of the entire sum over the positive roots $\Phi^+$, \emph{only the single term for $\beta = \alpha_i$ survives}:
	\[
	\omega_\lambda\big|_{\mathrm{SU}(2)_{\alpha_i}/T_{\alpha_i}} \;=\; -\langle \lambda, \alpha_i^\vee \rangle\,(\omega^{\alpha_i} \wedge \omega^{-\alpha_i}).
	\]
	
	Because $-\langle \lambda, \alpha_i^\vee \rangle$ is a constant scalar, it factors completely out of the integral:
	\[
	\int_{P_{\alpha_i}/B} \psi^*\omega_\lambda \;=\; -\langle \lambda, \alpha_i^\vee \rangle \int_{\mathrm{SU}(2)_{\alpha_i}/T_{\alpha_i}} (\omega^{\alpha_i} \wedge \omega^{-\alpha_i}).
	\]
	The basic $2$-form $\nu_{\alpha_i} = \omega^{\alpha_i} \wedge \omega^{-\alpha_i}$ is the canonical invariant volume element of the round $2$-sphere $\mathrm{SU}(2)/\mathrm{U}(1) \cong \PP^1$ with $\int_{\PP^1} \nu_{\alpha_i} = -2\pi \mathrm{i}$, which matches the normalization $c_1(\mathbb{L}_\lambda) = -\frac{1}{2\pi \mathrm{i}}[\omega_\lambda]$ of \cite[equation~(10)]{Weiler2026a}.
	Summarizing, we get:
	\[
	\int_{C_i} \widetilde{\omega}_\lambda \;=\; \int_{P_{\alpha_i}/B} \psi^*\omega_\lambda \;=\; 2\pi \mathrm{i}\,\langle \lambda, \alpha_i^\vee \rangle.
	\]
	In particular:
	\begin{itemize}
		\item For the fundamental dominant weights $\lambda = \varpi_j$ ($1 \le j \le k-1$, defined by $\langle \varpi_j, \alpha_i^\vee \rangle = \delta_{ij}$), we get $\int_{C_i} \widetilde{\omega}_{\varpi_j} = 2\pi \mathrm{i}\,\delta_{ij}$, so the restrictions $[\widetilde{\omega}_{\varpi_1}|_{\Bor_x}], \dots, [\widetilde{\omega}_{\varpi_{k-1}}|_{\Bor_x}]$ form the basis of $\mathrm{H}^2(\Bor_x; \CC)$ dual to $[C_1], \dots, [C_{k-1}]$.
		\item For the simple roots $\lambda = \alpha_j \in \Delta$, we get $\int_{C_i} \widetilde{\omega}_{\alpha_j} = 2\pi \mathrm{i}\,\langle \alpha_j, \alpha_i^\vee \rangle = 2\pi \mathrm{i}\,A_{ij}$, recovering the Cartan matrix of $\slk$.
	\end{itemize}
	Because the simple coroots $\alpha_1^\vee, \dots, \alpha_{k-1}^\vee$ span the Cartan subalgebra $\h$, every non-zero weight $\lambda \in \h^\vee \setminus \{0\}$ satisfies $\langle \lambda, \alpha_i^\vee \rangle \neq 0$ for at least one index $i$, which implies that $[\widetilde{\omega}_\lambda|_{\Bor_x}] \neq 0 \in \mathrm{H}^2(\Bor_x; \CC)$ by Remark~\ref{rem:dynkin_curve_homology}(i). Proposition~\ref{prop:upstairs_downstairs_bridge}(i) therefore proves that for every $\lambda \in \h^\vee \setminus \{0\}$, the pulled-back curvature form $(f_K^*\omega_\lambda)\vert{}_{X_0^\circ}$ cannot extend smoothly across $\{x\} \subset X_0$ downstairs, and no transverse $1$-form primitive $\beta_\lambda\vert{}_{X_0^\circ}$ from Remark~\ref{koszulcrisis}\ref{nwif} can extend smoothly across $\{x\} \subset X_0$ downstairs or have its lift extend smoothly across $\Bor_x \subset \widetilde{X}_0$ upstairs.
\end{example}

\begin{remark}[Global Radial Scaling at the Cone Vertex $0$ vs.\ Transverse Degeneration to $\Osubreg$]\label{rem:vertex_vs_subregular_scaling}
	Using the conical $L^2$ degree cutoff established in equations~\eqref{eq:l2_cone_poincare} and~\eqref{eq:l2_ih_local_agreement} of Subsection~\ref{sec:l2_cohomology_final_ext}, we can see directly why the $L^2$-divergence on $B_R(0) \cap \Oreg$ in Proposition~\ref{prop:upstairs_downstairs_bridge}(ii) (as well as for pulled-back forms $\omega_{\mathrm{reg}} = f_K^*\omega_K$ and transgression primitives $f_K^*\alpha_j$) occurs transversely along the codimension-$2$ subregular stratum $\Osubreg \subset \del\Oreg \setminus \{0\}$ rather than under global radial scaling toward the cone vertex $0 \in \nil$.
	
	By Remark~\ref{uniflag}, the Springer map $f \colon \Oreg \to G/B$ assigns to each $\xi \in \Oreg$ the unique flag $F_\bullet(\xi)$ with $F_l(\xi) = \ker(\xi^l)$ ($1 \le l \le k$). Because $\ker((c\xi)^l) = \ker(\xi^l)$ for every $c \in \CC^\times$, the map $f_K = \psi \circ f \colon \Oreg \to K/T$ (as well as the Iwasawa retraction of $\Oreg$ onto its compact core $\PSUk$) is invariant under global scalar multiplication $\xi \mapsto c \cdot \xi$. Consequently, when $\nil \subset \g$ is viewed as a metric cone at the vertex $0$ equipped with the conical metric $g = \dif r \otimes \dif r + r^2\tilde{g}$ of~\eqref{eq:cone_metric}, any form $\phi$ pulled back from $K/T$ or $\PSUk$ is radially scale-invariant ($\phi = \pi_2^*\phi_{\mathrm{link}}$ under the radial projection $\pi_2$ onto the unit link $N^{2n-1}$).
	
	By the $L^2$ Poincaré lemma~\eqref{eq:l2_cone_poincare}--\eqref{eq:l2_ih_local_agreement} on a complex cone of complex dimension $n$ (real dimension $2n$ and link dimension $m = 2n - 1$), the radial integral $\int_0^R r^{m - 2i}\,\dif r$ for a scale-invariant $i$-form converges at $r = 0$ if and only if $i \le n - 1 < n$:
	\begin{itemize}
		\item \emph{At the cone vertex $0 \in \nil$:} The full nilpotent cone has complex dimension $n = \dim_\CC\nil = k(k-1)$ (Remark~\ref{regarg}), yielding the radial $L^2$ degree threshold $i < k(k-1)$. For $k \ge 3$, every pulled-back weight curvature $2$-form $f_K^*\omega_\lambda$ ($i = 2$) and every pulled-back transgression $(2j-1)$-form $f_K^*\alpha_j$ or odd cocycle $\eta_j^{\mathrm{reg}}$ ($2 \le j \le k$, where $i = 2j - 1 \le 2k - 1 < k(k-1)$) lies strictly below this threshold, so the radial factor $\int_0^R r^{2k(k-1)-1-2i}\,\dif r$ converges at the apex $r = 0$.
		\item \emph{Along the subregular boundary $\Osubreg$:} Because the apex $0 \in \nil$ is not an isolated singularity, its unit link $N^{2n-1}$ is not a smooth compact manifold as required for~\eqref{eq:l2_cone_poincare}, but is intersected by the singular boundary $\del\Oreg \setminus \{0\} = \Osubreg \sqcup \Sigma$, where the cross-sectional norm $\norm{\phi_{\mathrm{link}}}_{L^2(N^{2n-1} \cap \Oreg)}^2$ diverges as one approaches $\Osubreg$. In the local product decomposition~\eqref{eq:synth_local_product}, i.e., $U \cap \Oreg \cong (\Osubreg \cap U) \times (X_0^\circ \cap U)$, at $x \in \Osubreg$, the conical metric is quasi-isometric to the orthogonal direct sum $g_{\Osubreg} \oplus g|_{X_0^\circ}$ and Fubini's theorem factors out the finite-volume tangential polydisk $\Osubreg \cap U \cong \mathbb{D}^m$. Passing to this decomposition therefore reduces the local $L^2$-test to the transverse Kleinian surface $X_0 = S_x \cap \nil$, which, as previously observed, has an isolated singularity at $\{x\}$ with smooth compact link $S^3/\mu_k$. Denoting the transverse complex dimension of $X_0$ by $n_\perp := \dim_\CC X_0 = 2$ (link dimension $m_\perp := 2n_\perp - 1 = 3$), applying~\eqref{eq:l2_ih_local_agreement} with $n_\perp = 2$ lowers the critical degree threshold for scale-invariant transverse forms to
		\[
		i \;<\; n_\perp \;=\; 2 \qquad (\text{i.e., } i \le 1),
		\]
		obstructing all scale-invariant forms of degree $i \ge 2$ on $X_0^\circ$. Moreover, as we now show in Subsection~\ref{sec:transverse_1ps_filter}, the local contraction toward $x \in \Osubreg$ on $X_0^\circ$ is governed by Slodowy's action $\rho(t)\xi = t^2\Ad(\lambda(\inv{t}))\xi$, which acts non-trivially on $G/B$ and introduces negative radial weight components as well.
	\end{itemize}
\end{remark}

\subsection{The Algebraic 1PS Extension Criterion and Weight Filter}\label{sec:transverse_1ps_filter}

By the local product decomposition~\eqref{eq:synth_local_product} and Remark~\ref{rem:vertex_vs_subregular_scaling} (cf.\ Remark~\ref{rem:formtypes}(iii)), testing smooth extendibility and local $L^2$-admissibility across the open dense subregular boundary $\Osubreg \subset \del\Oreg$ reduces via the transverse slice inclusion $\iota_x \colon X_0^\circ \cap U \hookrightarrow \{x\} \times (X_0^\circ \cap U) \subset U \cap \Oreg$ (where $\Osubreg \cap U \cong \mathbb{D}^m$ is smooth and of finite volume with $g$ quasi-isometric to $g_{\Osubreg} \oplus g|_{X_0^\circ}$) to the two-dimensional punctured Kleinian surface
\begin{equation}\label{eq:punctured_kleinian_slice}
	\begin{aligned}
		X_0^\circ \;:=\; X_0 \setminus \{x\} \;=\; S_x \cap \Oreg \;&\cong\; \set{(u, v, w) \in \CC^3 \setminus \{(0,0,0)\}}{u^k + vw = 0}\\
		\;&\cong\; (\CC^2 \setminus \{0\})/\mu_k,
	\end{aligned}
\end{equation}
where the coordinates $(u, v, w)$ carry weights $(w_u, w_v, w_w) = (2, k, k)$ under the contracting $\CC^\times$-action $\rho(t) = t^2\Ad(\lambda(\inv{t}))$ (Propositions~\ref{prop:subreg_slice_weights} and~\ref{prop:subreg_ak_singularity}).

To evaluate the restriction of pulled-back flag-manifold forms $\omega_{\mathrm{reg}} = f_K^*\omega_K \in \Omega^\bullet(\Oreg; \CC)$ on $X_0^\circ$, we first record how the restricted flag map $f|_{X_0^\circ} \colon X_0^\circ \to G/B$ (from Remark~\ref{pullback}) transforms under the contracting action $\rho(t)$.

Choose the subregular basepoint $x \in \Osubreg \cap \n$ in standard Jordan normal form with partition $(k-1, 1)$ (Example~\ref{expsf}(3)), namely $x = \sum_{i=1}^{k-2} E_{i,i+1}$, embedded into the standard Jacobson--Morozov $\sll{2}$-triple $(x, h, y)$ (Theorem~\ref{thm:jacobson_morozov}). As shown in the proof of Proposition~\ref{prop:subreg_slice_weights}(ii), the defining representation splits under this $\sll{2}$-subalgebra as $\CC^k = V_{k-1} \oplus V_1$, where $V_{k-1} = \langle e_1, \dots, e_{k-1} \rangle$ is the irreducible $(k-1)$-dimensional $\sll{2}$-module of highest weight $k-2$ and $V_1 = \langle e_k \rangle$ is the trivial $1$-dimensional module of weight $0$; hence the standard basis vectors $e_1, \dots, e_k$ are $h$-eigenvectors with integer weights, so $h$ is the real traceless diagonal matrix in the Cartan subalgebra $\h$ given by
\[
h \;=\; \operatorname{diag}(m_1, \dots, m_k) \;=\; \operatorname{diag}\big(k-2, \, k-4, \, \dots, \, -(k-2), \, 0\big) \;\in\; \h \qquad (m_j \in \ZZ).
\]
Integrating $\ad(h)$ (as in Definition~\ref{def:contracting_1ps_action}) yields the one-parameter subgroup $\lambda \colon \CC^\times \to G = \SLk$,
\[
\lambda(t) \;=\; \operatorname{diag}(t^{m_1}, \dots, t^{m_k}),
\]
which takes values in the complexified maximal torus $T_\CC \subset B$ of diagonal matrices in $\SLk$ (since $m_j \in \ZZ$ and $\sum_{j=1}^k m_j = \tr(h) = 0$). In the Iwasawa decomposition $G = KAN$ of Subsection~\ref{compred}, restricting to the unit circle $S^1 = \{t \in \CC^\times \mid \abs{t} = 1\}$ yields unitary diagonal entries ($\abs{t^{m_j}} = 1$), so $\lambda(S^1) \subset T = K \cap B = \mathrm{S}(\mathrm{U}(1)^k)$ lies in the maximal compact torus of $K = \SUk$, whereas restricting to $\RR_{>0}$ yields strictly positive real diagonal entries ($t^{m_j} > 0$), so $\lambda(\RR_{>0}) \subset A = \exp(\mathfrak{a})$ lies in the positive diagonal Iwasawa subgroup.

\begin{lemma}[$\CC^\times$-Equivariance of the Restricted Springer Map]\label{lem:springer_slodowy_intertwining}
	Let $f = p_1 \circ \inv{\tilde{p}_2} \colon \Oreg \to G/B$ be the Springer projection from Remark~\ref{pullback}.
	\begin{enumerate}[(i)]
		\item The map $f$ is $G$-equivariant and invariant under scalar homotheties by $\CC^\times$: for all $s \in \Oreg$, $g \in G$, and $c \in \CC^\times$,
		\begin{equation}\label{eq:springer_scale_equiv}
			f\big(\Ad(g)s\big) \;=\; g \cdot f(s) \qquad \text{and} \qquad f(c \cdot s) \;=\; f(s).
		\end{equation}
		\item On the punctured transverse slice $X_0^\circ = S_x \cap \Oreg$, the restricted flag map 
		\[f|_{X_0^\circ} \colon X_0^\circ \to G/B\]
		is $\CC^\times$-equivariant with respect to the contracting action 
		\[\rho(t)s \;=\; t^2\Ad(\lambda(\inv{t}))s \quad\text{on}\quad X_0^\circ\]
		and left translation $L_{\lambda(\inv{t})}$ by the inverse one-parameter subgroup on $G/B$:
		\begin{equation}\label{eq:springer_rho_intertwining}
			f\big(\rho(t)s\big) \;=\; \lambda(\inv{t}) \cdot f(s) \qquad \forall s \in X_0^\circ, \; t \in \CC^\times.
		\end{equation}
		Consequently, for every differential form $\omega \in \Omega^\bullet(G/B; \CC)$, its pullback to $X_0^\circ$ transforms under $\rho(t)$ via
		\begin{equation}\label{eq:pullback_rho_intertwining}
			\rho(t)^*\Big((f^*\omega)\big|_{X_0^\circ}\Big) \;=\; (f|_{X_0^\circ})^*\big(L_{\lambda(\inv{t})}^*\omega\big).
		\end{equation}
		\item For every left-$K$-invariant form $\omega_K \in \prescript{K}{}{\Omega}^\bullet(K/T; \CC)$ with pullback \[f_K^*\omega_K = f^*(\psi^*\omega_K)\]
		along $f_K = \psi \circ f \colon \Oreg \to K/T$:
		\begin{itemize}
			\item Under the angular phase $t = \ee{\mathrm{i}\theta} \in S^1$, $\lambda(\ee{-\mathrm{i}\theta}) \in T \subset K$ preserves $\psi^*\omega_K$, so $(f_K^*\omega_K)|_{X_0^\circ}$ is $S^1$-invariant:
			\[
			\rho(\ee{\mathrm{i}\theta})^*\Big((f_K^*\omega_K)\big|_{X_0^\circ}\Big) \;=\; (f_K^*\omega_K)\big|_{X_0^\circ} \qquad \forall \ee{\mathrm{i}\theta} \in S^1.
			\]
			\item Under radial contraction $t = r \in \RR_{>0}$, $\lambda(\inv{r}) \in A$ acts non-trivially across the $K$-orbits on $G/B$, with $\Ad(\lambda(\inv{r}))$ scaling each root space $\g_\alpha$ by $r^{-\alpha(h)}$ and the pullback $\Ad(\lambda(\inv{r}))^*$ scaling each dual root covector $\omega^\alpha$ by $r^{-\alpha(h)}$.
		\end{itemize}
	\end{enumerate}
\end{lemma}

\begin{proof}
	\begin{enumerate}[(i)]
		\item By Remark~\ref{isofib}, $\{f(\Ad(g)s)\} = \Bor_{\Ad(g)s} = L_g(\Bor_s) = \{g \cdot f(s)\}$ for all $s \in \Oreg$, establishing $G$-equivariance, while scale invariance $f(c \cdot s) = f(s)$ follows from $\ker((cs)^l) = \ker(s^l)$ ($1 \le l \le k$) as noted in Remark~\ref{rem:vertex_vs_subregular_scaling}.
		\item Applying \eqref{eq:springer_scale_equiv} with $c = t^2 \in \CC^\times$ and $g = \lambda(\inv{t}) \in G$ yields
		\[
		f\big(\rho(t)s\big) \;=\; f\Big(t^2 \Ad\big(\lambda(\inv{t})\big)s\Big) \;=\; f\Big(\Ad\big(\lambda(\inv{t})\big)s\Big) \;=\; \lambda(\inv{t}) \cdot f(s),
		\]
		which is \eqref{eq:springer_rho_intertwining}, and pulling back $\omega \in \Omega^\bullet(G/B; \CC)$ gives \eqref{eq:pullback_rho_intertwining}.
		\item Since the Iwasawa diffeomorphism $\psi \colon G/B \xrightarrow{\sim} K/T$ is left-$K$-equivariant (Subsection~\ref{compred}) and $\lambda(\ee{-\mathrm{i}\theta}) \in T \subset K$, left translation $L_{\lambda(\ee{-\mathrm{i}\theta})}$ commutes with $\psi$ and preserves $\psi^*\omega_K$ for any left-$K$-invariant form $\omega_K$ on $K/T$; substituting $\omega = \psi^*\omega_K$ into \eqref{eq:pullback_rho_intertwining} yields $\rho(\ee{\mathrm{i}\theta})^*((f_K^*\omega_K)|_{X_0^\circ}) = (f_K^*\omega_K)|_{X_0^\circ}$. For $t = r \in \RR_{>0}$ and $e_\alpha \in \g_\alpha$, $[h, e_\alpha] = \alpha(h)e_\alpha$ implies $\Ad(\lambda(\inv{r}))e_\alpha = r^{-\alpha(h)}e_\alpha$ by definition of the 1PS (by~\eqref{eq:lambda_weight_action} in Definition~\ref{def:contracting_1ps_action}(i)), and taking the dual pullback gives $\Ad(\lambda(\inv{r}))^*\omega^\alpha = r^{-\alpha(h)}\omega^\alpha$. \qedhere
	\end{enumerate}
\end{proof}

Next, we determine the $\rho(t)$-scaling of the canonical holomorphic volume form and explicitly realize the conical metric of equation~\eqref{eq:cone_metric} on $X_0^\circ$.

\begin{lemma}[Canonical Holomorphic $2$-Form and Conical Metric on $X_0^\circ$]\label{lem:poincare_residue_quotient_metric}
	On the punctured Kleinian surface $X_0^\circ = \set{(u, v, w) \in \CC^3 \setminus \{(0,0,0)\}}{P(u,v,w) := u^k + vw = 0}$:
	\begin{enumerate}[(i)]
		\item Because $\dif P = k u^{k-1}\dif u + w\,\dif v + v\,\dif w$ vanishes only at $(0,0,0)$, the punctured surface $X_0^\circ$ is covered by the three open coordinate charts $U_u := \{u \neq 0\} \cap X_0^\circ$, $U_v := \{v \neq 0\} \cap X_0^\circ$, and $U_w := \{w \neq 0\} \cap X_0^\circ$, on which the local holomorphic $(2,0)$-forms
		\begin{equation}\label{eq:poincare_residue_form}
			\Omega_{\mathrm{can}} \;:=\; \frac{\dif v \wedge \dif w}{k u^{k-1}} \;=\; \frac{\dif u \wedge \dif v}{v} \;=\; -\frac{\dif u \wedge \dif w}{w} \;\in\; \Omega^{2,0}(X_0^\circ)
		\end{equation}
		agree on all overlaps and glue to a nowhere-vanishing global holomorphic $2$-form. 
		Under $\rho(t)$, $\Omega_{\mathrm{can}}$ is homogeneous of weight $2$.
		\item Under the Kleinian quotient map $\pi_{\mu_k} \colon \CC^2 \setminus \{0\} \to X_0^\circ \cong (\CC^2 \setminus \{0\})/\mu_k$ of Theorem~\ref{thm:rdp_normal_forms}
		given by 
		\[\pi_{\mu_k}(\zeta_1, \zeta_2) = (u, v, w) = (-\zeta_1\zeta_2, \, \zeta_1^k, \, -(-\zeta_2)^k),\]
		the contracting action $\rho(t)$ pulls back to the scalar dilation $\tilde{\rho}(t)(\zeta_1, \zeta_2) = (t\zeta_1, t\zeta_2)$ of weight $1$, and $\pi_{\mu_k}^*\Omega_{\mathrm{can}} = k\,\dif\zeta_1 \wedge \dif\zeta_2$. 
		
		\item Equipping $\CC^2 \cong \RR^4$ ($\zeta_a = x_a + \mathrm{i} y_a$) with the standard Euclidean metric $g_{\mathrm{flat}} = \sum_{a=1}^2 (\dif x_a \otimes \dif x_a + \dif y_a \otimes \dif y_a) = \dif r \otimes \dif r + r^2 g_{S^3}$ 
		in polar coordinates $(r, \tilde{y}) \in (0, \infty) \times S^3$, the radial coordinate
		\[
		r \;:=\; \big(\abs{\zeta_1}^2 + \abs{\zeta_2}^2\big)^{1/2} \;=\; \big(\abs{v}^{2/k} + \abs{w}^{2/k}\big)^{1/2}
		\]
		and $g_{\mathrm{flat}}$ are invariant under the free unitary action of $\mu_k = \{\operatorname{diag}(\xi, \xi^{-1}) \mid \xi^k = 1\} \subset \mathrm{SU}(2)$ and descend along the regular covering $\pi_{\mu_k}$ to the smooth incomplete conical metric
		\begin{equation}\label{eq:quotient_conical_metric_def}
			g_{\mathrm{orb}} \;=\; \dif r \otimes \dif r + r^2 g_{S^3/\mu_k}
		\end{equation}
		of the warped-product form~\eqref{eq:cone_metric} on $X_0^\circ \cong (0, \infty) \times (S^3/\mu_k)$ with smooth link $N^3 = S^3/\mu_k$. 
		
		\item Under radial dilation $\rho(r_0)(r, y) = (r_0 r, y)$ ($r_0 \in \RR_{>0}$), $g_{\mathrm{orb}}$ and its Riemannian volume form satisfy
		\begin{equation}\label{eq:quotient_metric_scaling}
			\rho(r_0)^*g_{\mathrm{orb}} \;=\; r_0^2 g_{\mathrm{orb}}, \qquad \dif\mathrm{vol}_{g_{\mathrm{orb}}} \;=\; r^3\,\dif r \wedge \dif\mathrm{vol}_{S^3/\mu_k} \;=\; \frac{1}{4k^2}\,\Omega_{\mathrm{can}} \wedge \quer{\Omega}_{\mathrm{can}}
		\end{equation}
		of radial volume weight $4$.
	\end{enumerate}
\end{lemma}

\begin{proof}
	\begin{enumerate}[(i)]
		\item By the holomorphic implicit function theorem, $(v, w)$, $(u, v)$, and $(u, w)$ form local holomorphic coordinates on $U_u = \{\del_u P = k u^{k-1} \neq 0\}$, $U_v = \{\del_w P = v \neq 0\}$, and $U_w = \{\del_v P = w \neq 0\}$, respectively, so each expression in \eqref{eq:poincare_residue_form} is a nowhere-vanishing holomorphic $(2,0)$-form on its chart. Restricting $\dif P = 0$ to $X_0^\circ$ gives $k u^{k-1}\dif u = -w\,\dif v - v\,\dif w$; wedging this identity with $\dif v$ and $\dif w$ yields $k u^{k-1}\dif u \wedge \dif v = -v\,\dif w \wedge \dif v = v\,\dif v \wedge \dif w$ and $k u^{k-1}\dif u \wedge \dif w = -w\,\dif v \wedge \dif w$, showing that the three expressions in \eqref{eq:poincare_residue_form} agree on all overlaps and define $\Omega_{\mathrm{can}} \in \Omega^{2,0}(X_0^\circ)$. Since $(\rho(t)^*\dif v, \rho(t)^*\dif w, \rho(t)^*u) = (t^k\dif v, t^k\dif w, t^2 u)$, we have
		\[
		\rho(t)^*\Omega_{\mathrm{can}} \;=\; \frac{t^k\dif v \wedge t^k\dif w}{k (t^2 u)^{k-1}} \;=\; t^{2k - 2(k-1)}\Omega_{\mathrm{can}} \;=\; t^2\Omega_{\mathrm{can}},
		\]
		establishing the claimed weight.
		\item Under $\pi_{\mu_k}(\zeta_1, \zeta_2) = (-\zeta_1\zeta_2, \, \zeta_1^k, \, -(-\zeta_2)^k)$, we have $u^k + vw = (-1)^k\zeta_1^k\zeta_2^k - (-1)^k\zeta_1^k\zeta_2^k = 0$ and $\abs{v}^{2/k} + \abs{w}^{2/k} = \abs{\zeta_1}^2 + \abs{\zeta_2}^2 = r^2$. Scaling $(\zeta_1, \zeta_2) \mapsto (t\zeta_1, t\zeta_2)$ multiplies $(u, v, w)$ by $(t^2, t^k, t^k)$ (which is $\rho(t)$), and pulling back \eqref{eq:poincare_residue_form} on $\{u \neq 0\}$ gives
		\[
		\pi_{\mu_k}^*\Omega_{\mathrm{can}} \;=\; \frac{k\zeta_1^{k-1}\dif\zeta_1 \wedge (-1)^{k+1} k\zeta_2^{k-1}\dif\zeta_2}{k(-\zeta_1\zeta_2)^{k-1}} \;=\; k\,\dif\zeta_1 \wedge \dif\zeta_2.
		\]
		\item Under the polar diffeomorphism $(0, \infty) \times S^3 \xrightarrow{\sim} \CC^2 \setminus \{0\}$, $(r, \tilde{y}) \mapsto r\tilde{y}$ (where $r = (\abs{\zeta_1}^2 + \abs{\zeta_2}^2)^{1/2}$ and $\tilde{y} = (\zeta_1, \zeta_2)/r \in S^3$), each $\operatorname{diag}(\xi, \xi^{-1}) \in \mu_k \subset \mathrm{SU}(2)$ ($\abs{\xi} = 1$) preserves $r$ and acts linearly on $\CC^2$, so it acts trivially on $(0, \infty)$ and freely by isometries on $(S^3, g_{S^3})$ via $(r, \tilde{y}) \mapsto (r, \operatorname{diag}(\xi, \xi^{-1})\tilde{y})$. Passing to the $\mu_k$-quotient therefore yields the product diffeomorphism
		\[
		X_0^\circ \;\cong\; (\CC^2 \setminus \{0\})/\mu_k \;\cong\; (0, \infty) \times (S^3/\mu_k), \qquad \pi_{\mu_k}(r\tilde{y}) \longmapsto (r, y) := (r, [\tilde{y}]),
		\]
		under which $g_{\mathrm{flat}} = \dif r \otimes \dif r + r^2 g_{S^3}$ descends to $g_{\mathrm{orb}} = \dif r \otimes \dif r + r^2 g_{S^3/\mu_k}$.
		
		\item For $r_0 \in \RR_{>0}$, the scalar dilation $\tilde{\rho}(r_0)(\zeta_1, \zeta_2) = (r_0\zeta_1, r_0\zeta_2)$ acts in polar coordinates on $\CC^2 \setminus \{0\}$ by $\tilde{\rho}(r_0)(r\tilde{y}) = (r_0 r)\tilde{y}$, scaling $r$ by $r_0$ and fixing $\tilde{y} \in S^3$; by item~(ii) ($\rho(r_0) \circ \pi_{\mu_k} = \pi_{\mu_k} \circ \tilde{\rho}(r_0)$), this descends to $\rho(r_0)(r, y) = (r_0 r, y)$ on $X_0^\circ \cong (0, \infty) \times (S^3/\mu_k)$, and $\tilde{\rho}(r_0)^*g_{\mathrm{flat}} = r_0^2 g_{\mathrm{flat}}$ descends to $\rho(r_0)^*g_{\mathrm{orb}} = r_0^2 g_{\mathrm{orb}}$.
		
		In the real coordinates $\zeta_a = x_a + \mathrm{i} y_a$ ($a = 1, 2$) of item~(iii), we have $\dif\zeta_a \wedge \dif\quer{\zeta}_a = (\dif x_a + \mathrm{i}\,\dif y_a) \wedge (\dif x_a - \mathrm{i}\,\dif y_a) = -2\mathrm{i}\,\dif x_a \wedge \dif y_a$, so
		\[
		(\dif\zeta_1 \wedge \dif\zeta_2) \wedge (\dif\quer{\zeta}_1 \wedge \dif\quer{\zeta}_2) \;=\; -(\dif\zeta_1 \wedge \dif\quer{\zeta}_1) \wedge (\dif\zeta_2 \wedge \dif\quer{\zeta}_2) \;=\; 4\,\dif x_1 \wedge \dif y_1 \wedge \dif x_2 \wedge \dif y_2 \;=\; 4\,\dif\mathrm{vol}_{g_{\mathrm{flat}}}.
		\]
		Combined with $\pi_{\mu_k}^*\Omega_{\mathrm{can}} = k\,\dif\zeta_1 \wedge \dif\zeta_2$ from item~(ii) and the polar volume formula $\dif\mathrm{vol}_{g_{\mathrm{flat}}} = r^3\,\dif r \wedge \dif\mathrm{vol}_{S^3}$, this yields
		\begin{align*}
			\pi_{\mu_k}^*\!\left(\frac{1}{4k^2}\,\Omega_{\mathrm{can}} \wedge \quer{\Omega}_{\mathrm{can}}\right) \;&=\; \frac{1}{4}\,(\dif\zeta_1 \wedge \dif\zeta_2) \wedge (\dif\quer{\zeta}_1 \wedge \dif\quer{\zeta}_2) \;=\; \dif\mathrm{vol}_{g_{\mathrm{flat}}}\\
			\;&=\; r^3\,\dif r \wedge \dif\mathrm{vol}_{S^3} \;=\; \pi_{\mu_k}^*\big(r^3\,\dif r \wedge \dif\mathrm{vol}_{S^3/\mu_k}\big).
		\end{align*}
		Since $\pi_{\mu_k}$ is a local isometry from $(\CC^2 \setminus \{0\}, g_{\mathrm{flat}})$ onto $(X_0^\circ, g_{\mathrm{orb}})$ (by item~(iii)) and $\pi_{\mu_k}^*$ is injective on forms, descending to $X_0^\circ$ establishes~\eqref{eq:quotient_metric_scaling}. 
		
		Finally, under $\rho(r_0)(r, y) = (r_0 r, y)$ (where $r_0 \in \RR_{>0}$), we have $\rho(r_0)^*r = r_0 r$, $\rho(r_0)^*(\dif r) = r_0\,\dif r$, and $\rho(r_0)^*(\dif\mathrm{vol}_{S^3/\mu_k}) = \dif\mathrm{vol}_{S^3/\mu_k}$, whence
		\[
		\rho(r_0)^*\big(\dif\mathrm{vol}_{g_{\mathrm{orb}}}\big) \;=\; (r_0 r)^3 (r_0\,\dif r) \wedge \dif\mathrm{vol}_{S^3/\mu_k} \;=\; r_0^4\,\dif\mathrm{vol}_{g_{\mathrm{orb}}}
		\]
		(equivalently, $\rho(r_0)^*(\Omega_{\mathrm{can}} \wedge \quer{\Omega}_{\mathrm{can}}) = (r_0^2\Omega_{\mathrm{can}}) \wedge (r_0^2\quer{\Omega}_{\mathrm{can}}) = r_0^4\,\Omega_{\mathrm{can}} \wedge \quer{\Omega}_{\mathrm{can}}$ by item~(i)), showing that $\dif\mathrm{vol}_{g_{\mathrm{orb}}}$ has radial volume weight $4$.
	\end{enumerate}
\end{proof}

Before stating the main extension criterion, we fix our notation for the weight spaces of differential forms and their pointwise metric norm on $X_0^\circ$.

\begin{definition}[Bigraded Weight Spaces, Radial Weight Spaces, and Pointwise Metric Norm]\label{def:alg_forms_weight_spaces}
	Let $(z_1, z_2, z_3) := (u, v, w)$ denote the affine coordinates on $M \cong \CC^3$ of $\rho(t)$-weights $(w_1, w_2, w_3) := (2, k, k)$.
	\begin{enumerate}[(i)]
		\item For multi-indices $A = (A_1, A_2, A_3), B = (B_1, B_2, B_3) \in \ZZ^3$ and ordered subsets $I = \{i_1 < \dots < i_a\}, J = \{j_1 < \dots < j_b\} \subset \{1, 2, 3\}$ with $\abs{I} + \abs{J} = a + b = p$, set $z^A := z_1^{A_1}z_2^{A_2}z_3^{A_3}$, $\quer{z}^B := \quer{z}_1^{B_1}\quer{z}_2^{B_2}\quer{z}_3^{B_3}$, $\dif z_I := \dif z_{i_1} \wedge \dots \wedge \dif z_{i_a}$, and $\dif\quer{z}_J := \dif\quer{z}_{j_1} \wedge \dots \wedge \dif\quer{z}_{j_b}$. Under $\rho(t)^*z_a = t^{w_a}z_a$ and $\rho(t)^*\quer{z}_b = \quer{t}^{w_b}\quer{z}_b$ ($t \in \CC^\times$), each polynomial ($A_a, B_b \ge 0$) or Laurent ($A_a, B_b \in \ZZ$, on the open locus where coordinates with negative exponents are non-zero) differential monomial $z^A\quer{z}^B\,\dif z_I \wedge \dif\quer{z}_J$ is bihomogeneous of \emph{holomorphic weight} $w_+$ and \emph{antiholomorphic weight} $w_-$ given by
		\begin{equation}\label{eq:monomial_bidegree_weights}
			w_+ \;=\; \sum_{a=1}^3 w_a A_a + \sum_{i \in I} w_i \;\in\; \ZZ, \qquad w_- \;=\; \sum_{b=1}^3 w_b B_b + \sum_{j \in J} w_j \;\in\; \ZZ.
		\end{equation}
		\item For $(w_+, w_-) \in \ZZ \times \ZZ$, we define the \emph{bihomogeneous $\rho$-weight space} of holomorphic weight $w_+$ and antiholomorphic weight $w_-$ on $X_0^\circ$ by
		\[
		\Omega^p(X_0^\circ)_{(w_+, w_-)} \;:=\; \set{\varphi \in \Omega^p(X_0^\circ)}{\rho(t)^*\varphi = t^{w_+} \quer{t}^{w_-}\varphi \;\;\forall t \in \CC^\times},
		\]
		and define the subcomplex of \emph{$\rho(t)$-finite differential forms} on $X_0^\circ$ (i.e., finite sums of bihomogeneous $\rho(t)$-eigenforms, for which $\rho(t)^*\varphi \in \Omega^\bullet(X_0^\circ)[t, t^{-1}, \quer{t}, \quer{t}^{-1}]$ is a Laurent polynomial in $t, \quer{t}$) by
		\[
		\Omega^\bullet_{\mathrm{alg}}(X_0^\circ) \;:=\; \bigoplus_{(w_+, w_-) \in \ZZ \times \ZZ} \Omega^\bullet(X_0^\circ)_{(w_+, w_-)}.
		\]
		Under the polar decomposition $t = r_0 \ee{\mathrm{i}\theta} \in \CC^\times$ ($r_0 \in \RR_{>0}$, $\ee{\mathrm{i}\theta} \in S^1$), restricting to the real contracting subgroup $r_0 \mapsto \rho(r_0)$ groups the bigrading by the \emph{total radial $\rho$-weight} $W := w_+ + w_- \in \ZZ$:
		\begin{align*}
			\Omega^\bullet_{\mathrm{alg}}(X_0^\circ) \;&=\; \bigoplus_{W \in \ZZ} \Omega^\bullet_{\mathrm{alg}}(X_0^\circ)_{(W)},\\
			\text{where} \quad \Omega^p_{\mathrm{alg}}(X_0^\circ)_{(W)} \;:&=\; \bigoplus_{w_+ + w_- = W} \Omega^p(X_0^\circ)_{(w_+, w_-)}.
		\end{align*}
		More generally, a smooth $p$-form $\varphi \in \Omega^p(X_0^\circ)$ is called \emph{radially homogeneous of radial weight $W \in \ZZ$}, written $\varphi \in \Omega^p_{\mathrm{rad}}(X_0^\circ)_W$, if $\rho(r_0)^*\varphi = r_0^W\varphi$ for all $r_0 \in \RR_{>0}$ (in particular, $\Omega^p_{\mathrm{alg}}(X_0^\circ)_{(W)} \subset \Omega^p_{\mathrm{rad}}(X_0^\circ)_W$).
		\item With respect to the conical metric $g_{\mathrm{orb}}$ of Lemma~\ref{lem:poincare_residue_quotient_metric}(iii), the \emph{pointwise metric norm} $\abs{\varphi}_{g_{\mathrm{orb}}}(s)$ of a $p$-form $\varphi \in \Omega^p(X_0^\circ)$ at $s \in X_0^\circ$ is the norm on $\Lambda^p\mathrm{T}_s^* X_0^\circ$ induced by $g_{\mathrm{orb}}$, characterized by $\varphi \wedge *\quer{\varphi} = \abs{\varphi}_{g_{\mathrm{orb}}}^2\,\dif\mathrm{vol}_{g_{\mathrm{orb}}}$ (so that $\norm{\varphi}_{L^2(Y, g_{\mathrm{orb}})}^2 = \int_Y \abs{\varphi}_{g_{\mathrm{orb}}}^2\,\dif\mathrm{vol}_{g_{\mathrm{orb}}}$ in~\eqref{eq:l2_norm_def}), or equivalently as the Euclidean norm of the components of $\varphi_s$ in any $g_{\mathrm{orb}}$-orthonormal coframe of $\mathrm{T}_s^* X_0^\circ$.
	\end{enumerate}
\end{definition}

We now formulate the master algebraic criterion governing the asymptotic behavior and extension of differential forms on $X_0^\circ$ under radial contraction $\rho(r_0)s \to x$ as $r_0 \to 0^+$. 
\begin{theorem}[Algebraic 1PS Criterion for Boundary Extension from $\Oreg$ to $\Osubreg$]\label{thm:algebraic_extension_criterion}
	Let $x \in \Osubreg \subset \slk$ ($k \ge 3$). Under the polar decomposition $t = r_0 \ee{\mathrm{i}\theta} \in \CC^\times$ ($r_0 = \abs{t} \in \RR_{>0}$, $\ee{\mathrm{i}\theta} \in S^1$) of the contracting action $\rho(t)$ on $X_0^\circ = S_x \cap \Oreg$:
	\begin{enumerate}[(i)]
		\item Every $p$-form $\varphi \in \Omega^p_{\mathrm{alg}}(X_0^\circ)$ decomposes into bihomogeneous weight components $\varphi_{(w_+, w_-)} \in \Omega^p(X_0^\circ)_{(w_+, w_-)}$ and radially homogeneous weight components $\varphi_{(W)} \in \Omega^p_{\mathrm{alg}}(X_0^\circ)_{(W)}$ ($W = w_+ + w_-$):
		\begin{equation}\label{eq:bigraded_weight_expansion}
			\begin{aligned}
				\varphi \;&=\; \sum_{w_+, w_- \in \ZZ} \varphi_{(w_+, w_-)} \;=\; \sum_{W \in \ZZ} \varphi_{(W)},\\
				\rho(t)^*\varphi_{(w_+, w_-)} \;&=\; t^{w_+} \quer{t}^{w_-} \varphi_{(w_+, w_-)} \;=\; r_0^W \ee{\mathrm{i}(w_+ - w_-)\theta} \varphi_{(w_+, w_-)},
			\end{aligned}
		\end{equation}
		where 
		\[\varphi_{(W)} := \sum_{w_+ + w_- = W} \varphi_{(w_+, w_-)} \in \Omega^p_{\mathrm{alg}}(X_0^\circ)_{(W)} \subset \Omega^p_{\mathrm{rad}}(X_0^\circ)_W\]
		satisfies $\rho(r_0)^*\varphi_{(W)} = r_0^W \varphi_{(W)}$.
		\item Along each contracting ray $r_0 \mapsto \rho(r_0)s$ ($s \in X_0^\circ$), the pointwise metric norm of any radially homogeneous $p$-form $\varphi_{(W)} \in \Omega^p_{\mathrm{rad}}(X_0^\circ)_W$ with respect to $g_{\mathrm{orb}}$ satisfies the scaling identity
		\begin{equation}\label{eq:pointwise_norm_scaling}
			\abs{\varphi_{(W)}}_{g_{\mathrm{orb}}}\big(\rho(r_0)s\big) \;=\; r_0^{W - p} \abs{\varphi_{(W)}}_{g_{\mathrm{orb}}}(s) \qquad \forall r_0 \in \RR_{>0}.
		\end{equation}
		More generally, if $\varphi = \sum_{W \ge W_0} \varphi_{(W)}$ ($\varphi_{(W)} \in \Omega^p_{\mathrm{rad}}(X_0^\circ)_W$) has minimal non-zero radial weight $W_0 := \min\set{W \in \ZZ}{\varphi_{(W)} \neq 0}$, then
		\begin{equation}\label{eq:leading_norm_asymptotic}
			\abs{\varphi}_{g_{\mathrm{orb}}}\big(\rho(r_0)s\big) \;=\; r_0^{W_0 - p}\Big(\abs{\varphi_{(W_0)}}_{g_{\mathrm{orb}}}(s) + O(r_0)\Big) \qquad \text{as } r_0 \to 0^+.
		\end{equation}
		\item Let $\Phi \in \Omega^p(\Oreg; \CC)$ ($p \ge 1$) be a differential form on the regular orbit whose transverse restriction $\varphi := \Phi|_{X_0^\circ}$ admits a radial weight expansion $\varphi = \sum_{W \ge W_0} \varphi_{(W)}$ with minimal non-zero radial weight $W_0 \in \ZZ$ as in~\eqref{eq:leading_norm_asymptotic}:
		\begin{enumerate}[(a)]
			\item If $\varphi$ extends across the origin $x = (0,0,0)$ as the restriction of a smooth differential form on the ambient affine slice $M \cong \CC^3$, then $\varphi_{(w_+, w_-)} = 0$ for all $(w_+, w_-)$ with $w_+ < 0$, $w_- < 0$, or $W = w_+ + w_- < 2p$.
			\item If $\pi_{\mu_k}^*\varphi$ extends to a smooth $\mu_k$-invariant form across $0 \in \CC^2$ on the Kleinian cover of $X_0 \cong \CC^2/\mu_k$, then $\varphi_{(W)} = 0$ for all $W < p$.
			\item Suppose the leading asymptotic~\eqref{eq:leading_norm_asymptotic} holds uniformly on the unit link $S^3/\mu_k$ (as is automatic for $\varphi \in \Omega^p_{\mathrm{alg}}(X_0^\circ)$). Then, in terms of the radial coordinate $r$ of Lemma~\ref{lem:poincare_residue_quotient_metric}(iii), the form $\varphi$ remains pointwise bounded in the conical metric $g_{\mathrm{orb}}$ on $B_\eps(x) \cap X_0^\circ = (0, \eps] \times (S^3/\mu_k)$ as $r \to 0^+$ if and only if its minimal radial weight satisfies
			\begin{equation}\label{eq:metric_boundedness_threshold}
				W_0 \;\ge\; p, \qquad \text{i.e.,}\quad \varphi_{(W)} = 0 \quad \text{for all}\quad W < p.
			\end{equation}
			If, however, $W_0 < p$, then $\varphi$ blows up in pointwise metric norm at the rate $r^{-(p - W_0)}$ as $r \to 0^+$.
		\end{enumerate}
	\end{enumerate}
\end{theorem}

\begin{remark}[Scope of the Weight Expansion and Conical Coordinates]\label{rem:weight_expansion_scope}
	\leavevmode
	\begin{enumerate}[(i)]
		\item \emph{Restrictions of Ambient Forms:} Because $P(u, v, w) = u^k + vw$ satisfies $P(\rho(t)s) = t^{2k}P(s)$ (Proposition~\ref{prop:subreg_slice_weights}(i)), the punctured surface $X_0^\circ = \{P = 0\} \setminus \{0\}$ is $\rho(t)$-stable and the inclusion $\iota_{X_0^\circ} \colon X_0^\circ \hookrightarrow M \setminus \{0\}$ commutes with $\rho(t)$. Consequently, the restriction pullback $\iota_{X_0^\circ}^*$ commutes with $\rho(t)^*$ and maps every polynomial differential $p$-form on $M \cong \CC^3$ into $\Omega^p_{\mathrm{alg}}(X_0^\circ)$ (while rational forms glued from compatible bihomogeneous Laurent expressions on the $\rho(t)$-stable charts $U_u, U_v, U_w$, such as $\Omega_{\mathrm{can}} \in \Omega^2(X_0^\circ)_{(2,0)}$ in Lemma~\ref{lem:poincare_residue_quotient_metric}(i), likewise belong to $\Omega^p_{\mathrm{alg}}(X_0^\circ)$).
		\item \emph{Asymptotic Expansions Beyond $\Omega^p_{\mathrm{alg}}(X_0^\circ)$:} While elements of $\Omega^p_{\mathrm{alg}}(X_0^\circ)$ are finite sums of weight components, smoothness on the punctured slice $X_0^\circ$ alone does not guarantee an expansion in integer powers of $r$ as $r \to 0^+$ (for instance, $\sin(1/r)\,\dif r$ and $(\log r)\,\dif r$ have no leading integer-power asymptotic, while $\ee{-1/r^2}\,\dif r$ vanishes faster than every power of $r$ so every radial weight component $\varphi_{(W)}$ vanishes). The existence of an asymptotic radial expansion $\varphi \sim \sum_{W \ge W_0} \varphi_{(W)}$ (meaning that for every $N \ge W_0$, \[\abs{\rho(r_0)^*\!\left(\varphi - \sum_{W = W_0}^N \varphi_{(W)}\right)}_{g_{\mathrm{orb}}}(s) = O(r_0^{N+1})\]
		as $r_0 \to 0^+$, strengthening to an equality $=$ when the series converges) with $\varphi_{(W)} \in \Omega^p_{\mathrm{rad}}(X_0^\circ)_W$ and minimal radial weight $W_0 \in \ZZ$ ($\varphi_{(W_0)} \neq 0$) is therefore an explicit hypothesis in~\eqref{eq:leading_norm_asymptotic} and Theorem~\ref{thm:algebraic_extension_criterion}(iii).
		Beyond $\Omega^p_{\mathrm{alg}}(X_0^\circ)$, a global expansion is satisfied in particular by non-zero forms that are real-analytic across $x \in S_x$ or $0 \in \CC^2$ (possibly up to a finite power $r^{-N}$); for general smooth pullbacks such as $(f_K^*\omega_K)|_{X_0^\circ}$, the minimal radial weight $W_0(s)$ may jump across contracting rays $r_0 \mapsto \rho(r_0)s$, which is accommodated by the raywise formulation of Corollary~\ref{cor:smooth_forms_iwasawa_filter} and illustrated explicitly for $\mathfrak{sl}_3(\CC)$ in Subsection~\ref{sec:k3_filter_example}.
		\item \emph{Ray Parameter $r_0$ vs.\ Radial Coordinate $r$:} Under the conical product identification $X_0^\circ \cong (0, \infty) \times (S^3/\mu_k)$ of Lemma~\ref{lem:poincare_residue_quotient_metric}(iii)--(iv), where $\rho(r_0)(r, y) = (r_0 r, y)$, every point $s = (r, y) \in X_0^\circ$ is obtained from its unit-link projection $(1, y) \in S^3/\mu_k = \{r = 1\}$ by setting the group parameter $r_0$ equal to the radial coordinate $r$, i.e., $(r, y) = \rho(r)(1, y)$. Evaluating~\eqref{eq:pointwise_norm_scaling}--\eqref{eq:leading_norm_asymptotic} at $s = (1, y)$ with $r_0 = r$ thus identifies the ray contraction $r_0 \to 0^+$ with $r \to 0^+$ on $B_\eps(x) \cap X_0^\circ = (0, \eps] \times (S^3/\mu_k)$.
	\end{enumerate}
\end{remark}	

\begin{proof}
	\begin{enumerate}[(i)]
		\item By Definition~\ref{def:alg_forms_weight_spaces}(ii), every $\varphi \in \Omega^p_{\mathrm{alg}}(X_0^\circ)$ decomposes as a finite sum $\varphi = \sum_{w_+, w_- \in \ZZ} \varphi_{(w_+,w_-)}$ of bihomogeneous eigenforms $\varphi_{(w_+,w_-)} \in \Omega^p(X_0^\circ)_{(w_+,w_-)}$. Substituting the polar decomposition $t = r_0 \ee{\mathrm{i}\theta}$ ($r_0 \in \RR_{>0}$, $\ee{\mathrm{i}\theta} \in S^1$) into $\rho(t)^*\varphi_{(w_+,w_-)} = t^{w_+} \quer{t}^{w_-}\varphi_{(w_+,w_-)}$ gives
		\begin{align*}
			\rho(t)^*\varphi_{(w_+,w_-)} \;&=\; (r_0 \ee{\mathrm{i}\theta})^{w_+} (r_0 \ee{-\mathrm{i}\theta})^{w_-} \varphi_{(w_+,w_-)}\\
			\;&=\; r_0^{w_+ + w_-} \ee{\mathrm{i}(w_+ - w_-)\theta} \varphi_{(w_+,w_-)}\\
			\;&=\; r_0^W \ee{\mathrm{i}(w_+ - w_-)\theta} \varphi_{(w_+,w_-)},
		\end{align*}
		where $W = w_+ + w_-$. Grouping terms with $w_+ + w_- = W$ defines $\varphi_{(W)} := \sum_{w_+ + w_- = W} \varphi_{(w_+,w_-)} \in \Omega^p_{\mathrm{alg}}(X_0^\circ)_{(W)}$, and setting $\theta = 0$ ($t = r_0 \in \RR_{>0}$) yields $\rho(r_0)^*\varphi_{(W)} = r_0^W \varphi_{(W)}$, confirming that $\varphi_{(W)} \in \Omega^p_{\mathrm{rad}}(X_0^\circ)_W$ and establishing~\eqref{eq:bigraded_weight_expansion}.
		
		\item Under the product decomposition $X_0^\circ \cong (0, \infty) \times (S^3/\mu_k)$ of Lemma~\ref{lem:poincare_residue_quotient_metric}(iii) with projections $r \colon X_0^\circ \to (0, \infty)$ and $\pi_2 \colon X_0^\circ \to S^3/\mu_k$, the splitting $\mathrm{T}^* X_0^\circ = \RR\,\dif r \oplus \pi_2^*\mathrm{T}^*(S^3/\mu_k)$ induces the exterior-power decomposition 
		\[\Lambda^p\mathrm{T}^* X_0^\circ = \pi_2^*\Lambda^p\mathrm{T}^*(S^3/\mu_k) \oplus (\dif r \wedge \pi_2^*\Lambda^{p-1}\mathrm{T}^*(S^3/\mu_k)).\]
		Any $p$-form $\varphi \in \Omega^p(X_0^\circ)$ therefore decomposes uniquely as $\varphi(r, y) = \alpha_r(y) + \dif r \wedge \gamma_r(y)$, where $\alpha_r \in \Omega^p(S^3/\mu_k)$ and $\gamma_r \in \Omega^{p-1}(S^3/\mu_k)$ are smooth $r$-dependent forms. Since $\rho(r_0)(r, y) = (r_0 r, y)$ satisfies $\rho(r_0)^*r = r_0 r$ and $\rho(r_0)^*(\dif r) = r_0\,\dif r$, we have $(\rho(r_0)^*\varphi)(r, y) = \alpha_{r_0 r}(y) + r_0\,\dif r \wedge \gamma_{r_0 r}(y)$. For $\varphi = \varphi_{(W)} \in \Omega^p_{\mathrm{rad}}(X_0^\circ)_W$, the condition $\rho(r_0)^*\varphi_{(W)} = r_0^W\varphi_{(W)}$ forces $\alpha_{r_0 r} = r_0^W\alpha_r$ and $r_0\gamma_{r_0 r} = r_0^W\gamma_r$; setting $r = 1$ and replacing $r_0$ by $r$ yields
		\[
		\varphi_{(W)} \;=\; r^W\pi_2^*\alpha + r^{W-1}\dif r \wedge \pi_2^*\gamma
		\]
		with $\alpha := \alpha_1 = \iota_{\{r=1\}}^*\varphi_{(W)} \in \Omega^p(S^3/\mu_k)$ and $\gamma := \gamma_1 = \iota_{\{r=1\}}^*(\iota_{\del_r}\varphi_{(W)}) \in \Omega^{p-1}(S^3/\mu_k)$. As shown below~\eqref{eq:l2_cone_poincare} in Subsection~\ref{sec:l2_cohomology_final_ext}, if $\{\theta^1, \theta^2, \theta^3\}$ is a local $g_{S^3/\mu_k}$-orthonormal coframe on $S^3/\mu_k$ (so $g_{S^3/\mu_k} = \sum_{a=1}^3 \theta^a \otimes \theta^a$), then $g_{\mathrm{orb}} = \dif r \otimes \dif r + r^2 g_{S^3/\mu_k} = \dif r \otimes \dif r + \sum_{a=1}^3 (r\pi_2^*\theta^a) \otimes (r\pi_2^*\theta^a)$ has orthonormal coframe $\{\dif r, r\pi_2^*\theta^1, r\pi_2^*\theta^2, r\pi_2^*\theta^3\}$. Expressing $\pi_2^*\alpha$ and $\dif r \wedge \pi_2^*\gamma$ in this orthonormal coframe picks up a factor of $r^{-1}$ for each horizontal covector $\pi_2^*\theta^a = r^{-1}(r\pi_2^*\theta^a)$, so $\abs{\pi_2^*\alpha}_{g_{\mathrm{orb}}}(r, y) = r^{-p}\abs{\alpha}_{g_{S^3/\mu_k}}(y)$ and $\abs{\dif r \wedge \pi_2^*\gamma}_{g_{\mathrm{orb}}}(r, y) = r^{-(p-1)}\abs{\gamma}_{g_{S^3/\mu_k}}(y)$. Multiplying by $r^W$ and $r^{W-1}$ and using the pointwise orthogonality of $\dif r$ to $\pi_2^*\theta^a$ yields
		\[
		\abs{\varphi_{(W)}}_{g_{\mathrm{orb}}}(r, y) \;=\; r^{W - p}\Big(\abs{\alpha}_{g_{S^3/\mu_k}}^2(y) + \abs{\gamma}_{g_{S^3/\mu_k}}^2(y)\Big)^{1/2} \;=\; r^{W - p}\abs{\varphi_{(W)}}_{g_{\mathrm{orb}}}(1, y).
		\]
		Replacing $(1, y)$ by an arbitrary point $s = (r, y) \in X_0^\circ$ and evaluating at $\rho(r_0)s = (r_0 r, y)$ gives~\eqref{eq:pointwise_norm_scaling}. For a general expansion $\varphi = \sum_{W \ge W_0} \varphi_{(W)}$ with minimal non-zero radial weight $W_0$, the reverse triangle inequality and~\eqref{eq:pointwise_norm_scaling} yield, for all $r_0 \in (0, 1]$,
		\begin{align*}
			\Big|\,\abs{\varphi}_{g_{\mathrm{orb}}}\big(\rho(r_0)s\big) - r_0^{W_0 - p}\abs{\varphi_{(W_0)}}_{g_{\mathrm{orb}}}(s)\,\Big| \;&\le\; \sum_{W \ge W_0 + 1} r_0^{W - p}\abs{\varphi_{(W)}}_{g_{\mathrm{orb}}}(s)\\
			\;&=\; r_0^{W_0 - p}\cdot O(r_0) \qquad \text{as } r_0 \to 0^+,
		\end{align*}
		which establishes~\eqref{eq:leading_norm_asymptotic}.
		
		\item
		\begin{enumerate}[(a)]
			\item Suppose $\varphi = \iota_{X_0^\circ}^*\widetilde{\Phi}$ is the restriction of a smooth $p$-form $\widetilde{\Phi} \in \Omega^p(M)$ defined on a neighborhood of $x = (0,0,0)$ in $M \cong \CC^3$. The Taylor expansion of $\widetilde{\Phi}$ at $(0,0,0)$ is generated by polynomial differential monomials $z^A \quer{z}^B \dif z_I \wedge \dif\quer{z}_J$ with non-negative exponents $A_a, B_b \ge 0$ and $\abs{I} + \abs{J} = a + b = p$. Since each coordinate weight on $M \cong \CC^3$ satisfies $w_i \in \{2, k, k\} \ge 2$, equation~\eqref{eq:monomial_bidegree_weights} implies that every term of bidegree $(a, b)$ in the Taylor expansion of $\widetilde{\Phi}$ satisfies $w_+ \ge 2a \ge 0$, $w_- \ge 2b \ge 0$, and $W = w_+ + w_- \ge 2(a + b) = 2p$. Because $P(u, v, w) = u^k + vw$ satisfies $P(\rho(t)s) = t^{2k}P(s)$ (Proposition~\ref{prop:subreg_slice_weights}(i)), $X_0^\circ = \{P = 0\} \setminus \{0\}$ is $\rho(t)$-stable and the inclusion $\iota_{X_0^\circ} \colon X_0^\circ \hookrightarrow M \setminus \{0\}$ satisfies $\rho(t) \circ \iota_{X_0^\circ} = \iota_{X_0^\circ} \circ \rho(t)|_{X_0^\circ}$ (Remark~\ref{rem:weight_expansion_scope}(i)). Hence $\iota_{X_0^\circ}^* \circ \rho(t)^* = (\rho(t)|_{X_0^\circ})^* \circ \iota_{X_0^\circ}^*$, so $\iota_{X_0^\circ}^*$ preserves the $(w_+,w_-)$-weight spaces and $\varphi = \iota_{X_0^\circ}^*\widetilde{\Phi}$ satisfies $\varphi_{(w_+,w_-)} = 0$ whenever $w_+ < 0$, $w_- < 0$, or $W < 2p$.
			\item Suppose $\pi_{\mu_k}^*\varphi$ extends to a smooth $\mu_k$-invariant $p$-form $\widehat{\Phi} \in \Omega^p(\CC^2)$ across $0 \in \CC^2$. The Taylor expansion of $\widehat{\Phi}$ at $0 \in \CC^2$ is generated by polynomial monomials $\zeta^A \quer{\zeta}^B \dif\zeta_I \wedge \dif\quer{\zeta}_J$ in the coordinates $(\zeta_1, \zeta_2)$ with $A_a, B_b \ge 0$ and $\abs{I} + \abs{J} = p$. Under the scalar dilation $\tilde{\rho}(r_0)(\zeta_1, \zeta_2) = (r_0\zeta_1, r_0\zeta_2)$ of weight $1$ ($r_0 \in \RR_{>0}$), each such monomial has radial weight $W = \abs{A} + \abs{B} + \abs{I} + \abs{J} \ge \abs{I} + \abs{J} = p$. Since $\pi_{\mu_k} \circ \tilde{\rho}(r_0) = \rho(r_0) \circ \pi_{\mu_k}$ by Lemma~\ref{lem:poincare_residue_quotient_metric}(ii), we have $\tilde{\rho}(r_0)^*(\pi_{\mu_k}^*\varphi_{(W)}) = \pi_{\mu_k}^*(\rho(r_0)^*\varphi_{(W)}) = r_0^W\pi_{\mu_k}^*\varphi_{(W)}$; because $\pi_{\mu_k} \colon \CC^2 \setminus \{0\} \to X_0^\circ$ is a surjective local diffeomorphism, $\pi_{\mu_k}^*$ is injective, forcing $\varphi_{(W)} = 0$ for all $W < p$.
			\item On the bounded conical neighborhood $B_\eps(x) \cap X_0^\circ = (0, \eps] \times (S^3/\mu_k)$ of Lemma~\ref{lem:poincare_residue_quotient_metric}(iii), every point has the form $(r, y) = \rho(r)(1, y)$ with $r \in (0, \eps]$ and $y \in S^3/\mu_k = \{r = 1\}$ (Remark~\ref{rem:weight_expansion_scope}(iii)). Evaluating~\eqref{eq:leading_norm_asymptotic} at the basepoint $s = (1, y) \in S^3/\mu_k$ with $r_0 = r$ gives
			\[
			\abs{\varphi}_{g_{\mathrm{orb}}}(r, y) \;=\; r^{W_0 - p}\Big(\abs{\varphi_{(W_0)}}_{g_{\mathrm{orb}}}(1, y) + O(r)\Big),
			\]
			uniformly in $y \in S^3/\mu_k$ as $r \to 0^+$.
			Because the unit link $S^3/\mu_k$ is compact and $\varphi_{(W_0)} \neq 0$, the continuous function $y \mapsto \abs{\varphi_{(W_0)}}_{g_{\mathrm{orb}}}(1, y)$ is bounded on $S^3/\mu_k$ and attains a strictly positive maximum, so $\abs{\varphi}_{g_{\mathrm{orb}}}(r, y)$ remains bounded on $(0, \eps] \times (S^3/\mu_k)$ as $r \to 0^+$ if and only if $W_0 - p \ge 0 \iff W_0 \ge p$, and blows up at rate $r^{-(p - W_0)}$ when $W_0 < p$. \qedhere
		\end{enumerate}
	\end{enumerate}
\end{proof}

We proceed to specialize Theorem~\ref{thm:algebraic_extension_criterion} in four corollaries to: (1)~holomorphic and antiholomorphic forms, (2)~smooth forms and flag-manifold pullbacks of mixed bidegree, (3)~closed and exact forms via the algebraic Euler contracting homotopy, and (4)~$L^2$-integrable forms and local $L^2$-cohomology.

\begin{corollary}[Effect on Holomorphic and Antiholomorphic Forms]\label{cor:holomorphic_antiholomorphic_filter}
	Let $\varphi \in \Omega^{p,0}(X_0^\circ)$ be a holomorphic $p$-form (respectively, $\quer{\varphi} \in \Omega^{0,p}(X_0^\circ)$ an antiholomorphic $p$-form) with $p \ge 1$ (for instance, the transverse restriction $\varphi := \Phi\vert{}_{X_0^\circ}$ of a holomorphic $p$-form $\Phi \in \Omega^{p,0}(\Oreg)$):
	\begin{enumerate}[(i)]
		\item The pullback $\pi_{\mu_k}^*\varphi$ extends uniquely to a holomorphic $(p,0)$-form across $0 \in \CC^2$, inducing a convergent weight expansion of $\varphi$ into purely holomorphic weight components $\varphi_{(w_+, 0)} \in \Omega^{p,0}(X_0^\circ)_{(w_+, 0)}$ of antiholomorphic weight $w_- = 0$ and radial weight $W = w_+ \ge p$ (respectively, $\quer{\varphi}_{(0, w_-)} \in \Omega^{0,p}(X_0^\circ)_{(0, w_-)}$ of holomorphic weight $w_+ = 0$ and radial weight $W = w_- \ge p$):
		\[
		\varphi \;=\; \sum_{w_+ \ge p} \varphi_{(w_+, 0)}, \qquad \rho(t)^*\varphi_{(w_+, 0)} \;=\; t^{w_+} \varphi_{(w_+, 0)}
		\]
		(respectively, $\rho(t)^*\quer{\varphi}_{(0, w_-)} = \quer{t}^{w_-} \quer{\varphi}_{(0, w_-)}$)  for all $t \in \CC^\times$.
		In particular, every holomorphic $(p,0)$-form on $X_0^\circ$ satisfies $W_0 \ge p$ and is pointwise $g_{\mathrm{orb}}$-bounded near $x$.
		\item  If $\varphi$ extends across $x = (0,0,0)$ as the restriction of a smooth (or holomorphic) $p$-form on the ambient affine slice $M \cong \CC^3$, then $\varphi_{(w_+, 0)} = 0$ for all $w_+ < 2p$. 
		
		In particular, any holomorphic $(p,0)$-form on $X_0^\circ$ with minimal weight in the range $p \le w_0 < 2p$ (such as $\Omega_{\mathrm{can}} \in \Omega^{2,0}(X_0^\circ)_{(2,0)}$ in Lemma~\ref{lem:poincare_residue_quotient_metric}(i), where $p = 2$ and $w_0 = 2 < 2p = 4$) is $g_{\mathrm{orb}}$-bounded and extends across $0 \in \CC^2$ on the Kleinian cover $\CC^2$, but cannot extend smoothly to the ambient slice $M \cong \CC^3$.
		\item A lifted holomorphic form $\tilde{p}_2^*\Phi \in \Omega^{p,0}(\TOreg)$ extends holomorphically to the entire resolution $\nild$ if and only if it extends holomorphically across the codimension-$1$ subregular divisor $\TOsubreg = \inv{p_2}(\Osubreg)$.
	\end{enumerate}
\end{corollary}

\begin{proof}
	\begin{enumerate}[(i)]
		\item Because $\pi_{\mu_k}(\zeta_1, \zeta_2) = (-\zeta_1\zeta_2, \zeta_1^k, -(-\zeta_2)^k)$ in Lemma~\ref{lem:poincare_residue_quotient_metric}(ii) is given in the local holomorphic coordinate charts $U_u, U_v, U_w$ of $X_0^\circ$ (Lemma~\ref{lem:poincare_residue_quotient_metric}(i)) by holomorphic polynomials in $(\zeta_1, \zeta_2)$, the quotient map $\pi_{\mu_k} \colon \CC^2 \setminus \{0\} \to X_0^\circ$ is a holomorphic covering map, so $\pi_{\mu_k}^*\varphi \in \Omega^{p,0}(\CC^2 \setminus \{0\})$ is a holomorphic $(p,0)$-form on $\CC^2 \setminus \{0\}$. Since $\codim_{\CC^2}(\{0\}) = 2 \ge 2$, Theorem~\ref{hartogs} (Hartogs' Extension Theorem) implies that $\pi_{\mu_k}^*\varphi$ extends uniquely to a holomorphic $(p,0)$-form on $\CC^2$, whose globally convergent Taylor series at $0 \in \CC^2$ is generated by holomorphic monomials $\zeta_1^{A_1}\zeta_2^{A_2}\,\dif\zeta_I$ ($A_1, A_2 \in \ZZ_{\ge 0}$, $\abs{I} = p$), each transforming under $\tilde{\rho}(t)(\zeta_1, \zeta_2) = (t\zeta_1, t\zeta_2)$ by $t^{A_1 + A_2 + p}\quer{t}^{\,0}$ with $w_- = 0$ and $W = w_+ = A_1 + A_2 + p \ge p$, and thus decomposes $\pi_{\mu_k}^*\varphi = \sum_{w_+ \ge p} \widetilde{\varphi}_{(w_+, 0)}$ into homogeneous polynomial $(p,0)$-forms satisfying $\tilde{\rho}(t)^*\widetilde{\varphi}_{(w_+, 0)} = t^{w_+}\widetilde{\varphi}_{(w_+, 0)}$ for all $t \in \CC^\times$ (vanishing if $p \ge 3$). Since the linear action of $\mu_k = \{\operatorname{diag}(\xi, \xi^{-1}) \mid \xi^k = 1\}$ on $\CC^2$ commutes with the scalar dilation $\tilde{\rho}(t)(\zeta_1, \zeta_2) = (t\zeta_1, t\zeta_2)$, it preserves each homogeneous degree-$w_+$ summand; by $\mu_k$-invariance of $\pi_{\mu_k}^*\varphi$ and uniqueness of the Taylor expansion, each $\widetilde{\varphi}_{(w_+, 0)}$ is individually $\mu_k$-invariant and descends via $\pi_{\mu_k}$ to a holomorphic $(p,0)$-form $\varphi_{(w_+, 0)}$ on $X_0^\circ$. By Lemma~\ref{lem:poincare_residue_quotient_metric}(ii) ($\pi_{\mu_k}^* \circ \rho(t)^* = \tilde{\rho}(t)^* \circ \pi_{\mu_k}^*$ and injectivity of $\pi_{\mu_k}^*$), each component satisfies $\rho(t)^*\varphi_{(w_+, 0)} = t^{w_+}\varphi_{(w_+, 0)}$, so $\varphi_{(w_+, 0)} \in \Omega^{p,0}(X_0^\circ)_{(w_+, 0)}$ (and complex conjugation gives the antiholomorphic case with $w_+ = 0$ and $W = w_- \ge p$). Pointwise $g_{\mathrm{orb}}$-boundedness near $x$ for $\varphi \neq 0$ (where $W_0 = w_0 \ge p$) then follows from Theorem~\ref{thm:algebraic_extension_criterion}(iii)(c) (and is trivial when $\varphi = 0$).
		\item By Theorem~\ref{thm:algebraic_extension_criterion}(iii)(a) applied to $\varphi = \sum_{w_+ \ge p} \varphi_{(w_+, 0)}$ (for which $w_- = 0$ and $W = w_+ + w_- = w_+$), smooth extension of $\varphi$ across $x \in M \cong \CC^3$ requires $\varphi_{(w_+, 0)} = 0$ for all $w_+ < 2p$. Consequently, if a holomorphic $(p,0)$-form $\varphi \in \Omega^{p,0}(X_0^\circ)$ has minimal weight $w_0$ satisfying $p \le w_0 < 2p$, then:
		\begin{itemize}
			\item $\varphi$ is pointwise $g_{\mathrm{orb}}$-bounded on $B_\eps(x) \cap X_0^\circ$ as $r \to 0^+$ by Theorem~\ref{thm:algebraic_extension_criterion}(iii)(c) (since $W_0 = w_0 \ge p$),
			\item its pullback $\pi_{\mu_k}^*\varphi$ extends holomorphically across $0 \in \CC^2$ on the smooth covering space $\CC^2$ of $X_0 \cong \CC^2/\mu_k$ by part~(i);
			\item yet $\varphi$ cannot extend as the restriction of a smooth $p$-form on the ambient slice $M \cong \CC^3$, because $\varphi_{(w_0, 0)} \neq 0$ with $w_0 < 2p$ contradicts the necessary condition above.
		\end{itemize}
		In particular, by Lemma~\ref{lem:poincare_residue_quotient_metric}(i)--(ii), $\Omega_{\mathrm{can}} \in \Omega^{2,0}(X_0^\circ)_{(2,0)}$ satisfies $p = 2 \le w_0 = 2 < 2p = 4$ and pulls back to the globally holomorphic $2$-form $\pi_{\mu_k}^*\Omega_{\mathrm{can}} = k\,\dif\zeta_1 \wedge \dif\zeta_2$ on $\CC^2$.
		\item This was proven in Corollary~\ref{cor:hartogs_subreg_reduction}. \qedhere
	\end{enumerate}
\end{proof}
	
The following results apply the transverse weight criterion to smooth differential forms on $\Oreg$: unconditionally to pullbacks $f_K^*\omega_K$ of real-analytic (and left-$K$-invariant) forms on $K/T$ (in particular, the even characteristic forms $f_K^*\omega_\lambda, f_K^*p_j(F_{\ttt})$ and the pulled-back relative transgression primitives $-f_K^*\alpha_j$ from Subsection~\ref{sec:exactness_pullbacks}) as well as to any interior primitive $\beta$ (such as $\beta_\lambda$) or odd cohomology representative $\eta_j^{\mathrm{reg}}$ whose transverse restriction admits a raywise radial expansion.

\begin{definition}[Raywise Radial and Bihomogeneous Expansions]\label{def:raywise_radial_expansion}
	Let $\varphi \in \Omega^p(X_0^\circ)$ ($p \ge 0$) be a smooth $p$-form on $X_0^\circ$, and fix a basepoint $s \in X_0^\circ$:
	\begin{enumerate}[(i)]
		\item We say that $\varphi$ admits a \emph{raywise asymptotic radial expansion} of minimal radial weight $W_0(s) \in \ZZ$ at $s$ if there exist covectors $\sigma_W(s) \in \Lambda^p\mathrm{T}_s^* X_0^\circ$ ($W \ge W_0(s)$) with $\sigma_{W_0(s)}(s) \neq 0$ such that
		\begin{equation}\label{eq:raywise_radial_expansion}
			\big(\rho(r_0)^*\varphi\big)_s \;\sim\; \sum_{W \ge W_0(s)} r_0^W\,\sigma_W(s) \qquad \text{as } r_0 \to 0^+,
		\end{equation}
		meaning that 
		\begin{equation}\label{eq:raywise_radial_expansion2}
			\big(\rho(r_0)^*\varphi\big)_s = \sum_{W = W_0(s)}^N r_0^W\,\sigma_W(s) + O(r_0^{N+1}) \in \Lambda^p\mathrm{T}_s^* X_0^\circ,
		\end{equation}
		for every $N \ge W_0(s)$.
		\item More strongly, we say that $\varphi$ admits a \emph{raywise bihomogeneous asymptotic expansion} at $s$ if there exist an integer lower bound $M \in \ZZ$ and covectors $\sigma_{(w_+, w_-)}(s) \in \Lambda^p\mathrm{T}_s^* X_0^\circ$ ($w_+, w_- \ge M$, not all zero) such that for every $N \ge 2M$,
		\begin{equation}\label{eq:raywise_bihomog_expansion}
			\big(\rho(t)^*\varphi\big)_s \;=\; \sum_{\substack{w_+, w_- \ge M \\ w_+ + w_- \le N}} t^{w_+}\quer{t}^{w_-}\,\sigma_{(w_+, w_-)}(s) + O\big(\abs{t}^{N+1}\big) \qquad \text{as } t \to 0 \text{ in } \CC^\times
		\end{equation}
		(note that for each total weight $W = w_+ + w_- \ge 2M$, the lower bound $w_+, w_- \ge M$ leaves only finitely many summands).
	\end{enumerate}
\end{definition}

\begin{lemma}[Existence of Raywise Expansions]\label{lem:raywise_expansion_existence}
	The expansions of Definition~\ref{def:raywise_radial_expansion} hold in particular for the following classes of differential forms $\varphi \in \Omega^p(X_0^\circ)$:
	\begin{enumerate}[(i)]
		\item \emph{Globally Expandable, Algebraic, and Smooth Forms:}
		\begin{enumerate}[(a)]
			\item If $\varphi$ admits a global asymptotic radial expansion $\varphi \sim \sum_{W \ge W_0} \varphi_{(W)}$ as in Theorem~\ref{thm:algebraic_extension_criterion}(iii) and Remark~\ref{rem:weight_expansion_scope}(ii) (in particular, if $\varphi \in \Omega^p_{\mathrm{alg}}(X_0^\circ)$ or $\varphi \in \Omega^p_{\mathrm{rad}}(X_0^\circ)_W$, such as a link pullback $\pi_2^*\gamma$), then $\varphi$ satisfies~\eqref{eq:raywise_radial_expansion} at every $s \in X_0^\circ$ with $\varphi_{(W_0)}(s) \neq 0$, with $\sigma_W(s) = (\varphi_{(W)})_s$ and $W_0(s) = W_0$ (and every non-zero $\varphi \in \Omega^p_{\mathrm{alg}}(X_0^\circ)$ satisfies~\eqref{eq:raywise_bihomog_expansion} at every $s \in X_0^\circ$ where $\varphi$ does not vanish everywhere along $\rho(\CC^\times)s$).
			\item If $\varphi$ extends smoothly across $0 \in M \cong \CC^3$ (or if $\pi_{\mu_k}^*\varphi$ extends smoothly across $0 \in \CC^2$), then at every $s \in X_0^\circ$ where the Taylor expansion at the origin does not vanish everywhere along $t \mapsto \rho(t)s$ (resp.\ along $r_0 \mapsto \rho(r_0)s$), $\varphi$ satisfies~\eqref{eq:raywise_bihomog_expansion} with $M = 0$ (resp.~\eqref{eq:raywise_radial_expansion} with $W_0(s) \ge 2p$, or $W_0(s) \ge p$ on $\CC^2$).
		\end{enumerate}
		\item \emph{Flag-Manifold Pullbacks:} Let $\omega_K \in \Omega^p(K/T; \CC)$ ($p \ge 1$) be a real-analytic $p$-form on $K/T$ (in particular, any left-$K$-invariant form $\omega_K \in \prescript{K}{}{\Omega}^p(K/T; \CC)$), and set $\varphi := (f_K^*\omega_K)|_{X_0^\circ} \in \Omega^p(X_0^\circ)$. Then for every basepoint $s \in X_0^\circ$:
		\begin{enumerate}[(a)]
			\item As $t \to 0$ in $\CC^\times$, the flag orbit $\lambda(\inv{t}) \cdot f(s) \in G/B$ converges to a $\lambda$-fixed point $b_0 \in \Bor_x \subset G/B$.
			\item There exist $\eps > 0$, $M \in \ZZ$, and covectors $\sigma_{(w_+, w_-)}(s) \in \Lambda^p\mathrm{T}_s^* X_0^\circ$ ($w_+, w_- \ge M$) such that $(\rho(t)^*\varphi)_s$ admits an absolutely convergent bihomogeneous Laurent expansion
			\begin{equation}\label{eq:flag_bihomog_laurent}
				\big(\rho(t)^*\varphi\big)_s \;=\; \sum_{w_+, w_- \ge M} t^{w_+}\quer{t}^{w_-}\,\sigma_{(w_+, w_-)}(s) \qquad \forall t \in \CC^\times \text{ with } 0 < \abs{t} \le \eps.
			\end{equation}
			\item In particular, whenever $\varphi$ does not vanish everywhere along the contracting ray $r_0 \mapsto \rho(r_0)s$ (with $r_0 > 0$), $\varphi$ satisfies both~\eqref{eq:raywise_radial_expansion} and~\eqref{eq:raywise_bihomog_expansion} at $s$ (with convergent radial expansion $\sum_{W \ge W_0(s)} r_0^W\sigma_W(s)$ for $0 < r_0 \le \eps$).
		\end{enumerate}
	\end{enumerate}
\end{lemma}

\begin{proof}
	\begin{enumerate}[(i)]
		\item
		\begin{enumerate}[(a)]
			\item If $\varphi \sim \sum_{W \ge W_0} \varphi_{(W)}$ globally in the sense of Remark~\ref{rem:weight_expansion_scope}(ii), then $(\rho(r_0)^*\varphi_{(W)})_s = r_0^W(\varphi_{(W)})_s$ and $\abs{\rho(r_0)^*(\varphi - \sum_{W = W_0}^N \varphi_{(W)})}_{g_{\mathrm{orb}}}(s) = O(r_0^{N+1})$ as $r_0 \to 0^+$, which is~\eqref{eq:raywise_radial_expansion} with $\sigma_W(s) = (\varphi_{(W)})_s$ and $W_0(s) = W_0$ whenever $(\varphi_{(W_0)})_s \neq 0$. For $\varphi \in \Omega^p_{\mathrm{alg}}(X_0^\circ)$, the finite sum~\eqref{eq:bigraded_weight_expansion} directly yields~\eqref{eq:raywise_bihomog_expansion}.
			\item If $\varphi = \iota^*\widetilde{\Phi}$ for a smooth $p$-form $\widetilde{\Phi}$ near $0 \in M \cong \CC^3$, expanding the coefficients of $\widetilde{\Phi}$ by Taylor's theorem at $0$ in $(u, v, w, \quer{u}, \quer{v}, \quer{w})$ and applying $\rho(t)^*(u, v, w) = (t^2 u, t^k v, t^k w)$ produces an asymptotic expansion in non-negative integer powers $t^{w_+}\quer{t}^{w_-}$ ($M = 0$) with $w_+ + w_- \ge 2p$ (since $\min(2, k, k) = 2$). The analogous Taylor expansion of $\pi_{\mu_k}^*\varphi$ at $0 \in \CC^2$ under $(\zeta_1, \zeta_2) \mapsto (t\zeta_1, t\zeta_2)$ yields $M = 0$ and $w_+ + w_- \ge p$.
		\end{enumerate}
		
		\item
		\begin{enumerate}[(a)]
			\item For fixed $s \in X_0^\circ = S_x \cap \Oreg$, the contracting orbit map $t \mapsto \rho(t)s$ is a polynomial morphism $\CC^\times \to X_0^\circ \subset \Oreg$ (Definition~\ref{def:contracting_1ps_action}(ii) and Proposition~\ref{prop:subreg_ak_singularity}(i)), and $f = p_1 \circ \tilde{p}_2^{-1} \colon \Oreg \to G/B$ is a morphism of algebraic varieties (Proposition~\ref{prop:springer_proj_birat} and Remark~\ref{pullback}). By Lemma~\ref{lem:springer_slodowy_intertwining}(ii), their composition is the flag orbit morphism
			\[
			\gamma_s \colon \CC^\times \longrightarrow G/B, \qquad \gamma_s(t) \;=\; f\big(\rho(t)s\big) \;=\; \lambda(\inv{t}) \cdot f(s).
			\]
			Since $\mathbb{A}^1_\CC$ is a nonsingular affine (and therefore quasiprojective) curve over $\CC$, it is isomorphic to an abstract nonsingular curve (\cite[Chapter~I, Proposition~6.7]{hartsh77}), while $G/B$ is a smooth, irreducible projective  variety (Proposition~\ref{prop:springer_proj_birat}; irreducibility follows from that of $G$ in Proposition~\ref{nilirr}). Applying the curve-extension theorem (\cite[Chapter~I, Proposition~6.8]{hartsh77}) to $\gamma_s$ on $\CC^\times = \mathbb{A}^1_\CC \setminus \{0\}$ therefore yields a unique morphism of algebraic varieties $\bar{\gamma}_s \colon \mathbb{A}^1_\CC \to G/B$ extending $\gamma_s$. Because any morphism of complex algebraic varieties is locally given in affine charts by polynomials, $\bar{\gamma}_s$ is continuous in the classical Hausdorff topology, giving the limit $b_0 := \bar{\gamma}_s(0) = \lim_{t \to 0} \lambda(\inv{t}) \cdot f(s) \in G/B$. For any $c \in \CC^\times$, continuity of left translation by $\lambda(c)$ yields $\lambda(c) \cdot b_0 = \lim_{t \to 0} \lambda((c^{-1}t)^{-1}) \cdot f(s) = b_0$, so $b_0$ is $\lambda$-fixed. Finally, for every $t \in \CC^\times$, Lemma~\ref{lem:springer_slodowy_intertwining}(ii) and Remark~\ref{pullback} give $\big(\lambda(\inv{t}) \cdot f(s), \, \rho(t)s\big) = \big(f(\rho(t)s), \, \rho(t)s\big) \in \nild \subset \mathcal{B} \times \nil$. Since $\nild$ is Zariski-closed in $\mathcal{B} \times \nil$ (see the proof of Proposition~\ref{prop:springer_proj_birat}), it is in particular closed in the classical complex-analytic product topology on $\mathcal{B} \times \nil \hookrightarrow \PP^M \times \g$; letting $t \to 0$ therefore yields $(b_0, x) \in \nild$, i.e., $b_0 \in \Bor_x$.
			
			\item From the proof of Proposition~\ref{prop:springer_proj_birat}, $G/B$ admits a closed immersion $G/B \hookrightarrow \PP^L$. Relabeling the homogeneous coordinates $[Z_0 : \dots : Z_L]$ on $\PP^L$ so that $Z_0(b_0) \neq 0$, let $U_{\mathrm{aff}} := \{Z_0 \neq 0\} \cong \CC^L$ be the standard affine open chart with shifted coordinates $z_a := Z_a/Z_0 - Z_a(b_0)/Z_0(b_0)$ ($a = 1, \dots, L$), so that $z_a(b_0) = 0$. Then $U := G/B \cap U_{\mathrm{aff}}$ is a Zariski-open neighborhood of $b_0$ in $G/B$ on which each $z_a|_U$ is a regular (and holomorphic) function. Because $G/B \hookrightarrow \PP^L$ is a holomorphic embedding of a smooth complex manifold of dimension $N := \dim_\CC(G/B) = k(k-1)/2$, the tangent inclusion $\mathrm{T}_{b_0}^{1,0}(G/B) \hookrightarrow \mathrm{T}_{b_0}^{1,0}U_{\mathrm{aff}}$ is injective; dually, the restricted differentials $\dif_{b_0}(z_1|_U), \dots, \dif_{b_0}(z_L|_U)$ span $\mathrm{T}_{b_0}^{*(1,0)}(G/B)$. Relabeling $z_1, \dots, z_L$ so that $\dif_{b_0}(z_1|_U), \dots, \dif_{b_0}(z_N|_U)$ form a basis of $\mathrm{T}_{b_0}^{*(1,0)}(G/B)$, the holomorphic map $z := (z_1|_U, \dots, z_N|_U) \colon U \to \CC^N$ has bijective complex differential $\dif_{b_0} z \colon \mathrm{T}_{b_0}^{1,0}(G/B) \xrightarrow{\sim} \mathrm{T}_0^{1,0}\CC^N$. By the holomorphic inverse function theorem (shrinking to a polydisc around $0 = z(b_0)$), there exist $\delta_0 > 0$ and a classical open neighborhood $U_0 \subset U$ of $b_0$ such that $z|_{U_0} \colon U_0 \xrightarrow{\sim} D_{\delta_0} := \{\zeta \in \CC^N \mid \abs{\zeta_a} < \delta_0 \;\forall a\}$ is a biholomorphism.
			
			On $X_0^\circ = \{u^k + vw = 0\} \setminus \{0\}$, $v$ and $w$ cannot vanish simultaneously, so $s = (u_s, v_s, w_s)$ lies in the Zariski-open chart $U_v := \{s' = (u, v, w) \in X_0^\circ \mid v \neq 0\}$ (parametrized algebraically by $\iota_v \colon \CC \times \CC^\times \xrightarrow{\sim} U_v$, $\iota_v(u, v) := (u, v, -u^k/v)$) or symmetrically in $U_w$; assume without loss of generality that $s \in U_v$. The map
			\[
			\Psi \colon \CC^\times \times (\CC \times \CC^\times) \longrightarrow G/B, \qquad \Psi(t, u, v) \;:=\; \lambda(\inv{t}) \cdot f\big(\iota_v(u, v)\big),
			\]
			is a morphism of algebraic varieties. Since $U \subset G/B$ is Zariski-open, it is also open in the classical complex-analytic topology on $G/B$; because $\Psi(t, u_s, v_s) = \lambda(\inv{t}) \cdot f(s) \to b_0 \in U$ as $t \to 0$ by part~(a), there exists $t_0 \in \CC^\times$ with $(t_0, u_s, v_s) \in \Psi^{-1}(U)$. By definition of regular functions on the Zariski-open subset $\Psi^{-1}(U) \subset \mathbb{A}^3_\CC$, there is a Zariski-open neighborhood $V \subset \Psi^{-1}(U)$ of $(t_0, u_s, v_s)$ on which each coordinate $z_a \circ \Psi$ ($a = 1, \dots, N$) is a rational function $P_a(t, u, v)/Q_a(t, u, v)$ with $P_a, Q_a \in \CC[t, u, v]$ and $Q_a$ nowhere-vanishing on $V$. Consider the curve $C_s := \{(t, u_s, v_s) \mid t \in \CC^\times\} \cong \CC^\times$. Since $V \cap C_s$ is a non-empty Zariski-open subset of $C_s$ (containing $(t_0, u_s, v_s)$), its complement $C_s \setminus V$ in $C_s$ is a proper Zariski-closed subset of $\CC^\times$, hence finite. Choosing $\eps_0 > 0$ strictly smaller than the modulus of every point in $C_s \setminus V$ ensures that $(t, u_s, v_s) \in V$ for all $t \in \CC^\times$ with $0 < \abs{t} \le \eps_0$; in particular, each univariate polynomial $q_a(t) := Q_a(t, u_s, v_s)$ has no zeros on $0 < \abs{t} \le \eps_0$, and since $q_a$ has only finitely many roots in $\CC$, there exists $R > \eps_0$ such that $q_a(t) \neq 0$ on $0 < \abs{t} < R$ for all $a = 1, \dots, N$.
			
			For each $a = 1, \dots, N$, the rational function $t \mapsto P_a(t, u_s, v_s)/q_a(t)$ is holomorphic on $0 < \abs{t} < R$ and tends to $z_a(b_0) = 0$ as $t \to 0$, so $t = 0$ is a removable singularity; its holomorphic extension to the full open disk $\abs{t} < R$ therefore admits a Taylor series $z_a(\Psi(t, u_s, v_s)) = \sum_{n=1}^\infty c_{a, n} t^n$ converging absolutely on the closed subdisk $\abs{t} \le \eps_0 < R$. Likewise, for each $0 < \abs{t} \le \eps_0$, the set $V$ contains a classical open neighborhood of $(t, u_s, v_s)$ on which $z_a \circ \Psi = P_a/Q_a$; differentiating with respect to $u$ and $v$ at $(u_s, v_s)$ produces rational functions of $t$ with denominator $q_a(t)^2$, which are holomorphic on $0 < \abs{t} < R$ with at worst finite-order poles at $t = 0$. Choosing $m_0 \in \ZZ_{\ge 0}$ larger than all such pole orders, multiplying by $t^{m_0}$ removes the singularity at $t = 0$ on $\abs{t} < R$, yielding Laurent series in $t$ (with powers $\ge -m_0$) that converge absolutely on $0 < \abs{t} \le \eps_0$.
			
			Next, the inverse Iwasawa map $\psi^{-1} \colon K/T \to G/B$, $kT \mapsto kB$, is induced by the real-analytic inclusion $K \hookrightarrow G$ and has bijective differential $\kk/\ttt \xrightarrow{\sim} \g/\bb$ at $1T$ (Subsection~\ref{compred}); by $K$-equivariance and the real-analytic inverse function theorem, $\psi \colon G/B \xrightarrow{\sim} K/T$ is a real-analytic diffeomorphism. Moreover, every left-$K$-invariant form $\omega_K \in \prescript{K}{}{\Omega}^p(K/T; \CC)$ is automatically real-analytic: using a real-analytic local section $\sigma \colon U_K \to K$ on an open neighborhood $U_K \subset K/T$ of $p_0 := 1T$ (via the exponential map on a complement of $\ttt$ in $\kk$), left-invariance expresses $(\omega_K)_q = (\dif_q L_{\sigma(q)^{-1}})^*(\omega_K)_{p_0}$ in terms of real-analytic maps on $U_K$, and hence around every $k_0 T \in K/T$ by left translation. Thus $\psi^*\omega_K$ is real-analytic on $G/B$; choosing $\delta \in (0, \delta_0]$ sufficiently small and setting $U_\delta := (z|_{U_0})^{-1}(\{\zeta \in \CC^N \mid \abs{\zeta_a} < \delta \;\forall a\}) \subset U_0$, we have on the open polydisk $U_\delta$
			\[
			(\psi^*\omega_K)\big|_{U_\delta} \;=\; \sum_{\abs{I} + \abs{J} = p} c_{I, J}(z, \quer{z})\,\dif z_I \wedge \dif\quer{z}_J,
			\]
			where each $c_{I, J}(z, \quer{z})$ is an absolutely convergent power series on $\abs{z_a} < \delta$. Because $\Psi(t, u_s, v_s) \to b_0 \in U_0$ as $t \to 0$ (part~(a)) and $\sum_{n=1}^\infty \abs{c_{a, n}}\abs{t}^n \to 0$ as $t \to 0$, we may choose $\eps \in (0, \eps_0]$ so small that both $\Psi(t, u_s, v_s) \in U_0$ for all $0 < \abs{t} \le \eps$ and $\sum_{n=1}^\infty \abs{c_{a, n}}\eps^n < \delta$ for all $a = 1, \dots, N$ (whence $\Psi(t, u_s, v_s) \in U_\delta$ for all $0 < \abs{t} \le \eps$).
			
			For each fixed $t \in \CC^\times$ with $0 < \abs{t} \le \eps$, define $F_t \colon U_v \to G/B$ by $F_t(s') := \lambda(\inv{t}) \cdot f(s')$. By Lemma~\ref{lem:springer_slodowy_intertwining}(ii), $f \circ \rho(t)|_{U_v} = F_t$, whence $(\rho(t)^*\varphi)_s = (F_t^*(\psi^*\omega_K))_s$. Since $F_t(s) = \Psi(t, u_s, v_s) \in U_\delta$, $F_t$ maps an open neighborhood of $s$ in $U_v$ into $U_\delta$, giving
			\[
			\big(\rho(t)^*\varphi\big)_s \;=\; \sum_{\abs{I} + \abs{J} = p} c_{I, J}\big((z \circ F_t)(s), \, \quer{(z \circ F_t)(s)}\big)\,\big(\dif(z_I \circ F_t) \wedge \dif(\quer{z}_J \circ F_t)\big)_s.
			\]
			Here $(z_a \circ F_t)(s) = \sum_{n=1}^\infty c_{a, n} t^n$, so by the choice $\sum_{n=1}^\infty \abs{c_{a, n}}\eps^n < \delta$, substituting into $c_{I, J}$ yields an absolutely convergent power series in non-negative integer powers of $(t, \quer{t})$ on $\abs{t} \le \eps$. Because $(z_a \circ F_t \circ \iota_v)(u, v) = P_a(t, u, v)/Q_a(t, u, v)$ is holomorphic in $(u, v)$ near $(u_s, v_s)$, we have
			\[
			\dif_s(z_a \circ F_t) \;=\; \left.\frac{\del}{\del u}\!\left(\frac{P_a}{Q_a}\right)\right|_{(t, u_s, v_s)} (\dif u)_s \;+\; \left.\frac{\del}{\del v}\!\left(\frac{P_a}{Q_a}\right)\right|_{(t, u_s, v_s)} (\dif v)_s,
			\]
			whose coefficients are absolutely convergent Laurent series in $t$ (powers $\ge -m_0$) on $0 < \abs{t} \le \eps$, while $\dif_s(\quer{z}_a \circ F_t)$ is its complex conjugate (coefficients given by absolutely convergent Laurent series in $\quer{t}$ with powers $\ge -m_0$). Expanding the $p$-fold wedge products $\big(\dif(z_I \circ F_t) \wedge \dif(\quer{z}_J \circ F_t)\big)_s$ in the fixed ($t$-independent) basis $\{\theta_\nu(s)\}_{\nu=1}^{\binom{4}{p}}$ of $\Lambda^p\mathrm{T}_s^* X_0^\circ$ formed by $p$-fold wedge products of $(\dif u)_s, (\dif v)_s, (\dif\quer{u})_s, (\dif\quer{v})_s$, and taking Cauchy products with the coefficient series of $c_{I, J}$, yields for each $\theta_\nu(s)$ an absolutely convergent scalar Laurent series $\sum_{w_+, w_- \ge M} a_{\nu, w_+, w_-}(s)\,t^{w_+}\quer{t}^{w_-}$ on $0 < \abs{t} \le \eps$ with $M := -pm_0$. Setting $\sigma_{(w_+, w_-)}(s) := \sum_{\nu=1}^{\binom{4}{p}} a_{\nu, w_+, w_-}(s)\,\theta_\nu(s) \in \Lambda^p\mathrm{T}_s^* X_0^\circ$ establishes~\eqref{eq:flag_bihomog_laurent}.
			
			\item For any $N \ge 2M$ and $0 < \abs{t} \le \eps$, every tail term of~\eqref{eq:flag_bihomog_laurent} with $w_+ + w_- \ge N + 1$ has $w_+ + w_- - (N + 1) \ge 0$ and $\abs{t}/\eps \le 1$, so $\abs{t^{w_+}\quer{t}^{w_-}} = \abs{t}^{w_+ + w_-} \le (\abs{t}/\eps)^{N+1}\eps^{w_+ + w_-}$. Summing over all $w_+ + w_- \ge N + 1$ and using the finite constant $C := \sum_{w_+, w_- \ge M} \eps^{w_+ + w_-}\abs{\sigma_{(w_+, w_-)}(s)}_{g_{\mathrm{orb}}} < \infty$ (from absolute convergence of~\eqref{eq:flag_bihomog_laurent} at $t = \eps$) bounds the $g_{\mathrm{orb}}$-norm of the tail by $(C/\eps^{N+1})\abs{t}^{N+1} = O(\abs{t}^{N+1})$ as $t \to 0$. 
			
			Restricting~\eqref{eq:flag_bihomog_laurent} to real $t = r_0 \in (0, \eps]$ and grouping by total weight $W = w_+ + w_-$ (justified by absolute convergence, with  
			\[\sigma_W(s) := \sum_{\substack{w_+, w_- \ge M \\ w_+ + w_- = W}} \sigma_{(w_+, w_-)}(s)\]
			as finite inner sums) gives the absolutely convergent radial expansion 
			\[(\rho(r_0)^*\varphi)_s = \sum_{W \ge 2M} r_0^W\sigma_W(s)\]
			on $(0, \eps]$. 
			
			Because $\rho(r_0)$ is a diffeomorphism of $X_0^\circ$ (with smooth inverse $\rho(r_0^{-1})$), we conclude that $(\rho(r_0)^*\varphi)_s = 0$ if and only if $\varphi_{\rho(r_0)s} = 0$. Moreover, since $\varphi = (f|_{X_0^\circ})^*(\psi^*\omega_K)$ is real-analytic on $X_0^\circ$ and $(r_0, s') \mapsto \rho(r_0)s'$ is polynomial, the curve $r_0 \mapsto (\rho(r_0)^*\varphi)_s$ is real-analytic on the connected interval $(0, \infty)$; by the identity theorem, non-vanishing of $\varphi$ along the ray $r_0 \mapsto \rho(r_0)s$ ensures that $(\rho(r_0)^*\varphi)_s$ does not vanish everywhere on $(0, \eps]$. Hence at least one $\sigma_W(s)$ (and thus at least one $\sigma_{(w_+, w_-)}(s)$) is non-zero; letting $W_0(s) \ge 2M$ be the minimal index with $\sigma_{W_0(s)}(s) \neq 0$ establishes both~\eqref{eq:raywise_radial_expansion} and~\eqref{eq:raywise_bihomog_expansion}. \qedhere
		\end{enumerate}
	\end{enumerate}
\end{proof}

Unlike the purely holomorphic and antiholomorphic forms of Corollary~\ref{cor:holomorphic_antiholomorphic_filter}, smooth forms constructed via the non-holomorphic Iwasawa diffeomorphism $\psi \colon G/B \xrightarrow{\sim} K/T$ or the retraction $\Oreg \simeq \PSUk$ generally carry mixed $(a, b)$-bidegrees ($a + b = p$, Remark~\ref{rem:formtypes}(ii)), so their leading boundary behavior along a contracting ray $r_0 \mapsto \rho(r_0)s$ is governed by the total radial weight $W_0(s) \in \ZZ$ rather than a pure holomorphic grading.

\begin{corollary}[Effect on Smooth Forms and Flag-Manifold Pullbacks]\label{cor:smooth_forms_iwasawa_filter}
	Let $\Phi \in \Omega^p(\Oreg; \CC)$ (with $p \ge 1$) be a smooth differential form on $\Oreg$ with transverse restriction $\varphi := \Phi|_{X_0^\circ} \in \Omega^p(X_0^\circ)$:
	\begin{enumerate}[(i)]
		\item If $\Phi = f_K^*\omega_K$ is the pullback of a left-$K$-invariant form $\omega_K \in \prescript{K}{}{\Omega}^p(K/T; \CC)$, then at every basepoint $s \in X_0^\circ$, $S^1$-invariance forces $\sigma_{(w_+, w_-)}(s) = 0$ whenever $w_+ \neq w_-$ in the bihomogeneous Laurent expansion~\eqref{eq:flag_bihomog_laurent} of Lemma~\ref{lem:raywise_expansion_existence}(ii)(b). Consequently, every non-zero radial weight is even ($W = 2w_+ \in 2\ZZ$); in particular, whenever $\varphi$ does not vanish identically along $r_0 \mapsto \rho(r_0)s$, its minimal radial weight satisfies $W_0(s) \in 2\ZZ$.
		
		\item
		\begin{enumerate}[(a)]
			\item If $\varphi$ extends across $x$ as the restriction of a smooth $p$-form on an open neighborhood of $0 \in M \cong \CC^3$, then $\pi_{\mu_k}^*\varphi$ extends smoothly across $0 \in \CC^2$, in which case $\varphi$ is pointwise $g_{\mathrm{orb}}$-bounded on $B_\eps(x) \cap X_0^\circ$ for some $\eps > 0$. 
			
			Whenever $\varphi$ is pointwise $g_{\mathrm{orb}}$-bounded on $B_\eps(x) \cap X_0^\circ$ for some $\eps > 0$, we have $\lim_{r_0 \to 0^+} \rho(r_0)^*\varphi = 0$ pointwise on $X_0^\circ$, and at every basepoint $s \in X_0^\circ$ admitting a raywise asymptotic radial expansion~\eqref{eq:raywise_radial_expansion}, its minimal radial weight satisfies $W_0(s) \ge p \ge 1$ (with the sharper bound $W_0(s) \ge 2p$ if $\varphi$ extends smoothly to $S_x$).
			
			\item Conversely, if there exists a basepoint $s \in X_0^\circ$ at which $\varphi$ admits a raywise asymptotic radial expansion~\eqref{eq:raywise_radial_expansion} with $W_0(s) < p$ (e.g., with non-positive minimal radial weight $W_0(s)\le0<p$ for $p\ge1$), then $\abs{\varphi}_{g_{\mathrm{orb}}}(\rho(r_0)s)$ blows up at rate $r_0^{-(p - W_0(s))}$ (at least $r_0^{-p}$ when $W_0(s) \le 0$) as $r_0 \to 0^+$.
			
			This divergence along the open dense boundary stratum $\Osubreg \subset \del\Oreg$ obstructs any smooth extension of $\Phi$ to an ambient neighborhood of $x \in \Osubreg$ (and hence of $\nil$) in $\g$, any smooth extension of $\pi_{\mu_k}^*\varphi$ across $0 \in \CC^2$, and pointwise boundedness of $\Phi$ near $x \in \Osubreg$ with respect to a local conical product metric $g$ on $U \cap \Oreg$.
		\end{enumerate}
	\end{enumerate}
\end{corollary}

\begin{proof}
	\begin{enumerate}[(i)]
		\item For $\varphi = (f_K^*\omega_K)|_{X_0^\circ}$ with $\omega_K \in \prescript{K}{}{\Omega}^p(K/T; \CC)$, Lemma~\ref{lem:raywise_expansion_existence}(ii)(b)--(c) provides the absolutely convergent bihomogeneous Laurent expansion~\eqref{eq:flag_bihomog_laurent} on $0 < \abs{t} \le \eps$ with tail $O(\abs{t}^{N+1})$ for every $N \ge 2M$, while Lemma~\ref{lem:springer_slodowy_intertwining}(iii) gives $\rho(\ee{\mathrm{i}\theta})^*\varphi = \varphi$ for all $\ee{\mathrm{i}\theta} \in S^1$. Writing $t = r_0\ee{\mathrm{i}\theta} \in \CC^\times$ ($0 < r_0 \le \eps$, $\theta \in \RR$), the commutativity $\rho(r_0\ee{\mathrm{i}\theta}) = \rho(\ee{\mathrm{i}\theta}) \circ \rho(r_0)$ yields
		\[
		\big(\rho(r_0\ee{\mathrm{i}\theta})^*\varphi\big)_s \;=\; \Big(\rho(r_0)^*\big(\rho(\ee{\mathrm{i}\theta})^*\varphi\big)\Big)_s \;=\; \big(\rho(r_0)^*\varphi\big)_s \qquad \forall r_0 \in (0, \eps], \; \theta \in \RR.
		\]
		Substituting $t = r_0\ee{\mathrm{i}\theta}$ into~\eqref{eq:flag_bihomog_laurent} and grouping terms by $W = w_+ + w_-$ gives, for every $N \ge 2M$ and each fixed $\theta \in \RR$,
		\[
		\big(\rho(r_0)^*\varphi\big)_s \;=\; \sum_{W = 2M}^N r_0^W \left(\sum_{\substack{w_+, w_- \ge M \\ w_+ + w_- = W}} \ee{\mathrm{i}(w_+ - w_-)\theta}\,\sigma_{(w_+, w_-)}(s)\right) + O\big(r_0^{N+1}\big) \qquad \text{as } r_0 \to 0^+.
		\]
		By uniqueness of the coefficients of an asymptotic expansion in powers of $r_0$ as $r_0 \to 0^+$ (dividing by $r_0^W$ and letting $r_0 \to 0^+$), each coefficient is independent of $\theta \in \RR$:
		\[
		\sum_{\substack{w_+, w_- \ge M \\ w_+ + w_- = W}} \ee{\mathrm{i}(w_+ - w_-)\theta}\,\sigma_{(w_+, w_-)}(s) \;=\; \sum_{\substack{w_+, w_- \ge M \\ w_+ + w_- = W}} \sigma_{(w_+, w_-)}(s) \qquad \forall \theta \in \RR.
		\]
		The right-hand side is constant in $\theta$ (a multiple of the trivial $S^1$-character $1$), whereas distinct pairs $(w_+, w_-)$ with fixed sum $w_+ + w_- = W$ have distinct differences $w_+ - w_- \in \ZZ$ and hence distinct characters $\ee{\mathrm{i}\theta} \mapsto \ee{\mathrm{i}(w_+ - w_-)\theta}$. Linear independence of characters on $S^1$ (applied after pairing with any linear functional on $\Lambda^p\mathrm{T}_s^* X_0^\circ$) therefore forces $\sigma_{(w_+, w_-)}(s) = 0$ whenever $w_+ \neq w_-$. Every non-zero term satisfies $w_+ = w_-$ and carries even radial weight $W = 2w_+ \in 2\ZZ$; if $\varphi$ does not vanish identically along $r_0 \mapsto \rho(r_0)s$, Lemma~\ref{lem:raywise_expansion_existence}(ii)(c) guarantees a minimal radial weight $W_0(s)$, which is therefore even.
		
		\item
		\begin{enumerate}[(a)]
			\item Write $s = (r_s, y) \in (0, \infty) \times (S^3/\mu_k) \cong X_0^\circ$ (Lemma~\ref{lem:poincare_residue_quotient_metric}(iii)), and let $\{\theta^1, \theta^2, \theta^3\}$ be a local $g_{S^3/\mu_k}$-orthonormal coframe on an open neighborhood $W_y \subset S^3/\mu_k$ of $y = \pi_2(s)$. As in~\eqref{bases}, the warped-product metric $g_{\mathrm{orb}} = \dif r \otimes \dif r + r^2 g_{S^3/\mu_k}$ admits the $g_{\mathrm{orb}}$-orthonormal coframe
			\[
			\vartheta^0 \;:=\; \dif r, \qquad \vartheta^a \;:=\; r\,\pi_2^*\theta^a \qquad (a = 1, 2, 3)
			\]
			on the radial sector $(0, \infty) \times W_y \subset X_0^\circ$. Since $\rho(r_0)(r, y') = (r_0 r, y')$ ($r_0 \in \RR_{>0}$, Lemma~\ref{lem:poincare_residue_quotient_metric}(iv)) preserves $(0, \infty) \times W_y$ and satisfies $\rho(r_0)^*r = r_0 r$ and $\pi_2 \circ \rho(r_0) = \pi_2$, each coframe $1$-form scales as $\rho(r_0)^*\vartheta^\mu = r_0\vartheta^\mu$ ($\mu = 0, 1, 2, 3$). Expanding $\varphi = \sum_{0 \le \mu_1 < \dots < \mu_p \le 3} \varphi_{\mu_1 \dots \mu_p}\,\vartheta^{\mu_1} \wedge \dots \wedge \vartheta^{\mu_p}$ on $(0, \infty) \times W_y$ therefore gives
			\[
			\rho(r_0)^*\varphi \;=\; r_0^p \sum_{0 \le \mu_1 < \dots < \mu_p \le 3} (\varphi_{\mu_1 \dots \mu_p} \circ \rho(r_0))\,\vartheta^{\mu_1} \wedge \dots \wedge \vartheta^{\mu_p}.
			\]
			Because $\{\vartheta^{\mu_1} \wedge \dots \wedge \vartheta^{\mu_p}\}_{0 \le \mu_1 < \dots < \mu_p \le 3}$ is $g_{\mathrm{orb}}$-orthonormal at every point of $(0, \infty) \times W_y$ (Definition~\ref{def:alg_forms_weight_spaces}(iii)), taking pointwise $g_{\mathrm{orb}}$-norms at $s$ yields
			\begin{equation}\label{eq:pullback_norm_scaling}
				\abs{\rho(r_0)^*\varphi}_{g_{\mathrm{orb}}}(s) \;=\; r_0^p \left(\sum_{0 \le \mu_1 < \dots < \mu_p \le 3} \abs{\varphi_{\mu_1 \dots \mu_p}\big(\rho(r_0)s\big)}^2\right)^{1/2} \;=\; r_0^p \abs{\varphi}_{g_{\mathrm{orb}}}\big(\rho(r_0)s\big)
			\end{equation}
			for all $s \in X_0^\circ$ and $r_0 \in \RR_{>0}$.
		
			We first verify the chain of implications. If $\varphi$ extends across $x$ as the restriction of a smooth $p$-form $\widetilde{\Phi}$ on an open neighborhood $V_x$ of $0 \in M \cong \CC^3$, pulling back along the smooth polynomial map $\pi_{\mu_k} \colon \CC^2 \to M$ (Theorem~\ref{thm:rdp_normal_forms}) shows that $\pi_{\mu_k}^*\varphi$ extends smoothly across $0 \in \CC^2$ to $\pi_{\mu_k}^*\widetilde{\Phi}$. Next, if $\pi_{\mu_k}^*\varphi$ extends smoothly across $0 \in \CC^2$, its pointwise norm with respect to the smooth Euclidean metric $g_{\mathrm{flat}}$ on $\CC^2$ is continuous near $0$, hence bounded by some $C_0 > 0$ on a compact ball $\{\abs{\zeta} \le \eps\} \subset \CC^2$ for small $\eps > 0$. By Lemma~\ref{lem:poincare_residue_quotient_metric}(iii), $\pi_{\mu_k}^*g_{\mathrm{orb}} = g_{\mathrm{flat}}$ and $r \circ \pi_{\mu_k} = \abs{\zeta}$ on $\CC^2 \setminus \{0\}$, so $\pi_{\mu_k}$ is a local isometry onto $X_0^\circ$ and $\abs{\varphi}_{g_{\mathrm{orb}}}(\pi_{\mu_k}(\zeta)) = \abs{\pi_{\mu_k}^*\varphi}_{g_{\mathrm{flat}}}(\zeta) \le C_0$ for all $0 < \abs{\zeta} < \eps$; thus $\abs{\varphi}_{g_{\mathrm{orb}}} \le C_0$ on $\pi_{\mu_k}(\{0 < \abs{\zeta} < \eps\}) = B_\eps(x) \cap X_0^\circ$.
			
			Given that $\abs{\varphi}_{g_{\mathrm{orb}}} \le C_0$ on $B_\eps(x) \cap X_0^\circ$ for some $\eps>0$ and $C_0 > 0$, for any fixed $s \in X_0^\circ$ it holds that $\rho(r_0)s \in B_\eps(x) \cap X_0^\circ$ for all sufficiently small $r_0 > 0$, so~\eqref{eq:pullback_norm_scaling} gives
			\[
			\abs{\rho(r_0)^*\varphi}_{g_{\mathrm{orb}}}(s) \;=\; r_0^p\abs{\varphi}_{g_{\mathrm{orb}}}\big(\rho(r_0)s\big) \;\le\; C_0 r_0^p \;\longrightarrow\; 0 \qquad \text{as } r_0 \to 0^+,
			\]
			since $p \ge 1$. Because $\abs{\,\cdot\,}_{g_{\mathrm{orb}}}(s)$ is a norm on the finite-dimensional space $\Lambda^p\mathrm{T}_s^* X_0^\circ$, this forces $\lim_{r_0 \to 0^+} (\rho(r_0)^*\varphi)_s = 0$ for every $s \in X_0^\circ$.
			
			Moreover, at any $s \in X_0^\circ$ admitting a raywise expansion~\eqref{eq:raywise_radial_expansion2}, taking $N = W_0(s)$ writes $(\rho(r_0)^*\varphi)_s = r_0^{W_0(s)}\sigma_{W_0(s)}(s) + R(r_0)$ with $\abs{R(r_0)}_{g_{\mathrm{orb}}} \le C_1 r_0^{W_0(s) + 1}$ for some $C_1, \eta > 0$ and all $r_0 \in (0, \eta)$. Applying the reverse triangle inequality 
			\[\big\lvert \abs{A + B}_{g_{\mathrm{orb}}} - \abs{A}_{g_{\mathrm{orb}}} \big\rvert \le \abs{B}_{g_{\mathrm{orb}}}\]
			in $\Lambda^p\mathrm{T}_s^* X_0^\circ$ gives:
			\[
			\Big\lvert \abs{\rho(r_0)^*\varphi}_{g_{\mathrm{orb}}}(s) - r_0^{W_0(s)}\abs{\sigma_{W_0(s)}(s)}_{g_{\mathrm{orb}}} \Big\rvert \;\le\; \abs{R(r_0)}_{g_{\mathrm{orb}}} \;\le\; C_1 r_0^{W_0(s) + 1}, 
			\]
			for all $r_0 \in (0, \eta)$, or, put differently:
			\begin{equation}\label{eq:raywise_norm_asymptotic}
				\abs{\rho(r_0)^*\varphi}_{g_{\mathrm{orb}}}(s) \;=\; r_0^{W_0(s)}\Big(\abs{\sigma_{W_0(s)}(s)}_{g_{\mathrm{orb}}} + O(r_0)\Big) \qquad \text{as } r_0 \to 0^+,
			\end{equation}
			with $\abs{\sigma_{W_0(s)}(s)}_{g_{\mathrm{orb}}} > 0$. Comparing~\eqref{eq:raywise_norm_asymptotic} with $\abs{\rho(r_0)^*\varphi}_{g_{\mathrm{orb}}}(s) \le C_0 r_0^p$ yields $\abs{\sigma_{W_0(s)}(s)}_{g_{\mathrm{orb}}} + O(r_0) \le C_0 r_0^{p - W_0(s)}$, which is impossible as $r_0 \to 0^+$ if $W_0(s) < p$; hence $W_0(s) \ge p \ge 1$. 
			
			Finally, in the ambient smooth case $\varphi = \iota^*\widetilde{\Phi}$ ($\iota \colon X_0^\circ \hookrightarrow M$), writing $\widetilde{\Phi} = \sum_{\abs{I} + \abs{J} = p} c_{I, J}(z, \quer{z})\,\dif z_I \wedge \dif\quer{z}_J$ in the coordinates $(z_1, z_2, z_3) = (u, v, w)$ of $\rho$-weights $(2, k, k)$ ($k \ge 3$) gives $\abs{\rho(r_0)^*\varphi}_{g_{\mathrm{orb}}}(s) = \abs{\iota^*(\rho(r_0)^*\widetilde{\Phi})}_{g_{\mathrm{orb}}}(s) = O(r_0^{2p})$ as $r_0 \to 0^+$ (since each coefficient 
			\[c_{I, J}(\rho(r_0)s, \quer{\rho(r_0)s})\]
			is bounded near $0$ and every $p$-fold coordinate differential scales by at least $r_0^{2p}$), which by~\eqref{eq:raywise_norm_asymptotic} similarly forces $W_0(s) \ge 2p$.
			
			\item If $\varphi$ admits a raywise expansion~\eqref{eq:raywise_radial_expansion} at $s \in X_0^\circ$ with $W_0(s) < p$, dividing~\eqref{eq:raywise_norm_asymptotic} by $r_0^p$ via~\eqref{eq:pullback_norm_scaling} yields
			\[
			\abs{\varphi}_{g_{\mathrm{orb}}}\big(\rho(r_0)s\big) \;=\; r_0^{-(p - W_0(s))}\Big(\abs{\sigma_{W_0(s)}(s)}_{g_{\mathrm{orb}}} + O(r_0)\Big) \qquad \text{as } r_0 \to 0^+,
			\]
			which blows up at rate $r_0^{-(p - W_0(s))}$ (at least $r_0^{-p}$ when $W_0(s) \le 0$) as $r_0 \to 0^+$. By part~(a), this divergence rules out smooth extension of $\pi_{\mu_k}^*\varphi$ across $0 \in \CC^2$ as well as smooth extension of $\Phi$ to an open neighborhood of $x \in \Osubreg$ in $\g$ (whose restriction to $S_x \subset \g$ would extend $\varphi$ smoothly across $x \in S_x$). 
			
			Similarly, on the local product $U \cap \Oreg \cong (\Osubreg \cap U) \times (X_0^\circ \cap U)$ of~\eqref{eq:synth_local_product}, any conical metric $g$ quasi-isometric to the orthogonal direct sum $g_{\Osubreg} \oplus g_{\mathrm{orb}}$ (Remark~\ref{rem:vertex_vs_subregular_scaling}) satisfies
			\[
			\abs{\Phi}_g(x, s') \;\ge\; C\abs{\Phi}_{g_{\Osubreg} \oplus g_{\mathrm{orb}}}(x, s') \;\ge\; C\abs{\varphi}_{g_{\mathrm{orb}}}(s') \qquad \forall s' \in X_0^\circ \cap U
			\]
			for a constant $C > 0$, because tangential and transverse form components are pointwise orthogonal in $g_{\Osubreg} \oplus g_{\mathrm{orb}}$ and the purely transverse component is $\varphi = \Phi|_{X_0^\circ}$. Since $\rho(r_0)s \in X_0^\circ \cap U$ for all sufficiently small $r_0 > 0$, taking $s' = \rho(r_0)s$ shows that the blow-up of $\abs{\varphi}_{g_{\mathrm{orb}}}$ precludes $\Phi$ from remaining pointwise $g$-bounded on $U \cap \Oreg$ near the open dense boundary stratum $\Osubreg \subset \del\Oreg$. \qedhere
		\end{enumerate}
	\end{enumerate}
\end{proof}

\begin{remark}[Non-Positive Radial Weights and Weight Jumps]\label{rem:fixed_point_weight_jumps}
	For a flag pullback $\varphi = (f_K^*\omega_K)|_{X_0^\circ}$ (from $\omega_K \in \prescript{K}{}{\Omega}^p(K/T; \CC)$), the equivariance identity \[\rho(r_0)^*\varphi = (f|_{X_0^\circ})^*(L_{\lambda(\inv{r_0})}^*\psi^*\omega_K)\]
	of Lemma~\ref{lem:springer_slodowy_intertwining}(ii) gives a direct geometric explanation for both the ray-dependence of $W_0(s)$ and the appearance of non-positive weights $W_0(s) \le 0$. By Lemma~\ref{lem:raywise_expansion_existence}(ii)(a), each contracting ray $r_0 \mapsto \rho(r_0)s$ (as $r_0 \to 0^+$) drives the flag orbit $\lambda(\inv{r_0}) \cdot f(s)$ to a $\lambda$-fixed limit $b_0(s) \in \Bor_x$. Letting $\bb_0 \subset \g$ be the Borel subalgebra of $b_0(s)$ (which is $\lambda$-stable), the differential of left translation $L_{\lambda(\inv{r_0})}$ acts on each $\mathrm{ad}(h)$-weight-$m$ eigenspace of $\mathrm{T}_{b_0(s)}^{1,0}(G/B) \cong \g/\bb_0$ by $r_0^{-m}$.
	
	Concretely, since $h$ acts diagonally on $\CC^k$ and stabilizes the flag $b_0(s)$, we may choose an ordered $h$-eigenbasis $(v_1, \dots, v_k)$ of $\CC^k$ adapted to $b_0(s)$. In this basis, $B_0 := \operatorname{Stab}_G(b_0(s))$ consists of upper-triangular matrices, the diagonal maximal torus $T_0 \subset B_0$ contains $\lambda(\CC^\times)$, and the strictly lower-triangular Lie subalgebra $\mathfrak{u}_0^- \subset \g$ (with lower-unitriangular group $U_0^- = \exp(\mathfrak{u}_0^-)$) complements $\bb_0$ in $\g = \mathfrak{u}_0^- \oplus \bb_0$. By Gaussian elimination (LU decomposition), the orbit map $U_0^- \to U_0^- \cdot b_0(s) \subset G/B$ is an isomorphism onto the Zariski-open neighborhood of flags with non-vanishing leading principal minors (since $U_0^- \cap B_0 = \{I_k\}$), and $\exp \colon \mathfrak{u}_0^- \xrightarrow{\sim} U_0^-$ is a polynomial isomorphism (as in the proof of Theorem~\ref{oregsuk}). Because $\lambda(t^{-1}) \in T_0 \subset B_0$ fixes $b_0(s)$ and normalizes $\mathfrak{u}_0^-$, the composite isomorphism $\Psi \colon \mathfrak{u}_0^- \xrightarrow{\sim} U_0^- \cdot b_0(s)$, $X \mapsto \exp(X) \cdot b_0(s)$, satisfies
	\[
	\lambda(t^{-1}) \cdot \Psi(X) \;=\; \big(\lambda(t^{-1})\exp(X)\lambda(t)\big) \cdot b_0(s) \;=\; \Psi\big(\Ad(\lambda(t^{-1}))X\big).
	\]
	Thus $U_0^- \cdot b_0(s)$ is $\lambda(\CC^\times)$-invariant. Expanding $X = \sum_{a=1}^N y_a E_a$ in the strictly lower-triangular root basis $\{E_a\}$ of $\mathfrak{u}_0^- \cong \g/\bb_0$ (where $[h, E_a] = m_a E_a$, hence $\Ad(\lambda(t^{-1}))E_a = t^{-m_a}E_a$ by~\eqref{eq:lambda_weight_action}), the inverse chart $y = \Psi^{-1} \colon U_0^- \cdot b_0(s) \xrightarrow{\sim} \CC^N$ is $\lambda$-equivariant: $y_a(\lambda(t^{-1})\cdot b) = t^{-m_a}y_a(b)$ for all $t \in \CC^\times$. For real $t = r_0 \in \RR_{>0}$, the factor $r_0^{-m_a}$ is real and constant, so $L_{\lambda(\inv{r_0})}^*$ scales both $\dif y_a$ and $\dif\quer{y}_a$ by the same real weight $r_0^{-m_a}$.
	 
	Accordingly, the tangent directions at $b_0(s)$ split as $r_0 \to 0^+$ into:
	\begin{itemize}
		\item \emph{attracting directions}, where $-m > 0$ and $r_0^{-m} \to 0$,
		\item \emph{neutral directions}, where $-m = 0$, tangent to positive-dimensional connected components of the fixed-point locus $(G/B)^\lambda := \{b \in G/B \mid \lambda(t) \cdot b = b \;\forall t \in \CC^\times\}$, and
		\item \emph{repelling directions}, where $-m < 0$ and $r_0^{-m} \to \infty$.
	\end{itemize}
	Because different basepoints $s \in X_0^\circ$ can converge to distinct $\lambda$-fixed points $b_0(s) \in \Bor_x$ carrying different sets of tangent weights $-m$ (including non-positive weights $-m \le 0$ where $r_0^{-m}$ does not decay as $r_0 \to 0^+$), the minimal radial weight $W_0(s)$ of a flag pullback $\varphi = (f_K^*\omega_K)|_{X_0^\circ}$ can both vary with the contracting ray and take non-positive values $W_0(s) \le 0$. This accounts for the raywise formulation of Corollary~\ref{cor:smooth_forms_iwasawa_filter}.
\end{remark}

The tangent-weight trichotomy of Remark~\ref{rem:fixed_point_weight_jumps} partitions the contracting rays on $X_0^\circ$ into two geometric classes. Define the attracting fixed locus
\[
Z_{\mathrm{att}} \;:=\; \set{b_0 \in (G/B)^\lambda}{-m \ge 0 \text{ on } \mathrm{T}_{b_0}^{1,0}(G/B) \cong \g/\bb_0}.
\]
For any $b_0 \in Z_{\mathrm{att}}$, every $\ad(h)$-weight $m$ occurring in $\g/\bb_0$ satisfies $m \le 0$, so every strictly positive weight space $\g(m)$ (where $m > 0$) must already lie in $\bb_0$; in particular, $x \in \g(2) \subset \bb_0$, proving that $Z_{\mathrm{att}} \subset \Bor_x$ by definition of the Springer fiber.

Equivalently, decomposing $\CC^k = \bigoplus_{w \in \ZZ} V_w$ into $h$-eigenspaces and setting $W_{\ge c} := \bigoplus_{w \ge c} V_w$ (of dimension $d_c := \dim W_{\ge c}$) and $W_{< c} := \bigoplus_{w < c} V_w$, $Z_{\mathrm{att}}$ consists of flags refining the descending weight filtration $\{W_{\ge c}\}$. 

Since $\lambda(\inv{r_0})$ scales $V_w$ by $r_0^{-w}$ as $r_0 \to 0^+$, a flag $F_\bullet \in G/B$ satisfies $\lim_{r_0 \to 0^+} \lambda(\inv{r_0}) \cdot F_\bullet \in Z_{\mathrm{att}}$ if and only if $F_{d_c} \cap W_{< c} = \{0\}$ for every eigenvalue $c$ of $h$ (equivalently, the projection $F_{d_c} \to W_{\ge c}$ along $W_{< c}$ is an isomorphism, so rescaling each basis vector by its leading weight drives $\lambda(\inv{r_0}) \cdot F_{d_c} \to W_{\ge c}$, whereas any non-zero vector in $F_{d_c} \cap W_{< c}$ contributes a non-zero limit in $W_{< c}$). 

Order a basis of $\CC^k$ by weakly decreasing $h$-eigenvalues so that the first $d_c$ basis vectors span $W_{\ge c}$ and the remaining $k - d_c$ span $W_{< c}$. Represent a flag $F_\bullet = gB \in G/B$ by a matrix $g \in \SLk$ whose first $d$ columns span $F_d$ (for $1 \le d \le k$). The projection $\pi_{\ge c}\vert{}_{F_{d_c}} \colon F_{d_c} \to W_{\ge c}$ is represented in these bases by the top-left $d_c \times d_c$ submatrix $g_{[1..d_c,\; 1..d_c]}$ of $g$. Thus, in an eigenbasis of $h$ ordered by decreasing eigenvalues, $F_{d_c} \cap W_{< c} = \{0\}$ is the non-vanishing of the leading $d_c \times d_c$ minor of $F_{d_c}$, so intersecting over the finitely many eigenvalues $c$ cuts out a Zariski-open \emph{attracting basin} $W^+_{\mathrm{att}} \subset G/B$ containing $Z_{\mathrm{att}} \subset \Bor_x$. Since $Z_{\mathrm{att}} \subset \Bor_x$ is non-empty, $p_1^{-1}(W^+_{\mathrm{att}}) \cap \widetilde{X}_0$ is a non-empty Zariski-open subset of the irreducible surface $\widetilde{X}_0$ and hence intersects the dense open stratum $\widetilde{X}_0 \setminus \Bor_x \cong X_0^\circ$.

Pulling $W^+_{\mathrm{att}}$ back along the algebraic morphism $f|_{X_0^\circ} \colon X_0^\circ \to G/B$ therefore yields a non-empty Zariski-open (and therefore dense) $\rho(\CC^\times)$-invariant subset of the irreducible surface $X_0^\circ$, whereas basepoints whose limit $b_0(s) \in \Bor_x \setminus Z_{\mathrm{att}}$ carries a repelling direction ($-m < 0$) lie in the proper Zariski-closed complement.

\begin{definition}[Generic and Non-Generic Contracting Rays]\label{def:generic_rays}
For a basepoint $s \in X_0^\circ$, let $b_0(s) := \lim_{r_0 \to 0^+} \lambda(\inv{r_0}) \cdot f(s) \in \Bor_x \cap (G/B)^\lambda$ be the $\lambda$-fixed limit of Lemma~\ref{lem:raywise_expansion_existence}(ii)(a), with Borel subalgebra $\bb_0 \subset \g$. The contracting ray $r_0 \mapsto \rho(r_0)s$ ($r_0 \in \RR_{>0}$) is called:
		\begin{enumerate}[(i)]
			\item \emph{generic} if $\g/\bb_0$ has no repelling tangent directions ($-m \ge 0$ for all $\ad(h)$-weights $m$ on $\g/\bb_0$; equivalently, $b_0(s) \in Z_{\mathrm{att}}$), in which case $L_{\lambda(\inv{r_0})}^*$ acts with only non-negative radial weights on local differentials at $b_0(s)$ and forces $W_0(s) \ge 0$ for every flag pullback $(f_K^*\omega_K)\vert{}_{X_0^\circ}$;
			\item \emph{non-generic} if $\g/\bb_0$ admits at least one repelling tangent direction ($-m < 0$), which forces the repelling coordinates of $f(s)$ in a $\lambda$-equivariant chart around $b_0(s)$ to vanish (cutting out a proper closed subset of $X_0^\circ$) and allows $L_{\lambda(\inv{r_0})}^*$ to produce non-positive radial weights $W_0(s) \le 0$.
		\end{enumerate}
\end{definition}

\begin{corollary}[Effect on Closed and Exact Forms]\label{cor:closed_exact_euler_homotopy}
	Let $\mathcal{E}_\rho^{\mathrm{rad}} \in \Gamma(\mathrm{T}_\RR X_0^\circ)$ denote the real radial Euler vector field generating the quasihomogeneous contracting flow $r_0 \mapsto \rho(r_0)$ (where $r_0 \in \RR_{>0}$) of weights $(2, k, k)$ on $X_0^\circ \cong (0, \infty) \times (S^3/\mu_k)$ (Definition~\ref{def:contracting_1ps_action} and Proposition~\ref{prop:subreg_slice_weights}):
	\begin{equation}\label{eq:radial_euler_vector_field}
		\begin{aligned}
			\mathcal{E}_\rho^{\mathrm{rad}} \;&:=\; \left.\frac{\dif}{\dif\tau}\right|_{\tau=0} \rho(\ee{\tau}) \;=\; r\frac{\del}{\del r} \;=\; \mathcal{E}_\rho + \quer{\mathcal{E}}_\rho,\\
			\text{where} \quad \mathcal{E}_\rho \;&:=\; \left.\left(2u\frac{\del}{\del u} + kv\frac{\del}{\del v} + kw\frac{\del}{\del w}\right)\right|_{X_0^\circ} \;\in\; \Gamma(\mathrm{T}^{1,0} X_0^\circ).
		\end{aligned}
	\end{equation}
	\begin{enumerate}[(i)]
		\item The exterior derivative $\dif$ (as well as $\del$ and $\quer{\del}$) preserves each bihomogeneous weight space $\Omega^\bullet(X_0^\circ)_{(w_+, w_-)}$, and $\dif$ preserves each radial weight space $\Omega^\bullet_{\mathrm{alg}}(X_0^\circ)_{(W)}$ and $\Omega^\bullet_{\mathrm{rad}}(X_0^\circ)_W$, splitting the $\rho(t)$-finite de Rham complex on $X_0^\circ$ into a direct sum of radial weight subcomplexes:
		\begin{equation}\label{eq:derham_radial_weight_splitting}
			\big(\Omega^\bullet_{\mathrm{alg}}(X_0^\circ), \dif\big) \;=\; \bigoplus_{W \in \ZZ} \big(\Omega^\bullet_{\mathrm{alg}}(X_0^\circ)_{(W)}, \dif\big).
		\end{equation}
		\item On each radial weight space $\Omega^p_{\mathrm{rad}}(X_0^\circ)_W$, the Lie derivative $\mathcal{L}_{\mathcal{E}_\rho^{\mathrm{rad}}}$ acts as scalar multiplication by $W$ (and on holomorphic $(p,0)$-forms $\varphi_{(w_+, 0)} \in \Omega^{p,0}(X_0^\circ)_{(w_+, 0)}$, $\mathcal{L}_{\mathcal{E}_\rho}\varphi_{(w_+, 0)} = w_+\,\varphi_{(w_+, 0)}$). 
		
		Consequently, for every non-zero weight $W \in \ZZ \setminus \{0\}$, the algebraic contraction operator
		\begin{equation}\label{eq:radial_euler_homotopy_op}
			h_{(W)} \;:=\; \frac{1}{W}\iota_{\mathcal{E}_\rho^{\mathrm{rad}}} \colon \Omega^p_{\mathrm{rad}}(X_0^\circ)_W \longrightarrow \Omega^{p-1}_{\mathrm{rad}}(X_0^\circ)_W,
		\end{equation}
		restricting to 
		\[
		\Omega^p_{\mathrm{alg}}(X_0^\circ)_{(W)} \longrightarrow \Omega^{p-1}_{\mathrm{alg}}(X_0^\circ)_{(W)}
		\]
		and to $\frac{1}{w_+}\iota_{\mathcal{E}_\rho}$ on $\Omega^{p,0}(X_0^\circ)_{(w_+, 0)}$ for $w_+ = W \neq 0$, satisfies the cochain homotopy identity
		\begin{equation}\label{eq:radial_euler_homotopy_id}
			\dif \circ h_{(W)} + h_{(W)} \circ \dif \;=\; \id_{\Omega^\bullet_{\mathrm{rad}}(X_0^\circ)_W}.
		\end{equation}
		\item For every $W \neq 0$ and all $p \ge 0$, the radial weight subcomplexes $(\Omega^\bullet_{\mathrm{rad}}(X_0^\circ)_W, \dif)$ and $(\Omega^\bullet_{\mathrm{alg}}(X_0^\circ)_{(W)}, \dif)$ are acyclic:
		\[
		\mathrm{H}^p\big(\Omega^\bullet_{\mathrm{rad}}(X_0^\circ)_W, \dif\big) \;=\; \mathrm{H}^p\big(\Omega^\bullet_{\mathrm{alg}}(X_0^\circ)_{(W)}, \dif\big) \;=\; 0.
		\]
		More precisely, every closed radially homogeneous $p$-form $\varphi_{(W)} \in \Omega^p_{\mathrm{rad}}(X_0^\circ)_W$ of weight $W \neq 0$ (i.e., $\dif\varphi_{(W)} = 0$) vanishes if $p = 0$, and is exact on $X_0^\circ$ for $p \ge 1$ with canonical primitive
		\begin{equation}\label{eq:explicit_euler_primitive}
			\varphi_{(W)} \;=\; \dif\Big(\frac{1}{W}\iota_{\mathcal{E}_\rho^{\mathrm{rad}}}\varphi_{(W)}\Big)
		\end{equation}
		(so every closed $\varphi = \sum_{W \in \ZZ} \varphi_{(W)} \in \Omega^p_{\mathrm{alg}}(X_0^\circ)$ with $p \ge 1$ satisfies $\varphi = \varphi_{(0)} + \dif\big(\sum_{W \neq 0} \frac{1}{W}\iota_{\mathcal{E}_\rho^{\mathrm{rad}}}\varphi_{(W)}\big)$ with $\dif\varphi_{(0)} = 0$). Moreover, the de Rham cohomology of $X_0^\circ$ is concentrated entirely in radial weight $W = 0$ on the horizontal link subcomplex $\Omega^\bullet_{\mathrm{hor}}(X_0^\circ)_0 := \ker(\iota_{\mathcal{E}_\rho^{\mathrm{rad}}}) \cap \Omega^\bullet_{\mathrm{rad}}(X_0^\circ)_0 = \pi_2^*\Omega^\bullet(S^3/\mu_k)$:
		\begin{equation}\label{eq:cohomology_weight_zero}
			\mathrm{H}^p_{\mathrm{dR}}(X_0^\circ; \CC) \;\cong\; \mathrm{H}^p\big(\Omega^\bullet_{\mathrm{hor}}(X_0^\circ)_0, \dif\big) \;\cong\; \mathrm{H}^p_{\mathrm{dR}}(S^3/\mu_k; \CC) \;\cong\; \begin{cases} \CC & \text{for } p = 0, 3, \\ 0 & \text{otherwise.} \end{cases}
		\end{equation}
	\end{enumerate}
\end{corollary}

\begin{proof}
	We first verify~\eqref{eq:radial_euler_vector_field}. Consider the ambient holomorphic vector field $\widetilde{\mathcal{E}}_\rho := 2u\frac{\del}{\del u} + kv\frac{\del}{\del v} + kw\frac{\del}{\del w} \in \Gamma(\mathrm{T}^{1,0}(\CC^3 \setminus \{0\}))$. Applying $\widetilde{\mathcal{E}}_\rho$ to the defining polynomial $P(u, v, w) = u^k + vw$ of $X_0^\circ = \{P = 0\} \setminus \{0\}$ gives
	\[
	\widetilde{\mathcal{E}}_\rho(P) \;=\; 2u(ku^{k-1}) + kv(w) + kw(v) \;=\; 2k(u^k + vw) \;=\; 2kP,
	\]
	which vanishes identically along $X_0^\circ$. Because $\dif P = ku^{k-1}\dif u + w\,\dif v + v\,\dif w$ is nowhere vanishing on $X_0^\circ$ (Lemma~\ref{lem:poincare_residue_quotient_metric}(i)), $X_0^\circ$ is a smooth complex hypersurface with holomorphic tangent space $\mathrm{T}_s^{1,0} X_0^\circ = \ker(\dif_s P)$ at every $s \in X_0^\circ$; since $(\dif_s P)(\widetilde{\mathcal{E}}_\rho(s)) = \widetilde{\mathcal{E}}_\rho(P)(s) = 0$, $\widetilde{\mathcal{E}}_\rho$ is tangent to $X_0^\circ$ and restricts to a holomorphic section $\mathcal{E}_\rho \in \Gamma(\mathrm{T}^{1,0} X_0^\circ)$. Under the Kleinian quotient map $\pi_{\mu_k}(\zeta_1, \zeta_2) = (u, v, w) = (-\zeta_1\zeta_2, \zeta_1^k, -(-\zeta_2)^k)$ of Lemma~\ref{lem:poincare_residue_quotient_metric}(ii), the $\mu_k$-invariant complex Euler vector field $\widetilde{E} := \zeta_1\frac{\del}{\del\zeta_1} + \zeta_2\frac{\del}{\del\zeta_2}$ on $\CC^2 \setminus \{0\}$ satisfies $\widetilde{E}(-\zeta_1\zeta_2) = -2\zeta_1\zeta_2 = 2u \circ \pi_{\mu_k}$, $\widetilde{E}(\zeta_1^k) = k\zeta_1^k = kv \circ \pi_{\mu_k}$, and $\widetilde{E}(-(-\zeta_2)^k) = k(-(-\zeta_2)^k) = kw \circ \pi_{\mu_k}$, so $(\dif_\zeta\pi_{\mu_k})(\widetilde{E}_\zeta) = \mathcal{E}_\rho(\pi_{\mu_k}(\zeta))$ (i.e., $\widetilde{E}$ and $\mathcal{E}_\rho$ are $\pi_{\mu_k}$-related). Next, writing $(z_1, z_2, z_3) = (u, v, w)$ with weights $(w_1, w_2, w_3) = (2, k, k)$, we have $\rho(\ee{\tau})(z_1, z_2, z_3) = (\ee{w_1\tau}z_1, \ee{w_2\tau}z_2, \ee{w_3\tau}z_3)$ for $\tau \in \RR$. For any smooth complex-valued function $g(z, \quer{z})$ near $s \in X_0^\circ$ in $\CC^3 \setminus \{0\}$, the complex chain rule and $\quer{\ee{w_a\tau}} = \ee{w_a\tau}$ ($\tau \in \RR$) give
	\[
	\left.\frac{\dif}{\dif\tau}\right|_{\tau=0} g\big(\rho(\ee{\tau})s\big) \;=\; \sum_{a=1}^3 \left(\frac{\del g}{\del z_a}(s)\,w_a z_a(s) + \frac{\del g}{\del\quer{z}_a}(s)\,w_a\quer{z}_a(s)\right) \;=\; \big(\widetilde{\mathcal{E}}_\rho + \quer{\widetilde{\mathcal{E}}}_\rho\big)_s(g).
	\]
	Restricting to the $\rho(\ee{\tau})$-invariant submanifold $X_0^\circ$ yields $\mathcal{E}_\rho^{\mathrm{rad}} = \mathcal{E}_\rho + \quer{\mathcal{E}}_\rho$, which is fixed by conjugation in $\mathrm{T}_\CC X_0^\circ = \mathrm{T}^{1,0} X_0^\circ \oplus \mathrm{T}^{0,1} X_0^\circ$ and hence lies in $\Gamma(\mathrm{T}_\RR X_0^\circ)$. Finally, under the conical product diffeomorphism $X_0^\circ \cong (0, \infty) \times (S^3/\mu_k)$ of Lemma~\ref{lem:poincare_residue_quotient_metric}(iii)--(iv), radial dilation acts by $\rho(r_0)(r, y) = (r_0 r, y)$ ($r_0 \in \RR_{>0}$); setting $r_0 = \ee{\tau}$ and differentiating at $\tau = 0$ gives
	\[
	\mathcal{E}_\rho^{\mathrm{rad}}(r, y) \;=\; \left.\frac{\dif}{\dif\tau}\right|_{\tau=0} (\ee{\tau}r, y) \;=\; \left(\left.\frac{\dif(\ee{\tau}r)}{\dif\tau}\right|_{\tau=0}, \, 0\right) \;=\; r\frac{\del}{\del r}\Big|_{(r, y)},
	\]
	establishing~\eqref{eq:radial_euler_vector_field}.
	
	\begin{enumerate}[(i)]
		\item Because $\rho(t)$ is a biholomorphism of $X_0^\circ$ for every $t \in \CC^\times$, pullback $\rho(t)^*$ commutes with $\del$, $\quer{\del}$, and $\dif$. Hence $\rho(t)^*(\dif\varphi_{(w_+, w_-)}) = \dif(\rho(t)^*\varphi_{(w_+, w_-)}) = t^{w_+}\quer{t}^{w_-}\dif\varphi_{(w_+, w_-)}$ (and similarly for $\del, \quer{\del}$), while $\rho(r_0)^*(\dif\varphi_{(W)}) = \dif(\rho(r_0)^*\varphi_{(W)}) = r_0^W\dif\varphi_{(W)}$ for all $r_0 \in \RR_{>0}$. Thus $\dif$ preserves $\Omega^\bullet(X_0^\circ)_{(w_+, w_-)}$, $\Omega^\bullet_{\mathrm{alg}}(X_0^\circ)_{(W)}$, and $\Omega^\bullet_{\mathrm{rad}}(X_0^\circ)_W$, yielding the direct-sum splitting~\eqref{eq:derham_radial_weight_splitting}.
		
		\item Differentiating $\rho(\ee{\tau})^*\varphi_{(W)} = \ee{W\tau}\varphi_{(W)}$ at $\tau = 0$ gives $\mathcal{L}_{\mathcal{E}_\rho^{\mathrm{rad}}}\varphi_{(W)} = W\,\varphi_{(W)}$ on $\Omega^p_{\mathrm{rad}}(X_0^\circ)_W$. Because $\CC^\times$ is abelian, $\rho(t) \circ \rho(\ee{\tau}) = \rho(\ee{\tau}) \circ \rho(t)$ for all $t \in \CC^\times$ and $\tau \in \RR$; differentiating with respect to $\tau$ at $\tau = 0$ yields $\rho(t)_*\mathcal{E}_\rho^{\mathrm{rad}} = \mathcal{E}_\rho^{\mathrm{rad}}$, and since $\rho(t)$ is holomorphic, taking $(1,0)$-parts also gives $\rho(t)_*\mathcal{E}_\rho = \mathcal{E}_\rho$. 
		Using the fact that for any vector field $X$ on a manifold $M$ and any diffeomorphism $\Psi \colon M \to M$ it holds that $\Psi^*(\iota_X \eta) = \iota_{(\Psi^{-1})_* X}(\Psi^*\eta)$, we obtain:
		\[\rho(t)^*(\iota_X \varphi) =  \iota_{(\rho(t^{-1}))_* X}(\rho(t)^*\varphi)  = \iota_X(\rho(t)^*\varphi)\]
		for $X\in\{\mathcal{E}_\rho^{\mathrm{rad}}, \mathcal{E}_\rho\}$, in particular \[\rho(t)^*(\iota_{\mathcal{E}_\rho^{\mathrm{rad}}}\varphi) = \iota_{\mathcal{E}_\rho^{\mathrm{rad}}}(\rho(t)^*\varphi)\]
		and 
		\[\rho(t)^*(\iota_{\mathcal{E}_\rho}\varphi) = \iota_{\mathcal{E}_\rho}(\rho(t)^*\varphi).\]
		Thus $\iota_{\mathcal{E}_\rho}$ preserves each $\Omega^\bullet(X_0^\circ)_{(w_+, w_-)}$ while $\iota_{\mathcal{E}_\rho^{\mathrm{rad}}}$ preserves $\Omega^\bullet_{\mathrm{alg}}(X_0^\circ)_{(W)}$ and $\Omega^\bullet_{\mathrm{rad}}(X_0^\circ)_W$. On a holomorphic $(p,0)$-form $\varphi_{(w_+, 0)} \in \Omega^{p,0}(X_0^\circ)_{(w_+, 0)}$ (of radial weight $W = w_+$), both $\varphi_{(w_+, 0)}$ and $\dif\varphi_{(w_+, 0)} = \del\varphi_{(w_+, 0)}$ are purely holomorphic, so $\iota_{\quer{\mathcal{E}}_\rho}\varphi_{(w_+, 0)} = 0$ and 
		\[\iota_{\quer{\mathcal{E}}_\rho}(\dif\varphi_{(w_+, 0)}) = 0;\]
		hence $\iota_{\mathcal{E}_\rho^{\mathrm{rad}}}\varphi_{(w_+, 0)} = \iota_{\mathcal{E}_\rho}\varphi_{(w_+, 0)}$ and Cartan's magic formula yields
		\begin{align*}
			\mathcal{L}_{\mathcal{E}_\rho}\varphi_{(w_+, 0)} \;&=\; (\dif\iota_{\mathcal{E}_\rho} + \iota_{\mathcal{E}_\rho}\dif)\varphi_{(w_+, 0)}\\
			\;&=\; (\dif\iota_{\mathcal{E}_\rho^{\mathrm{rad}}} + \iota_{\mathcal{E}_\rho^{\mathrm{rad}}}\dif)\varphi_{(w_+, 0)}\\
			\;&=\; \mathcal{L}_{\mathcal{E}_\rho^{\mathrm{rad}}}\varphi_{(w_+, 0)}\\
			\;&=\; w_+\,\varphi_{(w_+, 0)}.
		\end{align*}
		Dividing Cartan's magic formula $\mathcal{L}_{\mathcal{E}_\rho^{\mathrm{rad}}} = \dif \circ \iota_{\mathcal{E}_\rho^{\mathrm{rad}}} + \iota_{\mathcal{E}_\rho^{\mathrm{rad}}} \circ \dif$ by $W \neq 0$ establishes~\eqref{eq:radial_euler_homotopy_id}.
		
		\item If $\dif\varphi_{(W)} = 0$ and $W \neq 0$, equation~\eqref{eq:radial_euler_homotopy_id} gives $\varphi_{(W)} = \dif(h_{(W)}\varphi_{(W)})$, which vanishes for $p = 0$ (as $\Omega^{-1}(X_0^\circ) = 0$) and yields~\eqref{eq:explicit_euler_primitive} for $p \ge 1$, proving acyclicity of both $(\Omega^\bullet_{\mathrm{rad}}(X_0^\circ)_W, \dif)$ and $(\Omega^\bullet_{\mathrm{alg}}(X_0^\circ)_{(W)}, \dif)$.
		
		Under the conical product decomposition 
		\[X_0^\circ \cong (0, \infty) \times (S^3/\mu_k)\]
		of Lemma~\ref{lem:poincare_residue_quotient_metric}(iii), every $\varphi_{(0)} \in \Omega^p_{\mathrm{rad}}(X_0^\circ)_0$ decomposes uniquely as $\varphi_{(0)} = \pi_2^*\alpha + \frac{\dif r}{r} \wedge \pi_2^*\gamma$ with $\alpha \in \Omega^p(S^3/\mu_k)$ and $\gamma \in \Omega^{p-1}(S^3/\mu_k)$ (as in the proof of Theorem~\ref{thm:algebraic_extension_criterion}(ii) with $W = 0$), satisfying $\iota_{\mathcal{E}_\rho^{\mathrm{rad}}}\varphi_{(0)} = \iota_{r\del_r}\varphi_{(0)} = \pi_2^*\gamma$. Since $\pi_2 \circ \rho(r_0) = \pi_2$ and $(\dif\pi_2)(\mathcal{E}_\rho^{\mathrm{rad}}) = 0$, we have $\pi_2^*(\Omega^\bullet(S^3/\mu_k)) \subset \Omega^\bullet_{\mathrm{hor}}(X_0^\circ)_0$, while the unit-link inclusion $i_1 \colon S^3/\mu_k \hookrightarrow X_0^\circ$, $i_1(y) := (1, y)$, satisfies $\pi_2 \circ i_1 = \id_{S^3/\mu_k}$ and hence $i_1^* \circ \pi_2^* = \id$, so $\pi_2^*$ is injective. Consequently, $\varphi_{(0)} \in \ker(\iota_{\mathcal{E}_\rho^{\mathrm{rad}}})$ if and only if $\gamma = 0$ and hence $\varphi_{(0)} = \pi_2^*\alpha \in \operatorname{im}(\pi_2^*)$, proving that the corestricted pullback $\Phi_{\pi_2} \colon \Omega^\bullet(S^3/\mu_k) \xrightarrow{\sim} \Omega^\bullet_{\mathrm{hor}}(X_0^\circ)_0$, $\alpha \mapsto \pi_2^*\alpha$, is an isomorphism of cochain complexes (whereas any closed weight-$0$ radial term $\frac{\dif r}{r} \wedge \pi_2^*\gamma$ with $\dif\gamma = 0$ is exact on $X_0^\circ$ via $\dif((\log r)\pi_2^*\gamma)$). 
		
		In addition to the fact that $\pi_2 \circ i_1 = \id_{S^3/\mu_k}$, the map
		\[
		H \colon [0, 1] \times X_0^\circ \longrightarrow X_0^\circ, \qquad H\big(\tau, (r, y)\big) \;:=\; \big(r^{1-\tau}, y\big) \;=\; \big(\ee{(1-\tau)\log r}, y\big),
		\]
		is smooth (as $r > 0$ on $X_0^\circ$) and defines a strong deformation retraction of $X_0^\circ$ onto $i_1(S^3/\mu_k)$. Indeed, $H(0, \cdot) = \id_{X_0^\circ}$, $H(1, \cdot) = i_1 \circ \pi_2$, and $H(\tau, i_1(y)) = i_1(y)$ for all $\tau \in [0, 1]$. Thus $\pi_2$ and $i_1$ are mutual smooth homotopy inverses, so the induced pullback homomorphism on de Rham cohomology, $\mathrm{H}^p(\pi_2) \colon \mathrm{H}^p_{\mathrm{dR}}(S^3/\mu_k; \CC) \xrightarrow{\sim} \mathrm{H}^p_{\mathrm{dR}}(X_0^\circ; \CC)$, $[\alpha] \mapsto [\pi_2^*\alpha]$, is an isomorphism (with inverse $\mathrm{H}^p(i_1)$). Denoting by $\jmath \colon \Omega^\bullet_{\mathrm{hor}}(X_0^\circ)_0 \hookrightarrow \Omega^\bullet(X_0^\circ)$ the subcomplex inclusion, we have $\pi_2^* = \jmath \circ \Phi_{\pi_2}$ as cochain maps; passing to cohomology yields
		\[
		\mathrm{H}^p(\pi_2) \;=\; \mathrm{H}^p(\jmath) \circ \mathrm{H}^p(\Phi_{\pi_2}),
		\]
		where $\mathrm{H}^p(\Phi_{\pi_2}) \colon \mathrm{H}^p_{\mathrm{dR}}(S^3/\mu_k; \CC) \xrightarrow{\sim} \mathrm{H}^p(\Omega^\bullet_{\mathrm{hor}}(X_0^\circ)_0, \dif)$ is an isomorphism of cohomology groups. Hence $\mathrm{H}^p(\jmath) \colon \mathrm{H}^p(\Omega^\bullet_{\mathrm{hor}}(X_0^\circ)_0, \dif) \xrightarrow{\sim} \mathrm{H}^p_{\mathrm{dR}}(X_0^\circ; \CC)$ is also an isomorphism, establishing the first two isomorphisms in~\eqref{eq:cohomology_weight_zero}.
		
		Finally, because $\mu_k$ is contained in the path-connected group $\mathrm{SU}(2)$, its deck transformations on $S^3$ are homotopic to the identity, so $\mathrm{H}^p_{\mathrm{dR}}(S^3/\mu_k; \CC) \cong \mathrm{H}^p_{\mathrm{dR}}(S^3; \CC)^{\mu_k} = \mathrm{H}^p_{\mathrm{dR}}(S^3; \CC)$ by the same covering argument as in the proof of Theorem~\ref{oregsuk}. \qedhere
	\end{enumerate}
\end{proof}

\begin{remark}[Explicit Primitives: Flag Transgression vs.\ Radial Euler Homotopy]\label{rem:euler_homotopy_ic_ce}
	Corollary~\ref{cor:closed_exact_euler_homotopy}(iii) clarifies how the explicit primitives constructed in \cite[Sections~2--4]{Weiler2026a} interact with the local intersection-cohomology vanishing $\IH_x^{>0}(\nil; \CC) \cong \mathrm{H}_{(2)}^{>0}(B_\eps(x) \cap X_0^\circ) = 0$ for $x\in\Osubreg$ (Propositions~\ref{prop:ih_nil_vanishing} and~\ref{prop:borho_rhm}; \eqref{eq:l2_vanishing_oreg}) on $X_0^\circ \cong (0, \infty) \times (S^3/\mu_k)$:
	\begin{enumerate}[(i)]
		\item \emph{Weyl-invariant vs.\ non-invariant primitives:} In the relative Chevalley--Eilenberg presentation $\mathrm{H}^*(K/T; \CC) \cong \mathrm{H}^*_{\mathrm{CE}}(\kk, \ttt; \CC) \cong S(\h^\vee)/I_W$ (Remark~\ref{koszulcrisis}), dynamic connection interpolation constructs explicit horizontal transgression primitives $\alpha_j \in (\Lambda^{2j-1}\m_\CC^\vee)^T$ cobounding the \emph{Weyl-invariant} characteristic forms $-p_j(F_{\ttt})$ directly on $K/T$. By contrast, the \emph{non-$W$-invariant} degree-$2$ generators $\omega_\lambda = \lambda(F_{\ttt}) \in (\Lambda^2\m_\CC^\vee)^T$ ($\lambda \in \h^\vee \setminus \{0\}$) are non-exact on $K/T$ (their pullbacks to $K$ are cobounded by the non-horizontal connection forms $\lambda(\theta_{\ttt})$) and pair non-trivially with the subregular Dynkin curve $\Bor_x$ (Example~\ref{ex:weight_curvature_slodowy}).
		\item \emph{Exactness on $X_0^\circ$ vs.\ primitive blow-up:} Restricting to $X_0^\circ$, the vanishing of $\mathrm{H}^2_{\mathrm{dR}}(X_0^\circ; \CC)$ in Corollary~\ref{cor:closed_exact_euler_homotopy}(iii) guarantees that $(f_K^*\omega_\lambda)|_{X_0^\circ}$ is always exact on the punctured slice: there exists $\beta_\lambda|_{X_0^\circ} \in \Omega^1(X_0^\circ; \CC)$ with $\dif(\beta_\lambda|_{X_0^\circ}) = (f_K^*\omega_\lambda)|_{X_0^\circ}$. Thus, the failure of $\beta_\lambda|_{X_0^\circ}$ to extend smoothly across $\{x\} \subset X_0$ (Corollary~\ref{cor:topological_obstruction} and Example~\ref{ex:weight_curvature_slodowy}) reflects boundary blow-up as $r \to 0^+$ rather than non-exactness on $X_0^\circ$: because $\dif$ preserves radial weight $W$, any closed $2$-form component of weight $W \le 0$ (for globally expandable forms; cf.\ the raywise non-positive weights of Corollary~\ref{cor:smooth_forms_iwasawa_filter}) requires a $1$-form primitive of the same weight $W \le 0$ (constructed explicitly via $h_{(W)} = \frac{1}{W}\iota_{\mathcal{E}_\rho^{\mathrm{rad}}}$ when $W < 0$, or via $\pi_2^*\eta$ using $\mathrm{H}^2_{\mathrm{dR}}(S^3/\mu_k; \CC) = 0$ for horizontal weight-$0$ terms), whose $g_{\mathrm{orb}}$-norm blows up at rate $r^{-(1 - W)} \ge r^{-1}$ (Theorem~\ref{thm:algebraic_extension_criterion}(ii)).
		\item \emph{Explicit $L^2$-primitives on radially homogeneous forms:} On $B_\eps(x) \cap X_0^\circ \cong (0, \eps) \times (S^3/\mu_k)$, a non-zero radially homogeneous $p$-form $\varphi_{(W)} \in \Omega^p_{\mathrm{rad}}(X_0^\circ)_W$ satisfies \[\abs{\varphi_{(W)}}_{g_{\mathrm{orb}}}^2(r, y) = r^{2(W-p)}\abs{\varphi_{(W)}}_{g_{\mathrm{orb}}}^2(1, y)\] (recall Theorem~\ref{thm:algebraic_extension_criterion}(ii)), so integrating against $\dif\mathrm{vol}_{g_{\mathrm{orb}}} = r^3\,\dif r \wedge \dif\mathrm{vol}_{S^3/\mu_k}$ gives the radial integral $\int_0^\eps r^{2(W-p)+3}\,\dif r$, which converges at $r = 0$ if and only if $2(W - p) + 3 > -1$, i.e., $W > p - 2$. For any closed $L^2$-integrable homogeneous $p$-form with $p \ge 2$ (so $W > p - 2 \ge 0$, hence $W \ge 1$), Corollary~\ref{cor:closed_exact_euler_homotopy}(iii) constructs the explicit primitive $\vartheta_{(W)} := \frac{1}{W}\iota_{\mathcal{E}_\rho^{\mathrm{rad}}}\varphi_{(W)}$ of degree $p - 1$ and the same weight $W > (p - 1) - 2$, which is therefore again $L^2$-integrable. Conversely, the unique non-trivial smooth de Rham class on $X_0^\circ$, i.e., the weight-$0$ link volume form $\pi_2^*\dif\mathrm{vol}_{S^3/\mu_k} \in \Omega^3_{\mathrm{hor}}(X_0^\circ)_0$, has $g_{\mathrm{orb}}$-norm $\sim r^{-3}$ and fails $L^2$-integrability, 
		realizing the local $L^2$-acyclicity $\mathrm{H}_{(2)}^{>0}(B_\eps(x) \cap X_0^\circ) = 0$ of~\eqref{eq:l2_vanishing_oreg} at the cochain level.
	\end{enumerate}	
\end{remark}

\begin{corollary}[Effect on $L^2$-Forms and Cohomology]\label{cor:l2_cohomology_weight_filter}
	Let $x \in \Osubreg \subset \slk$ (with $k \ge 3$), and equip $X_0^\circ = \set{(u, v, w) \in \CC^3 \setminus \{(0,0,0)\}}{u^k + vw = 0}$ with the conical metric $g_{\mathrm{orb}}$ and its volume element $\dif\mathrm{vol}_{g_{\mathrm{orb}}} = \frac{1}{4k^2}\,\Omega_{\mathrm{can}} \wedge \quer{\Omega}_{\mathrm{can}} = r^3\,\dif r \wedge \dif\mathrm{vol}_{S^3/\mu_k}$ of radial volume weight $4$ from Lemma~\ref{lem:poincare_residue_quotient_metric}(iii)--(iv).
	\begin{enumerate}[(i)]
		\item A non-zero radially homogeneous $p$-form $\varphi_{(W)} \in \Omega^p_{\mathrm{rad}}(X_0^\circ)_W$ ($p \ge 0$) is square-integrable on the bounded conical neighborhood $B_\eps(x) \cap X_0^\circ = (0, \eps] \times (S^3/\mu_k)$ of the subregular singularity $x$ with respect to $g_{\mathrm{orb}}$ if and only if its radial weight $W$ strictly exceeds the critical threshold $W_{\mathrm{crit}}(p) := p - 2$:
		\begin{equation}\label{eq:l2_weight_filter_inequality}
			\begin{aligned}
				&\norm{\varphi_{(W)}}_{L^2(B_\eps(x) \cap X_0^\circ, \, g_{\mathrm{orb}})}^2\\
				\;=\; &\left(\int_{S^3/\mu_k} \abs{\varphi_{(W)}}_{g_{\mathrm{orb}}}^2(1, y)\,\dif\mathrm{vol}_{S^3/\mu_k}(y)\right) \int_0^\eps r^{2(W - p) + 3}\,\dif r, 
			\end{aligned}
		\end{equation}
		which is finite if and only if
		\[ W \;>\; W_{\mathrm{crit}}(p) \;=\; p - 2.\]
		More generally, a $p$-form $\varphi = \sum_{W \ge W_0} \varphi_{(W)}$ ($\varphi_{(W)} \in \Omega^p_{\mathrm{rad}}(X_0^\circ)_W$) with minimal radial weight $W_0 \in \ZZ$ whose leading asymptotic~\eqref{eq:leading_norm_asymptotic} holds \textit{uniformly} on $S^3/\mu_k$ lies in $L^2\Omega^p(B_\eps(x) \cap X_0^\circ, g_{\mathrm{orb}})$ if and only if $W_0 > p - 2$ (i.e., $\varphi_{(W)} = 0$ for all $W \le p - 2$). 
		
		\item For all degrees $p \ge 2$, every non-zero weight component with $W \le 0$ violates the $L^2$-threshold~\eqref{eq:l2_weight_filter_inequality}:
		\begin{equation}\label{eq:cohomology_violates_l2}
			W \;\le\; 0 \;\le\; p - 2 \;=\; W_{\mathrm{crit}}(p) \qquad \forall p \ge 2.
		\end{equation}

		Consequently, no radially expandable form (as in~(i)) in degree $p \ge 2$ with minimal radial weight $W_0 \le 0$, and no smooth closed representative of a non-trivial class in $\mathrm{H}^p_{\mathrm{dR}}(X_0^\circ; \CC)$ (with $p \ge 1$), lies in $L^2\Omega^p(B_\eps(x) \cap X_0^\circ, g_{\mathrm{orb}})$.
		
		Likewise, whenever $(f_K^*\omega_\lambda)|_{X_0^\circ} \notin L^2\Omega^2(B_\eps(x) \cap X_0^\circ, g_{\mathrm{orb}})$, no $1$-form primitive $\beta_\lambda|_{X_0^\circ}$ with $\dif(\beta_\lambda|_{X_0^\circ}) = (f_K^*\omega_\lambda)|_{X_0^\circ}$ belongs to the $L^2$-domain $\operatorname{dom}\dif_1(B_\eps(x) \cap X_0^\circ)$ of Definition~\ref{def:l2_cohomology}.

		\item For all degrees $p \ge 2$, every non-zero closed $L^2$-integrable $p$-form 
		\[\varphi = \sum_{W \ge W_0} \varphi_{(W)} \in \Omega^p_{\mathrm{alg}}(X_0^\circ) \cap L^2\Omega^p(B_\eps(x) \cap X_0^\circ, g_{\mathrm{orb}})\]
		(with $\varphi_{(W_0)} \neq 0$) has strictly positive radial weights ($W \ge W_0 \ge 1$) and is explicitly $L^2$-exact on $B_\eps(x) \cap X_0^\circ$ via the algebraic Euler homotopy of Corollary~\ref{cor:closed_exact_euler_homotopy}(iii):
		\begin{align*}
			\varphi \;&=\; \dif\vartheta, \qquad \text{where}\\
			\vartheta \;:&=\; \sum_{W \ge W_0} \frac{1}{W}\iota_{\mathcal{E}_\rho^{\mathrm{rad}}}\varphi_{(W)} \;\in\; \Omega^{p-1}_{\mathrm{alg}}(X_0^\circ) \cap \operatorname{dom}\dif_{p-1}\big(B_\eps(x) \cap X_0^\circ\big),
		\end{align*}
		(and trivially $\vartheta := 0$ when $\varphi = 0$).
	\end{enumerate}
\end{corollary}

\begin{proof}
	\begin{enumerate}[(i)]
		\item Using $(r, y) = \rho(r)(1, y)$ on $B_\eps(x) \cap X_0^\circ = (0, \eps] \times (S^3/\mu_k)$ (Remark~\ref{rem:weight_expansion_scope}(iii)), combining $\dif\mathrm{vol}_{g_{\mathrm{orb}}} = r^3\,\dif r \wedge \dif\mathrm{vol}_{S^3/\mu_k}$ from~\eqref{eq:quotient_metric_scaling} with 
		\[\abs{\varphi_{(W)}}_{g_{\mathrm{orb}}}^2(r, y) = r^{2(W - p)}\abs{\varphi_{(W)}}_{g_{\mathrm{orb}}}^2(1, y)\] from~\eqref{eq:pointwise_norm_scaling} and applying Fubini's theorem yields~\eqref{eq:l2_weight_filter_inequality}. Since $\varphi_{(W)} \neq 0$ is smooth on the compact link $S^3/\mu_k$, the angular integral over $S^3/\mu_k$ is strictly positive and finite, so the $L^2$-norm converges at $r = 0$ if and only if $2(W - p) + 3 > -1 \iff W > p - 2$.
		
		Now let $\varphi = \sum_{W \ge W_0} \varphi_{(W)}$ be a general sum with minimal radial weight $W_0 \in \ZZ$ ($\varphi_{(W_0)} \neq 0$) whose leading asymptotic~\eqref{eq:leading_norm_asymptotic} holds uniformly in $y \in S^3/\mu_k$ at $s = (1, y)$ with $r_0 = r$; that is,
		\begin{align*}
			\abs{\varphi}_{g_{\mathrm{orb}}}(r, y) \;&=\; r^{W_0 - p}\Big(\abs{\varphi_{(W_0)}}_{g_{\mathrm{orb}}}(1, y) + E(r, y)\Big), \\
			\sup_{y \in S^3/\mu_k} \abs{E(r, y)}
			\;&=\; O(r) \quad \text{as } r \to 0^+.
		\end{align*}
		Note that for a finite sum $\varphi = \sum_{W = W_0}^{W_{\max}} \varphi_{(W)} \in \Omega^p_{\mathrm{alg}}(X_0^\circ)$, uniformity is automatic: each continuous function $y \mapsto \abs{\varphi_{(W)}}_{g_{\mathrm{orb}}}(1, y)$ on the compact link $S^3/\mu_k$ is bounded by some constant $M_W \ge 0$, so the triangle inequality gives $\abs{E(r, y)} \le \sum_{W = W_0 + 1}^{W_{\max}} M_W r^{W - W_0} = O(r)$ uniformly in $y$. 
		
		We check both directions of the equivalence:
		\begin{itemize}
			\item[$\impliedby$] Assume $W_0 > p - 2$. By continuity of $y \mapsto \abs{\varphi_{(W_0)}}_{g_{\mathrm{orb}}}(1, y)$ on the compact link $S^3/\mu_k$ and the uniform bound $\sup_y \abs{E(r, y)} \to 0$ as $r \to 0^+$, there exist $\eps_1 \in (0, \eps]$ and $C_1 > 0$ such that $\abs{\varphi_{(W_0)}}_{g_{\mathrm{orb}}}(1, y) + \abs{E(r, y)} \le C_1$ for all $(r, y) \in (0, \eps_1] \times (S^3/\mu_k)$. Squaring gives $\abs{\varphi}_{g_{\mathrm{orb}}}^2(r, y) \le C_1^2\,r^{2(W_0 - p)}$ on $(0, \eps_1] \times (S^3/\mu_k)$, which is integrable against $\dif\mathrm{vol}_{g_{\mathrm{orb}}} = r^3\,\dif r \wedge \dif\mathrm{vol}_{S^3/\mu_k}$ because $2(W_0 - p) + 3 > -1$. On the remaining compact collar $[\eps_1, \eps] \times (S^3/\mu_k)$, the continuous function $\abs{\varphi}_{g_{\mathrm{orb}}}^2$ is bounded and hence integrable. Thus $\varphi \in L^2\Omega^p(B_\eps(x) \cap X_0^\circ, g_{\mathrm{orb}})$.
			\item[$\implies$] Assume $W_0 \le p - 2$. Because $\varphi_{(W_0)} \neq 0$, the continuous function $y \mapsto \abs{\varphi_{(W_0)}}_{g_{\mathrm{orb}}}(1, y)$ is strictly positive somewhere on $S^3/\mu_k$; hence there exist a non-empty open subset $V \subset S^3/\mu_k$ and a constant $c > 0$ such that 
			\[\abs{\varphi_{(W_0)}}_{g_{\mathrm{orb}}}(1, y) \ge 2c\]
			for all $y \in V$. Since $\sup_{y \in S^3/\mu_k} \abs{E(r, y)} = O(r) \to 0$ as $r \to 0^+$, we may choose $\eps' \in (0, \eps]$ small enough that $\abs{E(r, y)} \le c$ for all $(r, y) \in (0, \eps'] \times V$. Then $\abs{\varphi}_{g_{\mathrm{orb}}}(r, y) \ge c\,r^{W_0 - p}$ on $(0, \eps'] \times V$, and squaring and integrating yields
			\[
			\norm{\varphi}_{L^2(B_\eps(x) \cap X_0^\circ, \, g_{\mathrm{orb}})}^2 \;\ge\; c^2\operatorname{vol}_{g_{S^3/\mu_k}}(V) \int_0^{\eps'} r^{2(W_0 - p) + 3}\,\dif r \;=\; \infty,
			\]
			since $\operatorname{vol}_{g_{S^3/\mu_k}}(V) > 0$ and $2(W_0 - p) + 3 \le -1$.
		\end{itemize}
	
		\item For $p \ge 2$, we have $p - 2 \ge 0$, so any radially expandable form as in~(i) with minimal radial weight $W_0 \le 0$ satisfies $W_0 \le p - 2$ and fails to lie in $L^2\Omega^p(B_\eps(x) \cap X_0^\circ, g_{\mathrm{orb}})$ by part~(i). 
		
		For cohomology classes in $\mathrm{H}^p_{\mathrm{dR}}(X_0^\circ; \CC)$ (where $p \ge 1$), equation~\eqref{eq:cohomology_weight_zero} leaves only $p = 3$, where $\mathrm{H}^3_{\mathrm{dR}}(X_0^\circ; \CC) \cong \CC$ is generated by $[\pi_2^*\dif\mathrm{vol}_{S^3/\mu_k}]$ with $\pi_2^*\dif\mathrm{vol}_{S^3/\mu_k} \in \Omega^3_{\mathrm{hor}}(X_0^\circ)_0$. Any radially expandable closed representative $\varphi = \sum_{W \ge W_0} \varphi_{(W)}$ of a non-zero class cannot lie purely in weights $W \ge 1$ (since all closed components of weight $W \neq 0$ are exact by Corollary~\ref{cor:closed_exact_euler_homotopy}(iii)), forcing $W_0 \le 0 \le 3 - 2$ and hence $\varphi \notin L^2\Omega^3$. 
		
		More generally, let $\omega \in \Omega^3(X_0^\circ)$ be an arbitrary smooth closed representative of $c\,[\pi_2^*\dif\mathrm{vol}_{S^3/\mu_k}]$ (where $c \neq 0$), and for each $r \in (0, \eps]$ let $i_r \colon S^3/\mu_k \hookrightarrow X_0^\circ$, $i_r(y) := (r, y)$, be the link inclusion at radius $r$. Because $i_r$ is smoothly homotopic to $i_1$ via $\tau \mapsto (r^{1-\tau}, y)$ (with $\tau \in [0, 1]$) and $\omega$ is closed, Stokes' theorem implies that the period integral is independent of $r$:
		\[
		\int_{S^3/\mu_k} i_r^*\omega \;=\; \int_{S^3/\mu_k} i_1^*\omega \;=\; c\operatorname{vol}(S^3/\mu_k) \qquad \forall r \in (0, \eps].
		\]
		Write $i_r^*\omega = a(r, y)\,\dif\mathrm{vol}_{S^3/\mu_k}(y)$. Choosing a positively oriented $g_{S^3/\mu_k}$-orthonormal coframe $\{\theta^1, \theta^2, \theta^3\}$ at $y$ (so $\dif\mathrm{vol}_{S^3/\mu_k}(y) = \theta^1 \wedge \theta^2 \wedge \theta^3$), the $1$-forms $\vartheta^0 := \dif r$ and $\vartheta^j := r\pi_2^*\theta^j$ ($j = 1, 2, 3$) form a $g_{\mathrm{orb}}$-orthonormal coframe of $\mathrm{T}^*_{(r, y)} X_0^\circ$. Expanding $\omega_{(r, y)}$ in the induced $g_{\mathrm{orb}}$-orthonormal basis of $\Lambda^3\mathrm{T}^*_{(r, y)} X_0^\circ$,
		\begin{align*}
			\omega_{(r, y)} \;=&\; c_0(r, y)\,\vartheta^1 \wedge \vartheta^2 \wedge \vartheta^3 + c_1(r, y)\,\vartheta^0 \wedge \vartheta^2 \wedge \vartheta^3\\
			&+ c_2(r, y)\,\vartheta^0 \wedge \vartheta^1 \wedge \vartheta^3 + c_3(r, y)\,\vartheta^0 \wedge \vartheta^1 \wedge \vartheta^2,
		\end{align*}
		gives $\abs{c_0(r, y)}^2 \le \sum_{\mu=0}^3 \abs{c_\mu(r, y)}^2 = \abs{\omega}_{g_{\mathrm{orb}}}^2(r, y)$ (Definition~\ref{def:alg_forms_weight_spaces}(iii)). Because $r \circ i_r \equiv r$ is constant and $\pi_2 \circ i_r = \id_{S^3/\mu_k}$, we have $i_r^*\vartheta^0 = \dif(r \circ i_r) = 0$ and $i_r^*\vartheta^j = r\,\theta^j$; thus pulling back along $i_r$ kills all $\vartheta^0$-terms and leaves $(i_r^*\omega)_y = r^3 c_0(r, y)\,\dif\mathrm{vol}_{S^3/\mu_k}(y)$, whence $\abs{a(r, y)} = r^3\abs{c_0(r, y)} \le r^3\abs{\omega}_{g_{\mathrm{orb}}}(r, y)$. Applying Cauchy--Schwarz to $1$ and $\abs{a(r, \cdot)}$ on $S^3/\mu_k$ therefore yields
		\begin{align*}
			\abs{c}^2\operatorname{vol}(S^3/\mu_k)^2 \;&=\; \abs{\int_{S^3/\mu_k} a(r, y)\,\dif\mathrm{vol}_{S^3/\mu_k}(y)}^2\\
			\;&\le\; \left(\int_{S^3/\mu_k} \abs{a(r, y)}\,\dif\mathrm{vol}_{S^3/\mu_k}(y)\right)^2\\ 
			\;&\le\; \operatorname{vol}(S^3/\mu_k)\int_{S^3/\mu_k} r^6\abs{\omega}_{g_{\mathrm{orb}}}^2(r, y)\,\dif\mathrm{vol}_{S^3/\mu_k}(y).
		\end{align*}
		Dividing by $\operatorname{vol}(S^3/\mu_k) > 0$ and multiplying by $r^{-3}$ gives
		\[
		\int_{S^3/\mu_k} \abs{\omega}_{g_{\mathrm{orb}}}^2(r, y)\,r^3\,\dif\mathrm{vol}_{S^3/\mu_k}(y) \;\ge\; \abs{c}^2\operatorname{vol}(S^3/\mu_k)\,r^{-3},
		\]
		whose integral against $\dif r$ over $(0, \eps]$ diverges. 
		
		For $p = 1$, Definition~\ref{def:l2_cohomology} requires any $\beta_\lambda|_{X_0^\circ} \in \operatorname{dom}\dif_1(B_\eps(x) \cap X_0^\circ)$ to satisfy $\dif(\beta_\lambda|_{X_0^\circ}) = (f_K^*\omega_\lambda)|_{X_0^\circ} \in L^2\Omega^2(B_\eps(x) \cap X_0^\circ, g_{\mathrm{orb}})$, a contradiction. 
	
		\item For $p \ge 2$, any non-zero $\varphi = \sum_{W \ge W_0} \varphi_{(W)} \in \Omega^p_{\mathrm{alg}}(X_0^\circ) \cap L^2\Omega^p(B_\eps(x) \cap X_0^\circ, g_{\mathrm{orb}})$ satisfies $W_0 > p - 2 \ge 0$ by part~(i), hence $W \ge W_0 \ge 1$ for every non-zero weight component. If $\dif\varphi = 0$, the direct-sum splitting~\eqref{eq:derham_radial_weight_splitting} of Corollary~\ref{cor:closed_exact_euler_homotopy}(i) forces $\dif\varphi_{(W)} = 0$ for each $W \ge W_0$, so Corollary~\ref{cor:closed_exact_euler_homotopy}(iii) produces the finite sum $\vartheta := \sum_{W \ge W_0} \frac{1}{W}\iota_{\mathcal{E}_\rho^{\mathrm{rad}}}\varphi_{(W)} \in \Omega^{p-1}_{\mathrm{alg}}(X_0^\circ)$ satisfying $\dif\vartheta = \varphi$. Since $\dif\big(\frac{1}{W_0}\iota_{\mathcal{E}_\rho^{\mathrm{rad}}}\varphi_{(W_0)}\big) = \varphi_{(W_0)} \neq 0$, the leading component $\vartheta_{(W_0)}$ is non-zero, so $\vartheta$ has degree $p - 1$ and minimal radial weight $W_0 > p - 2 > (p - 1) - 2 = W_{\mathrm{crit}}(p - 1)$, whence $\vartheta \in L^2\Omega^{p-1}(B_\eps(x) \cap X_0^\circ, g_{\mathrm{orb}})$ by part~(i). Because $\dif\vartheta = \varphi \in L^2\Omega^p(B_\eps(x) \cap X_0^\circ, g_{\mathrm{orb}})$ as well, $\vartheta \in \operatorname{dom}\dif_{p-1}(B_\eps(x) \cap X_0^\circ)$ (Definition~\ref{def:l2_cohomology}).
	\end{enumerate} \qedhere
\end{proof}

\begin{remark}[Geometric and Topological Interpretation of Corollary~\ref{cor:l2_cohomology_weight_filter}]\label{rem:l2_weight_filter_interpretation}
	\leavevmode
	\begin{enumerate}[(i)]
		\item The uniform equivalence in Corollary~\ref{cor:l2_cohomology_weight_filter}(i) applies in particular to every non-zero algebraic form $\varphi \in \Omega^p_{\mathrm{alg}}(X_0^\circ)$, and Corollary~\ref{cor:l2_cohomology_weight_filter}(ii) applies non-trivially in degrees $p \in \{2, 3, 4\}$ on the real $4$-manifold $X_0^\circ$ (as well as to transverse factors of degrees $2, 3, 4$ under~\eqref{eq:synth_local_product}), including the weight-$0$ generator $[\pi_2^*\dif\mathrm{vol}_{S^3/\mu_k}]$ of $\mathrm{H}^3_{\mathrm{dR}}(X_0^\circ; \CC) \cong \CC$ in~\eqref{eq:cohomology_weight_zero}. It likewise applies to pulled-back forms such as $(f_K^*\omega_\lambda)|_{X_0^\circ}$, $(f_K^*\alpha_2)|_{X_0^\circ}$, $\eta_2^{\mathrm{reg}}|_{X_0^\circ}$, and $(f_K^*p_2(F_{\ttt}))|_{X_0^\circ}$ provided they admit a global radial expansion with uniform leading asymptotic on $S^3/\mu_k$ as in~(i); in general, such pullbacks only admit the raywise expansion of Lemma~\ref{lem:raywise_expansion_existence} and Corollary~\ref{cor:smooth_forms_iwasawa_filter}, whose minimal radial weight $W_0(s)$ may vary across rays (Remark~\ref{rem:fixed_point_weight_jumps}).
		\item For scale-invariant forms (i.e., satisfying $W = 0$), the $L^2$-condition $0 > p - 2 \iff p < 2$ directly reproduces the conical $L^2$ degree cutoff $p < n_\perp = 2$ (and vanishing for $p \ge n_\perp = 2$) of~\eqref{eq:l2_ih_local_agreement} on the complex surface cone $X_0^\circ$ ($n_\perp = \dim_\CC X_0 = 2$, link $S^3/\mu_k$ of real dimension $2n_\perp - 1 = 3$). Combined with the explicit Euler primitives in Corollary~\ref{cor:l2_cohomology_weight_filter}(iii), this realizes the transverse local $L^2$-acyclicity $\mathrm{H}_{(2)}^p(B_\eps(x) \cap X_0^\circ) = 0$ for all $p \ge 1$ (and hence, via the quasi-isometric product splitting~\eqref{eq:synth_local_product} with the contractible ball $\Osubreg \cap U$ and the $L^2$-K\"unneth formula, of $\mathrm{H}_{(2)}^p(U \cap \Oreg) \cong \mathrm{H}_{(2)}^p(B_\eps(x) \cap X_0^\circ) = 0$ in~\eqref{eq:l2_vanishing_oreg}) at the cochain level. 
		
		Topologically, this matches $\mathrm{H}_{(2)}^p(X_0^\circ) \cong \Hom(\IH_p(X_0; \CC), \CC) = 0$ from~\eqref{eq:cgm_isomorphism} and Corollary~\ref{cor:cgm_isolated_singularity} ($n_\perp = 2$): contractibility of $X_0$ under $\rho(t)$ as $t \to 0$ (Definition~\ref{def:contracting_1ps_action}(ii)) yields $\IH_3(X_0; \CC) = \mathrm{H}_3(X_0; \CC) = 0$ (killing the weight-$0$ generator of $\mathrm{H}_3(X_0^\circ; \CC) \cong \CC$ in degree $3 > n_\perp$) and $\IH_2(X_0; \CC) = \operatorname{Im}(\mathrm{H}_2(X_0^\circ; \CC) \to \mathrm{H}_2(X_0; \CC)) = 0$ (for $2 = n_\perp$), while $\IH_1(X_0; \CC) = \mathrm{H}_1(X_0^\circ; \CC) \cong \mathrm{H}_1(S^3/\mu_k; \CC) = 0$ (for $1 < n_\perp$).
	\end{enumerate}
\end{remark}

\begin{remark}[The Three Radial Weight Regimes on $X_0^\circ$]\label{rem:pole_order_regimes}
	For each non-trivial degree $p \in \{2, 3, 4\}$ on the real $4$-manifold $X_0^\circ$, Theorem~\ref{thm:algebraic_extension_criterion}(iii) and Corollary~\ref{cor:l2_cohomology_weight_filter}(i) partition the radial weights $W \in \ZZ$ of non-zero radially homogeneous $p$-forms $\varphi_{(W)} \in \Omega^p_{\mathrm{rad}}(X_0^\circ)_W$ into three distinct analytic regimes on $B_\eps(x) \cap X_0^\circ = (0, \eps] \times (S^3/\mu_k)$ as $r \to 0^+$:
	\begin{enumerate}[(1)]
		\item \emph{Pointwise Bounded Regime ($W \ge p$, with $W \ge 2p$ required on $M \cong \CC^3$):} By~\eqref{eq:pointwise_norm_scaling}, $\abs{\varphi_{(W)}}_{g_{\mathrm{orb}}}(r, y) = r^{W - p}\abs{\varphi_{(W)}}_{g_{\mathrm{orb}}}(1, y)$ remains bounded as $r \to 0^+$ (a necessary condition for smooth extension of $\pi_{\mu_k}^*\varphi_{(W)}$ across $0 \in \CC^2$, while ambient smooth extension to $M \cong \CC^3$ requires $W \ge 2p$).
		
		\item \emph{Mildly Divergent but $L^2$-Admissible Regime ($p - 2 < W < p$, i.e., $W = p - 1$):} The pointwise norm blows up as $r^{-1}$, yet the four-dimensional conical volume factor $r^3\,\dif r$ in~\eqref{eq:quotient_metric_scaling} makes $\int_0^\eps r^{2(-1) + 3}\,\dif r = \int_0^\eps r\,\dif r < \infty$ convergent. Since $W = p - 1 \ge 1$ for $p \ge 2$, every closed form $\varphi_{(p-1)}$ in this regime is still $L^2$-exact via the Euler primitive $\frac{1}{p-1}\iota_{\mathcal{E}_\rho^{\mathrm{rad}}}\varphi_{(p-1)}$ (which has degree $p - 1$ and weight $W = p - 1$, hence is even pointwise $g_{\mathrm{orb}}$-bounded by~\eqref{eq:pointwise_norm_scaling}) by Corollary~\ref{cor:closed_exact_euler_homotopy}(ii)--(iii) and Corollary~\ref{cor:l2_cohomology_weight_filter}(i),(iii), matching the conical $L^2$-vanishing $\mathrm{H}_{(2)}^{\ge 2}(B_\eps(x) \cap X_0^\circ) \cong \underline{\mathrm{H}}^{\ge 2}(\underline{\IC}^\bullet(\underline{\CC}))_x = 0$ of~\eqref{eq:l2_ih_local_agreement}. Together with $\mathrm{H}^1(S^3/\mu_k; \CC) = 0$ and the contractibility of $X_0$, this yields the vanishing of middle-perversity intersection cohomology $\IH^{>0}(X_0; \CC) = 0$ (Remark~\ref{rem:l2_weight_filter_interpretation}(ii)).
		
		\item \emph{Severely Divergent / Non-$L^2$ Regime ($W \le p - 2$):} The pointwise norm blows up at rate $r^{-(p - W)} \ge r^{-2}$, causing the radial $L^2$-integral $\int_0^\eps r^{2(W - p) + 3}\,\dif r$ to diverge. Both the weight-$0$ generator $[\pi_2^*\dif\mathrm{vol}_{S^3/\mu_k}]$ of $\mathrm{H}^3_{\mathrm{dR}}(X_0^\circ; \CC) \cong \CC$ and any homogeneous $p$-form ($p \in \{2, 3, 4\}$) of weight $W \le 0$ fall into this divergent regime.
	\end{enumerate}
	By Theorem~\ref{thm:algebraic_extension_criterion}(iii)(c) and Corollary~\ref{cor:l2_cohomology_weight_filter}(i), the same trichotomy governs any globally radially expandable form $\varphi = \sum_{W \ge W_0} \varphi_{(W)}$ (with uniform $O(r)$ remainder on $S^3/\mu_k$) through its minimal radial weight $W_0$, while for pulled-back flag-manifold forms $(f_K^*\omega_K)|_{X_0^\circ}$ in degree $p \ge 2$ (Lemma~\ref{lem:raywise_expansion_existence} and Corollary~\ref{cor:smooth_forms_iwasawa_filter}), non-generic rays with raywise minimal weight $W_0(s) \le 0$ exhibit the pointwise blow-up of Regime~(3). In low degrees $p \in \{0, 1\}$, by contrast, weight $W = 0$ satisfies $W > p - 2$ and passes the $L^2$-threshold (lying in Regime~(1) for $p = 0$, where $\mathrm{H}^0_{(2)} \cong \CC$, and in Regime~(2) for $p = 1$, where $\mathrm{H}^1_{\mathrm{dR}}(X_0^\circ; \CC) = 0$, though a $1$-form primitive $\beta_\lambda|_{X_0^\circ}$ still fails to lie in $\operatorname{dom}\dif_1(B_\eps(x) \cap X_0^\circ)$ whenever $\dif(\beta_\lambda|_{X_0^\circ}) = (f_K^*\omega_\lambda)|_{X_0^\circ} \notin L^2\Omega^2(B_\eps(x) \cap X_0^\circ, g_{\mathrm{orb}})$ by Corollary~\ref{cor:l2_cohomology_weight_filter}(ii)).
\end{remark}

\subsection{Explicit Realization for \texorpdfstring{$k = 3$}{k = 3}}\label{sec:k3_filter_example}

To illustrate how the algebraic 1PS weight filter of Subsection~\ref{sec:transverse_1ps_filter} operates on the explicit differential forms constructed in \cite[Sections~2--5]{Weiler2026a}, we specialize to our benchmark case $k = 3$, where $G = \mathrm{SL}_3(\CC)$, $K = \mathrm{SU}(3)$, $\g = \mathfrak{sl}_3(\CC)$, and the root system is of type $A_2$.

\subsubsection{Explicit Matrix Parametrization and \texorpdfstring{$\lambda$}{lambda}-Fixed Points on the \texorpdfstring{$A_2$}{A2} Subregular Slice}
In $\mathfrak{sl}_3(\CC)$, a subregular nilpotent element $x \in \Osubreg$ corresponds to the partition $(k-1, 1) = (2, 1)$ and is represented by the standard Jordan matrix $x = E_{12}$, which embeds into the Jacobson--Morozov $\sll{2}$-triple $(x, h, y)$ (Theorem~\ref{thm:jacobson_morozov}) given by
\begin{align*}
	x \;&=\; E_{12} \;=\; \begin{pmatrix} 0 & 1 & 0 \\ 0 & 0 & 0 \\ 0 & 0 & 0 \end{pmatrix},\\
	h \;&=\; E_{11} - E_{22} \;=\; \begin{pmatrix} 1 & 0 & 0 \\ 0 & -1 & 0 \\ 0 & 0 & 0 \end{pmatrix},\\
	y \;&=\; E_{21} \;=\; \begin{pmatrix} 0 & 0 & 0 \\ 1 & 0 & 0 \\ 0 & 0 & 0 \end{pmatrix},
\end{align*}
with associated one-parameter subgroup $\lambda(t) = \operatorname{diag}(t, \inv{t}, 1) \in \mathrm{SL}_3(\CC)$. 
{By Proposition~\ref{prop:sl2_complement}(iii), Definition~\ref{def:contracting_1ps_action}(ii), and the $\sll{2}$-module splitting~\eqref{eq:slk_subreg_sl2_splitting} in the proof of Proposition~\ref{prop:subreg_slice_weights}(ii) (for $k = 3$, where $\CC^3 = V_2 \oplus V_1$), the $4$-dimensional transverse complement $\mathfrak{z}_\g(y) = \ker(\ad(y))$ is spanned by the four lowest-weight $\ad(h)$-eigenvectors
	\begin{align*}
		b_1 \;&=\; E_{21} \;\in\; \g(-2), \qquad
		b_2 \;=\; -\tfrac{1}{2}H_0 \;=\; \operatorname{diag}\!\big({-\tfrac{1}{2}}, -\tfrac{1}{2}, 1\big) \;\in\; \g(0),\\
		b_3 \;&=\; E_{23} \;\in\; \g(-1), \qquad
		b_4 \;=\; E_{31} \;\in\; \g(-1)
	\end{align*}
	(indeed, $[y, b_j] = 0$ for $j = 1, \dots, 4$ and $\dim\mathfrak{z}_\g(y) = 4$ by Remark~\ref{rem:dim_centralizer}), arising from irreducible $\sll{2}$-submodules of highest weights $(n_1, n_2, n_3, n_4) = (2, 0, 1, 1)$ and carrying $\rho(t)$-weights $w_j = n_j + 2$, namely $(w_1, w_2, w_3, w_4) = (4, 2, 3, 3)$. Writing $(z_1, u, v, w)$ for the corresponding affine coordinates $(z_1, z_2, z_3, z_4)$ on the Slodowy slice $S_x = x + \mathfrak{z}_\g(y)$ (introduced in Definition~\ref{def:contracting_1ps_action}(ii) and Proposition~\ref{prop:subreg_ak_singularity}(ii)), a general element $s = x + z_1 b_1 + u b_2 + v b_3 + w b_4 \in S_x$ takes the explicit matrix form}
\begin{equation}\label{eq:sl3_slodowy_matrix}
	s(z_1, u, v, w) \;=\; \begin{pmatrix} -\frac{1}{2}u & 1 & 0 \\[0.3em] z_1 & -\frac{1}{2}u & v \\[0.3em] w & 0 & u \end{pmatrix},
\end{equation}
on which the contracting action $\rho(t)s = t^2\Ad(\lambda(\inv{t}))s = t^2 \operatorname{diag}(\inv{t}, t, 1)\,s\,\operatorname{diag}(t, \inv{t}, 1)$ acts by
\[
\rho(t) \, s(z_1, u, v, w) \;=\; s\big(t^4 z_1, \, t^2 u, \, t^3 v, \, t^3 w\big).
\]
{Squaring \eqref{eq:sl3_slodowy_matrix} gives
	\[
	s(z_1, u, v, w)^2 \;=\; \begin{pmatrix} \frac{1}{4}u^2 + z_1 & -u & v \\[0.3em] -uz_1 + vw & \frac{1}{4}u^2 + z_1 & \frac{1}{2}uv \\[0.3em] \frac{1}{2}uw & w & u^2 \end{pmatrix}.
	\]
	Taking the trace and expanding $\det(s)$ along the first row therefore evaluates the fundamental trace invariants $\varphi_2(s) = \tr(s^2)$ (of $\rho$-weight $4$) and $\varphi_3(s) = \tr(s^3) = 3\det(s)$ (of $\rho$-weight $6$) explicitly on \eqref{eq:sl3_slodowy_matrix} as
	\begin{align*}
		\varphi_2(s) \;&=\; \left(\frac{1}{4}u^2 + z_1\right) + \left(\frac{1}{4}u^2 + z_1\right) + u^2 \;=\; \frac{3}{2}u^2 + 2z_1,\\
		\frac{1}{3}\varphi_3(s) \;&=\; \det(s) \;=\; -\frac{1}{2}u\left(-\frac{1}{2}u^2\right) - (uz_1 - vw) \;=\; \frac{1}{4}u^3 - uz_1 + vw.
	\end{align*}
}
In accordance with Proposition~\ref{prop:subreg_ak_singularity}(ii), the equation $\varphi_2(s) = 0$ eliminates the weight-$4$ coordinate via $z_1 = -\frac{3}{4}u^2$, and substituting this into $\varphi_3(s) = 0$ cuts out the subregular nilpotent slice $X_0 = S_x \cap \nil$ as the $A_2$ Kleinian surface
\begin{equation}\label{eq:sl3_kleinian_slice}
	\begin{aligned}
		X_0 \;&=\; \set{s(u, v, w) := \begin{pmatrix} -\frac{1}{2}u & 1 & 0 \\[0.3em] -\frac{3}{4}u^2 & -\frac{1}{2}u & v \\[0.3em] w & 0 & u \end{pmatrix}}{(u, v, w) \in \CC^3, \;\; u^3 + vw = 0}\\
		\;&\cong\; \CC^2/\mu_3.
	\end{aligned}
\end{equation}
{Substituting $z_1 = -\frac{3}{4}u^2$ and $vw = -u^3$ into the expression for $s^2$ above gives
	\begin{equation}\label{eq:sl3_s_squared}
		s(u, v, w)^2 \;=\; \begin{pmatrix} -\frac{1}{2}u^2 & -u & v \\[0.3em] -\frac{1}{4}u^3 & -\frac{1}{2}u^2 & \frac{1}{2}uv \\[0.3em] \frac{1}{2}uw & w & u^2 \end{pmatrix},
	\end{equation}
	which is non-zero of rank~$1$ whenever $(u, v, w) \neq (0, 0, 0)$ (for $u \neq 0$, its first and third columns equal $\frac{1}{2}u$ and $-\frac{v}{u}$ times its second column $(-u, -\frac{1}{2}u^2, w)^T$ since $-vw/u = u^2$; for $u = 0$, only its $(1,3)$ and $(3,2)$ entries $v, w$ survive and $(v, w) \neq (0, 0)$). Multiplying \eqref{eq:sl3_kleinian_slice} by \eqref{eq:sl3_s_squared} and using $u^3 + vw = 0$ yields
	\begin{align*}
		s(u, v, w)^3 \;&=\; \begin{pmatrix} -\frac{1}{2}u & 1 & 0 \\[0.3em] -\frac{3}{4}u^2 & -\frac{1}{2}u & v \\[0.3em] w & 0 & u \end{pmatrix}\begin{pmatrix} -\frac{1}{2}u^2 & -u & v \\[0.3em] -\frac{1}{4}u^3 & -\frac{1}{2}u^2 & \frac{1}{2}uv \\[0.3em] \frac{1}{2}uw & w & u^2 \end{pmatrix}\\
		\;&=\; \begin{pmatrix} 0 & 0 & 0 \\[0.3em] \frac{1}{2}u(u^3 + vw) & u^3 + vw & 0 \\[0.3em] 0 & 0 & u^3 + vw \end{pmatrix} \;=\; 0,
	\end{align*}
	confirming directly that every $s \in X_0^\circ = X_0 \setminus \{x\}$ has Jordan type $(3)$ and hence $X_0^\circ = S_x \cap \Oreg$ (Proposition~\ref{prop:subreg_ak_singularity}(i)).}

Under the Kleinian quotient map $\pi_{\mu_3} \colon \CC^2 \setminus \{0\} \to X_0^\circ$, $\pi_{\mu_3}(\zeta_1, \zeta_2) = (u, v, w) = (-\zeta_1\zeta_2, \, \zeta_1^3, \, \zeta_2^3)$ (Theorem~\ref{thm:rdp_normal_forms} and Lemma~\ref{lem:poincare_residue_quotient_metric}(ii), since $-(-\zeta_2)^3 = \zeta_2^3$), we obtain
	\[
	s\big(\pi_{\mu_3}(\zeta_1, \zeta_2)\big) \;=\; \begin{pmatrix} \frac{1}{2}\zeta_1\zeta_2 & 1 & 0 \\[0.3em] -\frac{3}{4}\zeta_1^2\zeta_2^2 & \frac{1}{2}\zeta_1\zeta_2 & \zeta_1^3 \\[0.3em] \zeta_2^3 & 0 & -\zeta_1\zeta_2 \end{pmatrix}.
	\]
	
	Substituting this into~\eqref{eq:sl3_s_squared} factors the rank-$1$ matrix $s^2$ explicitly as the outer product
	\[
	s\big(\pi_{\mu_3}(\zeta_1, \zeta_2)\big)^2 \;=\; \begin{pmatrix} -\frac{1}{2}\zeta_1^2\zeta_2^2 & \zeta_1\zeta_2 & \zeta_1^3 \\[0.2em] \frac{1}{4}\zeta_1^3\zeta_2^3 & -\frac{1}{2}\zeta_1^2\zeta_2^2 & -\frac{1}{2}\zeta_1^4\zeta_2 \\[0.2em] -\frac{1}{2}\zeta_1\zeta_2^4 & \zeta_2^3 & \zeta_1^2\zeta_2^2 \end{pmatrix} \;=\; v_1(\zeta_1, \zeta_2)\,v_2(\zeta_1, \zeta_2)^T,
	\]
	where the column vectors $v_1(\zeta_1, \zeta_2), v_2(\zeta_1, \zeta_2) \in \CC^3 \setminus \{0\}$ are given by
	\begin{equation}\label{eq:sl3_kleinian_flag_vectors}
		v_1(\zeta_1, \zeta_2) \;:=\; \begin{pmatrix} \zeta_1 \\[0.2em] -\frac{1}{2}\zeta_1^2\zeta_2 \\[0.2em] \zeta_2^2 \end{pmatrix}, \qquad
		v_2(\zeta_1, \zeta_2) \;:=\; \begin{pmatrix} -\frac{1}{2}\zeta_1\zeta_2^2 \\[0.2em] \zeta_2 \\[0.2em] \zeta_1^2 \end{pmatrix}
	\end{equation}
	and vanish nowhere on $\CC^2 \setminus \{0\}$ (as $v_1 = 0$ forces $\zeta_1 = \zeta_2^2 = 0$ and $v_2 = 0$ forces $\zeta_2 = \zeta_1^2 = 0$). Since any rank-$1$ outer product $v_1 v_2^T$ ($v_1, v_2 \neq 0$) has image $\CC\,v_1$ and kernel $\ker(v_2^T)$, the unique full flag $f(s) = (0 \subset F_1(s) \subset F_2(s) \subset \CC^3) \in G/B$ of Remark~\ref{uniflag} ($F_1(s) = \operatorname{im}(s^2) = \ker(s)$ and $F_2(s) = \ker(s^2) = \operatorname{im}(s)$) is globally parametrized on $\CC^2 \setminus \{0\}$ by
	\begin{equation}\label{eq:sl3_explicit_flag}
		F_1\big(s(\pi_{\mu_3}(\zeta_1, \zeta_2))\big) \;=\; \CC\,v_1(\zeta_1, \zeta_2), \qquad
		F_2\big(s(\pi_{\mu_3}(\zeta_1, \zeta_2))\big) \;=\; \ker\big(v_2(\zeta_1, \zeta_2)^T\big).
	\end{equation}
	
	Over the subregular basepoint $x = E_{12}$ (where $x(e_1) = x(e_3) = 0$ and $x(e_2) = e_1$, so $\operatorname{im}(x) = \langle e_1 \rangle$ and $\ker(x) = \langle e_1, e_3 \rangle$), a full flag $(0 \subset F_1 \subset F_2 \subset \CC^3) \in G/B$ lies in the Springer fiber $\Bor_x$ if and only if $x(F_1) = \{0\}$, $x(F_2) \subset F_1$, and $x(\CC^3) \subset F_2$ (Example~\ref{expsf}(2)), equivalently $F_1 \subset \langle e_1, e_3 \rangle$, $x(F_2) \subset F_1$, and $\langle e_1 \rangle \subset F_2$. If $F_1 = \langle e_1 \rangle$, then $x(F_2) \subset \operatorname{im}(x) = F_1$ holds automatically for every $2$-plane $F_2 \supset \langle e_1 \rangle$; if instead $F_1 \neq \langle e_1 \rangle$, then since both are $1$-dimensional we have $F_1 \cap \operatorname{im}(x) = \{0\}$, whence $x(F_2) \subset F_1 \cap \operatorname{im}(x) = \{0\}$ forces $F_2 \subset \ker(x) = \langle e_1, e_3 \rangle$ and therefore $F_2 = \langle e_1, e_3 \rangle$ by dimension comparison (for which all three conditions hold for any line $F_1 \subset \langle e_1, e_3 \rangle$). Thus $\Bor_x = C_1 \cup C_2$ decomposes into the two projective lines of Example~\ref{expsf}(3),
	\begin{align*}
		C_1 \;&=\; \set{(0 \subset \langle e_1 \rangle \subset F_2 \subset \CC^3)}{\langle e_1 \rangle \subset F_2} \;\cong\; \PP(\CC^3/\langle e_1 \rangle) \;\cong\; \PP^1,\\
		C_2 \;&=\; \set{(0 \subset F_1 \subset \langle e_1, e_3 \rangle \subset \CC^3)}{F_1 \subset \langle e_1, e_3 \rangle} \;\cong\; \PP(\langle e_1, e_3 \rangle) \;\cong\; \PP^1,
	\end{align*}
	meeting at the unique flag $p_{12} := (0 \subset \langle e_1 \rangle \subset \langle e_1, e_3 \rangle \subset \CC^3)$ (i.e., $C_1 \cap C_2 = \{p_{12}\}$).
	
	For the simple roots $\alpha_1 = L_1 - L_2$, $\alpha_2 = L_2 - L_3$, and $\alpha_3 = \alpha_1 + \alpha_2 = L_1 - L_3$ on $h = \operatorname{diag}(1, -1, 0)$, we have $\alpha_1(h) = 2$, $\alpha_2(h) = -1$, and $\alpha_3(h) = 1$. Evaluating \eqref{eq:sl3_kleinian_flag_vectors}--\eqref{eq:sl3_explicit_flag} along contracting rays $\tilde{\rho}(r_0)(\zeta_1, \zeta_2) = (r_0\zeta_1, r_0\zeta_2)$ (for $r_0 \to 0^+$) exhibits the three $\lambda$-fixed limit flags $b_0(s) \in \Bor_x$ of Lemma~\ref{lem:raywise_expansion_existence}(ii)(a) and their tangent weights from Remark~\ref{rem:fixed_point_weight_jumps} and Definition~\ref{def:generic_rays}:
	
	\begin{itemize}
		\item Along generic rays ($\zeta_1 \neq 0$ and $\zeta_2 \neq 0$, i.e., $u \neq 0$), rescaling $v_1(r_0\zeta_1, r_0\zeta_2) = (r_0\zeta_1, -\frac{1}{2}r_0^3\zeta_1^2\zeta_2, r_0^2\zeta_2^2)^T$ by $(r_0\zeta_1)^{-1}$ and $v_2(r_0\zeta_1, r_0\zeta_2) = (-\frac{1}{2}r_0^3\zeta_1\zeta_2^2, r_0\zeta_2, r_0^2\zeta_1^2)^T$ by $(r_0\zeta_2)^{-1}$ yields $\lim_{r_0 \to 0^+} \CC v_1(r_0\zeta_1, r_0\zeta_2) = \langle e_1 \rangle$ and $\lim_{r_0 \to 0^+} \ker(v_2(r_0\zeta_1, r_0\zeta_2)^T) = \ker(0, 1, 0) = \langle e_1, e_3 \rangle$, so $\lambda(\inv{r_0}) \cdot f(s) = f(\rho(r_0)s) \to p_{12} = C_1 \cap C_2$ as $r_0 \to 0^+$. The stabilizer of $p_{12}$ in $\g$ is $\bb_{12} := \h \oplus \g_{\alpha_1} \oplus \g_{\alpha_3} \oplus \g_{-\alpha_2}$, so $\mathrm{T}_{p_{12}}^{1,0}(G/B) \cong \g/\bb_{12}$ is spanned by the root spaces of $-\alpha_1, -\alpha_3, +\alpha_2$ of $\ad(h)$-weights $m \in \{-2, -1, -1\}$; hence the $L_{\lambda(\inv{r_0})}$-weights $-m \in \{+2, +1, +1\}$ are all strictly positive, making $p_{12}$ an attracting fixed point in $Z_{\mathrm{att}}$.
		\item Along non-generic rays in $\{\zeta_1 = 0, \zeta_2 \neq 0\}$ (where $u = v = 0, w \neq 0$), \eqref{eq:sl3_kleinian_flag_vectors}--\eqref{eq:sl3_explicit_flag} gives $v_1(0, r_0\zeta_2) = (0, 0, r_0^2\zeta_2^2)^T$ and $v_2(0, r_0\zeta_2) = (0, r_0\zeta_2, 0)^T$ for all $r_0 > 0$, so $\lambda(\inv{r_0}) \cdot f(s) \equiv p_2 := (0 \subset \langle e_3 \rangle \subset \langle e_1, e_3 \rangle \subset \CC^3) \in C_2 \setminus C_1$. Its stabilizer is $\bb_2 = \h \oplus \g_{\alpha_1} \oplus \g_{-\alpha_2} \oplus \g_{-\alpha_3}$, so $\mathrm{T}_{p_2}^{1,0}(G/B) \cong \g/\bb_2$ is spanned by the root spaces of $+\alpha_3, +\alpha_2, -\alpha_1$ ($m \in \{+1, -1, -2\}$) and carries the repelling weight $-m = -\alpha_3(h) = -1 < 0$. 
		
		Symmetrically, along rays in $\{\zeta_2 = 0, \zeta_1 \neq 0\}$, $v_1(r_0\zeta_1, 0) = (r_0\zeta_1, 0, 0)^T$ and $v_2(r_0\zeta_1, 0) = (0, 0, r_0^2\zeta_1^2)^T$ give $\lambda(\inv{r_0}) \cdot f(s) \equiv p_1 := (0 \subset \langle e_1 \rangle \subset \langle e_1, e_2 \rangle \subset \CC^3) \in C_1 \setminus C_2$ with standard Borel stabilizer $\bb_1 = \bb = \h \oplus \g_{\alpha_1} \oplus \g_{\alpha_2} \oplus \g_{\alpha_3}$, so $\mathrm{T}_{p_1}^{1,0}(G/B) \cong \g/\bb_1$ is spanned by the negative root spaces of $-\alpha_1, -\alpha_2, -\alpha_3$ ($m \in \{-2, +1, -1\}$) and carries the repelling weight $-m = -(-\alpha_2)(h) = +\alpha_2(h) = -1 < 0$.
	\end{itemize}
	
	\subsubsection{Action of the Filter on the \texorpdfstring{$A_2$}{A2} Characteristic and Transgression Forms}
	Recall from \cite[Corollary~4.5 and Sections~5.2--5.3, equation~(29)]{Weiler2026a} the explicit coordinate forms on the $6$-real-dimensional flag manifold $\mathrm{SU}(3)/T$ in terms of the positive roots $\alpha_1 = L_1 - L_2$, $\alpha_2 = L_2 - L_3$, $\alpha_3 = \alpha_1 + \alpha_2 = L_1 - L_3$ and basic $2$-forms $\nu_{\alpha_i} = \omega^{\alpha_i} \wedge \omega^{-\alpha_i} \in (\Lambda^2\m_\CC^\vee)^T$.
	
	\paragraph{\textbf{Degree $p = 2$:}} The cohomology $\mathrm{H}^2(\mathrm{SU}(3)/T; \CC)$ is isomorphic to the $2$-dimensional standard $S_3$-representation $\mathbf{2}$ (\cite[Example~6.1]{Weiler2026a}) and is spanned by the closed weight curvature $2$-forms
	\[
	\omega_\lambda \;=\; \lambda(F_{\ttt}) \;=\; -\sum_{i=1}^3 \langle\lambda, \alpha_i^\vee\rangle\,\nu_{\alpha_i} \;=\; -c_1\nu_{\alpha_1} - c_2\nu_{\alpha_2} - (c_1 + c_2)\nu_{\alpha_3}
	\]
	(for $\lambda = c_1\varpi_1 + c_2\varpi_2 \in \h^\vee \setminus \{0\}$), representing $-2\pi \mathrm{i}\,c_1(\mathbb{L}_\lambda)$ in~\cite[equation~(10)]{Weiler2026a}. Note that the forms $\omega_\lambda$ are of bidegree $(1,1)$ with respect to the $K$-invariant complex structure of \cite[Theorem~2.5 and Section~5.2]{Weiler2026a}, since $\mathrm{T}_{1T}^{1,0}(K/T) = \m^-$ implies that $\omega^{-\alpha_i}$ is $(1,0)$ and $\omega^{\alpha_i}$ is $(0,1)$, so each $\nu_{\alpha_i} = \omega^{\alpha_i} \wedge \omega^{-\alpha_i}$ is $(1,1)$. Introducing the unitary signed permutation $g_{12} := E_{11} - E_{23} + E_{32} \in \mathrm{SU}(3)$ (which maps $(e_1, e_2, e_3) \mapsto (e_1, e_3, -e_2)$ with $\det g_{12} = 1$, hence sends $1B \mapsto p_{12}$ and $\langle e_1, e_2 \rangle \mapsto \langle e_1, e_3 \rangle$), we identify $C_1 = P_{\alpha_2}/B$ as the standard line of type $\alpha_2$ (fixing $F_1 = \langle e_1 \rangle$) and $C_2 = g_{12}(P_{\alpha_1}/B)$ as a line of type $\alpha_1$ (fixing $F_2 = \langle e_1, e_3 \rangle$). Example~\ref{ex:weight_curvature_slodowy} therefore yields the periods
	\[
	\int_{C_1}\widetilde{\omega}_\lambda \;=\; 2\pi \mathrm{i}\,\langle\lambda, \alpha_2^\vee\rangle \;=\; 2\pi \mathrm{i}\,c_2, \qquad
	\int_{C_2}\widetilde{\omega}_\lambda \;=\; 2\pi \mathrm{i}\,\langle\lambda, \alpha_1^\vee\rangle \;=\; 2\pi \mathrm{i}\,c_1,
	\]
	at least one of which is non-zero.
	
	Along generic rays ($\zeta_1 \neq 0$ and $\zeta_2 \neq 0$; Definition~\ref{def:generic_rays}(i)), we saw above that $f(\rho(r_0)s) \to p_{12} = C_1 \cap C_2$, where all tangent weights $-m \in \{+2, +1, +1\}$ are strictly positive (Remark~\ref{rem:fixed_point_weight_jumps}), so every $(1,1)$-term scales by at least $r_0^{1+1} = r_0^2$. Around $p_{12} = (0 \subset \langle e_1 \rangle \subset \langle e_1, e_3 \rangle \subset \CC^3)$, the $\lambda$-equivariant affine chart adapted to the $h$-eigenbasis $(e_1, e_3, e_2)$ (Remark~\ref{rem:fixed_point_weight_jumps}) is given by 
	\[
	(z_1, z_2, z_3) \longmapsto M(z_1, z_2, z_3) \cdot p_{12},
	\]
	for the complementary lower-unitriangular matrices
	\[M(z_1, z_2, z_3) \;:=\; I_3 + z_1 E_{21} + z_2 E_{31} + z_3 E_{23} \;\in\; \mathrm{SL}_3(\CC),\]
	where $(E_{21}, E_{31}, E_{23})$ span $\g_{-\alpha_1} \oplus \g_{-\alpha_3} \oplus \g_{\alpha_2}$ with $L_{\lambda(\inv{r_0})}$-weights $(+2, +1, +1)$. Applying $M = M(z_1, z_2, z_3)$ to $\langle e_1 \rangle$ and $\langle e_1, e_3 \rangle = \ker(e_2^T)$ gives
	\begin{align*}
		F_1 \;&=\; \CC(M e_1) \;=\; \CC(1, z_1, z_2)^T,\\
		F_2 \;&=\; M\ker(e_2^T) \;=\; \ker(e_2^T M^{-1}) \;=\; \ker(z_2 z_3 - z_1, \, 1, \, -z_3),
	\end{align*}
	where setting $z_1 = z_3 = 0$ (resp.\ $z_1 = z_2 = 0$) recovers $C_2 \setminus \{p_2\}$ (resp.\ $C_1 \setminus \{p_1\}$), showing that $\mathrm{T}_{p_{12}}^{1,0} C_2 = \CC E_{31} = \g_{-\alpha_3}$ and $\mathrm{T}_{p_{12}}^{1,0} C_1 = \CC E_{23} = \g_{\alpha_2}$ are the two weight-$1$ directions, with coordinates $z_2$ and $z_3$. Normalizing the flag vectors~\eqref{eq:sl3_kleinian_flag_vectors}--\eqref{eq:sl3_explicit_flag} at $(r_0\zeta_1, r_0\zeta_2)$ by $(r_0\zeta_1)^{-1}$ and $(r_0\zeta_2)^{-1}$ and matching components directly yields
	\[
	z_1 \;=\; -\frac{1}{2}r_0^2\zeta_1\zeta_2, \qquad z_2 \;=\; r_0 w_2, \qquad z_3 \;=\; r_0 w_3, \qquad \text{where } w_2 := \frac{\zeta_2^2}{\zeta_1}, \;\; w_3 := -\frac{\zeta_1^2}{\zeta_2}.
	\]
	Differentiating $w_2$ and $w_3$ on $\{\zeta_1\zeta_2 \neq 0\}$ gives
	\begin{align*}
		\dif w_2 \wedge \dif w_3 \;&=\; \left(-\frac{\zeta_2^2}{\zeta_1^2}\,\dif\zeta_1 + \frac{2\zeta_2}{\zeta_1}\,\dif\zeta_2\right) \wedge \left(-\frac{2\zeta_1}{\zeta_2}\,\dif\zeta_1 + \frac{\zeta_1^2}{\zeta_2^2}\,\dif\zeta_2\right)\\
		\;&=\; 3\,\dif\zeta_1 \wedge \dif\zeta_2 \;\neq\; 0,
	\end{align*}
	so the $(1,0)$-forms $\dif w_2, \dif w_3$ (and hence the $(1,1)$-forms $\dif w_2 \wedge \dif\quer{w}_2$ and $\dif w_3 \wedge \dif\quer{w}_3$) are linearly independent everywhere on $\{\zeta_1\zeta_2 \neq 0\}$. To evaluate $(\psi^*\omega_\lambda)_{p_{12}}$, we transport $p_{12}$ back to $1B$ via $g_{12} \in \mathrm{SU}(3)$, which conjugates $M(z_1, z_2, z_3)$ to
	\[
	g_{12}^{-1} M(z_1, z_2, z_3) g_{12} \;=\; I_3 - z_1 e_{-\alpha_3} + z_2 e_{-\alpha_1} - z_3 e_{-\alpha_2}
	\]
	(writing $e_{-\alpha_1} = E_{21}$, $e_{-\alpha_2} = E_{32}$, $e_{-\alpha_3} = E_{31}$, and $e_{\alpha_i} = e_{-\alpha_i}^T$). At the basepoint $1B$, the triangular decomposition $\g = \m^- \oplus \h \oplus \n = \m^- \oplus \bb$ (where $\m^- = \bigoplus_{\alpha \in \Phi^+} \g_{-\alpha} = \mathrm{T}_{1T}^{1,0}(K/T)$ and $\n = \m^+ = \bigoplus_{\alpha \in \Phi^+} \g_\alpha$ in the notation of~\cite[Theorem~2.5 and Section~6.6]{Weiler2026a}) and the real Iwasawa decomposition $\g = \kk \oplus \mathfrak{a} \oplus \n = \m \oplus \bb$ (Subsection~\ref{compred}) exhibit both $\m^-$ and $\m$ as real complements to $\bb$ in $\g$, identifying both with $\g/\bb \cong \mathrm{T}_{1B}(G/B)$. Since $\psi^{-1} \colon K/T \xrightarrow{\sim} G/B$ is induced by $K \hookrightarrow G$, its differential maps $c\,e_{-\alpha} - \quer{c}\,e_\alpha \in \m$ (which is skew-Hermitian since $e_{-\alpha}^* = e_\alpha$) to $(c\,e_{-\alpha} - \quer{c}\,e_\alpha) + \bb = c\,e_{-\alpha} + \bb$ (as $\quer{c}\,e_\alpha \in \n \subset \bb$). Inverting this gives $(\dif_{1B}\psi)(c\,e_{-\alpha}) = c\,e_{-\alpha} - \quer{c}\,e_\alpha \in \m \subset \m_\CC$. For a coordinate $z_j$ multiplying $\pm e_{-\alpha}$ in $g_{12}^{-1}M(z_1, z_2, z_3)g_{12}$, a tangent vector $v$ at the origin in the $z_j$-direction maps to $\pm\dif z_j(v)\,e_{-\alpha} \in \m^-$ and hence under $\dif_{1B}\psi$ to $\pm\dif z_j(v)\,e_{-\alpha} \mp \dif\quer{z}_j(v)\,e_\alpha \in \m \subset \m_\CC$; thus $(\dif_{1B}\psi)^*$ pulls $\omega^{-\alpha}$ back to $\pm\dif z_j$, $\omega^\alpha$ back to $\mp\dif\quer{z}_j$, and $\nu_\alpha = \omega^\alpha \wedge \omega^{-\alpha}$ back to $(\mp\dif\quer{z}_j) \wedge (\pm\dif z_j) = \dif z_j \wedge \dif\quer{z}_j$ (independently of the sign). By left-$\mathrm{SU}(3)$-invariance of $\psi^*\omega_\lambda$ (Definition~\ref{def:iwasawa_psi}), pulling $\omega_\lambda = -c_1\nu_{\alpha_1} - c_2\nu_{\alpha_2} - (c_1 + c_2)\nu_{\alpha_3}$ back from $1T$ to $1B$ along $\dif_{1B}\psi$ gives
	\[
	(\psi^*\omega_\lambda)_{p_{12}} \;=\; -(c_1 + c_2)\,\dif z_1 \wedge \dif\quer{z}_1 \;-\; c_1\,\dif z_2 \wedge \dif\quer{z}_2 \;-\; c_2\,\dif z_3 \wedge \dif\quer{z}_3.
	\]
	Substituting $z_1 = -\frac{1}{2}r_0^2\zeta_1\zeta_2$, $z_2 = r_0 w_2$, and $z_3 = r_0 w_3$, the leading $r_0^2$-term is $-r_0^2(c_1\,\dif w_2 \wedge \dif\quer{w}_2 + c_2\,\dif w_3 \wedge \dif\quer{w}_3)$ (while every higher Taylor term in $z, \quer{z}$ carries radial weight $\ge 3$), which is non-zero for every $\lambda \neq 0$ by the linear independence above; hence $W_0(s) = +2 = p$.
	
	Along non-generic rays in $\{\zeta_1 = 0, \zeta_2 \neq 0\}$ (Definition~\ref{def:generic_rays}(ii)), however, we saw above that $f(\rho(r_0)s) \equiv p_2 = (0 \subset \langle e_3 \rangle \subset \langle e_1, e_3 \rangle \subset \CC^3) \in C_2 \setminus C_1$, whose tangent space $\mathrm{T}_{p_2}^{1,0}(G/B) \cong \g/\bb_2$ is spanned by $\g_{\alpha_3} \oplus \g_{\alpha_2} \oplus \g_{-\alpha_1}$ and carries the repelling weight $-m = -\alpha_3(h) = -1$ along $\g_{\alpha_3}$. To verify that $X_0^\circ$ meets this repelling direction non-trivially and compute the resulting radial weight of $(f_K^*\omega_\lambda)|_{X_0^\circ}$, we pass to the $\lambda$-equivariant affine chart around $p_2$ adapted to the $h$-eigenbasis $(e_3, e_1, e_2)$ (Remark~\ref{rem:fixed_point_weight_jumps}). The complementary strictly lower-triangular subalgebra is $\mathfrak{u}_2^- = \operatorname{span}(E_{13}, E_{23}, E_{21})$. Setting 
	\[ M_2(y_1, y_2, y_3) \;:=\; I_3 + y_1 E_{13} + y_2 E_{23} + y_3 E_{21} \;\in\; \mathrm{SL}_3(\CC),\]
	gives the lower-unitriangular chart
	\[
	(y_1, y_2, y_3) \longmapsto M_2(y_1, y_2, y_3) \cdot p_2,
	\]
	on which conjugation by 
	\[\lambda(\inv{r_0}) = \operatorname{diag}(\inv{r_0}, r_0, 1)\]
	scales $(y_1, y_2, y_3)$ with weights $(-1, +1, +2)$. Applying $M_2$ to $\langle e_3 \rangle$ and $\langle e_1, e_3 \rangle = \ker(e_2^T)$ expresses the flag $M_2(y_1, y_2, y_3) \cdot p_2$ as
	\[
	F_1 \;=\; \CC(y_1, y_2, 1)^T, \qquad F_2 \;=\; \ker(e_2^T M_2^{-1}) \;=\; \ker(-y_3,\, 1,\, y_1 y_3 - y_2),
	\]
	where setting $y_2 = y_3 = 0$ recovers $C_2 \setminus \{p_{12}\}$, showing that $\mathrm{T}_{p_2}^{1,0} C_2 = \CC E_{13} = \g_{\alpha_3}$ is the repelling direction, with coordinate $y_1$. On the neighborhood $\{\zeta_2 \neq 0\}$ of our ray, rescaling the flag vectors~\eqref{eq:sl3_kleinian_flag_vectors}--\eqref{eq:sl3_explicit_flag} by $\zeta_2^{-2}$ and $\zeta_2^{-1}$ to normalize the third entry of $v_1$ and second entry of $v_2$ to $1$ yields $\zeta_2^{-2}v_1 = (\zeta_1/\zeta_2^2, -\frac{1}{2}\zeta_1^2/\zeta_2, 1)^T$ and $\zeta_2^{-1}v_2 = (-\frac{1}{2}\zeta_1\zeta_2, 1, \zeta_1^2/\zeta_2)^T$, from which matching components reads off
	\[
	y_1 \;=\; \frac{\zeta_1}{\zeta_2^2}, \qquad y_2 \;=\; -\frac{\zeta_1^2}{2\zeta_2}, \qquad y_3 \;=\; \frac{1}{2}\zeta_1\zeta_2.
	\]
	Differentiating at $(0, \zeta_2)$ shows that all $\del_{\zeta_2}$-derivatives vanish while $\dif_{(0,\zeta_2)}(f \circ \pi_{\mu_3})(\del_{\zeta_1}) = \zeta_2^{-2}E_{13} + \frac{1}{2}\zeta_2 E_{21}$ has non-zero component along the repelling direction $\mathrm{T}_{p_2}^{1,0} C_2 = \CC E_{13}$. Transporting $p_2$ back to $1B$ via the unitary cyclic permutation $g_2 := E_{31} + E_{12} + E_{23} \in \mathrm{SU}(3)$ (which satisfies $g_2 \cdot 1B = p_2$) conjugates $M_2(y_1, y_2, y_3)$ to
	\[
	g_2^{-1} M_2(y_1, y_2, y_3) g_2 \;=\; I_3 + y_1 e_{-\alpha_1} + y_2 e_{-\alpha_3} + y_3 e_{-\alpha_2}.
	\]
	By left-$\mathrm{SU}(3)$-invariance and the same computation of $\dif_{1B}\psi$ at $1B$ as above, pulling back $\omega_\lambda$ gives
	\[
	(\psi^*\omega_\lambda)_{p_2} \;=\; -c_1\,\dif y_1 \wedge \dif\quer{y}_1 \;-\; (c_1 + c_2)\,\dif y_2 \wedge \dif\quer{y}_2 \;-\; c_2\,\dif y_3 \wedge \dif\quer{y}_3.
	\]
	Under the radial contraction $\tilde{\rho}(r_0)(\zeta_1, \zeta_2) = (r_0\zeta_1, r_0\zeta_2)$ ($r_0 \in \RR_{>0}$), the composite map $F_{r_0} := f \circ \pi_{\mu_3} \circ \tilde{\rho}(r_0)$ fixes $p_2$ at $(0, \zeta_2)$ for all $r_0 > 0$ (so only the single covector $(\psi^*\omega_\lambda)_{p_2}$ enters, with no higher-order Taylor terms in $y$), while its coordinates $(y_1, y_2, y_3) \circ \tilde{\rho}(r_0) = (r_0^{-1}\zeta_1/\zeta_2^2,\, -\frac{1}{2}r_0\zeta_1^2/\zeta_2,\, \frac{1}{2}r_0^2\zeta_1\zeta_2)$ differentiate at $(0, \zeta_2)$ to $(r_0^{-1}\zeta_2^{-2}\dif\zeta_1,\, 0,\, \frac{1}{2}r_0^2\zeta_2\dif\zeta_1)$. Substituting into $(\psi^*\omega_\lambda)_{p_2}$ therefore gives the exact pullback
	\[
	\Big(\tilde{\rho}(r_0)^*\pi_{\mu_3}^*\big((f_K^*\omega_\lambda)\vert{}_{X_0^\circ}\big)\Big)_{(0, \zeta_2)} \;=\; \left(-c_1 r_0^{-2}\abs{\zeta_2}^{-4} - \frac{1}{4}c_2 r_0^4\abs{\zeta_2}^2\right)\dif\zeta_1 \wedge \dif\quer{\zeta}_1.
	\]
	Whenever $c_1 \neq 0$, the minimal radial weight therefore drops to
	\[
	W_0(s) \;=\; -2 \;\le\; 0 \;=\; W_{\mathrm{crit}}(2) \;=\; 2 - 2.
	\]
	
	Symmetrically, along non-generic rays in $\{\zeta_2 = 0, \zeta_1 \neq 0\}$, we have $f(\rho(r_0)s) \equiv p_1 = 1B \in C_1 \setminus C_2$. In the standard lower-unitriangular chart $M_1(\tilde{y}_1, \tilde{y}_2, \tilde{y}_3) = I_3 + \tilde{y}_3 E_{21} + \tilde{y}_2 E_{31} + \tilde{y}_1 E_{32}$ opposite to $\bb_1 = \bb$ (where $F_1 = \CC(1, \tilde{y}_3, \tilde{y}_2)^T$ and $F_2 = \ker(\tilde{y}_1\tilde{y}_3 - \tilde{y}_2, -\tilde{y}_1, 1)$, so $\tilde{y}_1$ runs along $C_1$ with $L_{\lambda(\inv{r_0})}$-weight $-1$, while $\tilde{y}_2, \tilde{y}_3$ have weights $+1, +2$), normalizing~\eqref{eq:sl3_kleinian_flag_vectors}--\eqref{eq:sl3_explicit_flag} by $\zeta_1^{-1}$ and $\zeta_1^{-2}$ reads off
	\[
	\tilde{y}_1 \;=\; -\frac{\zeta_2}{\zeta_1^2}, \qquad \tilde{y}_2 \;=\; \frac{\zeta_2^2}{\zeta_1}, \qquad \tilde{y}_3 \;=\; -\frac{1}{2}\zeta_1\zeta_2.
	\]
	Evaluating directly at the basepoint $p_1 = 1B$ (where $M_1(\tilde{y}) = I_3 + \tilde{y}_3 e_{-\alpha_1} + \tilde{y}_2 e_{-\alpha_3} + \tilde{y}_1 e_{-\alpha_2}$, requiring no conjugating permutation) yields $(\psi^*\omega_\lambda)_{p_1} = -c_2\,\dif\tilde{y}_1 \wedge \dif\quer{\tilde{y}}_1 - (c_1 + c_2)\,\dif\tilde{y}_2 \wedge \dif\quer{\tilde{y}}_2 - c_1\,\dif\tilde{y}_3 \wedge \dif\quer{\tilde{y}}_3$, whose pullback along $\tilde{\rho}(r_0)$ at $(\zeta_1, 0)$ is $(-c_2 r_0^{-2}\abs{\zeta_1}^{-4} - \frac{1}{4}c_1 r_0^4\abs{\zeta_1}^2)\,\dif\zeta_2 \wedge \dif\quer{\zeta}_2$; whenever $c_2 \neq 0$, the minimal radial weight likewise drops to $W_0(s) = -2 \le 0 = W_{\mathrm{crit}}(2)$.
	
	By Corollary~\ref{cor:smooth_forms_iwasawa_filter}(ii)(b), $(f_K^*\omega_\lambda)|_{X_0^\circ}$ blows up in $g_{\mathrm{orb}}$-norm at rate $r_0^{-4}$ along these non-generic rays (at $p_2$ when $c_1 \neq 0$, and at $p_1$ when $c_2 \neq 0$), while no transverse $1$-form primitive $\beta_\lambda|_{X_0^\circ}$ extends smoothly across $\{x\} \subset X_0$ downstairs or lifts smoothly across $\Bor_x \subset \widetilde{X}_0$ upstairs by Example~\ref{ex:weight_curvature_slodowy}.	

	\paragraph{\textbf{Degree $p = 3$:}} On $\mathrm{SU}(3)/T$, the second relative transgression primitive (\cite[Corollary~4.5]{Weiler2026a}) is the difference of the clockwise and counter-clockwise root-triangle $3$-forms:
	\begin{align*}
 (\Lambda^3\m_\CC^\vee)^T\ni\alpha_2 \;&=\; -\frac{1}{3}\tr(\theta_\m^3)\\
		\;&=\; \Omega_- - \Omega_+\\
		\;&=\; \omega^{-\alpha_1} \wedge \omega^{-\alpha_2} \wedge \omega^{\alpha_3} - \omega^{\alpha_1} \wedge \omega^{\alpha_2} \wedge \omega^{-\alpha_3},
	\end{align*}
	which cobounds the quadratic curvature trace $\dif_\m\alpha_2 = -p_2(F_{\ttt}) = -2(\nu_{\alpha_1} \wedge \nu_{\alpha_3} - \nu_{\alpha_1} \wedge \nu_{\alpha_2} + \nu_{\alpha_2} \wedge \nu_{\alpha_3})$ in~\cite[Sections~5.2--5.4, equation~(29)]{Weiler2026a}, while on $\Oreg \simeq \mathrm{PSU}(3) = \mathrm{SU}(3)/\mu_3$ the closed $3$-form $\eta_2^{\mathrm{reg}}$ (Remark~\ref{rem:formtypes}(i) and Proposition~\ref{prop:upstairs_downstairs_bridge}(ii)) generates $\mathrm{H}^3(\Oreg; \CC) \cong \CC$.
	
	On the punctured $A_2$ slice $X_0^\circ \cong (\CC^2 \setminus \{0\})/\mu_3 \cong (0, \infty) \times (S^3/\mu_3)$, where $\dif\mathrm{vol}_{g_{\mathrm{orb}}} = \frac{1}{36}\Omega_{\mathrm{can}} \wedge \quer{\Omega}_{\mathrm{can}} = r^3\,\dif r \wedge \dif\mathrm{vol}_{S^3/\mu_3}$ (Lemma~\ref{lem:poincare_residue_quotient_metric}(iii)--(iv) for $k = 3$) and $\mathcal{E}_\rho^{\mathrm{rad}} = r\frac{\del}{\del r}$, contracting with $\mathcal{E}_\rho^{\mathrm{rad}}$ yields the scale-invariant link volume $3$-form
	\begin{align*}
		\Omega^3_{\mathrm{hor}}(X_0^\circ)_0\ni\Theta_0 \;&:=\; \pi_2^*\dif\mathrm{vol}_{S^3/\mu_3}\\
		\;&=\; r^{-4}\iota_{\mathcal{E}_\rho^{\mathrm{rad}}}\big(\dif\mathrm{vol}_{g_{\mathrm{orb}}}\big)\\
		\;&=\; \frac{1}{36 r^4}\iota_{\mathcal{E}_\rho^{\mathrm{rad}}}\big(\Omega_{\mathrm{can}} \wedge \quer{\Omega}_{\mathrm{can}}\big),
	\end{align*}
	which spans the one-dimensional transverse de Rham cohomology in~\eqref{eq:cohomology_weight_zero}:
	\[
	\mathrm{H}^3_{\mathrm{dR}}(X_0^\circ; \CC) \;\cong\; \mathrm{H}^3\big(\Omega^\bullet_{\mathrm{hor}}(X_0^\circ)_0, \dif\big) \;\cong\; \mathrm{H}^3_{\mathrm{dR}}(S^3/\mu_3; \CC) \;=\; \CC[\Theta_0].
	\]
	For degree $p = 3$, the critical $L^2$-threshold of Corollary~\ref{cor:l2_cohomology_weight_filter}(i) is
	\[
	W_{\mathrm{crit}}(3) \;=\; 3 - 2 \;=\; 1.
	\]
	Consequently, the weight-$0$ cohomological representative $\Theta_0$ (and indeed every smooth closed representative of a non-zero class in $\mathrm{H}^3_{\mathrm{dR}}(X_0^\circ; \CC)$ by Corollary~\ref{cor:l2_cohomology_weight_filter}(ii) and Proposition~\ref{prop:upstairs_downstairs_bridge}(ii)) violates $W > W_{\mathrm{crit}}(3) = 1$, lying in Regime~(3) of Remark~\ref{rem:pole_order_regimes} with $g_{\mathrm{orb}}$-norm scaling as $r^{-3}$ and diverging in $L^2$:
	\begin{align*}
		\norm{\Theta_0}_{L^2(B_\eps(x) \cap X_0^\circ, \, g_{\mathrm{orb}})}^2 \;&=\; \operatorname{vol}(S^3/\mu_3) \int_0^\eps r^{2(0 - 3) + 3}\,\dif r\\
		\;&=\; \operatorname{vol}(S^3/\mu_3) \int_0^\eps r^{-3}\,\dif r\\
		\;&=\; \infty.
	\end{align*}
	Conversely, any closed $3$-form $\beta = \sum_{W \ge W_0} \beta_{(W)} \in \Omega^3_{\mathrm{alg}}(X_0^\circ)$ lying in $L^2\Omega^3(B_\eps(x) \cap X_0^\circ, g_{\mathrm{orb}})$ must have minimal radial weight $W_0 > W_{\mathrm{crit}}(3) = 1$, hence $W \ge 2 > 0$ for every non-zero component. Because $\iota_{\mathcal{E}_\rho^{\mathrm{rad}}}$ preserves radial weight and $W \ge 2 > 0 = W_{\mathrm{crit}}(2)$, the $A_2$ Euler contracting homotopy of Corollary~\ref{cor:closed_exact_euler_homotopy}(ii)--(iii) and Corollary~\ref{cor:l2_cohomology_weight_filter}(iii) produces an explicit $L^2$-primitive $\gamma \in \operatorname{dom}\dif_2(B_\eps(x) \cap X_0^\circ)$:
	\[
	\beta \;=\; \dif\gamma, \qquad \gamma \;:=\; \sum_{W \ge 2} \frac{1}{W}\iota_{\mathcal{E}_\rho^{\mathrm{rad}}}\beta_{(W)},
	\]
	where
	\[\mathcal{E}_\rho^{\mathrm{rad}} \;=\; \mathcal{E}_\rho + \quer{\mathcal{E}}_\rho, \quad \mathcal{E}_\rho \;=\; 2u\frac{\del}{\del u} + 3v\frac{\del}{\del v} + 3w\frac{\del}{\del w},
	\]
	realizing the local $L^2$-acyclicity $\mathrm{H}_{(2)}^3(U \cap \Oreg) \cong \IH_x^3(\nil; \CC) = 0$ on $\mathfrak{sl}_3(\CC)$.
	
	By contrast, the non-closed flag pullback $(f_K^*\alpha_2)|_{X_0^\circ}$ is unobstructed along $\Osubreg$: on generic rays ($\zeta_1\zeta_2 \neq 0$, limit $p_{12}$), since $\lambda(\inv{r_0}) = \operatorname{diag}(\inv{r_0}, r_0, 1)$ fixes $p_{12}$, conjugating $M(z_1, z_2, z_3) = I_3 + z_1 E_{21} + z_2 E_{31} + z_3 E_{23}$ yields
	\[
	\lambda(\inv{r_0})\,M(z_1, z_2, z_3)\,\lambda(r_0) \;=\; M(r_0^2 z_1, r_0 z_2, r_0 z_3),
	\]
	so $L_{\lambda(\inv{r_0})}^*$ scales $(z_1, \quer{z}_1, \dif z_1, \dif\quer{z}_1)$ by $r_0^2$ and $(z_2, \quer{z}_2, z_3, \quer{z}_3, \dif z_2, \dif\quer{z}_2, \dif z_3, \dif\quer{z}_3)$ by $r_0$ (as $r_0 \in \RR_{>0}$). Because $\alpha_2 \in \prescript{K}{}{\Omega}^3(K/T; \CC)$ is left-$\mathrm{SU}(3)$-invariant and $\psi$ is left-$\mathrm{SU}(3)$-equivariant (Definition~\ref{def:iwasawa_psi}), we have $L_{g_{12}}^*(\psi^*\alpha_2) = \psi^*\alpha_2$ for $g_{12} = E_{11} - E_{23} + E_{32} \in \mathrm{SU}(3)$ (which maps $1B \mapsto p_{12}$). Evaluating $(\psi^*\alpha_2)_{p_{12}}$ in the chart $z \mapsto M(z) \cdot p_{12}$ therefore reduces to evaluating $(\psi^*\alpha_2)_{1B}$ in the conjugated chart $z \mapsto \big(g_{12}^{-1} M(z) g_{12}\big) \cdot 1B$, where
	\[
	g_{12}^{-1} M(z) g_{12} \;=\; I_3 + z_2 e_{-\alpha_1} - z_3 e_{-\alpha_2} - z_1 e_{-\alpha_3}.
	\]
	At $z = 0$, the differential $\dif_{1B}\psi$ computed in degree~$p = 2$ (sending $c\,e_{-\alpha} \mapsto c\,e_{-\alpha} - \quer{c}\,e_\alpha \in \m$) pulls the basis covectors $(\omega^{-\alpha_1}, \omega^{-\alpha_2}, \omega^{-\alpha_3}) \in \m_\CC^\vee$ back to $(\dif z_2, -\dif z_3, -\dif z_1)$ and $(\omega^{\alpha_1}, \omega^{\alpha_2}, \omega^{\alpha_3})$ back to $(-\dif\quer{z}_2, \dif\quer{z}_3, \dif\quer{z}_1)$. Substituting these into $\alpha_2 = \omega^{-\alpha_1} \wedge \omega^{-\alpha_2} \wedge \omega^{\alpha_3} - \omega^{\alpha_1} \wedge \omega^{\alpha_2} \wedge \omega^{-\alpha_3}$ shows that the zero-order term of $\psi^*\alpha_2$ at $p_{12}$ is $-\dif z_2 \wedge \dif z_3 \wedge \dif\quer{z}_1 - \dif\quer{z}_2 \wedge \dif\quer{z}_3 \wedge \dif z_1$, of radial weight $1 + 1 + 2 = 4$, and every higher-order Taylor term in $(z, \quer{z})$ has weight at least $1 + (1 + 1 + 1) = 4$. Since $(z_1, z_2, z_3) = (-\frac{1}{2}r_0^2\zeta_1\zeta_2, r_0 w_2, r_0 w_3)$ depends smoothly (in fact polynomially in $r_0$) on $(r_0, \zeta_1, \zeta_2)$ across $r_0 = 0$ on the open locus $U_{\mathrm{gen}} := \{\zeta_1\zeta_2 \neq 0\}$ and $\psi^*\alpha_2$ is smooth near $p_{12}$, we obtain an expansion $\tilde{\rho}(r_0)^*\pi_{\mu_3}^*\big((f_K^*\alpha_2)|_{X_0^\circ}\big) = r_0^4\,\sigma_4 + O(r_0^5)$ with a smooth $3$-form $\sigma_4$ on $U_{\mathrm{gen}}$. Applying $\tilde{\rho}(r_0)^*\pi_{\mu_3}^*$ to $\dif\big((f_K^*\alpha_2)|_{X_0^\circ}\big) = -(f_K^*p_2(F_{\ttt}))|_{X_0^\circ}$, commuting $\dif$ with $\tilde{\rho}(r_0)^*\pi_{\mu_3}^*$, and comparing $r_0^4$-coefficients yields $\dif\sigma_4 = 2(\dif w_2 \wedge \dif\quer{w}_2) \wedge (\dif w_3 \wedge \dif\quer{w}_3) = -18\,\dif\zeta_1 \wedge \dif\zeta_2 \wedge \dif\quer{\zeta}_1 \wedge \dif\quer{\zeta}_2 \neq 0$ everywhere on $U_{\mathrm{gen}}$ (see degree~$p = 4$ below). Hence $\sigma_4$ cannot vanish identically on any non-empty open subset of $U_{\mathrm{gen}}$, so by continuity its non-vanishing locus $\{\zeta \in U_{\mathrm{gen}} \mid \sigma_4(\zeta) \neq 0\}$ is open and dense in $U_{\mathrm{gen}}$ (and invariant under $\mu_3$ and radial scaling, since $\tilde{\rho}(c)^*\sigma_4 = c^4\sigma_4$ for all $c > 0$). Pushing down to $X_0^\circ$ gives $W_0(s) = +4 > W_{\mathrm{crit}}(3) = 1$ on an open dense subset of generic rays, while along every generic ray the pullback vanishes to order at least $O(r_0^4)$ as $r_0 \to 0^+$.

	On non-generic rays ($\zeta_1 = 0$ or $\zeta_2 = 0$), $f|_{X_0^\circ}$ is constant along the complex ray by~\eqref{eq:sl3_kleinian_flag_vectors}, so $\dif_s(f|_{X_0^\circ})$ kills two real tangent directions and has real rank at most $2 < 3$, forcing $(f_K^*\alpha_2)|_{X_0^\circ}$ to vanish pointwise there. 
	Globally, $(f_K^*\alpha_2)|_{X_0^\circ}$ is the restriction of the smooth $3$-form $(p_1^*\psi^*\alpha_2)|_{\widetilde{X}_0}$ on the resolution $\widetilde{X}_0$.
	
	\paragraph{\textbf{Degree $p = 4$:}} On the real $4$-manifold $X_0^\circ$, the critical threshold is $W_{\mathrm{crit}}(4) = 4 - 2 = 2$. The conical volume form $\dif\mathrm{vol}_{g_{\mathrm{orb}}} = \frac{1}{36}\Omega_{\mathrm{can}} \wedge \quer{\Omega}_{\mathrm{can}} = r^3\,\dif r \wedge \dif\mathrm{vol}_{S^3/\mu_3}$ has radial weight $W = 4 = p > 2$ (Regime~(1) of Remark~\ref{rem:pole_order_regimes}, since $4 = p < 2p = 8$), so it is pointwise bounded and $L^2$-integrable on $B_\eps(x) \cap X_0^\circ$, with explicit $L^2$-primitive $h_{(4)}(\dif\mathrm{vol}_{g_{\mathrm{orb}}}) = \frac{1}{4}\iota_{\mathcal{E}_\rho^{\mathrm{rad}}}(\dif\mathrm{vol}_{g_{\mathrm{orb}}}) = \frac{1}{4}r^4\Theta_0$ by Corollaries~\ref{cor:closed_exact_euler_homotopy}(ii) and~\ref{cor:l2_cohomology_weight_filter}(iii) (directly, $\dif(\frac{1}{4}r^4\Theta_0) = r^3\,\dif r \wedge \Theta_0 = \dif\mathrm{vol}_{g_{\mathrm{orb}}}$ since $\dif\Theta_0 = 0$). Likewise, the pulled-back characteristic $4$-form $(f_K^*p_2(F_{\ttt}))|_{X_0^\circ} = -\dif\big((f_K^*\alpha_2)|_{X_0^\circ}\big)$ encounters no cohomological obstruction on the $2$-real-dimensional Springer fiber $\Bor_x$ ($\mathrm{H}^4(\Bor_x; \CC) = 0$). On generic rays, pulling back $p_2(F_{\ttt}) = 2(\nu_{\alpha_1}\wedge\nu_{\alpha_3} - \nu_{\alpha_1}\wedge\nu_{\alpha_2} + \nu_{\alpha_2}\wedge\nu_{\alpha_3})$ at $p_{12}$ in the chart $M(z_1, z_2, z_3)$ sends $(\nu_{\alpha_1}, \nu_{\alpha_2}, \nu_{\alpha_3})$ to $(\dif z_2 \wedge \dif\quer{z}_2,\, \dif z_3 \wedge \dif\quer{z}_3,\, \dif z_1 \wedge \dif\quer{z}_1)$ of radial weights $(2, 2, 4)$, so the unique lowest-weight term is $-2\nu_{\alpha_1} \wedge \nu_{\alpha_2}$ of radial weight $W_0(s) = 2 + 2 = +4 = p > W_{\mathrm{crit}}(4)$ (whereas the other two terms have radial weight $6$, and all higher Taylor terms have radial weight $\ge 5$, and in fact $\ge 6$ by the even-weight parity of Corollary~\ref{cor:smooth_forms_iwasawa_filter}(i); this leading term pulls back via $z_2 = r_0 w_2$, $z_3 = r_0 w_3$ to $2r_0^4(\dif w_2 \wedge \dif w_3) \wedge (\dif\quer{w}_2 \wedge \dif\quer{w}_3) = 18r_0^4\,\dif\zeta_1 \wedge \dif\zeta_2 \wedge \dif\quer{\zeta}_1 \wedge \dif\quer{\zeta}_2 \neq 0$). By contrast, on non-generic rays ($\zeta_1 = 0$ or $\zeta_2 = 0$), the map $f|_{X_0^\circ}$ is constant along the complex ray $\rho(\CC^\times)s$. Its differential therefore annihilates two real tangent directions,
	forcing $(f_K^*p_2(F_{\ttt}))|_{X_0^\circ}$ to vanish  everywhere along those rays (in fact, for a $4$-form on a $4$-manifold, even a single vanishing tangent direction already kills the pullback).

	To see global $L^2$-integrability on $B_\eps(x) \cap X_0^\circ$, write the top-degree $4$-form as
	\[
	(f_K^*p_2(F_{\ttt}))|_{X_0^\circ} \;=\; l\,\dif\mathrm{vol}_{g_{\mathrm{orb}}}
	\]
	for a unique smooth function $l \in C^\infty(X_0^\circ; \CC)$; because $\dif\mathrm{vol}_{g_{\mathrm{orb}}}$ has unit $g_{\mathrm{orb}}$-norm, we have $\abs{(f_K^*p_2(F_{\ttt}))|_{X_0^\circ}}_{g_{\mathrm{orb}}} = \abs{l}$. Upstairs on the minimal resolution $\widetilde{X}_0$, the left-hand side extends to the smooth $4$-form $(p_1^*\psi^*p_2(F_{\ttt}))|_{\widetilde{X}_0}$.

	Using the three affine flag charts $M(z_1, z_2, z_3)$, $M_2(y_1, y_2, y_3)$, and $M_1(\tilde{y}_1, \tilde{y}_2, \tilde{y}_3)$ from degree~$p = 2$ (setting $r_0 = 1$ at $p_{12}$), the incidence conditions $s(F_1) = \{0\}$, $s(F_2) \subset F_1$, and $s(\CC^3) \subset F_2$ cut out $\widetilde{X}_0 \subset G/B \times X_0$ as the graph of a polynomial map $\CC^2 \to \CC^4$ in three open charts covering $\Bor_x = C_1 \cup C_2$, allowing us to verify directly that $p_{2,x}^*\Omega_{\mathrm{can}}$ extends holomorphically and nowhere-vanishingly across $\Bor_x$:
	\begin{itemize}
		\item Near $p_{12} = C_1 \cap C_2$, the coordinates $(z_2, z_3) = (w_2, w_3) = (\zeta_2^2/\zeta_1, -\zeta_1^2/\zeta_2)$ from the $p_{12}$-chart $M(z_1, z_2, z_3)$ express all remaining coordinates of $\widetilde{X}_0$ uniquely as $z_1 = \frac{1}{2}z_2 z_3$, $u = z_2 z_3$, $v = z_2 z_3^2$, and $w = -z_2^2 z_3$. Thus $(z_2, z_3)$ are local holomorphic coordinates on $\widetilde{X}_0$ covering $(C_1 \cup C_2) \setminus \{p_1, p_2\}$ (with $C_1 \setminus \{p_1\} = \{z_2 = 0\}$ and $C_2 \setminus \{p_2\} = \{z_3 = 0\}$), in which $p_{2,x}^*\Omega_{\mathrm{can}} = \frac{\dif u \wedge \dif v}{v} = \dif z_2 \wedge \dif z_3$.
		\item Near $p_2 \in C_2 \setminus C_1$, the coordinates $(y_1, w) = (\zeta_1/\zeta_2^2, \zeta_2^3)$ from the $p_2$-chart 
		\[ M_2(y_1, y_2, y_3) \;:=\; I_3 + y_1 E_{13} + y_2 E_{23} + y_3 E_{21}\]
		express all remaining coordinates uniquely as $y_2 = -\frac{1}{2}y_1^2 w$, $y_3 = \frac{1}{2}y_1 w$, $u = -y_1 w$, and $v = y_1^3 w^2$, giving local holomorphic coordinates covering $C_2 \setminus \{p_{12}\} = \{w = 0\}$ in which $p_{2,x}^*\Omega_{\mathrm{can}} = -\frac{\dif u \wedge \dif w}{w} = \dif y_1 \wedge \dif w$.
		\item Symmetrically, near $p_1 = 1B \in C_1 \setminus C_2$, the coordinates $(\tilde{y}_1, v) = (-\zeta_2/\zeta_1^2, \zeta_1^3)$ from the $p_1$-chart $M_1(\tilde{y}_1, \tilde{y}_2, \tilde{y}_3)$ express all remaining coordinates uniquely as $\tilde{y}_2 = \tilde{y}_1^2 v$, $\tilde{y}_3 = \frac{1}{2}\tilde{y}_1 v$, $u = \tilde{y}_1 v$, and $w = -\tilde{y}_1^3 v^2$, giving local holomorphic coordinates covering $C_1 \setminus \{p_{12}\} = \{v = 0\}$ in which $p_{2,x}^*\Omega_{\mathrm{can}} = \frac{\dif u \wedge \dif v}{v} = \dif\tilde{y}_1 \wedge \dif v$.
	\end{itemize}
	Together these three charts cover all of $\Bor_x = C_1 \cup C_2$, so $p_{2,x}^*\Omega_{\mathrm{can}}$ extends holomorphically without zeros or poles across $\Bor_x$, and hence $p_{2,x}^*\dif\mathrm{vol}_{g_{\mathrm{orb}}} = \frac{1}{36}(p_{2,x}^*\Omega_{\mathrm{can}}) \wedge \quer{(p_{2,x}^*\Omega_{\mathrm{can}})}$ extends to a smooth, nowhere-vanishing volume form on $\widetilde{X}_0$.
		
	Therefore $l \circ p_{2,x}$ extends smoothly to $\widetilde{X}_0$ and is bounded on the compact preimage $p_{2,x}^{-1}(\overline{B_\eps(x) \cap X_0})$. Consequently, $(f_K^*p_2(F_{\ttt}))|_{X_0^\circ}$ is pointwise $g_{\mathrm{orb}}$-bounded and therefore $L^2$-integrable on the finite-volume neighborhood $B_\eps(x) \cap X_0^\circ$, with $-(f_K^*\alpha_2)|_{X_0^\circ}$ providing an explicit smooth primitive that lifts smoothly across $\Bor_x$ to $\widetilde{X}_0$.		

	\paragraph{\textbf{Summary:}} Combining the degree-by-degree results of Subsection~\ref{sec:k3_filter_example} yields Theorem~\ref{thm:intro_a2_realization}:
			
	\begin{proposition}[Explicit $A_2$ Weight Realization]\label{prop:a2_weight_realization}
		For $\g = \mathfrak{sl}_3(\CC)$ and the punctured subregular Kleinian slice $X_0^\circ \cong (\CC^2 \setminus \{0\})/\mu_3$ equipped with $g_{\mathrm{orb}}$:
		\begin{enumerate}[(i)]
			\item \emph{Degree $p = 2$:} Every non-zero weight curvature $2$-form $\omega_\lambda$ ($\lambda = c_1\varpi_1 + c_2\varpi_2 \neq 0$) has minimal radial weight $W_0(s) = +2$ along generic rays ($\zeta_1\zeta_2 \neq 0$, limit $p_{12} = C_1 \cap C_2$), but drops to $W_0(s) = -2 \le W_{\mathrm{crit}}(2) = 0$ along non-generic rays converging to repelling fixed points $p_2 \in C_2 \setminus C_1$ (when $c_1 \neq 0$) or $p_1 \in C_1 \setminus C_2$ (when $c_2 \neq 0$). Consequently, $(f_K^*\omega_\lambda)\vert{}_{X_0^\circ}$ blows up at rate $r_0^{-4}$ along those rays, obstructing smooth extension across $\{x\} \subset X_0$ and $0 \in \CC^2$ as well as pointwise $g$-boundedness near $\Osubreg$.
			\item \emph{Degree $p = 3$:} The scale-invariant link volume form $\Theta_0 = \pi_2^*\dif\mathrm{vol}_{S^3/\mu_3}$ generating $\mathrm{H}^3_{\mathrm{dR}}(X_0^\circ; \CC) \cong \CC$ violates $W > W_{\mathrm{crit}}(3) = 1$ and diverges in $L^2$, whereas every closed $L^2$-integrable algebraic $3$-form has weights $W \ge 2$ and is explicitly $L^2$-exact via $h_{(W)}$. By contrast, the pulled-back relative transgression $3$-form $(f_K^*\alpha_2)\vert{}_{X_0^\circ}$ (\cite[Corollary~4.5 and Section~5.3]{Weiler2026a}) has radial weight $W_0(s) = +4 > 1$ on an open dense subset of generic rays (decaying at least as $O(r_0^4)$ along every generic ray), vanishes pointwise on non-generic rays, and extends smoothly to $(p_1^*\psi^*\alpha_2)|_{\widetilde{X}_0}$ on the minimal resolution $\widetilde{X}_0$.
			\item \emph{Degree $p = 4$:} Both $\dif\mathrm{vol}_{g_{\mathrm{orb}}}$ (with explicit $L^2$-primitive $\frac{1}{4}r^4\Theta_0$) and $(f_K^*p_2(F_{\ttt}))\vert{}_{X_0^\circ}$ (generic weight $+4 > W_{\mathrm{crit}}(4) = 2$, vanishing pointwise on non-generic rays, with smooth primitive $-(f_K^*\alpha_2)\vert{}_{X_0^\circ}$ extending smoothly across $\Bor_x$ on $\widetilde{X}_0$) are pointwise $g_{\mathrm{orb}}$-bounded and $L^2$-integrable on $B_\eps(x) \cap X_0^\circ$.
		\end{enumerate}
	\end{proposition}
	
	Together, Theorem~\ref{thm:algebraic_extension_criterion}, Corollaries~\ref{cor:holomorphic_antiholomorphic_filter}--\ref{cor:l2_cohomology_weight_filter}, and Proposition~\ref{prop:a2_weight_realization} complete our algebraic analysis of the boundary extension problem on the nilpotent cone $\nil \subset \slk$. By combining the Springer--Iwasawa diagram~\eqref{pbdiag} with the local complex-analytic product decomposition along the open dense subregular boundary stratum $\Osubreg \subset \del\Oreg$ (Remark~\ref{rem:transverse_reduction}), we reduced the high-dimensional analytic problem of extending pulled-back differential forms across $\del\Oreg$ to a concrete weight-grading analysis on the two-dimensional punctured Kleinian surface $X_0^\circ = S_x \cap \Oreg \cong \{u^k + vw = 0\} \setminus \{0\} \cong (\CC^2 \setminus \{0\})/\mu_k$ under the contracting one-parameter subgroup action $\rho(t)$ of weights $(2, k, k)$. The resulting radial weight filter establishes a sharp dichotomy in all degrees $p \ge 2$: every non-trivial de Rham cohomology class on $X_0^\circ$ (in degree $p = 3$, weight $W = 0$) and every pulled-back characteristic or transgression form in degree $p \ge 2$ exhibiting non-positive raywise weights $W_0(s) \le 0$ along non-generic contracting rays violates the pointwise boundedness bound $W \ge p$ (as well as the ambient extension bound $W \ge 2p$, falling at or below the critical $L^2$-threshold $W_{\mathrm{crit}}(p) = p - 2$) and blows up in metric norm as one approaches $x \in \Osubreg$ along rays converging to repelling fixed points in $\Bor_x$; conversely, every closed algebraic differential form whose boundary behavior is mild enough to pass the $L^2$-weight filter is forced into strictly positive radial weights $W \ge 1 > 0$, where it is explicitly cobounded by the algebraic Euler contracting homotopy $h_{(W)} = \frac{1}{W}\iota_{\mathcal{E}_\rho^{\mathrm{rad}}}$. In this way, the contrast between the rich odd cohomology of the regular orbit $\mathrm{H}^*(\Oreg; \CC) \cong \mathrm{H}^*(\SUk; \CC)$ (Theorem~\ref{oregsuk}) and the intersection-cohomological acyclicity $\IH^{>0}(\nil, \QQ) = 0$ of the nilpotent cone (Propositions~\ref{prop:ih_nil_vanishing} and~\ref{prop:borho_rhm}) is realized at the level of explicit differential forms by a single elementary weight inequality.
	
	\subsection{Extension to General Simple Lie Algebras and Concluding Remarks}\label{sec:filter_applications}
	
	We conclude Section~\ref{algex} by extending the subregular $1$-parameter subgroup weight filter uniformly from $\slk$ to every simple complex Lie algebra, followed by a brief conceptual summary relating our weight criteria to the Hilbert--Mumford criterion.
	
	\begin{proposition}[Universal Subregular Filter Across Simple Lie Algebras]\label{prop:universal_simple_lie_filter}
		Let $\g$ be any simple complex Lie algebra of rank $r$ (that is, semisimple with connected Dynkin diagram $\Delta$), let $G$ be a connected semisimple complex algebraic group with Lie algebra $\g$ (for instance, $G = \SLk$ for $\g = \slk$), let $\nil(\g)$ be its nilpotent cone, and let $x \in \Osubreg(\g)$ be a subregular nilpotent element embedded in an $\sll{2}$-triple $(x, h, y)$ with Slodowy slice $S_x = x + \mathfrak{z}_\g(y)$ and contracting action $\rho(t) = t^2\Ad(\lambda(\inv{t}))$ (\cite[Sections~7.3--7.4]{Slodowy1980}).
		
		Then the transverse surface $X_0 := S_x \cap \nil(\g) = \{P(z_r, z_{r+1}, z_{r+2}) = 0\} \subset \CC^3$ is a Kleinian surface singularity $\CC^2/\Gamma$ for a finite subgroup $\Gamma \subset \mathrm{SL}_2(\CC)$ conjugate into $\mathrm{SU}(2)$, of Kleinian type $\Delta$ when $\Delta$ is simply-laced (types $A_r, D_r, E_6, E_7, E_8$) and of the associated unfolded simply-laced type ${}_h\Delta = A_{2r-1}, D_{r+1}, E_6, D_4$ for the non-simply-laced types $\Delta = B_r, C_r, F_4, G_2$, respectively (\cite[Section~6.1, pp.~72--74, and Section~6.4, Theorem, p.~92]{Slodowy1980}). On the punctured surface $X_0^\circ := X_0 \setminus \{x\} \cong (0, \infty) \times (S^3/\Gamma)$, the canonical nowhere-vanishing holomorphic $2$-form $\Omega_{\mathrm{can}}$, glued on the charts $\{\del P/\del z_j \neq 0\}$ ($j \in \{r, r+1, r+2\}$) from
		\[
		\Omega_{\mathrm{can}} \;=\; \frac{\dif z_{r+1} \wedge \dif z_{r+2}}{\del P/\del z_r} \;=\; -\frac{\dif z_r \wedge \dif z_{r+2}}{\del P/\del z_{r+1}} \;=\; \frac{\dif z_r \wedge \dif z_{r+1}}{\del P/\del z_{r+2}}
		\]
		(which agree on overlaps since $\dif P|_{X_0^\circ} = 0$, generalizing Lemma~\ref{lem:poincare_residue_quotient_metric}(i)), carries the universal $\rho(t)$-weight
		\begin{equation}\label{eq:universal_kappa_2}
			\kappa \;:=\; \operatorname{wt}_\rho(\Omega_{\mathrm{can}}) \;=\; (w_r + w_{r+1} + w_{r+2}) - d_r \;=\; 2
		\end{equation}
		for every simple Lie type ($A_r$ for $r \ge 1$, $B_r$ for $r \ge 2$, $C_r$ for $r \ge 3$, $D_r$ for $r \ge 4$, $E_6, E_7, E_8, F_4, G_2$). Consequently, Theorem~\ref{thm:algebraic_extension_criterion} (with the ambient $\CC^3$ bound $2p$ replaced by $w_r p$) and Corollaries~\ref{cor:holomorphic_antiholomorphic_filter}, \ref{cor:closed_exact_euler_homotopy}, and~\ref{cor:l2_cohomology_weight_filter} (with $S^3/\mu_k$, $u^k + vw = 0$, and the weights $(2, k, k)$ replaced by $S^3/\Gamma$, the Kleinian normal form $P = 0$ of $\CC^2/\Gamma$, and $(w_r, w_{r+1}, w_{r+2})$, respectively, and with the same $L^2$-threshold $W > W_{\mathrm{crit}}(p) = p - 2$) hold verbatim for every simple complex Lie algebra $\g$.
	\end{proposition}
	
	\begin{proof}
		By \cite[Section~7.4, Proposition~2, table on p.~112]{Slodowy1980}, the restricted adjoint quotient on $S_x$ has component $\rho(t)$-degrees $(d_1, \dots, d_r)$ and slice coordinate weights $(w_1, \dots, w_{r+2})$ with $w_i = d_i$ for $i = 1, \dots, r-1$. Setting the first $r - 1$ invariants to zero eliminates $z_1, \dots, z_{r-1}$ and leaves the defining polynomial $P(z_r, z_{r+1}, z_{r+2})$ of $X_0 \subset \CC^3$, whose coordinate weights $(w_r, w_{r+1}, w_{r+2})$ and $\rho(t)$-degree $d_r$ evaluate across all irreducible Dynkin types to:
		\begin{center}
			\renewcommand{\arraystretch}{1.15}
			\begin{tabular}{c|c|c}
				Type & $(w_r, w_{r+1}, w_{r+2})$ & $d_r$ \\ \hline
				$A_r$ ($r \ge 1$) & $(2, r+1, r+1)$ & $2r+2$ \\
				$B_r$ ($r \ge 2$) & $(2, 2r, 2r)$ & $4r$ \\
				$C_r$ ($r \ge 3$) & $(4, 2r-2, 2r)$ & $4r$ \\
				$D_r$ ($r \ge 4$) & $(4, 2r-4, 2r-2)$ & $4r-4$ \\
				$E_6$ & $(6, 8, 12)$ & $24$ \\
				$E_7$ & $(8, 12, 18)$ & $36$ \\
				$E_8$ & $(12, 20, 30)$ & $60$ \\
				$F_4$ & $(6, 8, 12)$ & $24$ \\
				$G_2$ & $(4, 4, 6)$ & $12$
			\end{tabular}
		\end{center}
		Since $P$ is quasihomogeneous of weight $d_r$, each partial derivative $\del P/\del z_j$ has weight $d_r - w_j$, so $\Omega_{\mathrm{can}}$ has weight $(w_r + w_{r+1} + w_{r+2}) - d_r$. In every row of the table, $(w_r + w_{r+1} + w_{r+2}) - d_r = 2$, proving~\eqref{eq:universal_kappa_2}, and $\min(w_r, w_{r+1}, w_{r+2}) = w_r$. Moreover, in every type, $(w_r, w_{r+1}, w_{r+2})$ coincides with the homogeneous polynomial degrees of the three fundamental $\Gamma$-invariant polynomials generating $\CC[\zeta_1, \zeta_2]^\Gamma$ (generalizing $u = -\zeta_1\zeta_2$, $v = \zeta_1^k$, $w = -(-\zeta_2)^k$ of degrees $(2, k, k)$ in Theorem~\ref{thm:rdp_normal_forms} and Lemma~\ref{lem:poincare_residue_quotient_metric}(ii); \cite[Section~6.1, pp.~72--73, Section~6.2, pp.~77--78, and Section~8.2, p.~124]{Slodowy1980}), so the Kleinian quotient map $\pi_\Gamma \colon \CC^2 \setminus \{0\} \to X_0^\circ$ is equivariant with respect to the isotropic scalar dilation $\tilde{\rho}(t)(\zeta_1, \zeta_2) = (t\zeta_1, t\zeta_2)$ and $\rho(t)$, i.e., $\pi_\Gamma \circ \tilde{\rho}(t) = \rho(t) \circ \pi_\Gamma$ for all $t \in \CC^\times$.
		
		Writing $\pi_\Gamma^*\Omega_{\mathrm{can}} = q(\zeta_1, \zeta_2)\,\dif\zeta_1 \wedge \dif\zeta_2$, the nowhere-vanishing holomorphic function $q$ on $\CC^2 \setminus \{0\}$ extends holomorphically to $\CC^2$ by Hartogs' theorem and is homogeneous of degree $\kappa - 2 = 0$ under $\tilde{\rho}(t)$, hence is a non-zero constant $c \in \CC^\times$. Averaging the standard Hermitian inner product on $\CC^2$ over the finite group $\Gamma \subset \mathrm{SL}_2(\CC)$ produces a $\Gamma$-invariant Hermitian inner product, so $\Gamma$ conjugates into $\mathrm{SU}(2)$ (matching the explicit $\mathrm{SU}(2)$ representatives in \cite[Section~6.1, pp.~73--74]{Slodowy1980}) and acts freely and isometrically on $\CC^2 \setminus \{0\}$. The Euclidean metric $g_{\mathrm{flat}} = \dif r \otimes \dif r + r^2 g_{S^3}$ therefore descends along the Riemannian covering $\pi_\Gamma$ to a conical quotient metric $g_{\mathrm{orb}} = \dif r \otimes \dif r + r^2 g_{S^3/\Gamma}$ with volume form $\dif\mathrm{vol}_{g_{\mathrm{orb}}} = \frac{1}{4\abs{c}^2}\Omega_{\mathrm{can}} \wedge \quer{\Omega}_{\mathrm{can}} = r^3\,\dif r \wedge \dif\mathrm{vol}_{S^3/\Gamma}$ of radial weight $2\kappa = 4$. Since the arguments of Theorem~\ref{thm:algebraic_extension_criterion} and Corollaries~\ref{cor:holomorphic_antiholomorphic_filter}, \ref{cor:closed_exact_euler_homotopy}, and~\ref{cor:l2_cohomology_weight_filter} depend only on the quasihomogeneous weights $(w_r, w_{r+1}, w_{r+2})$, the equivariance of $\pi_\Gamma$, and the conical metric $g_{\mathrm{orb}}$ (and not on the specific monomials of the normal form $P$), they carry over verbatim with $\min(w_r, w_{r+1}, w_{r+2}) = w_r$ replacing $2$ in the ambient $\CC^3$ bound.
	\end{proof}
	
	\begin{remark}[Differential-Form Analogue of the Hilbert--Mumford Criterion]\label{rem:hilbert_mumford_and_generalizations}
		Whereas the classical Hilbert--Mumford criterion in geometric invariant theory tests the semistability of points under a reductive group via numerical weights of linearized line bundles along one-parameter subgroups, Theorem~\ref{thm:algebraic_extension_criterion} and Corollaries~\ref{cor:smooth_forms_iwasawa_filter}--\ref{cor:l2_cohomology_weight_filter} (together with Proposition~\ref{prop:universal_simple_lie_filter}) provide an analogous numerical test for differential forms on a stratified singular space: global boundary boundedness and local $L^2$-admissibility along $\del\Oreg$ are reduced, via transverse slice localization and Slodowy's adapted $1$-parameter subgroup $\rho(t) = t^2\Ad(\lambda(\inv{t}))$, to checking the linear weight inequalities $W_0(s) \ge p$ (pointwise $g_{\mathrm{orb}}$-boundedness along the ray through $s$), $W \ge 2p$ (or $W \ge w_r p$ in general simple types, for smooth extension from the ambient slice $\CC^3$), and $W_0 > p - 2$ (local $L^2$-integrability near $x$).
	\end{remark}
	
	Taken together, the results of this paper resolve the boundary extension problem on $\Oreg$ at the level of explicit differential forms. While the pullback of left-$K$-invariant cohomology from $K/T$ becomes exact on $\Oreg$ via explicit transgression primitives, localization to the subregular Kleinian slice $X_0^\circ$ reveals that every leading boundary obstruction is governed by Slodowy's contracting $1$-parameter subgroup $\rho(t)$: repelling directions along the subregular Springer fiber $\Bor_x$ drive flag pullbacks to negative radial weights and severe metric blow-up (while the weight-$0$ generator of $\mathrm{H}^3_{\mathrm{dR}}(X_0^\circ; \CC)$ diverges in $L^2\Omega^3$), whereas every closed $L^2$-admissible algebraic form in degrees $p \ge 2$ is forced into strictly positive radial weights and explicitly cobounded by the algebraic Euler homotopy $h_{(W)}$, realizing the local $L^2$-acyclicity $\mathrm{H}_{(2)}^{>0}(U \cap \Oreg) = 0$ underlying $\IH^{>0}(\nil; \CC) = 0$.

\end{document}